\documentclass[11pt,a4paper]{article}
\usepackage[T1]{fontenc}
\usepackage{lmodern}
\usepackage{amsmath,amssymb,amsthm,mathtools}
\usepackage[margin=28mm,headheight=14pt]{geometry}
\usepackage{array,longtable,booktabs}
\usepackage{xcolor}
\usepackage[colorlinks=true,linkcolor=blue!50!black,citecolor=blue!50!black,urlcolor=blue!50!black]{hyperref}
\usepackage{enumitem}
\setlist{itemsep=3pt,topsep=5pt}
\numberwithin{equation}{section}
\hypersetup{bookmarksdepth=2,bookmarksopen=true,bookmarksopenlevel=1}
\newtheorem{theorem}{Theorem}[section]
\newtheorem{lemma}[theorem]{Lemma}

\newtheorem{corollary}[theorem]{Corollary}
\theoremstyle{definition}

\theoremstyle{remark}

\newcommand{\R}{\mathbb R}
\newcommand{\C}{\mathbb C}
\newcommand{\Sym}{\operatorname{Sym}}

\newcommand{\im}{\operatorname{im}}
\newcommand{\rank}{\operatorname{rank}}

\newcommand{\Isom}{\operatorname{Isom}}

\newcommand{\cyc}{\operatorname{cyc}}
\newcommand{\Id}{\operatorname{Id}}

\newcommand{\dd}{\mathrm d}

\newcommand{\nablah}{\nabla^h}

\newcommand{\diag}{\operatorname{diag}}

\usepackage{mathrsfs,tabularx,microtype,graphicx}
\allowdisplaybreaks[2]
\theoremstyle{plain}\newtheorem{thm}[theorem]{Theorem}
\newtheorem{prop}[theorem]{Proposition}
\newtheorem{lem}[theorem]{Lemma}

\theoremstyle{remark}
\DeclareMathOperator{\sym}{Sym}

\DeclareMathOperator{\trd}{trdeg}
\DeclareMathOperator{\curl}{curl}
\newcommand{\F}{\mathbb F}
\newcommand{\K}{\mathbb K}
\newcommand{\PP}{\mathsf P}
\newcommand{\JJ}{\mathcal J}

\newcommand{\OO}{\mathcal O}
\newcommand{\HH}{\nabla^{H}}
\newcommand{\VV}{\nabla^h}
\newcommand{\Span}{\operatorname{span}}

\newcommand{\vv}{\nabla^h}
\newcommand{\hh}{\nabla^{H}}

\newcommand{\1}{\mathbf{1}}
\newcommand{\fitmath}[1]{\resizebox{\linewidth}{!}{$\displaystyle #1$}}
\newcommand{\stag}[1]{\href{https://stacks.math.columbia.edu/tag/#1}{\texttt{#1}}}
\newcommand{\arx}[1]{\href{https://arxiv.org/abs/#1}{arXiv:#1}}
\newcommand{\doi}[2]{\href{https://doi.org/#1}{#2}}
\usepackage{fancyhdr}
\definecolor{ink}{RGB}{28,54,83}
\hypersetup{linkcolor=ink,citecolor=ink,urlcolor=ink,
pdftitle={The Landsberg\textendash Berwald problem in dimension three},
  pdfauthor={Zhuoqi Li and Zheming Xu},
  pdfsubject={Landsberg metrics and Berwald rigidity in dimension three},
  pdfkeywords={Finsler geometry, Landsberg metric, Berwald curvature, indicatrix, Cartan tensor},
  bookmarksnumbered=true,bookmarksopenlevel=0}
\theoremstyle{plain}
\newtheorem{keyprop}{Proposition}

\newcommand{\currentpart}{}
\makeatletter
\newcommand{\recordparttitle}[1]{\def\@currentlabelname{#1}}
\makeatother
\fancypagestyle{paper}{%
  \fancyhf{}
  \fancyhead[L]{\small\color{ink}\thepart\quad\currentpart}
\fancyhead[R]{\footnotesize Zhuoqi Li and Zheming Xu}
  \fancyfoot[C]{\thepage}
  \renewcommand{\headrulewidth}{.3pt}}
\makeatletter
\renewcommand*\l@part[2]{%
  \addpenalty{-300}\addvspace{.82em}%
  \begingroup
    \parindent\z@ \rightskip\@pnumwidth \parfillskip-\@pnumwidth
    \leavevmode\color{ink}\bfseries\setlength\@tempdima{2.35em}%
    #1\nobreak\hfill\nobreak\hb@xt@\@pnumwidth{\hss #2}\par
    \nobreak\vskip .13em
  \endgroup}
\renewcommand*\l@section{\vspace{.48pt}\@dottedtocline{1}{2.35em}{2.1em}}
\renewcommand*\l@subsection{\@dottedtocline{2}{4.45em}{2.65em}}
\renewcommand{\@dotsep}{5.5}
\makeatother
\newcommand{\paperpart}[3]{%
  \clearpage
  \refstepcounter{part}\recordparttitle{#2}\label{#1}%
  \renewcommand{\currentpart}{#3}%
  \pagestyle{paper}\thispagestyle{plain}%
  \addcontentsline{toc}{part}{\protect\numberline{\thepart}#2}%
  \begingroup\parindent0pt
    {\normalfont\small\scshape\color{ink}Part \thepart\par}
    \vspace{4pt}{\Large\bfseries #2\par}
    \vspace{2pt}{\color{ink}\hrule height .5pt}\vspace{9pt}
  \endgroup\noindent\ignorespaces}
\newcommand{\opentoc}{%
  \begingroup\linespread{.985}\small
  \setlength{\parskip}{0pt}
  \pdfbookmark[0]{Contents}{index}%
  \tableofcontents
  \endgroup}
\newcommand{\grad}{\operatorname{grad}}

\newcommand{\Nh}{\HH}
\newcommand{\Nv}{\nablah}
\newcommand{\ho}{H_\circ}

\newcommand{\eqs}[2]{\eqref{#1}--\eqref{#2}}

\newcommand{\rankset}{\mathcal U_Q}
\begin{document}
\title{\vspace{-1.45cm}The Landsberg--Berwald problem\\in dimension three}
\author{Zhuoqi Li \and Zheming Xu}
\date{\vspace{-1.6em}}
\maketitle\thispagestyle{plain}
\begin{abstract}
We prove that every regular Landsberg metric on a three-dimensional
manifold is Berwald. In dimensions at least four, pointwise isotropy
of the indicatrix implies constant sectional curvature by Schur's lemma.
In dimension three the indicatrix is a surface, so isotropy is automatic. We show that the Gaussian curvature is constant on each connected
component of the locus where the angular Berwald quartic has
insertion rank two.
We use mixed derivatives of the Cartan cubic to exclude poles of
rational functions on complete algebraic curves associated with a
moving frame and its conormal. A Killing field argument and a
maximum principle for three spectral parameters exclude rank~two.
\end{abstract}


\opentoc
\addtocontents{toc}{\protect\setcounter{tocdepth}{2}}
\paperpart{pt:one}{The Landsberg equation and the indicatrix}{The Landsberg equation}

\section{Introduction}\label{intro}
Let $P_\gamma$ denote canonical parallel translation along a curve
$\gamma$ in a Finsler manifold. For a Landsberg metric,
\[
 g_{P_\gamma(y)}\big((dP_\gamma)_y u,(dP_\gamma)_y v\big)=g_y(u,v).
\]
For a Berwald metric, $P_\gamma$ is linear. The Landsberg--Berwald
problem asks whether the isometry condition forces this linearity.
The answer depends on the dimension.

We use the regularity conventions of Section~\ref{h:sec:conventions}.
In particular, smoothness and strong convexity hold on the entire
slit tangent bundle. The theorem applies to compact and noncompact
manifolds alike and includes incomplete and nonreversible metrics.

\begin{thm}\label{main}
Let $M$ be a smooth three-dimensional manifold without boundary
and let $F$ be a regular Landsberg metric on $M$. Then $F$ is Berwald.
\end{thm}

The main step concerns the curvature of the indicatrix.
Write $\Sigma_x=\{y\in T_xM:F(x,y)=1\}$ and let $h$ be its
induced Riemannian metric. Lowering the output index of the
Berwald tensor and restricting to $T_y\Sigma_x$ gives a symmetric
quartic $Q$. It is the horizontal derivative of the Cartan cubic.
Let $\rankset$ be the open set of unit vectors $(x,y)$ where
\[
 \iota_{Q,y}\colon T_y\Sigma_x\longrightarrow\Sym^3 T_y^*\Sigma_x,\qquad
 X\longmapsto Q(X,\cdot,\cdot,\cdot)
\]
has rank two.

\begin{keyprop}[Angular curvature in dimension three]\label{coreA}
For a smooth strongly convex Landsberg metric in dimension three,
the Gaussian curvature $\kappa$ of the indicatrix is constant on
each connected component of $\rankset$.
\end{keyprop}

\noindent\textbf{Why dimension three is different.}
For a base of dimension $n\ge4$ the indicatrix has dimension
$m=n-1\ge3$. On the full-rank locus the higher-dimensional
argument first gives pointwise isotropy
$R^h=\kappa R_0$, with $R_0$ the unit-curvature tensor
\cite[Proposition~4.4]{LMZ}. Thus
$\operatorname{Ric}^h=(m-1)\kappa h$ and
$\operatorname{Scal}^h=m(m-1)\kappa$. The contracted Bianchi
identity gives Schur's conclusion through
\[
                      (m-2)\,\dd_\Sigma\kappa=0.
\]
For $n=3$ there is only one tangent two-plane at each point of
$\Sigma_x$. The identity $R^h=\kappa R_0$ holds on every surface,
and the coefficient $m-2$ vanishes.

We obtain $\dd_\Sigma\kappa=0$ from the compatibility of horizontal
and angular derivatives of the Cartan cubic. A nonzero derivative
would produce a moving frame whose Zariski closure and projective
normal lead to four cases. In each we construct a nonconstant
rational function on a complete curve and use the differential
equations to exclude every pole. Horizontal invariance then gives
Proposition~\ref{coreA}. Section~\ref{sec:proper} lists the four
functions and explains the deduction.

\begin{corollary}[The Landsberg--Berwald problem]\label{dimension}
Let $n\ge 2$. There exists an $n$-dimensional manifold carrying a
regular Landsberg metric that is not Berwald if and only if $n=2$.
\end{corollary}
\begin{proof}
Mao~\cite[Theorem~1.1]{Mao} constructed such a metric on a plane
domain. In dimension three the assertion follows from
Theorem~\ref{main}. In dimensions $n\ge4$ it follows from the
closed and open cases of Z.~Li, Mao and Zhou~\cite{Closed,LMZ},
applied to each connected component.
\end{proof}

\subsection{Historical background and related work}\label{history}
The problem stems from Landsberg's work on the calculus of
variations~\cite{Landsberg} and Berwald's study of parallel
translation~\cite{Berwald}. For a Landsberg metric the energy covector annihilates the
third fibre derivative of the spray. For a Berwald metric this
derivative vanishes.

Regularity in every direction is essential. On a surface, Bryant's
coframing description~\cite{Bryant} separates the local structure
equations from the problem of realizing a coframing by a Finsler
metric. The latter requires a closed, strongly convex indicatrix
in each tangent plane. For the basic curvature identities
see Bao, Chern and Shen~\cite{BCS} and Shen~\cite{ShenSurvey}.
Asanov's Finsleroid examples~\cite{Asanov} have exceptional
directions. Bao~\cite{Bao} called non-Berwald Landsberg metrics
\emph{unicorns}.

In Szab\'o's averaging argument~\cite{Szabo}, the differential
$(dP_\gamma)_y$ depends on the integration variable $y$.
As Matveev~\cite{Matveev} observed, the isometry identity above
does not directly give invariance of the averaged metric.
Szab\'o's correction~\cite{Correction} identifies the missing
step as the passage to the dual Landsberg condition.

For $n\ge3$, Shen~\cite[Theorem~1.1]{ShenAB} proved that every
regular Landsberg $(\alpha,\beta)$-metric is Berwald.
Sabau, Shibuya and Shimada~\cite{SSS} studied the existence of
generalized Landsberg structures on surfaces.
Crampin~\cite{Crampin} proved rigidity for $R$-quadratic
Landsberg metrics on compact manifolds of dimension at least three.
Here $R$-quadratic means that the Riemann curvature is quadratic
in the tangent vector. Vincze~\cite{Vincze} related Asanov's
examples to linear connections preserving the Finsler norm
and allowing torsion.
Xu and Matveev~\cite{XuMatveev} proved rigidity in dimension at
least three for tangent norms with linear
$\mathrm{SO}(k)\times\mathrm{SO}(n-k)$ symmetry.

Using an equivalence theorem for Minkowski spaces, M.~Li~\cite{LiMean}
proved that in dimension at least three the vanishing of the mean
Berwald curvature suffices for a Landsberg metric to be Berwald.
Crampin~\cite{Transport,Survey} studied the parallel translation
formulation and surveyed the known rigidity criteria.
M.~Li~\cite{LiClosed} proved rigidity on a closed manifold under
a definiteness assumption on the mean Berwald curvature.

In 2026, Mao and Zhou~\cite[Theorem~1.1]{MZ} proved the
three-dimensional theorem for closed manifolds. They used
the Killing fields of the indicatrix to obtain
$R$-quadraticity. In dimensions $n\ge4$, Ming Li and
Kefeng Liu~\cite[Theorem~1.1]{LLAnalytic} proved rigidity under real
analyticity of each tangent norm on the whole slit tangent space.
Their proof uses a twisted Codazzi equation for the angular
Berwald quartic.

In dimension two, Mao~\cite{Mao} constructed a regular example
of zero flag curvature with nonzero Berwald tensor by solving
a return problem for a periodically forced oscillator.
M.~Li and Liu~\cite[Theorem~1.1 and Corollary~1.2]{LLFamilies}
constructed families of such metrics on plane domains, including
infinitely many pairwise locally nonhomothetic examples.
Z.~Li, Mao and Zhou~\cite[Theorem~1.1]{Closed} proved rigidity
on closed manifolds of dimension at least four.

For forward complete Landsberg metrics in dimension $n\ge3$,
M.~Li and Liu~\cite[Theorem~1.1]{LLVolume} proved rigidity if
the Holmes--Thompson volume of a forward ball about some fixed
center grows sublinearly along a sequence of radii tending to
infinity. Z.~Li, Mao and Zhou~\cite[Theorem~1.1]{LMZ} removed the
compactness hypothesis for $n\ge4$. They also constructed a
nonreversible Landsberg metric on the two-torus with nonzero
Berwald tensor~\cite[Theorem~1]{Torus}.

M.~Li and Liu~\cite[Theorems~A and~C]{LLFinite} also proved rigidity under finite regularity assumptions. For the energy $E=\tfrac12 F^2$, $C^{3,5}\cap C^{1,n+1}$ suffices on an arbitrary base of
dimension $n\ge4$ and $C^{2,4}$ suffices on a closed three-manifold.
Here $C^{a,r}$ denotes continuity of the derivatives of total
order at most $r$ involving at most $a$ base derivatives.

The horizontal variation of the Cartan cubic and its augmented
algebra follow Z.~Li, Mao and Zhou~\cite[Lemmas~3.1 and~12.2]{LMZ}.
The angular rank arguments of M.~Li and Liu~\cite[Lemma~2.1]{LLVolume}
also use Schur's lemma in angular dimension at least three.
Propositions~\ref{coreB}--\ref{coreE} below supply the four exclusions
needed on an angular surface. Even after curvature is constant,
the higher-dimensional construction of spectral parameters uses
two labels complementary to a given pair. Only one remains here.
Section~\ref{neg} derives the equations from the three edges of a
single triangle. Our continuation argument builds on
\cite[Sections~18--19]{LMZ} and \cite[Sections~9--10]{LLFinite}.
The gap function in Section~\ref{spec:gaps} permits distinct roots
of the same modulus.

\subsection{Outline of the proof}\label{overview}

\paragraph{Horizontal flatness (Sections~\ref{h:sec:conventions}--\ref{h:sec:frame}).}
Suppose the spray is nonquadratic at some base
point. Lemma~\ref{lem:rank} gives a direction in $\rankset$
over that point.

The commutators of horizontal lifts of coordinate fields are
Killing fields on $\Sigma_x$. The dimension bound for the Killing
algebra and the cyclic curvature identity imply that these fields
are linear in the fibre. A nonzero curvature field would generate
a group preserving $C$ and its horizontal variations. On
$\rankset$ the kernel of contraction on $T_xM$ is the radial line.
Its invariance forces the group to fix an open patch, a contradiction.
Proposition~\ref{pr:flat} gives a local product $D\times\Sigma$
with $h$ independent of the base point.

\paragraph{The moving frame (Sections~\ref{binary:quartics}--\ref{sec:proper}).}
We now outline the proof of Proposition~\ref{coreA}.
Suppose $\dd_\Sigma\kappa\ne0$ on an open subset of $\rankset$.
On a smaller set, the binary cubic $C(\xi,J\xi,J\xi)$ has three
simple nonisotropic roots, where $J$ is a quarter-turn.
Adjoining a unit to the angular plane gives an associative
algebra whose three primitive idempotents determine a moving
frame. Two of their weights are independent horizontal
coordinates. The tangent plane of the resulting frame surface
determines $Q$ up to scale.

Take Taylor series at a point where these independence conditions
hold. Over the field of horizontal constants, let $d$ be the
dimension of the Zariski closure of the frame, and let $t_O$ be
the transcendence degree contributed by its projective normal
over the field of the frame. Lemma~\ref{lem:split} leaves four
pairs $(d,t_O)$. Propositions~\ref{coreB}--\ref{coreE} exclude them.

\paragraph{Poles on complete curves (Sections~\ref{normal}--\ref{finish}).}
In each case the differential equations exclude all poles of a
nonconstant rational function on a complete curve. The table in
Section~\ref{sec:proper} lists the four functions. Appendix~\ref{app:places}
records the restrictions of the derivations at the successive
places. Appendix~\ref{app:calculations} gives the coefficient
and rank calculations used in these tests.

When $t_O=0$, the normal is algebraic over the frame.
In a frame adapted to a root the cubic has entries
$(c,b,0,b+(1-\kappa)/b)$. The two cases share a pole estimate
for $c$ along $b=0$. For $d=2$, the boundary of the frame
surface supplies the orders at the two ends of the spin
parameter. The reciprocal of a leading coefficient would then
be regular on the projective line and vanish at infinity.
For $d=3$, the spin parameter is held generic. The Jacobi
equation along an angular geodesic controls the two transverse
derivatives and excludes a pole of $c$ on the resulting curve.

When $t_O=2$, restriction to a general line in the plane of
normal ratios gives a function of degree one on that line.
A periodic Hamiltonian change of coordinates gives a finite
set of harmonics for the first variation. Decomposability of a
Lagrangian three-plane forces the limiting direction of the
momentum to be aligned. Its first correction follows from the
transport of one angular momentum, since a transverse variation
removes the integral of the transport error. The residue calculation
in Section~\ref{sec:residue} then excludes the pole.

When $t_O=1$, the normal describes a curve. In the projective
coordinates $[a_0:a_1:a_2]$ of Section~\ref{sec:proper}, consider
\[
             \Psi_i=\frac{a_i(a_k-a_j)}{a_ja_k}
             \qquad ((i,j,k)\ \text{cyclic}).
\]
Sections~\ref{edge}--\ref{endslope} exclude intersections with the coordinate lines away from the vertices.
At the $i$th vertex take $a_i=1$. Equality of the leading terms
of $a_j$ and $a_k$ need not remove the pole of $\Psi_i$.
Section~\ref{equal} gives the stronger divisibility
$a_k-a_j=O(a_j^2)$ on every branch. Thus $\Psi_i$ is regular
there. All three functions would be constant, confining the image in the $H$ plane to three lines which cannot coincide. This proves Proposition~\ref{coreA}.

\paragraph{Unit curvature (Sections~\ref{const:split}--\ref{unitcase}).}
Each component of $\rankset$ contains a regular frame patch.
For $\kappa=1$ the Cartan multiplication operators commute.
In a simultaneous eigenframe the mixed derivative equations
give a nonvanishing local Killing field. Along its orthogonal
geodesics a scalar quantity satisfies a linear equation. Its
dependence on the frame angle gives a second equation,
incompatible with the asymptotics of the linear solution.

\paragraph{Spectral parameters (Sections~\ref{h:sec:frameeq}--\ref{spec:finish}).}
For $\kappa\ne1$ the three primitive idempotents yield three
distinct parameters $m_i$ and a local height function whose
restriction to each unit-speed angular geodesic satisfies
$b''+\kappa b=0$. On a fixed indicatrix set
\[
       \Phi=\prod_{i<j}\frac{|m_i-m_j|^2}{(|m_i|+|m_j|)^2}.
\]
The ratios of the $m_i$ give local coordinates in which $\Phi$
has no local maximum, even at a tie between moduli. We recover the $m_i$ from the two derivatives
of $C$ and derive a linear equation for the spectral endomorphism.
Along a finite-length arc on which $\Phi$ stays bounded away
from zero, the spectral projections have limits and the
parameters extend across the endpoint. Consequently $\Phi$
extends by zero to a continuous function on the compact
indicatrix. Its positive maximum gives the final contradiction.

\subsection{Notation and conventions}
All smoothness assertions on a slit tangent bundle mean $C^\infty$.
Complexification uses bilinear extensions of real pairings.
For a symmetric binary tensor, entry $j$ contains $j$ copies of
the second vector without a binomial factor. Derivatives of moving
components include the derivatives of their slots. We use
$D\log f=D f/f$ also over $\C$. We denote the Gaussian curvature of the indicatrix
by $\kappa$ in Parts~I, VII and VIII and by $K$ in Parts~II--VI.
In the binary calculation $k=1-K$ and $\beta=K-1$.

\section{The two derivatives of the Cartan cubic}\label{h:sec:conventions}
Let $M$ be a smooth three-manifold and $T^\circ M=TM\setminus0$. Regularity means that $F$ is continuous on $TM$, positive and smooth on $T^\circ M$, positively homogeneous of degree one in the fibre variable and has a positive-definite fundamental tensor. Write
\begin{equation}\label{h:eq:finsler}
 E=\tfrac12 F^2,\qquad p=d_yE,\qquad g_{ij}=\partial_{y^i}\partial_{y^j}E,\qquad
 C_{ijk}=\tfrac12\partial_{y^k}g_{ij}.
\end{equation}
On the vector space $V=T_xM$, $D$ denotes the original affine derivative. The endomorphism $C_u$ is defined by $g(C_uv,w)=C(u,v,w)$. Euler's identities give
\[
 p_y=g_y(y,\cdot),\qquad p_y(y)=F^2(y),\qquad C(y,\cdot,\cdot)=0.
\]
At $y\in\Sigma_x=\{F_x=1\}$ set
\[
 W=T_y\Sigma_x=\ker p_y,\qquad h_x=g|_W,\qquad
 u^\top=u-p_y(u)y.
\]
We omit $x$ when working on one fibre. Radial normalization maps any auxiliary Euclidean unit sphere diffeomorphically onto $\Sigma$. In particular $(\Sigma,h)$ is connected, compact and geodesically complete.

The curvature convention is $R^\nabla(X,Y)=[\nabla_X,\nabla_Y]-\nabla_{[X,Y]}$. Put $R_0(X,Y)Z=h(Y,Z)X-h(X,Z)Y$. The Levi--Civita connection of the Hessian metric $g$ is $D+C^\sharp$, since all three first derivatives of $g$ agree after permutation of the indices. With $r=F$ the metric is $dr^2+r^2h$. Thus on $\Sigma$ we have
\begin{align}
 D_XY&=\Nv_XY-C_XY-h(X,Y)y,\label{h:eq:affine}\\
 R^g(u,v)&=-[C_u,C_v],\qquad
 R^h(X,Y)=R_0(X,Y)-[C_X,C_Y].\label{h:eq:gauss}
\end{align}
Here $\Nv$ is the Levi--Civita connection of $h$. In the first curvature identity, derivatives of the lowered cubic cancel by symmetry of $D^4 E$, while differentiation of the inverse metric gives $-2[C_u,C_v]$. The connection commutator contributes $[C_u,C_v]$. The second identity follows by restricting the cone curvature to the angular directions. Also
\[
 T=\Nv C\in\Sym^4W^* .
\]
Indeed, in passing from $DC$ to the covariant derivative on angular slots the radial terms vanish and the three quadratic corrections are the three pairings of the four arguments.

In tangent coordinates set
\begin{align}
 G^a&=\tfrac12g^{ai}(E_{x^k y^i}y^k-E_{x^i}),&
 N_i^a&=\partial_{y^i}G^a,&
 \delta_i&=\partial_{x^i}-N_i^a\partial_{y^a},\label{h:eq:spray}\\
 \Gamma^a_{ij}&=\partial_{y^j}N_i^a,&
 B^a{}_{ijk}&=\partial_{y^i}\partial_{y^j}\partial_{y^k}G^a,&
 R^a{}_{ij}&=\delta_j N_i^a-\delta_i N_j^a.\label{h:eq:curv}
\end{align}
For fixed coordinate vectors $u,v$, write $N_u=u^iN_i$, $\delta_u=u^i\delta_i$. The vertical vector field $[\delta_u,\delta_v]$ on a fibre is denoted by $R_x(u,v)$. The labels $u,v$ are held fixed in all fibre derivatives of this field. The horizontal Berwald derivative $\Nh_u$ uses the matrix $DN_u$. On a vector field $Z$ along the projection it is given by
\[
 \Nh_u Z=\delta_u Z+(DN_u)Z .
\]
In particular $\Nh_u y=0$ by homogeneity. The condition $B^a{}_{ijk}=0$ is equivalent to the Berwald condition. The Landsberg equation is
\begin{equation}\label{h:eq:lands}
 p_a B^a{}_{ijk}=0 .
\end{equation}

We recall the metric identities in these conventions. Contracting the spray formula with $y$ gives $2p_aG^a=E_{x^k}y^k$. Differentiating in $y^i$ and using \eqref{h:eq:spray} gives $p_aN_i^a=E_{x^i}$, or $\delta_i E=0$. Two successive fibre derivatives yield
\begin{align}
 \delta_i p_j&=\Gamma^a_{ij}p_a,\nonumber\\
 \delta_i g_{jk}&=\Gamma^a_{ij}g_{ak}+\Gamma^a_{ik}g_{ja}+p_a B^a{}_{ijk}.\label{h:eq:metric}
\end{align}
Consequently horizontal differentiation preserves both $g$ and the angular subbundle. Along a fixed base path the differential of canonical parallel translation solves the linear variational equation with coefficient $-DN_{\dot x}$. By \eqref{h:eq:metric} this differential preserves $g$. On unit vectors a common interval for all initial directions exists by compactness. Subdivision of a finite path and reversal of the path give an isometry between the whole indicatrices.

We use $B$ also for the quartic obtained by lowering the vector index with $g$. Differentiating \eqref{h:eq:lands} in $y$ gives, for fixed labels,
\[
 B(u,v,w,z)=g(D^3G(u,v,w),z)=-p\big(D^4G(u,v,w,z)\big).
\]
Thus $B$ is completely symmetric. By homogeneity, $D^3G(y,u,v)=0$ at the reference vector $y$. Thus a radial insertion in any slot of $B$ gives zero. The angular quartic determines the original Berwald tensor on the slit by homogeneity and nondegeneracy.

Write $\mathcal R_{ij}=R_x(\partial_i,\partial_j)$ and
$K_x=\Isom(\Sigma_x,h_x)^0$. The groups $K_x$ are compact Lie
groups by the Myers--Steenrod theorem~\cite{MS} and compactness.
Translation identifies them by conjugation. Set
\[
       \OO=\{x\in M:B(x,\cdot)\not\equiv0\}.
\]
Suppose $\OO\ne\varnothing$. By homogeneity, $(x,y)\in\rankset$
if and only if the kernel of $u\mapsto B_y(u,\cdot,\cdot,\cdot)$
on $T_xM$ is $\R y$.

We use the connection on the angular bundle given by $\Nh$ in horizontal directions and by $\Nv$ in vertical directions. A tangent vector to the unit tangent bundle is uniquely the sum of a horizontal lift and an angular vector.

We recall the horizontal variation identity
\cite[Lemma~3.1]{LMZ} in the present conventions.

\begin{lemma}\label{h:lem:horizontal}
For a regular Landsberg metric and a fixed base vector $u$,
\begin{equation}\label{h:eq:HC}
 (\Nh_u C)(v,w,z)=B(u,v,w,z).
\end{equation}
In particular $\Nh_y C=0$.
\end{lemma}
\begin{proof}
Take all labels constant in the original coordinate trivialization. By \eqref{h:eq:metric},
\[
 \delta_u g(v,w)=g(D_vN_u,w)+g(v,D_wN_u).
\]
Apply $D_z$ to this identity. Since $[D_z,\delta_u]=-(D_zN_u)\cdot\partial_y$, the left hand side is
\[
 2\delta_u C(z,v,w)-2C(D_zN_u,v,w).
\]
The right hand side is
\[
 \begin{split}
 &2C(z,D_vN_u,w)+2C(z,v,D_wN_u)\\
 &\hspace{15mm}{}+g(D_zD_vN_u,w)+g(v,D_zD_wN_u).
 \end{split}
\]
The last two terms agree and are equal to $B(u,v,w,z)$. Collecting the three connection corrections proves the result. The assertion for $u=y$ follows by tensoriality and zero radial insertion.
\end{proof}

Let $V_X$ denote the angular vector with representative $X\in W$. Write $H_X=X^i\delta_i$ for the horizontal lift with this label and $\ho=y^i\delta_i$. When a label is a variable vector field, its components are differentiated in taking a bracket.

\begin{lemma}\label{h:lem:mix}
The mixed curvature of the angular connection is zero. For angular sections $X,Y$ one has
\begin{align}
 [H_X,V_Y]&=V_{\Nh_XY}-H_{\Nv_YX-C_YX}+h(X,Y)\ho,\label{h:eq:mix}\\
 [\ho,V_Y]&=V_{\Nh_yY}-H_Y .\label{h:eq:mix0}
\end{align}
Moreover $\Nh_uR^h=0$ for every horizontal direction $u$.
\end{lemma}
\begin{proof}
First fix one constant label $u$. Trivialize the indicatrices by canonical transport along parallel coordinate lines in this direction. In this trivialization $\Nh_u$ is ordinary differentiation. Each of the transport maps preserves $h$, hence its Levi--Civita connection and curvature. If an angular vector field and an angular section are obtained by transporting initial ones along the lines, their covariant angular derivative is transported as well. The angular field commutes with the coordinate lift along the lines. This proves vanishing of the mixed curvature for $\delta_u$ and any angular direction. Tensoriality at the point gives the assertion also for variable horizontal labels.

In the original tangent coordinates, $[\delta_u,V_Y]=V_{\Nh_uY}$ for constant $u$. For a variable label $X$, the additional term is the negative horizontal lift of $D_Y X$. Substitution of \eqref{h:eq:affine} proves \eqref{h:eq:mix}. Taking the label $y$ and using $D_Y y=Y$ gives \eqref{h:eq:mix0}.
\end{proof}

\section{The rank of the quartic and horizontal flatness}\label{sec:geom}

\subsection{The contraction map}
The full-rank reduction in higher dimensions appears in
\cite[Lemma~3.3]{LMZ}. In dimension three only rank one needs
to be ruled out once the quartic is nonzero. We give a direct
argument on an auxiliary sphere.

\begin{lem}[A direction of full rank]\label{lem:rank}
At every $x\in\OO$ the map $u\mapsto B_y(u,\cdot,\cdot,\cdot)$ has rank two for some direction $y\in\Sigma_x$.
\end{lem}
\begin{proof}
Put $A=\partial_y^2G$. By homogeneity its derivative annihilates $y$. If the maximum rank were one, on a rank-one neighborhood write $A=\Gamma(s)$ with $s$ a linear component of $A$. Symmetry of $\partial_y A$ implies that each nonzero output component of $\Gamma'$ is proportional to $\dd s\otimes\dd s$. Thus $\dd s$ spans a line depending only on $s$. Choose a smooth auxiliary unit covector $n(s)$ on that line. Differentiating $n(s)y=0$, which holds by homogeneity, gives
\[
             \dd s=-n(s)/(n'(s)y).
\]
Follow the great circle $n(s_0)y=0$ from the initial point on an auxiliary unit sphere. Locally the level $s=s_0$ is open in that circle by the implicit function theorem. Along overlapping rank-one charts the same component $s$ is a coordinate wherever $\dd s\ne0$, and the germs of $n$ agree there by the fixed sign. In particular $n'(s_0)$ stays fixed. At a first endpoint the displayed formula bounds $|\dd s|$ away from zero. A zero of its denominator would contradict smoothness. Otherwise the rank-one chart extends and the same local level continues. This would continue the formula to a zero of the linear functional $n'(s_0)$ on the circle, again impossible.
\end{proof}

\subsection{Intrinsic isometries and linear curvature fields}
In dimension three the curvature fields are linear on each fibre
for both compact and noncompact bases
\cite[Proposition~5.3, Corollary~6.2 and Remark~6.3]{MZ}.
See also \cite[Theorem~3.1]{LLVolume}. We recall the argument and
then use the radial kernel of the quartic to prove vanishing
over $\OO$.

\begin{prop}[Flatness on the non-Berwald locus]\label{pr:flat}
The canonical horizontal distribution is integrable over $\OO$.
On a sufficiently small box in $\OO$, parallel translation identifies
the indicatrices isometrically and independently of the path.
\end{prop}
\begin{proof}
By \eqref{h:eq:metric}, horizontal transport preserves the indicatrix metric. Its commutators $\mathcal R_{ij}=[\delta_i,\delta_j]$ are vertical Killing fields tangent to the indicatrix. Short transports are defined on the whole indicatrix by compactness, using the positive minimum of $E$ on the auxiliary unit spheres over a compact coordinate box. Their reverses give inverse transports.

First consider a fibre of constant Gaussian curvature $\kappa$.
Following the Codazzi argument of Mao and Zhou
\cite[Theorem~2.1 and Proposition~3.2]{MZ}, write
$C=(a,b,c,d)$ in orthonormal slots. By \eqref{h:eq:gauss},
\[
 1-\kappa=ac+bd-b^2-c^2.
\]
In a fixed linear basis put $f=\frac14\log\det g$. Then $\operatorname{tr}_h C=2\dd f$. Removing the trace by $A_{ijk}=C_{ijk}-(f_i h_{jk}+f_j h_{ik}+f_k h_{ij})/2$ gives by expansion
\[
 \kappa=1+\tfrac12|A|^2-\tfrac12|\dd f|^2 .
\]
At a maximum of $f$ we have $\kappa\ge1$. If $A$ were nowhere zero, the three positive maxima of its third harmonic on each unit tangent circle would form a three-sheeted covering of $\Sigma\simeq S^2$. Each sheet would give a nowhere vanishing tangent vector field. Thus $A$ vanishes somewhere, giving $\kappa\le1$ and hence $\kappa=1$.

The endomorphisms $C_X$ now commute. On the open set $C\ne0$ some $C_X$ has distinct eigenvalues, since the symmetry $C_X Y=C_Y X$ would force a family of scalar endomorphisms to vanish. Choose oriented orthonormal simultaneous axes locally and write $C=a(\theta^1)^3+b(\theta^2)^3$, $\nabla e_1=\omega e_2$. Codazzi in the three mixed slots gives
\[
 e_2 a=a\omega_1,\qquad e_1 b=-b\omega_2,\qquad a\omega_2+b\omega_1=0 .
\]
Write $(\omega_1,\omega_2)=t(a,-b)$ and $Z'=be_1+ae_2$. Then
\[
 \operatorname{div} Z'=e_1 b+e_2 a+b\omega_2-a\omega_1=0,\qquad
 -\kappa=e_1\omega_2-e_2\omega_1+\omega_1^2+\omega_2^2=-Z't.
\]
A quarter-turn changes the signs of $Z'$ and $t$ together. Thus $(\arctan t)Z'$ is intrinsic on this open set with divergence $1/(1+t^2)$. Multiply by a smooth cutoff in $|C|/\epsilon$ equal to zero below one and one above two. The absolute integral of the cutoff derivative term is bounded by a fixed multiple of
$\int_{\epsilon<|C|<2\epsilon}|\nabla C|\,\dd A_h$ since $|Z'|=|C|$. This tends to zero. Integrating the divergence on the closed surface and passing to the limit forces the open set to be empty. Consequently $\partial_y g=0$ and the norm is Euclidean.

Two independent Killing fields span the tangent plane on a dense open set. Otherwise one is locally a multiple of the other, with constant factor by the Killing equation, and the relation extends globally by the Jacobi equation. Thus two independent fields force constant curvature. Since transport preserves the dimension of the Killing algebra, every fibre in the box would then be Euclidean, contrary to $B\ne0$ somewhere on each fibre over $\OO$.

Finally each $\mathcal R^a_{ij}=\delta_j N_i^a-\delta_i N_j^a$ is homogeneous of degree one. Direct cyclic differentiation gives
\[
 \sum_{\mathrm{cyc}(i,j,k)}\partial_{y^k}\mathcal R^a_{ij}=0 .
\]
Indeed $\partial_{y^k}N_i^a$ is symmetric in $k,i$, cancelling both the horizontal terms and the products from the commutators with $\partial_{y^k}$. Where the curvature is nonzero all its components as fields have the form $\Omega_{ij}Z'$ for a fixed alternating form in the base arguments, by the dimension bound and homogeneous extension. Choose linear coordinates with $\Omega=\dd y^1\wedge\dd y^2$. The cyclic identity says $\partial_{y^3}Z'=0$. For $(y^1,y^2)\ne0$ the field therefore equals its value at $y^3=1$, a smooth extension across the origin of the plane. Degree-one homogeneity makes this extension equal to its derivative at zero applied to $(y^1,y^2)$. Continuity gives linearity on the whole slit fibre. Its flow preserves $F$ and hence $C$ by ordinary linear differentiation.

If curvature is nonzero over an open box, the linear flow just constructed generates the one-dimensional connected group $K_x$. In particular the angular cubic is invariant under $K_x$ at each point of the box. Fix a curve from $x$ with initial velocity $u$ and denote its parallel translation by $\tau_t$. For $A\in K_x$ the conjugate $\tau_t A\tau_t^{-1}$ belongs to $K_{x(t)}$. Consequently
\[
               A^*(\tau_t^* C_{x(t)})=\tau_t^* C_{x(t)} .
\]
By Lemma~\ref{h:lem:horizontal}, differentiation gives invariance of $B_y(u,\cdot,\cdot,\cdot)$ as an angular cubic for each fixed $u$. In particular the subspaces of initial velocities annihilating this cubic at $y$ and at $Ay$ are identical. At a point of $\rankset$ supplied by Lemma~\ref{lem:rank} they are $\R y$ and $\R Ay$. Connectedness and preservation of $F$ give $Ay=y$. This holds on an open patch, so the Killing generator is zero, a contradiction. We conclude that $[\delta_i,\delta_j]=0$ everywhere over $\OO$.

Frobenius' theorem gives path independence on a small box, which can be chosen uniformly by compactness of the initial indicatrix.
\end{proof}

\paperpart{pt:two}{A local curvature question on the angular surface}{The angular surface}
To prove Proposition~\ref{coreA}, suppose that $\dd_\Sigma K\ne0$
on an open subset of $\rankset$, where $K=\kappa$.
Shrinking this set, we may assume $K(1-K)\ne0$.

\section{The canonical product}\label{h:sec:frame}
For a sufficiently small coordinate box $D\subset\OO$,
Proposition~\ref{pr:flat} identifies the unit tangent bundle over
$D$ by parallel translation with
\begin{equation}\label{h:eq:product}
 D\times\Sigma,\qquad h=h(z),\qquad z\in\Sigma .
\end{equation}
Angular sections correspond to vector fields on $\Sigma$ depending on $x$. Under this identification $\Nh$ along a constant coordinate label is ordinary differentiation in $x$, and $\Nv$ is the Levi--Civita connection of $h$. The horizontal and mixed curvatures of the angular connection vanish.

The horizontal label of a vector in the product is still an element of $T_xM$ in the original coordinates. For variable labels, using $\Gamma^a_{ij}=\Gamma^a_{ji}$ and $\Nh y=0$ gives
\begin{equation}\label{h:eq:hh}
 [H_X,H_Y]=H_{\Nh_XY-\Nh_YX},\qquad
 [\ho,H_X]=H_{\Nh_y X}.
\end{equation}
For instance the first bracket has coefficients $H_XY^a-H_YX^a$. The two additional terms in the difference of the covariant derivatives cancel by symmetry. This cancellation does not occur in \eqref{h:eq:mix}.

\section{The horizontal and angular quartics}\label{binary:quartics}
Write $y=y(x,p)$ for the product immersion
and $\iota$ for its angular differential. Here $p$ denotes the
angular point. Thus $H_X$ is the horizontal derivative with label
$\iota X$ for an intrinsic angular field $X$. Write
$Q=B|_{(T_y\Sigma_x)^4}$ for the angular restriction of the
lowered Berwald tensor. We use the brackets \eqref{h:eq:mix} and
\eqref{h:eq:hh} throughout. In fixed angular slots we have
\[
 H_\circ C=0,\qquad H_XC=Q_X,\qquad
 T=\nablah C\in\sym^4,\qquad k=1-K=ac+bd-b^2-c^2 .
\]
The first two identities follow from Lemma~\ref{h:lem:horizontal} and the last two from the Codazzi and Gauss equations. The choice of orientation is local. Changing it changes the sign of $J$ and leaves the projective root conditions unchanged.

Define
\[
 Z_{ijkl}=C_{ijr}C_{klr}-k(2h_{ij}h_{kl}+h_{ik}h_{jl}+h_{il}h_{jk}),
 \qquad W=T+Z.
\]
The Gauss identity makes $Z$ symmetric. At a normal angular frame let $\curl S=H_1 S_2-H_2 S_1$, with subscripts denoting insertion. Commuting once in $Q_{2ijk}=H_i C_{2jk}$ gives
\[
 (\curl Z)_{ijk}=C_{2ir}Q_{1rjk}-C_{1ir}Q_{2rjk}
                  =-(\curl T)_{ijk}.
\]
It follows that $\curl W=\curl Q=0$, $H_\circ W=-Q$ and $H_\circ Q=0$.

\subsection{The linear system}
On a horizontal leaf, take a local transversal to $H_\circ$ and retain the radial derivative $H_\circ W=-Q$ when differentiating $W$. Put
\[
 \PP_C(D)=cD_0+(d-2b)D_1+(a-2c)D_2+bD_3.
\]
For a symmetric quartic $S$ consider
\begin{equation}\label{lin}
 \curl S=0,\qquad \PP_C(S_i)=\ell_i,\qquad H_j\ell_i=0.
\end{equation}
Since $\PP_C$ is the differential of the Gauss polynomial,
$Q$ and $W$ satisfy \eqref{lin} with right-hand sides $0$ and
$\dd_\Sigma k$, respectively.
Applying $H_1$ to the second component and $H_2$ to the first, then subtracting and using $\curl S=0$, gives $\omega(Q,S)=\PP_{Q_1}(S_2)-\PP_{Q_2}(S_1)=0$.
Let $J$ be the positive quarter-turn and put
\[
 P(\xi)=C(\xi,J\xi,J\xi),\qquad R_S(\xi)=S(\xi,J\xi,J\xi,J\xi).
\]

On fourth powers the three homogeneous rows have symbols
$\xi_1P,\xi_2P,-R_Q$. Both $Q,Z$ solve the homogeneous algebraic
equations. Thus if $P\ne0$ and $P$ does not divide $R_Q$, the three
rows are independent, and $Q,Z$ are a basis of the algebraic
kernel whenever they are independent.

With $L_C S=(\PP_C(S_1),\PP_C(S_2))$, we have
\[
 Z_C=(a^2+b^2-4k,\ b(a+c),\ b^2+c^2-k,\ c(b+d),\ c^2+d^2-4k).
\]
For instance the mixed entry follows from $ac+bd-2k=b^2+c^2-k$. Substituting the five entries gives $L_C Z_C=0$.
For the alternating row one obtains directly
$\omega(Q,Z)=(b+d)\PP_C(Q_1)-(a+c)\PP_C(Q_2)=0$.

\section{A simple-root frame}\label{regular}
\begin{lem}\label{regularlemma}
Every nonempty open subset of $\rankset$ on which $\dd_\Sigma K\ne0$ contains an
open subset with $kK\ne0$ on which the cubic $P$ has three simple
nonisotropic roots.
\end{lem}
\begin{proof}
With $C=(a,b,c,d)$ in oriented orthonormal slots we have
\[
 k=ac+bd-b^2-c^2,\qquad P(1,t)=c+(d-2b)t+(a-2c)t^2+bt^3.
\]
At fixed angle the horizontal differential of $C$ has rank two.
Persistent isotropic roots occur in a conjugate pair, giving
$a=3c,d=3b$, $k=2(b^2+c^2)$. The image would lie on a circle or at
a point. The identically zero polynomial would give $C=0$.

A multiple root of a nonzero real binary cubic must be real.
If it persists, choose the first unit axis along this root on an
open set of fixed multiplicities. Then $C=(a,b,0,2b)$ and $k=b^2$,
so $b$ is horizontally constant. Write $X=H_1$, $Y=H_2$, $U=V_1$,
$V=V_2$. Let $\omega=\langle\nabla e_1,e_2\rangle$ and put
$(w,w_2,t,u)=(\omega(X),\omega(Y),\omega(U),\omega(V))$.
Symmetry of $Q$ gives
\[
 Q_{1222}=Q_{2222}=Q_{1122}=0,\quad aw_2=0,\quad Q_{1112}=aw .
\]
Injectivity implies $aw\ne0$. Symmetry of $T$ gives $2Ub=0$
and $Vb+au=0$. Applying \eqref{h:eq:mix} to $b$ yields
$0=[X,U]b=wVb$. Therefore $\dd_\Sigma k=0$, a contradiction.
\end{proof}
The calculation through $wVb=0$ also applies to a persistent
multiple root on $\rankset$ when $K$ is constant.

\section{Three axes and a connection}\label{axesec}
The three roots determine three one-dimensional ideals in a
unital extension of the angular plane. Their primitive idempotents
will serve as a frame both here and in Part~\ref{pt:constant}.
We use the augmented product of \cite[Lemma~12.2]{LMZ} pointwise.
Here its parameter may vary in the angular directions. For the
relation between associativity and the Gauss equations in the
flat centroaffine setting, see Ferapontov~\cite{Ferapontov}.

In this section put $\beta=K-1=-k$ and $L=1/\beta$. The letter $k$ in a cyclic triple $(i,j,k)$ denotes an index only. Complexification uses the bilinear extension of $h$.
Adjoin a unit $e$ to the angular plane with $e\perp T\Sigma$, $\langle e,e\rangle=L$ and
\[
             X*Y=C_XY+\beta h(X,Y)e .
\]
\begin{lem}[The three primitive axes]\label{lem:axes}
If $\beta\ne0$ and $P$ has three simple nonisotropic roots, the augmented multiplication
is associative and the complexified algebra splits as the orthogonal
sum of three one-dimensional ideals.
\end{lem}
\begin{proof}
The Gauss equation is precisely associativity on the plane. Its cubic of eigendirections has three simple nonisotropic roots. Take a unit vector $v$ perpendicular to a root, $z=Jv$. Thus $C_vv=dv$, $C_vz=mz$, $m(d-m)=-\beta$ and $d-2m\ne0$ by simplicity. Multiplication gives
\[
 I=\frac{v-me}{d-2m},\qquad I*I=I,\quad I*z=0,\quad I*v=(d-m)I .
\]
The three lines so obtained are distinct ideals. Their pairwise products are zero, hence invariance makes them orthogonal and the three idempotents sum to the unit.
\end{proof}

In the resulting split algebra let $E_i$ be the orthogonal primitive idempotents. Put
\[
 \widehat q_i=\langle E_i,E_i\rangle,\quad q_i=\beta\widehat q_i,\quad
 \xi_i=E_i-q_i e,\quad D_i=H_{\xi_i},\quad V_i=V_{\xi_i}.
\]
The unnormalized weights $\widehat q_i$ sum to $L$, and the normalized weights $q_i$ sum to one. In this section $V_i$ has a moving axis. For $\theta_i(X)$ the coefficient of $E_i$ in $X$,
\begin{align}
 \sum q_i&=1,\quad \sum \xi_i=0,\quad \theta_j(\xi_i)=\delta_{ij}-q_i,\\
 \beta h(\xi_i,\xi_j)&=q_i\delta_{ij}-q_iq_j,\qquad
 \beta C(X,Y,Z)=\sum_i q_i\theta_i(X)\theta_i(Y)\theta_i(Z).
\end{align}
These formulas follow by pairing with $E_j$ and using $e=\sum E_i$.

Inserting the $\xi_i$, define $a_i,g_i$ by
\[
 \beta Q_{jjkk}=-q_jq_k a_i,\quad \beta T_{jjkk}=-q_jq_k g_i,\quad
 \ell_i^*=V_i\log|\beta|.
\]
With $R_*=q_0q_1q_2$ the rest of the table is
\[
 \beta T_{i012}=R_*\ell_i^*,\quad
 \beta T_{jjjk}=q_jq_k g_i-R_*\ell_j^*,\quad
 \beta T_{jjjj}=2R_*\ell_j^*-\sum_{m\ne j}q_j q_m g_{3-j-m}.
\]
For a cubic variation $D$ we claim that
\[
 D_{012}=-\beta\widehat q_0\widehat q_1\widehat q_2\PP_C(D).
\]
On the augmented algebra write $\widetilde\theta_j$ for the coordinate
dual to $E_j$. Its invariant cubic is
\[
 \widetilde C(a,b,c)=\langle a*b,c\rangle
   =\sum_j\widehat q_j\widetilde\theta_j^{\otimes3},\qquad
 \widetilde C(e,b,c)=\langle b,c\rangle .
\]
Vary $C$ on the level $k=-\beta$, keeping $e$ and the pairing fixed.
The simple roots in Lemma~\ref{lem:axes} give differentiable local
choices of the idempotents. Evaluate the derivative of the last sum
on the three \emph{initial} idempotents. In every term at least two
undifferentiated factors of the same coordinate occur on distinct
idempotents, so $\dot{\widetilde C}(E_0,E_1,E_2)=0$.
Since $\dot{\widetilde C}(e,\cdot,\cdot)=0$, this is precisely
$D(\xi_0,\xi_1,\xi_2)=0$ for $D=\dot C$.

The differential of $k$ is $\PP_C$ and $\PP_C(C)=2k\ne0$.
Thus every element of $\ker\PP_C$ occurs as such a tangent vector.
The proportionality factor is determined by
$\beta C(\xi_0,\xi_1,\xi_2)=2q_0q_1q_2$ and $k=-\beta$.
The three entries follow from the derivative of the Gauss identity and the zero sum of the axes. For $Q$ use $(a_i,0)$, for $Z$ use $(-1,0)$. In particular
\[
 Q=-\beta^{-1}\sum_{\rm cyc}q_jq_k a_i(\theta_j-\theta_k)^4.
\]
Differentiating idempotency, then using $\curl Q=0$, gives
\begin{align}
 \HH_{D_i}\xi_j&=-a_k(q_i\xi_j+q_j\xi_i),&
 D_iq_j&=-2q_iq_j a_k\quad(i\ne j),\label{axes}\\
 D_i a_i&=q_i\{a_i(a_j+a_k)-a_j a_k\}.&&\label{diag}
\end{align}
Thus $[D_i,D_j]=0$. No $a_i$ can vanish identically, since \eqref{diag} would force a second one to vanish at the same points. Shrink to their common nonvanishing locus and set
\[
 r_i=L/a_i,\quad R_i=r_i/r_0,\quad
 D_i r_i=\widehat q_i\left(\frac{(r_i-r_j)(r_i-r_k)}{r_jr_k}-1\right).
\]

\paperpart{pt:three}{The frame surface and its conormal}{The frame surface}
We now work on an open subset of $\rankset$ where $\dd_\Sigma K\ne0$. The three
idempotents of Lemma~\ref{lem:axes} vary horizontally in two
independent directions. We show that their weights can be used as
coordinates and that the tangent plane of the frame surface recovers
$Q$ up to scale. We then classify the possible algebraic relations
between a frame and its normal.

\section{Two horizontal coordinates}\label{coord}
Throughout this section $q_i$ denotes the unnormalized weight
$\widehat q_i$ of Section~\ref{axesec}, so that $\sum_i q_i=L$.
\begin{lem}[Determination by the insertion plane]\label{lem:insert}
Where all three $a_i$ are nonzero, a symmetric
quartic $S$ whose insertions lie in the insertion plane of $Q$ is a
scalar multiple of $Q$.
\end{lem}
\begin{proof}

On the angular plane $E$ put $\ell_i=\theta_j-\theta_k$ in cyclic order. Then
\[
 Q=\sum c_i\ell_i^4,\quad c_i=-q_jq_k/r_i\ne0,\quad
 D_iq_j=-2q_iq_j/r_k\quad(i\ne j).
\]
The three forms have coordinates $(0,1),(-1,0),(1,-1)$ on $\xi_0,\xi_1$. Their squares are independent, as are their cubes. In the basis of cubes the insertion plane consists of triples $(c_i\ell_i(X))_i$. Its equation is $\sum z_i/c_i=0$ since $\sum\ell_i=0$. Thus it already records the projective coefficients of $Q$.

By assumption $S_X=Q_{BX}$ for a linear map $B$. More generally, whenever $Q_{BX,Y}=Q_{BY,X}$, comparison of the three squares gives $\ell_i(BX)\ell_i(Y)=\ell_i(BY)\ell_i(X)$ for each $i$. The dual of $B$ preserves three distinct lines in a plane, so $B$ is scalar. This proves the assertion.
\end{proof}

\subsection{A fixed coefficient of the quadratic correction}
We claim that $Z+\lambda Q$ cannot be horizontally Codazzi for any function $\lambda$. Differentiating the product in $Z$ and alternating cancels the derivative on its first factor, giving
\[
 \begin{aligned}
   &(\hh_X Z)_{Y,U}-(\hh_Y Z)_{X,U}\\
   &\hspace{14mm}=Q_{X,C_YU}-Q_{Y,C_XU}.
 \end{aligned}
\]

If the combination were Codazzi, writing $\sigma(X)=H_X\lambda$ we would have
\[
      Q_{X,C_YU-\sigma(Y)U}=Q_{Y,C_XU-\sigma(X)U}.
\]

Applying the preceding observation for each $U$ gives a covector $\eta$ such that
\[
               C_YU=\sigma(Y)U+\eta(U)Y .
\]

Symmetry in $Y,U$ implies $\eta=\sigma$ by taking two independent vectors. Thus
\[
        C(Y,U,V)=\sigma(Y)h(U,V)+\sigma(U)h(Y,V).
\]

Take $Y=V$ unit and $U$ a unit perpendicular, and interchange $U,V$. Full symmetry gives $\sigma(U)=0$, so $C=0$ on an open set and hence $Q=0$, impossible.

\subsection{Excluding a purely rotational tangent}
The infinitesimal rotation on covariant tensors is
\[
       (\mathcal J S)(X_1,\ldots,X_m)=-\sum_{i=1}^m S(X_1,\ldots,JX_i,\ldots,X_m).
\]

It acts on vectors by $J$, respects contractions and satisfies
\[
                \mathcal J(S_X)=(\mathcal JS)_X+S_{JX} .
\]

Assume $Q_A=\JJ C$ throughout a patch. The unique $A$ is smooth and real by injectivity, even if obtained by complexification. Set
\[
                       \mathcal D=\hh_A-\mathcal J .
\]

We have $\mathcal D C=0$. Differentiating the assumed equality horizontally and using symmetry of $\HH Q$ gives
\[
           (\mathcal DQ)_X=Q_{JX-\hh_X A}.
\]

The left side is an insertion of a symmetric quartic. Thus for a scalar $a_*$
\[
            \hh_X A=JX+a_*X,\qquad\mathcal D Q=-a_*Q .
\]

For $X$ depending only on the angle, horizontal flatness gives
\[
   \hh_X(\mathcal DS)
      =(\mathcal D(\hh S))_X+a_*\hh_X S .
\]

The $JX$ part of $\HH_X A$ accounts for the action of rotation on the derivative slot. Thus $\mathcal D$ preserves the horizontal Codazzi condition. In particular $\mathcal D^2 W+W$ is horizontally Codazzi.

Equivariance gives $\mathcal DZ=0$. In a normal angular frame use \eqref{h:eq:mix}, $H_\circ C=0$ and $\VV J=0$ to obtain
\[
 \begin{aligned}
 \hh_A(T_X)&=\vv_X(\hh_A C)+Q_{C_X A-\vv_X A}\\
             &=\mathcal J(T_X)+Q_{C_X A-\vv_X A}.
 \end{aligned}
\]

With $BX=C_XA-\VV_XA$ the contraction rule gives
\[
                      (\mathcal D T)_X=T_{JX}+Q_{BX} .
\]

Using $\mathcal DJ=0$ and $\mathcal DQ=-a_*Q$ once more,
\[
 \begin{aligned}
     (\mathcal D^2T)_X
       &=-T_X+Q_{BJX-a_*BX+(\mathcal DB)X},\\
     (\mathcal D^2W+W)_X
       &=Z_X+Q_{BJX-a_*BX+(\mathcal DB)X}.
 \end{aligned}
\]

By Lemma~\ref{lem:insert} $\mathcal D^2 W+W=Z+\lambda Q$, contrary to the preceding subsection. The inclusion $\JJ C\in\langle Q_1,Q_2\rangle$ is closed on $\rankset$. Its complement is therefore open and dense.

\subsection{Coordinate derivatives}
\begin{lem}[Two independent weights]\label{lem:weights}
On a dense open subpatch any two distinct weights have independent
complexified horizontal differentials. They are algebraically
independent over the horizontal constants.
\end{lem}
\begin{proof}
Set $M=\sum q_i r_i$, $\rho=r_0r_1r_2$. By the weight derivatives
\[
             \det(D_iq_j)_{0\le i,j\le1}=4q_0q_1q_2 M/\rho .
\]

Persistent vanishing would give a nonzero horizontal direction $U$ annihilating all three $q_i$. The Gram matrix of the $\xi_i$ would be constant in that direction, so $\HH_U\xi_i=bJ\xi_i$ with a common $b$. Differentiating $C=\sum q_i\theta_i^3$ gives $Q_U=b\JJ C$ with $b\ne0$, impossible. Thus one may take $M\ne0$. For a conjugate pair one can use real and imaginary parts. In all cases two different weights have independent complexified differentials.

More explicitly
\[
      p_i^*=\frac{q_i r_i}{M},\qquad b_*=\frac{2M^2}{\rho},\qquad
      D_iq_j=b_* p_i^*(\delta_{ij}-p_j^*).
\]

Putting $\gamma_i=1/(b_*p_i^*)$ gives
\[
       (\gamma_i\dd q_i-\gamma_j\dd q_j)(D_m)=\delta_{im}-\delta_{jm}.
\]

On the plane $\sum q_i=L$ the coordinate derivative increasing $q_i$ and decreasing $q_j$ by the same amount is $\gamma_iD_i-\gamma_jD_j$. The same independence holds for the normalized weights $\beta q_i$ on the plane with sum one. A polynomial relation over horizontal constants could be differentiated repeatedly by the two coordinate derivatives to yield a nonzero constant equal to zero. Finally the four cubics $C,\JJ C,Q_1,Q_2$ are independent, since the last three are independent and annihilated by $\PP_C$, whereas $\PP_C(C)=2k\ne0$.
\end{proof}

\section{The algebraic frame and horizontal constants}\label{sec:frame}
Write $K$ for the Gaussian curvature and $\beta=K-1$.

\subsection{A frame over the field of angular coefficients}
Restore $q_i=\beta\widehat q_i$, $\sum q_i=1$, $a_i=L/r_i$ and
$R_i=r_i/r_0$. Choose a point where the preceding open conditions
hold, in particular the nonvanishing weight Jacobian. Take the
Taylor series of the metric data in the product coordinates
$(x,z)$ centered there. Work in the fields
\[
 \mathcal E=\operatorname{Frac}\C[[z_1,z_2,x_1,x_2,x_3]],
 \qquad \F=\overline{\operatorname{Frac}\C[[z_1,z_2]]}
                 \ \subset\ \overline{\mathcal E}.
\]
Taylor expansion commutes with all coordinate derivatives. It
preserves identities and takes a function nonzero at the center to
a unit. In the notation of Lemma~\ref{lem:weights}, the minor
$4q_0q_1q_2M/\rho$ has nonzero constant term. Normalizing the two
weights multiplies this minor by $\beta^2$, also a unit. We chose
the center where all $a_i$ are nonzero. Thus both the rank test
and the divisions at the center survive Taylor expansion. We use
only this forward implication, since a smooth germ may have zero
Taylor series without vanishing.

The horizontal constants in $\overline{\mathcal E}$ are exactly $\F$.
Indeed the horizontal labels span the three $x$ directions.
In $\mathcal E$ the assertion follows by embedding in iterated Laurent
series in the $x_i$ over $\operatorname{Frac}\C[[z_1,z_2]]$.
For an algebraic constant, differentiating its monic minimal
polynomial coefficientwise gives a polynomial of smaller degree
with the same root, hence the zero polynomial. Conversely the
horizontal derivations annihilate every algebraic extension of their
constants. Angular derivatives act on $\F$ and need not vanish.
All these extensions of derivations are unique by separability.

The dimensions below are dimensions of Zariski closures of tuples
in this field over $\F$. A tuple is the generic point of its own
closure, since its ideal of relations is the kernel of evaluation
into a field. Thus any relation found there can be differentiated
on the original Taylor data before one passes to a valuation.
The commuting coordinate fields, tangent planes and their
variations are understood in this sense. Reality of a series uses
coefficientwise conjugation. The fraction field of the real series
is formally real, for example by its iterated Laurent embedding.

Set $b^2=\beta$, $n_i^2=q_i$, and form the columns of $O\in{\rm SO}_3$ by
\[
 O_i=(n_i,A_i)^{\mathsf t},\qquad \xi_i=n_i A_i/b,\qquad m_i=n_jn_k a_i,
\]
where $A_i$ is the two-component angular column. The Gram table gives orthogonality. Choose signs for determinant one. With standard coordinate vectors $e_i$ in three dimensions and $O^{-1}\dd O=[\gamma]_\times$,
\begin{equation}\label{web}
 D_iO_j=-m_k O_i\quad(i\ne j),\qquad \gamma(D_i)=m_ke_k-m_je_j .
\end{equation}
The diagonal follows by orthogonality. On horizontal leaves $\gamma_i/m_i$ sum to zero and are closed since they take constant values on the commuting axes. The common factor making these three forms closed need not itself be algebraic. Its two logarithmic derivatives are obtained from the two independent closedness equations.
Put
\[
 d=\trd_{\F}\F(O),\qquad t_O=\trd_{\F(O)}\F(O,R).
\]
\begin{lem}[The four cases]\label{lem:split}
The field generated over $\F(O)$ by $R=(r_i/r_0)_i$ is the field
generated by the right normal line $[p]$. The pair $(d,t_O)$ belongs
to $\{(2,0),(3,0),(3,2),(3,1)\}$.
\end{lem}
\begin{proof}
Equation~\eqref{web} shows that the two independent horizontal
directions are annihilated by the covector $(1/m_i)_i$. All three
components are nonzero. Since $m_i=n_jn_k L/r_i$, normalizing by the
zeroth component gives
\[
              \frac{p_i}{p_0}=\frac{n_i}{n_0}\,\frac{r_i}{r_0}.
\]
The $n_i$ are entries of the frame. This proves the assertion about
fields. Lemma~\ref{lem:weights} gives $d\ge2$ since the normalized
weights are $n_i^2$, while $\dim\mathrm{SO}_3=3$ gives $d\le3$.
When $d=2$, the horizontal tangent plane equals the tangent plane of
the algebraic surface at a general smooth point. The differential of
a defining equation determines its normal over the frame field.
Thus $t_O=0$. When $d=3$, two projective ratios can contribute zero,
one or two independent parameters.
\end{proof}

\subsection{Angular derivatives of the axes}\label{angtable}
Use the normalized weights and write $l_i=\ell_i^*$. Let $\Gamma_{ij}=\HH_{D_i}\xi_j$, $\Pi_{ij}=\VV_{\xi_i}\xi_j$, $b_{jj}=q_j(1-q_j)$. Differentiation of idempotency gives
\[
 (1-2L_{E_j})\nabla_{V_i}E_j
   =T(\xi_i,\xi_j,\xi_j,\cdot)^\sharp+l_i b_{jj}e .
\]

The right side has coefficient $\beta T_{ijjm}/q_m+l_i b_{jj}$ on $E_m$. The operator on the left changes just the sign of coefficient $j$. Project to the angular plane, and differentiate $\langle E_j,E_j\rangle=q_j/\beta$ allowing the pairing on $e,e$ to vary by $-l_i/\beta$. This gives for $i\ne j$
\[
 \begin{aligned}
 C_{\xi_i}\xi_j&=-q_j\xi_i-q_i\xi_j,\\
 \Gamma_{ij}&=-a_k(q_j\xi_i+q_i\xi_j),\\
 \Pi_{ij}&=-q_j(g_k+q_i l_j)\xi_i\\
 &\quad +[-q_i g_k+q_i(q_k-q_j)l_j-2q_j(1-q_j)l_i]\xi_j,\\
 D_iq_j&=-2q_iq_j a_k,\\
 V_iq_j&=q_j[-2q_i g_k+2q_iq_k l_j+(1-q_j)(1-2q_j)l_i].
 \end{aligned}
\]

Here $L_{E_j}$ means multiplication by $E_j$. The zero sums give the remaining entries. In particular the angular derivatives of the frame can be computed once $T$ and the angular data are given.

\section{A single test on complete curves}\label{sec:proper}
The properness argument can be separated from all the differential
calculations. On the smooth complete model of a function field of
one variable, two nonzero sections $s_0,s_1$ of the same line bundle
give a function $s_1/s_0$. It is regular if and only if
\begin{equation}\label{pole:ideal}
                (s_1)_v\subseteq(s_0)_v
                     \quad\hbox{at every closed point }v ,
\end{equation}
in a common local trivialization. Since each local ring is a
discrete valuation ring, \eqref{pole:ideal} means
$\operatorname{ord}_v(s_1)\ge\operatorname{ord}_v(s_0)$.
After cancellation of the common zero divisor, $s_0$ is therefore
nowhere zero. The morphism $[s_0:s_1]$ omits $[0:1]$ and is constant
by properness. A finite cover multiplies both orders by the same
ramification index. For smooth complete models see
\cite[Tag~\stag{0BY1}]{Stacks}. For local fields see~\cite{Serre}.
We use Newton--Puiseux in characteristic zero in its finite
coefficient field form \cite[Section~3.1]{Bartolome}.
Our conventions for orders, coefficient fields and induced
derivations are given in Appendix~\ref{app:places}.

For an algebraic normal, write $C=(c,b,0,b+k/b)$ in a frame
adapted to a simple root. On the polar divisor $b=0$ let $r$ denote
the spin parameter. The two cases have the same local question of whether
$c$ can have a pole over a finite nonzero $r$. More precisely, on
the polar curves dominating the spin line, and on the curve over
its generic point, the bound to be proved is
\begin{equation}\label{pole:twoends}
                   (c)_\infty\le r^*([0]+[\infty]).
\end{equation}
For the frame surface we then use a marked value to count orders
at the two ends. For a dense frame the right side is empty. Here
$r$ belongs to the coefficient field of the curve but retains its
spin derivative.

\begin{keyprop}[Algebraic frame]\label{coreB}
The frame closure cannot have dimension two.
\end{keyprop}
\begin{keyprop}[Algebraic normal]\label{coreC}
For $d=3$ the normal cannot be algebraic over $\F(O)$.
\end{keyprop}

For a varying normal use the quadratic transformation
\begin{equation}\label{pole:cremona}
 H_i=p_i/n_i,\qquad
 [H_0:H_1:H_2]=[a_1a_2:a_2a_0:a_0a_1],\qquad
 \Psi_i=\frac{H_j-H_k}{H_i}
       =\frac{a_i(a_k-a_j)}{a_j a_k}.
\end{equation}
This follows from \eqref{web}. The conics in this pencil have a
base scheme of length two at the $i$th vertex. Indeed in the chart
$a_i=1$, with $x=a_j$, $y=a_k$, its ideal is
\begin{equation}\label{pole:double}
                (xy,y-x)=(x^2,y-x).
\end{equation}
At the other two vertices it is the reduced point ideal.
Thus for a branch through the $i$th vertex we need $xy$ to
generate the pullback of \eqref{pole:double}. Equivalently
$y-x=O(x^2)$, which forces $y/x$ to have residue one. Equality
of leading terms alone need not suffice on a ramified branch.
For instance, $x=t^2$, $y=t^2+t^3$ give
$\operatorname{ord}_t(y-x)=3<4=\operatorname{ord}_t(xy)$.
The quotient $(y-x)/(xy)$ still has a simple pole.
For two varying ratios we look along a general line through
$[1:1:1]$ in the $H$ plane and interchange the two sections of
this same pencil.

\begin{keyprop}[Free normal]\label{coreD}
For $d=3$ the two projective ratios of the normal cannot be
algebraically independent over $\F(O)$.
\end{keyprop}
\begin{keyprop}[Normal curve]\label{coreE}
For $d=3$ the normal cannot have transcendence degree one
over $\F(O)$.
\end{keyprop}

Here and throughout the next parts we are on the patch given by
Lemma~\ref{regularlemma}, with all three $a_i$ nonzero.
The following table records the object tested on each complete curve.
The leading coefficient $L_0$ is defined in Section~\ref{upperdegree}.
\begin{center}
\begin{tabular}{@{}clll@{}}
\toprule
$(d,t_O)$ & Curve & Function & Obstruction to constancy\\
\midrule
$(2,0)$ & spin line & $1/L_0$ & nonzero, vanishes at infinity\\
$(3,0)$ & polar curve at general spin & $c$ & transcendence of $c$\\
$(3,2)$ & cover of a general line & $1/\Psi_i$ & degree one on the line\\
$(3,1)$ & normal curve & $\Psi_i$ & values $-1$ and $1$\\
\bottomrule
\end{tabular}
\end{center}
The field of coefficients may be enlarged before taking a curve.
All differential identities are formed before specialization.
In particular the geometric work consists in proving the local
ideal inclusions. Properness alone cannot supply them.

\begin{proof}[Deduction of Proposition~\ref{coreA}]
If $\dd_\Sigma K\ne0$ at a point of $\rankset$,
Lemma~\ref{regularlemma} and the construction through
Lemma~\ref{lem:split} give one of the four pairs in the table,
excluded by Propositions~\ref{coreB}--\ref{coreE}.
Horizontal invariance then gives constancy on each connected
component of $\rankset$.
\end{proof}

\paperpart{pt:four}{The algebraic frame surface}{The algebraic frame surface}
\section{The normal equation of the horizontal frame}\label{normal}
To prove Proposition~\ref{coreB} we shall read the two extreme
powers of a Laurent polynomial from the boundary of the frame group.
We begin with an identity valid also for a dense frame. Pairing the
angular velocities with the normal removes the ambiguity of a
horizontal lift.

Use $X=\operatorname{grad}k/|\dd k|$, $Y=JX$, $b^2=-k$ and $d_*=|\dd k|/b^2$. Write $n,u,v$ for the rows of $O$, $A_i=(u_i,v_i)$, $p_i=(v_i,-u_i)$, $R=\prod n_i$. A right normal to the horizontal plane is $L\parallel(1/m_i)_i$ by \eqref{web}, and a left normal is $P=OL$. We have $P_0\ne0$ generically, since otherwise the right axis $n$ would be tangent to the plane and both weight coordinates stationary in a nonzero direction. For a lift of an angular direction $Z$ write $ZO=[r_Z]_\times O$. Only $P\cdot r_Z$ is independent of the lift. Put $s_*=\langle\nabla_X X,Y\rangle,t_*=\langle\nabla_Y X,Y\rangle$.

Write $C=b\sum A_i^3/n_i$. At fixed $b$ variation by the right axis $\lambda$ gives
\[
 \delta C=(b/R^2)\sum n_i^2\lambda_i p_i^3.
\]

Indeed in the $j,k$ plane the numerator is $(n_j A_k-n_k A_j)^3=p_i^3$. The left axis $e_0$ gives $\JJ C$ and the two left axes $-b e_2,b e_1$ give $-Z_X,-Z_Y$. On a vector $w$ the axis $-b e_2$ gives
\[
 -b^2\left\{3X\cdot w\, |w|^2+\sum_i u_i(A_i\cdot w)^3/n_i^2\right\},
\]
which is $-Z_X(w,w,w)$ by $A_i\cdot A_j=\delta_{ij}-n_i n_j$. Use right axes with components $Z_i'=(z_{Xi},z_{Yi})$ representing $W_X+d_* C/2,W_Y$ respectively. The connection and these two shifts give
\[
 \sum L_i Z_i'=(P\cdot r_X+s_*P_0+bP_2,\ P\cdot r_Y+t_*P_0-bP_1).
\]

Comparison of $W_{XY}=W_{YX}$ in the independent quadratics $p_i^2$ gives
\[
 A_i\cdot Z_i'=-\tfrac{d_*}2 n_j n_k(n_kv_j+n_jv_k).
\]

Also $Q=-b^2\sum m_i n_i^3p_i^4/R^3$ by insertion in the frame equations. Using $\PP_{p_i^3}(p_j^3)=-n_i n_j n_k^2$ for distinct indices and $\PP_{p_i^3}(C)=0$, alternation gives
\[
 \sum_{i\ne j}m_i n_i^2 n_j A_i\cdot Z_j'=0 .
\]

Now $\sum n_i A_i=0$ gives, with $P_\angle=(P_1,P_2)$,
\[
 L_j P_\angle +\frac{\prod L_i}{R}\sum_{i\ne j}
 \frac{n_i^2 n_j}{L_i} A_i=(2L_j^2-n_j L_j\sum L_i/n_i) A_j .
\]

Dot with $Z_j'$ and sum. Cancelling the two scale terms of opposite signs gives
\[
 d_* H(n,v,L)=P_1(P\cdot r_X)+P_2(P\cdot r_Y)+P_0(s_*P_1+t_*P_2),
\]
\[
 H(w,v,L)=-\tfrac12\sum_{\rm cyc}
 [L_i^2w_jw_k-L_iw_i(L_jw_k+w_jL_k)](w_kv_j+w_jv_k).
\]
This homogeneous identity remains polynomial in the normal coordinates as any one of them tends to zero.

\subsection{The matrix chart for a surface}
For $d=2$ use the projective space of $2\times2$ matrices.
Its rank-one quadric has the two rulings given by the column and row
lines. On the complement act by conjugation on traceless matrices
with pairing $\operatorname{tr}(AB)/2$.

Use the vectors
\[ H=(1,0,0),\quad E=(0,1,i)/2,\quad F=(0,1,-i)/2 \]
corresponding to $\operatorname{diag}(1,-1)$ and the upper and lower elementary matrices, respectively. Brackets are $2i$ times cross products. Conjugation has scalar kernel and its differential has rank three. Thus the projective chart on the open group is
\[ O=\operatorname{Ad}M,\qquad M=\begin{pmatrix}1&y\\x&xy+t\end{pmatrix}
       =\begin{pmatrix}1&0\\x&1\end{pmatrix}
        \operatorname{diag}(1,t)\begin{pmatrix}1&y\\0&1\end{pmatrix}.\]

Write subscripts $x,y$ for the conjugations by the lower and inverse upper factors given by
\[ E_x=E-xH-x^2F,\ H_x=H+2xF,\quad F_y=F-yH-y^2E,\ H_y=H+2yE.\]

The closure is a hypersurface with irreducible equation $\mathcal F$
over $\F$. Implicit differentiation recovers the normal components of
the angular velocities. Two solutions differ by horizontal motions,
so their quartics differ by a multiple of $Q$ by Lemma~\ref{lem:insert}.
We can therefore compute invariant expressions in the surface field,
clearing denominators on the Taylor data before expanding.

Apart from the common factor $2i$, the left and right axis forms from $\dd M M^{-1}$ and $M^{-1}\dd M$ are
\[ F\,dx-H_x\,dt/(2t)+E_x\,dy/t,\qquad
 F_y\,dx/t-H_y\,dt/(2t)+E\,dy.\]

For a fixed left vector $a=A E_x+B H_x+C F$,
\[ O^t a=t A E+B H_y+C F_y/t,\qquad C_x'=-2B .\]

Use $C,D$ for the last coefficients of $e_0,e_2$ respectively. These quadratics have simple roots and no common projective zero, by orthogonality and unit length of the two vectors. The letters $H,C,F$ used in this chart for basis vectors and coefficients will be distinguished from the normal polynomial, Cartan cubic and norm by their arguments or subscripts.

\begin{lem}[Right directions on the determinant quadric]\label{surf:directions}
Suppose $d=2$. On a component of the boundary of $\mathcal F=0$ along which $x$ varies, the limiting right null line is one of the six null lines with a zero coordinate. After a signed permutation taking this line to $[F]$, every branch at the generic point has $y=O(t)$, and $y/t$ has a nonconstant expansion in $t$.
\end{lem}
\begin{proof}
On $\det M=0$ the nonzero restriction of $\mathcal F$ has bidegree $(\deg\mathcal F,\deg\mathcal F)$. Take any component on which $x$ varies, using a constant adapted chart if needed. Write $y=y(x,t)$ by fractional expansion at a generic point. The normals are
\[ P=-y_x E_x+t y_t H_x+tF,\qquad L=-t y_x E+t y_t H_y+F_y.\]

The two angular normal components at fixed $x,t$ are $i\partial_{\rm ang}y$ by the axis forms. Thus the right side of the normal equation is bounded. If $F_y$ at the initial value has three nonzero components then $L\to F_y$ and $t^4 H(n,v,L)$ has nonzero initial value $C^3D H(F_y,F_y,F_y)$. Hence the right null direction is one of the six with one vanishing coordinate. Use an orientation-preserving signed permutation to send it to $F$. Identical $y=0$ would give $L_0=0$, impossible. If $y\sim f(x)t^j$ with $0<j<1$, then
\[ n_0\sim-C f t^{j-1},\quad L_0\sim(j-1)f t^j,\quad
 L_i/n_i\sim t/C\ (i=1,2),\quad v_i/n_i\to D/C\ (\text{all indices}).\]

Consequently the coefficient of $t^{2j-4}$ in $H(n,v,L)$ has, after removing nonzero common factors, the value
\[ 2[(1-j)^2+2]-(1-j+2)^2=-(1-j)(3+j),\]
which is nonzero. Thus $y=O(t)$. An identically $t$-independent $y/t$ would again give $L_0=0$. We have proved
\[
 y=t z,\quad z=f(x)+g(x)t^\delta+\cdots,\qquad
 g\ne0,\quad \delta>0,\quad q=B-Cz,\quad q_0=B-C f.
\]
\end{proof}

\section{Contact with the right boundary}\label{surf:contact}
The six directions of Lemma~\ref{surf:directions} are candidates for the boundary intersection. We now show that all six occur with the same multiplicity $m$. The key point is that the first nonconstant term of $z=y/t$ has degree four in $t$. The entire series then has the same quarter-turn symmetry, which passes from the individual branch to the irreducible surface.

Use $b_*=b$ for the square root of $-k$. In an angular frame of
bilinear metric $\operatorname{diag}(1,-1)$ write
$\nabla X=\Omega\otimes Y$, $\nabla Y=\Omega\otimes X$.
We abbreviate the frame velocity $\Omega(U)$ to $U\theta$.
Relative to a reference frame with connection form $\omega$ and
rotation parameter $\theta_{\rm loc}$ one has
$\Omega=\omega+\dd\theta_{\rm loc}$. In particular
\[
 \Omega([U,V])=U(V\theta)-V(U\theta)-\dd\Omega(U,V).
\]
The last term vanishes if one vector projects to zero on the angular
surface. On each frame fibre $\Omega$ restricts to the differential
of the rotation parameter. With $R=1-q^2$ set
\[
 Y=2(E_x)_{\rm ang}/C,\qquad X=(H_x)_{\rm ang}-B Y,\qquad
 \Omega(\partial_x)=-2/C,\qquad w=\frac{4t^4}{C^4-t^4 R^2}.
\]

Indeed $E_x'=-H_x$ gives $Y'=-2X/C$ and $n=X+qY$ is the angular part of $H_x-2z E_x$. Here $n$ denotes this angular vector only. Then
\[
 q=q_0+q_1 w^\gamma+\cdots,\qquad q_1\ne0,\quad\gamma=\delta/4>0 .
\]

To calculate the cubic, put $p'=E_x,D'=F+zH_x-z^2E_x,c=C/2,r=R/(4c)$. The other two columns are $t^{-1}p'+tD'$ and $-it^{-1}p'+itD'$. Since $p'_{\rm ang}=cY$ and $q(H_x-2zE_x)+2rp'+2cD'=e_0$, substitution in the cubic gives, in the slots $n,Y$ by increasing number of $Y$ entries,
\[
 C_{\rm Cartan}/b_*=(R(1-2q^2)/q,\ 2q^2-1,\ 2q,\ 2+w).
\]

For any differentiating field $Z$ subtract the moving-slot terms using $\nabla_Zn=q(Z\theta)n+(Zq+RZ\theta)Y$ and $\nabla_ZY=(Z\theta)(n-qY)$. Write $D=H_n,E=H_Y,p=D\theta,a=Ew$. Symmetry of $Q$ gives
\[
 Eq=q p,\qquad E\theta=qw(Dq+R p),\qquad Dw=-w(4q p+R E\theta) .
\]

Solving for $E\theta,Dw$ by the chain rule uses a unit determinant since $w^2q_w$ has positive order. Thus $p\ne0$, for otherwise $D$ annihilates both independent coordinates. Set
\[
 P=D/p,\quad I=E/p,\quad
 P=\partial_\theta+\mu\partial_w,\qquad I=\nu\partial_\theta+A\partial_w .
\]
\[
 \mu=-w(4q+R\nu),\quad \nu=qw(Pq+R),\quad A=a/p=(q-\nu q_\theta)/q_w.
\]

Take $F_Z=V_Z-\lambda H_Z$ with $U=F_Y$ satisfying $Uw=0$, and let $K_*=F_n$. The numerator of $A$ is nonzero by the leading estimates below. Put
\[
 h=U\theta,\quad v=K_*\theta,\quad \ell=K_* w,\quad
 L=X\log b_*,\quad M=Y\log b_*.
\]

Here $L$ is nonzero in the coefficient field since $X$ rotates and $\dd k\ne0$. Symmetry of $T-\lambda Q$ gives
\[
 \begin{aligned}
 v&=Uq/q-(1-2q^2)(qL+M),\\
 h&=-2q^2L-qM+qw(K_*q+Rv),\\
 \ell&=-2L-w(L+qM+Uq+Rh+3qv).
 \end{aligned}
\]

To see linearity, observe that $Uq$ is the coefficient derivative in direction $Y$ at fixed $\theta,w$ with the frame connection accounted for, plus $h q_\theta$, and $K_*q$ includes $\ell q_w$ as well.

\subsection{The initial value cannot vanish identically}
If $q_0=0$, then $q_\theta$ and the fixed-coordinate angular derivatives of $q$ are $O(q)$ and $wq_w/q\to\gamma$. Thus
\[
 \nu\sim q w,\quad \mu\sim-4qw,\quad A\sim w/\gamma,\quad Iq=q.
\]

The equations for $h,\ell$ have unit leading pivots, giving $h_0=0,\ell_0=-2L$, and the equation for $v$ after division by $q$ has bounded coefficients. Thus $v=O(1)$ and
\[
 h=-q M+o(q)
\]
since $wK_*q=O(q)$. Both $U,I$ preserve order. From $C^\sharp_{YY}=-b_*qwn-b_*(2+Rw)Y$ and \eqref{h:eq:mix},
\[
 [I,U]=\nu(K_*-qU)+(-b_* q w-h)P+C_* I,\qquad
 C_*=-b_*(2+Rw)+qh-E\lambda+U\log p .
\]

Its $w$ and angle components give respectively
\[
 C_*=-U\log A-\{\nu\ell+(-b_* q w-h)\mu\}/A=O(1).
\]
\[
 Ih-U\nu=\nu(v-qh)-b_* q w-h+C_* \nu .
\]

As $Iq=q,IM=\nu L,U\nu=O(qw)$ the last left side is $-qM+o(q)$ and the right side $qM+o(q)$. This would give $M=0$ and then $\partial_\theta M=L=0$.

\subsection{Exact contact and absence of further ramification}
Thus $\nu,\mu=O(w)$ and
\[
                       A\sim\frac{q_0}{\gamma q_1}w^{1-\gamma}.
\]

The three angular equations have unit pivots, solving first for $\ell,h$ and then $v$. In particular
\[
 h=h_0+O(w^{\delta_*}),\quad v=v_0+O(w^{\delta_*}),\quad
 \ell=-2L+O(w),\qquad \delta_*=\min(1,\gamma).
\]

The field $U$ preserves order and $K_*$ lowers it by at most one. Set $b=b_*$ and write
\[
 \begin{array}{ll}
 d=-q h-b,& e=-Uq-Rh-q b-D\lambda,\\
 d'=-q v+b(1-2q^2)/q-D\lambda,& e'=-K_*q-Rv,\\
 d''=-v-b-E\lambda,& e''=q(v-b).
 \end{array}
\]

Modulo the radial direction, \eqref{h:eq:mix} gives
\[
\begin{aligned}
 [D,U]&=p(K_*-qU)+dD+e E,\\
 [D,K_*]&=p(qK_*+(Pq+R)U)+d'D+e'E,\\
 [E,K_*]&=p(q\nu K_*+(q+R\nu)U)+d''D+e''E .
\end{aligned}
\]

Here $C_{nY}^\sharp=-b(n+qY),C_{nn}^\sharp=b(1-2q^2)n/q$. In the third bracket use $\nabla_{K_*}Y=v(n-qY)$. Project the first bracket on $\dd w-\mu\Omega$, the second on $\Omega$ and the last on $\Omega,\dd w$. No angular curvature term appears because one field is horizontal. We obtain
\[
\begin{aligned}
 e&=\frac{-U\mu-\mu P h-\ell+\mu(v-qh)}{A-\mu\nu},\\
 K_*\log p&=P v-qv-(Pq+R)h-d'-\nu e',\\
 d''&=I v-K_*\nu-\nu K_*\log p-q\nu v-(q+R\nu)h-\nu e'',\\
 K_*\log A&=\frac{I\ell-q\nu\ell-d''\mu}{A}-e''-K_*\log p .
\end{aligned}
\]

The first identity recovers $D\lambda$ through $e$, so neither $\lambda$ nor the scale $p$ requires algebraic continuation. Since $v_w=O(1)+O(w^{\gamma-1})$, $\ell_w=O(1)$ and $\nu/A=O(w^\gamma)$,
\[
 U\mu=O(w),\quad Ph,Pv=O(1),\quad K_*\nu=O(1),
 \quad I\ell/A=O(1),\quad Iv=O(1)+O(A).
\]

As $(A-\mu\nu)/A\to1$, the bracket equations give
\[
 e,\ D\lambda,\ K_*\log p=O(1)+O(w^{\gamma-1}),\qquad
 d''=O(1)+O(A),\qquad
 K_*\log A=O(1)+O(w^{\gamma-1}).
\]

But direct differentiation of the initial term gives
\[
 K_*\log A=\frac{-2L(1-\gamma)}{w}+o(w^{-1}).
\]

Thus $\gamma=1$.

Now $q_w,A,A-\mu\nu$ are units. Compute the last logarithmic derivative as
\[
 K_*\log A=K_*\log(q-\nu q_\theta)-K_*\log q_w
\]

Only the last term gives a coefficient on $q_{ww}$ without a factor of $w$, namely $-\ell/q_w$. Indeed $\nu,\mu,h,v,\ell$ depend on $q_w$ only through $wq_w$, while $A$ on the right is undifferentiated. Thus there is a rational recursion with unit denominators
\[
 q_{ww}=\mathscr R(w,q,q_w,\partial_\parallel q,
              \partial_\parallel^2q,\partial_\parallel q_w),
\]
where parallel derivatives mean $\partial_\theta$ and the angular derivatives at fixed $w$. A first fractional degree $\epsilon>1$ would appear on the left at $\epsilon-2$ but no earlier than $\epsilon-1$ on the right. The same comparison proves uniqueness of all integer terms given $q_0,q_1$. Since
\[
 t^4=\frac{w C^4}{4+w(1-q^2)^2}
\]
the series $z$ is an ordinary series in $h=t^4$, with constant term $f$ and linear coefficient $g=-4q_1/C^5\ne0$. The transformation $(y,t)\mapsto(iy,it)$ fixes this formal branch and hence preserves the irreducible surface by the embedding of its function field. It is a quarter-turn about the corresponding right axis.

\subsection{A trace identity}
\begin{prop}[Boundary multiplicities and trace]\label{surf:trace}
The defining form $\mathcal F$ has degree $6m$ for some integer $m\ge1$. In the right ruling parameter each of the six directions occurs with multiplicity $m$. Write $\phi(x)$ for the remaining factor in the boundary restriction, normalized by
$\mathcal F(1,y,x,xy)=\phi(x)(y-y^5)^m$.
The $m$ branches at $y=0$, marked by their full expansions in $t^4$, give a disjoint union of smooth complete curves of total degree $m$ over the $x$-line. Their initial values $f_i$ satisfy $\sum_i f_i=-\phi'/(6\phi)$.
\end{prop}
\begin{proof}
Let the multiplicities at opposite directions be $m_1,m_2$ and put them at $y=0,\infty$. At general $x$ the total order of $\mathcal F(1,y,x,xy+t)$ in $y,t$ is at least $m_1$ since all $m_1$ roots are $O(t)$ and the other factor is a unit. Thus every monomial has second-column degree at least $m_1$ and similarly first-column degree at least $m_2$. If only this axis occurred then $m_1+m_2=\deg\mathcal F$, giving invariance under the right diagonal torus and a vanishing normal component. Two different quarter-turn axes generate all orientation-preserving signed permutations. Thus the six multiplicities equal $m\ge1$, the degree is $6m$ and
\[
 \mathcal F(1,y,x,xy)=\phi(x)(y-y^5)^m ,
\]
where $\phi$ is the affine expression of a binary form of degree $6m$. Indeed, the quarter-turns act on the three unoriented coordinate axes by two distinct transpositions. Their squares generate the four diagonal sign changes of determinant one. The group thus has all $24$ signed permutations of determinant one and is transitive on the six null directions in question. The restriction of a homogeneous equation of degree $d_0$ to rank one has degree $d_0$ in each of the two homogeneous parameters. The multiplicities in the right parameter therefore sum to $d_0$, including the point at infinity.

Second-column degrees lie between $m$ and $5m$ and equal $m$ modulo four.

In matrix variables $(a,b,c,d_0)$ put $\Delta=\partial_a\partial_{d_0}-\partial_b\partial_c$. We claim
\[
                (\Delta\mathcal F)|_{\det M=0}=0 .
\]

Under lifts of the right group to $\mathrm{SL}_2$, $\mathcal F$ transforms by the $m$th power of the permutation sign. To check the transformation law on rank-one matrices, use the fact that the sextic $y-y^5$ is proportional to the product of the three null coordinates. The central sign acts trivially. The invariant operator $\Delta$ lowers both column degrees by one in each adapted chart. On the boundary its result is divisible by the sextic to power $m-1$. The quotient is a binary quartic changing by the permutation sign. Such a quartic vanishes. It is the restriction to the null cone of a unique trace-free quadratic form, since the restriction kernel consists of the metric and both spaces have dimension five. Double sign changes force diagonality and each transposition must negate the form, forcing all diagonal entries zero.

Define
\[
 \mathcal A(x,z,h)=t^{-m}\mathcal F(1,t z,x,t(1+xz)),\qquad
 A(x,z)=\mathcal A(x,z,0).
\]

This is polynomial of degree at most $m$ in $h$, and $[z^m]A=\phi$. Euler's identity gives on rank one
\[
\begin{gathered}\partial_x\partial_y\{\mathcal F(1,y,x,xy)\}\\
 =(\mathcal F_{bc}+x\mathcal F_{cd_0}+\mathcal F_{d_0}
     +y\mathcal F_{bd_0}+xy\mathcal F_{d_0d_0})(1,y,x,xy)\\
 =(6m\mathcal F_{d_0}-\Delta\mathcal F)(1,y,x,xy).\end{gathered}
\]

The $y^{m-1}$ term gives $m\phi'=6m[z^{m-1}]A$. Hence
\[
                  A(x,z)=\phi(x)\prod_{i=1}^m(z-f_i),\qquad
                  \sum_{i=1}^m f_i=-\frac{\phi'}{6\phi}.
\]

Mark each $f_i$ by its entire series in $h$, even when initial values coincide. Separability gives distinct full series. Every coefficient lies in one finite extension for each series because embeddings of the field generated by any finite prefix extend to the full coefficient field and give distinct roots of the same equation. Thus the degrees of the successive prefix fields are bounded by the polynomial degree and stabilize. On the disjoint union of the smooth complete curves for the conjugacy orbits the total degree over $x$ is $m$.
\end{proof}

\section{Differential identities on the marked curves}\label{surf:marked}
We need the limiting values of $q$ at the two ends of the matrix coordinate. All calculations on a marked branch will take place over the general point or at these two ends.

Take $e_0=H$, so $C=-2x,B=1,q=1+2xf$ on the boundary. From now through the curve calculations $t$ denotes $p/a$, independently of the matrix parameter. Put
\[
 \begin{gathered} L=X\log b_*,\quad M=Y\log b_*,\quad
 R=1-q^2,\quad J=4qL+M,\\
 h_*=-2q^2L-q M,\quad H_*=(1-2q^2)(qL+M).\end{gathered}
\]
\[
 U=F_Y,\qquad V=F_n+(2L/a)E
\]

Use a dot for $D/p$ on the curve, so $\dot\theta=1$. The fields $U,V$ are tangent to $w=0$. We claim
\[
 U\theta=h_*,\qquad Uq=q(v+H_*),\qquad
 V\theta=v,\qquad Vq=-R v+2t J.
\]

Indeed at zero the horizontal equations give $E\theta=Dw=0$, $qD\theta=q_w a$ and $Dq=q_\theta D\theta$, whence $t=-C^5 g/(4q)$. The normalized fields $D/a,E/a$ are regular and independent there. For the five angular entries $F_n w,F_Y\theta,F_Yq,F_n q,F_n\theta$ the three symmetry equations first give
\[
 F_nw=-2L,\quad F_Y\theta=h_*=-2q^2L-qM,\quad
 F_Yq=q(v+H_*).
\]

The normalized quartic $Q/(ab_*)$ in this frame has slots $(-(Dq/a)/q^2,-t/q,0,0,1)$. In the alternating equation with $(T-\lambda Q)/b_*$ the coefficient of $F_n q$ is $-1/q$ up to a common normalization. Substitution gives
\[
 F_n q=-Rv+2t(3qL+M).
\]

Adding $2LE/a$ gives the claimed $Vq$. The chain rule for $F_Yq$ has remaining pivot $q$ on $v$. The formula remains valid at zeros of $\dot q+R$ or $R$ whenever $q\ne0$.

\subsection{Eliminating the absolute scale}
Write $\rho=Ea/a^2$. The logarithmic derivatives of $a$ along $D/a,E/a,U,V$ are algebraic because the two components of the horizontal bracket of $D/a,E/a$ determine both horizontal derivatives of $\log a$ since these fields are independent, and the mixed brackets below determine the other two. At the boundary
\[
 D\lambda=-Uq-Rh_*-qb_*-2Lt,\qquad
 [D,U]=p V-qp U-(qh_*+b_*)D .
\]
\[
 U\log p=\dot h_*-v+2qh_*+b_* .
\]

For $v_E=E\theta=qw(Dq+Rp)$ the full horizontal bracket gives
\[
 D\log a=-6qp-2Rv_E+\frac w a\{-4E(qp)-E(Rv_E)-(p-qv_E)(4qp+Rv_E)\}
\]

Here $Ep=-p^2,E(qp)=0$ at $w=0$, and $ED\log a=-3Rqa(Dq+Rp)-4qp^2$. Adding $[D,E]\log a=-6qp^2-2qpa\rho$ and differentiating $1/a$ gives the middle row of
\[
 \begin{gathered}t=-C^5 g/(4q),\quad
 \dot\rho=4q\rho-3q R(\dot q+R)-10qt,\\
 V\log t=\dot v+4qv-b_*/q+L+qM-(\dot q+R)h_*-4Lt-2L\rho.\end{gathered}
\]

For the last identity use
\[
 [D,V]=qpV+(Dq+Rp)U+\{q H_*+R h_*+b_*R/q+4Lt\}D,
\]
and hence $V\log p=\dot v-qv-(\dot q+R)h_*-qH_*-Rh_*-b_*R/q-4Lt$. The exact equation for $F_n w$ from symmetry has to be differentiated before setting $w=0$. Since $[E,F_n]w=q(v-b_*)a$ there, it gives
\[ V\log a=-L-qM-5qv-qH_*-R h_*+qb_*+2L\rho .\]

Subtract to obtain the last identity for $V\log t$. The logarithmic derivatives are taken before specialization, including all moving-frame terms.
\subsection{The two ends of the matrix coordinate}
Near $x=0$ take null vectors $Z,\bar Z$ of pairing $1/2$ with $\nabla Z=-\omega Z,\nabla\bar Z=\omega\bar Z$. Put $l=Z\log b_*,j=\bar Z\log b_*$, both nonzero since the angular gradient is real and nonzero. With $s=\omega(Z)$ we have
\[
 X=Z/x+x\bar Z,\qquad Y=-Z/x+x\bar Z,\qquad
 L=l/x+j x,\quad M=-l/x+j x.
\]
Differentiation gives $\Omega=\omega+\dd\log x$. Thus a lift
with frame velocity $h_*$ over $Y$ has logarithmic $x$-velocity
$h_*-\omega(Y)$, and likewise for the lift over $n$. We use
\[
 \dot f=\mathscr D f,\qquad \mathscr D=x\partial_x,\quad
 U=\delta_Y+(h_*-\omega(Y))\mathscr D,\qquad
 V=\delta_n+(v-\omega(n))\mathscr D,\qquad n=X+qY
\]
where $\delta$ is at fixed $x$. Multiply $L,M,J,h_*,H_*,v,b_*$ by $x/l$ and denote the results by $L,M,J,h,H,v,B$ locally. Set
\[
 D=(-Z+s\mathscr D)/l,\qquad D_-=(-\bar Z+\omega(\bar Z)\mathscr D)/l,\qquad
 A=D\log a,\qquad C=x^2D_-\log a .
\]
Here $D$ is a new letter for an angular derivative. The scaled fields are
$D-x^2 D_-+h\mathscr D$ and $(q-1)D-(q+1)x^2D_-+v\mathscr D$. Both $D,D_-$ commute with the Euler derivative and preserve orders. They act on coefficients at fixed $x$ with the indicated Euler corrections. The logarithmic derivatives of $a$ are algebraic by the scale calculation above. Commutation on $\log a$ is understood by first taking brackets on the general surface and then restricting. Indeed these coordinate fields are combinations of the tangent lifts, with any radial ambiguity annihilating $a$.

Define
\[
 f=\dot q,\quad T=\dot t/t,\quad E=v+(1-q)h,\quad F=qH+(1-q)h .
\]
The two scaled equations on $q$ and the two on $\log t$ give
\begin{equation}\label{eq:markedvel}
\begin{aligned}
 (1-q+f)E&=(1-q)F+2tJ+2x^2D_- q,\\
 \dot E-(T+2-6q)E&=F+4Lt+(1-q)B/q-2C-2x^2D_-\log t,\\
 Dq&=q(v+H)-hf+x^2D_-q,\\
 D\log t&=\dot h-E+7qh+B-A+C-hT+x^2D_-\log t .
\end{aligned}
\end{equation}
For the first two rows subtract $q-1$ times the first scaled field from the second. The scale equations used here are
\begin{equation}\label{eq:markedlog}
\begin{aligned}
 (q-1)A-(q+1)C&=-L-qM+qv-qH-Rh+qB+2L\rho,\\
 \dot\rho&=4q\rho-3qR(f+R)-10qt,\\
 \dot A&=-6Dq,\qquad (\mathscr D-2)C=-6x^2D_-q .
\end{aligned}
\end{equation}
For the first row use $V\log a$, for the last use $\dot{\log a}=-6q$.
Recall $L=1+(j/l)x^2$, $M=-1+(j/l)x^2$, $B=b_* x/l$.

If $q$ has a pole, then $v\sim2q^3$ by $Dq$, hence $E\sim4q^3$. The first row of \eqref{eq:markedvel} gives $t\sim-q^4/4$ (here $f=O(q)$ and $H\sim-2q^3$). Indeed the terms of order $q^5$ on the right must cancel. Now $C=O(x^2 q)$ by its Euler equation, and the second row gives $24q^4\sim-3q^4$, impossible.

Thus $q$ is bounded. So are $A$ and $C/x^2$, since a pole would persist under the Euler derivative. Moreover $[Dq]_0=0$. The equation on $D\log q$ bounds $v$, and then the second row bounds $t$ whenever $B/q$ is bounded.

\subsection{A vanishing initial value}
Suppose $q$ has order $\alpha>0$. Then $J$ is a unit, so the first row bounds $t$. Write $c=t(0)$ and $\lambda=f/q$. We have $\lambda\to\alpha$. Since $E=-2t+O(q)+O(x^2)$, the terms in $t$ alone cancel in the second row, giving $B/q=O(q)+O(x^2)$. Hence $\alpha\le1/2$ and $x^2=O(q^4)$.

Normalize the valuation by $\operatorname{ord}q=1$. The first two terms of $B$ satisfy
\begin{equation}\label{eq:Bres}
 B=2q^2 t\{(\lambda-3)(\lambda+4)+\dot\lambda\}
         +2q^3(3-2\lambda+T)+O(q^3t)+O(q^4).
\end{equation}
The equation on $\dot A$ gives
\begin{equation}\label{eq:pres}
\begin{aligned}
 \dot t={}&(4+\lambda)(\rho-t)
 +q\{(4+\lambda)\dot t+(2\lambda^2+\dot\lambda-20)t-4\rho-3\}\\
 &\quad-9\lambda q^2+O(q^2t)+O(q^3).
\end{aligned}
\end{equation}
Use the first two rows of \eqref{eq:markedvel} successively to compute $E,B$. Up to errors $O(x^2)$ use
\[
 E=\frac{2(4q-1)t-2q^2(1-q)^3}{1+(\lambda-1)q},\qquad
 A=1-2q^3-\frac{q(E+B)+2\rho}{1-q}.
\]
In $-(1-q)^2(\dot A+6Dq)/(2q)$ first substitute $\dot B=B,\dot\rho,\dot E$ and then $E,B$. The error after division by $q$ is $O(q^3)$. This gives \eqref{eq:pres}.

Taking constant terms gives $\rho_0=c$, and $\dot\rho$ now gives
$\rho=c-(6c+3)q/\alpha+o(q)$. In \eqref{eq:pres} the operator on $t-c$ is $\mathscr D+4+\lambda$ with no positive resonant exponent. Thus
\[
 t=c+\lambda_1 q+o(q),\qquad
 (4+2\alpha)\lambda_1=-(4+\alpha)(6c+3)/\alpha+(2\alpha^2-24)c-3.
\]
We compare $D\dot t$ and $\dot{(Dt)}$ using these two equations.

If $c\ne0$, \eqref{eq:Bres} gives $\alpha=1/2$. Thus $\lambda_1=-6-31c/2$. From the angular equations,
\[
 Dq=-(1+2c)q+o(q),\qquad
 Dt=c(4c-1)+(6-32c-124c^2)q+o(q).
\]
In particular $Dc=c(4c-1)$. Since $[D,\mathscr D]=0$, the coefficient of $q$ in
$D\dot t-\dot{(Dt)}$ is
\[
 0=\tfrac12\bigl\{-\tfrac{31}{2}Dc-(1+2c)\lambda_1
                    -(6-32c-124c^2)\bigr\}
   =\tfrac32 c(31c+25).
\]
 This forces the constant $c=-25/31$, contradicting the formula for $Dc$.

If $c=0$, $\lambda_1=-3/\alpha$ and $T\to\alpha$. Equation \eqref{eq:Bres} gives $B\sim8(9-\alpha^2)q^3/\alpha$, so $\alpha=1/3$. Put $\Delta_*=t-\rho=o(q)$. Subtract the equation for $\dot\rho$ from \eqref{eq:pres}. Since $t\sim-9q$ we get
\[
 (\mathscr D+4+\lambda)\Delta_*=145q^2+o(q^2),\qquad
 \Delta_*=29q^2+o(q^2).
\]
Consequently
\[
 \dot t=-3q+\tfrac{217}3q^2+o(q^2),\quad
 Dq=-q+\tfrac{53}3q^2+o(q^2),\quad Dt=-t+324q^2+o(q^2).
\]
Here $\mathscr D(q^2)=2q^2/3+o(q^2)$. The coefficients of $q^2$
in $D\dot t$ and $\dot{(Dt)}$ are $-53-434/3$ and $-217/3+216$,
respectively. Their difference is $-1024/3$, again impossible.

\subsection{A nonzero initial value}
Suppose the initial value of $q$ is neither zero nor one. For one paragraph suppress subscripts on constant terms. We have $v=-H$ by $[Dq]_0=0$ and $\rho=5t/2+3R^2/4$. Write $d=\operatorname{ord}_x t_{\mathrm{series}}$. The first two velocity equations yield
\[
 -(1-q^2)H=2t(4q-1),\qquad -(d+2-6q)E=F+4t .
\]
If $t=0$ then $q=-1$ or $q^2=1/2$, requiring $d=-9$ or $d=6q-3$, impossible for positive rational $d$. Otherwise $d=0$. The first row excludes $4q=1$, and substituting for $t$ in the second gives
\[
 (2q-1)(3q-2)(3q+1)=0 .
\]
Thus $q,t$ are constants. At $q=1/2$ the first row gives $t=3/32$ and
$\rho=21/32$. Substitution in \eqref{eq:markedlog} and the last
row of \eqref{eq:markedvel} gives $Dt=45/256$, whereas $Dt=0$.

Rename the expansion parameter $w$, so $\mathscr D=w\partial_w$. Take $Z=(e_1+i e_2)/2$ in the gradient frame. Set $s_i=\langle\nabla_{e_i}e_1,e_2\rangle$, $s=s_1+i s_2$, $I=i d_*$, $p=i b_*$, $x=p/I$. Then
\[
 Q=2i(e_1+i e_2),\quad Q_-=2i(e_1-i e_2),\quad
 D=(Q+2s\mathscr D)/I,\qquad D_-=(Q_-+2\bar s\mathscr D)/I,
\]
with $L=1+w^2,M=-1+w^2,B=-4xw$.
Write $c=[C/w^2]_0$. Since $q_0,t_0$ are constant and
$t_0\ne0$, the terms $w^2D_-q,w^2D_-\log t$ are $o(w^2)$.
The Euler equation for $C$ then gives $C=cw^2+o(w^2)$.
Through degree two eliminate $E,v,A$ by
\[
 \begin{gathered}
 E=\frac{(1-q)F+2tJ}{1-q+f},\qquad v=E-(1-q)h,\\
 A=\frac{-L-qM+qv-qH-Rh+qB+2L\rho+(q+1)C}{q-1}.
 \end{gathered}
\]
Put $\mathscr Q=q(v+H)-hf$, $u=(q,t,\rho)^t$, and use the residual
\[
 \mathscr R(u)=
 \begin{pmatrix}
 \dot E-(T+2-6q)E-F-4Lt-(1-q)B/q+2C\\
 \dot\rho-4q\rho+3qR(f+R)+10qt\\
 \dot A+6\mathscr Q
 \end{pmatrix}.
\]
The two initial triples are $(-1/3,-16/81,8/81)$ and
$(2/3,1/162,20/81)$, denoted by $-$ and $+$, respectively.
For each positive Puiseux exponent $d\le2$, write $u_{<d}$ for
the truncation below $d$. Then
\[
 \mathsf M_\pm(d)u_d=-[w^d]\mathscr R(u_{<d}).
\]
In the coefficient of $w^d$ the unknown enters linearly, with
$\mathscr D$ acting on its contribution by $d$. Differentiating the
three displayed rows at the initial triples gives
\[
\begin{aligned}
\mathsf M_-(d)&=
\begin{pmatrix}
 -2(d-5)(3d-28)/27&-2(d-5)&0\\
 -8(3d+4)/27&-10/3&(3d+4)/3\\
 -(3d^2-184d-256)/54&-7(d-8)/8&-3d/2
\end{pmatrix},\\[3pt]
\mathsf M_+(d)&=
\begin{pmatrix}
 (d+1)(3d+20)/27&16(d+1)&0\\
 10(3d-8)/27&20/3&(3d-8)/3\\
 -(6d^2+169d-212)/27&-20(d-2)&-6d
\end{pmatrix}.
\end{aligned}
\]
Their determinants are
\[
 \begin{array}{c|c}
 q_0&\det\\\hline
 -1/3&-(d-5)(d+4)(d+8)(d+12)/12\\
 2/3&-4(d-12)(d-4)(d+1)(d+4)/3
 \end{array}
\]
and hence no fractional power can first occur through degree two.
The right sides at $d=1$ are $x(16,0,1)^t$ and $x(-2,0,-8)^t$.
After solving these two systems the right sides at $d=2$ are
\[
 \begin{pmatrix}
 -2(3c+64x^2+1)/3\\200x^2/81\\(9c-80x^2+3)/9
 \end{pmatrix},\qquad
 \begin{pmatrix}
 -2(3c+18x^2-1)/3\\-5x^2/18\\10(3c+21x^2-1)/3
 \end{pmatrix}.
\]
This gives
\[
\begin{array}{c|rrr|cc}
 q_0&t_0&A_0&q_1&q_2&[w^2]\mathscr Q\\\hline
 -1/3&-16/81&1&-2x/3&(3c+16x^2+1)/18&(c-24x^2-1)/9\\
 2/3&1/162&-1&-x&(3c+27x^2-1)/9&2(c+21x^2+1)/9
\end{array}
\]
At degree one the angular row gives $D(xw)=(-1+2\epsilon)xw$, with $\epsilon=0,4/3$ in the displayed order. Since $Q\log p=-I$, we have $Q\log I=2s-2\epsilon I$. Use $e_2\log d_*=s_1$ in the real part to get $s_1=0$, and then $s_2=e_1\log d_*+\epsilon d_*$. Thus $e_2d_*=e_2s_2=0$ by the frame bracket. Write $E_0=Q/I$, $z=s/I$, $\eta=1/I^2$. From $e_1s_2+s_2^2=p^2-1$,
\[
 E_0x=(-1+2\epsilon-2z)x,\qquad E_0\eta=(4\epsilon-4z)\eta,\qquad
 E_0z=-4z^2+2\epsilon z-2x^2+2\eta.
\]

The second angular derivative of the scale now supplies the test. Direct commutation gives
\[
 [D,D_-]=(4z-2\epsilon)(D-D_-)+8(x^2-\eta)\mathscr D .
\]
Indeed $D=E_0+2z\mathscr D$, $D_-=\bar E_0-2z\mathscr D$ and $[E_0,\bar E_0]=(4z-2\epsilon)(E_0-\bar E_0)$. Apply the bracket to $\log a$. In the constant term we obtain
\[
 \mathcal R=E_0c-(4z-2\epsilon)(A_0-c)+48q_0(x^2-\eta)=0 .
\]
Use $(E_0+4z)q_2=[w^2]\mathscr Q$ to eliminate $E_0 c$. The two expressions for $\mathcal R$ reduce to
\[
 \mathcal R_-=\tfrac23(c+24\eta-32x^2-8z-1),\qquad
 \mathcal R_+=\tfrac23(-3c-48\eta+24x^2+8z-3).
\]
Applying $E_0+4z-2/3$ once to $\mathcal R$ then gives respectively
\[
 \frac{64}3(3x^2-\eta)=0,\qquad \frac{32}3(6x^2-13\eta)=0 .
\]
Both would make $x^2/\eta=p^2=k$ constant. This proves the required exclusion.

Consequently every initial value at zero is $1$. The trace
$\sum q_i=m-x\phi'/(3\phi)$ implies $\phi(0)\ne0$. Interchanging the left rows gives $x'=1/x$, $y'=y+t_{\rm old}/x$, $t'_{\rm old}=-t_{\rm old}/x^2$, with signs of $e_0,b_*$ changed as required. Thus $q'=-q$ and the transformed binary form is $\widetilde\phi(x')=(x')^{6m}\phi(1/x')$ up to a nonzero constant. The same argument gives $q(\infty)=-1$ and $\deg\phi=6m$.

\section{The polar equation and the two projections}\label{surf:polar}
Work at $q=0$. With $h=t_{\rm old}^4$ take $\tau^2=1-q^2$, $\tau(0)=1$, and put
\[
 r=x(1+q)/\tau,\quad e_2=r^{-1}E+rF,\quad e_1=i(r^{-1}E-rF).
\]

In the simple-root frame the cubic has entries $(c,b,0,b+k/b)$. In fact substitution of the three columns from the contact calculation gives
\[
 b=-b_*q/\tau,\qquad
 c=\frac{c_*}{\tau}\frac{1+\tau^4 h/(16x^4)}{1-\tau^4 h/(16x^4)},\qquad
 c_*=2i b_*,\qquad c_*^2=4k .
\]

Here and below $k=1-K$. These two coordinate systems are regularly equivalent at $x=a,z=-1/(2a),h=0$. At $b=0$ put
\[
 \mathcal B(r,c)=(c+c_*)^m\mathcal A\left(r,-\frac1{2r},
                               16r^4\frac{c-c_*}{c+c_*}\right).
\]

It has degree at most $m$ in $c$ and $\mathcal B(r,c_*)$ is nonzero since no branch has identically zero $q$.

\begin{lem}[Counting by the two extreme powers]\label{surf:transfer}\label{surf:lower}
The Laurent polynomial $\mathcal B(r,c_*)$ has exactly $6m$ roots in $\F^\times$, with multiplicities.
\end{lem}
\begin{proof}
By the factorization in Proposition~\ref{surf:trace},
\[
 \mathcal B(r,c_*)=(-c_*)^m r^{-m}\phi(r)\prod_{i=1}^m q_i(r).
\]
Every factor $q_i$ is a unit at both ends by Section~\ref{surf:marked}. The extreme powers are therefore $-m$ and $5m$. Multiplication by $r^m$ gives a polynomial of degree $6m$ with nonzero constant term.
\end{proof}

\newpage
\noindent\textbf{Lifting a polar branch.}
Each irreducible factor of $\mathcal B$ in $\F[r^{\pm1},c]$ of
positive Laurent width defines a curve with $c$ nonconstant. Its
smooth complete model will be denoted by $D_j$. We allow constant
$r$ for now. Lift a generic root over $\F(c)$ in powers of $b$ using
\[
 x=r\tau/(1+q),\qquad z=(q-1)/(2x),\qquad
 h=\frac{16x^4}{\tau^4}\frac{c\tau-c_*}{c\tau+c_*}.
\]
All denominators are units at a generic root $r_0\ne0$.
Let $n$ be its multiplicity in the full polar equation over $\F(c)$.
Set $X=r-r_0$ and $R=\F(c,r_0)[[b]]$. In $R[[X]]$ the
coefficient of $X^n$ is a unit and all lower coefficients belong
to $(b)$. Since $R$ is complete and separated for the $(b)$-adic
topology, formal Weierstrass preparation
\cite[Corollary~1.2]{Berger} gives a unit times a monic
polynomial of degree $n$ reducing to $X^n$.
Choose a Newton--Puiseux root of this polynomial over $b=0$
\cite[Section~3.1]{Bartolome}. Its residue is zero since the reduced polynomial is $X^n$.
If necessary adjoin a fourth root
of $h$ to return to the matrix chart. This gives an embedding
\[
       \F(\mathcal S_{\rm fr})\lhook\joinrel\longrightarrow
                  K_0((b^{1/e})),\qquad [K_0:\F(c)]<\infty ,
\]
where $\mathcal S_{\rm fr}$ is the irreducible frame surface.
Indeed the lifted coordinates satisfy its equation, and $b,c$
are algebraically independent and algebraic over the field of
the lifted coordinates by the change of chart. A proper closed
subset of the surface would have dimension at most one.
The finite coefficient extension and the ramification index refer
to this choice alone. We use the same embedding for every entry
of the differential equations before restriction. The choice of
factor, root and branch is arbitrary. On its normalized polar
curve we subsequently test each place at which a pole is possible.

There are two successive choices of place here. At the first,
the residue of $r$ is $r_0$ and $c$ is still transcendental.
The field $\F(c,r_0)$ is the function field of $D_j$ and is
contained in $K_0$. At the second, a point of $D_j$ is lifted
to the complete model of $K_0$. A bound on the order of a
function from $D_j$ descends by dividing by the ramification
index, as in Section~\ref{sec:proper}.

Write $r_{\rm mat}$ for the spin parameter $r$, with
$\dd\theta=-i\,\dd\log r_{\rm mat}$ in the fibre. Parameter velocities
are included separately from differentiation of the coefficients.

\paperpart{pt:five}{A common polar divisor}{A common polar divisor}

\section{The two algebraic projections}\label{dens}
For both propositions concerning an algebraic normal we use the
polar chart $(b,c,\zeta)$ of Section~\ref{surf:polar}, with
$\zeta=r_{\rm mat}$. On a surface we use a lift constructed there.
In the dense case $b,c,\zeta$ are independent. The following lemma
gives the Pfaffian equation satisfied by the lifts.

\begin{lem}[Algebraicity of the lifts]\label{dense:bounds}
If $d=3$ and $t_O=0$, the two horizontal lifts and the two angular lifts determine a Pfaffian equation with algebraic coefficients over $\F(O)$.
\end{lem}

\begin{proof}
The normal equation determines one linear combination of the two angular coefficients. To recover the other we show that the direction of the angular projection of the left normal varies along the horizontal surface.

The angular component of $P$ cannot vanish identically since $L\parallel n$ would give three equal $a_i$. This would
make $Z$ a multiple of $Q$, already excluded by the horizontal
Codazzi calculation of Section~\ref{coord}, which also holds for
formal identities. Moreover, we have
\[
 P_\angle/(bP_0)=\sum_i \xi_i/a_i\ \Big/\sum_i q_i/a_i .
\]

The right side is real by conjugation of the idempotents and
hence nonisotropic. If a fixed angular axis annihilates $P$, it too
is nonisotropic. Normalize it over $\F$ as $a=(0,c,e)$,
$c^2+e^2=1$. Let $D$ be horizontal with $DO=[a]_\times O$. If $E$ projects to an angular field independent of horizontal position, differentiation gives
\[
 D r_E=r_{[D,E]}+E a+a\times r_E .
\]

For horizontal $E$ we have $Ea=0$ and $P\cdot r_E=P\cdot r_{[D,E]}=0$. Hence $DP-a\times P$ is proportional to $P$. Along a formal integral curve rescale to obtain $DP=a\times P$, so $DL=0$. For $E$ covering either member of the angular frame, the bracket is still horizontal, giving
\[
 D(P\cdot r_E)=P\cdot E a .
\]

As $P$ has only frequencies $1,-1$ and $Ea$ is constant along the curve, the contraction has frequencies $0,1,-1$. The right side of the normal equation in Section~\ref{normal} has degree at most two.

Put $h=Dn=cv-eu$, so $Dh=-n$, $W_0=n\times h$ is constant and $v=ch-eW_0$. For $c\ne0$ the fourth harmonics, with $z_\pm=n\pm ih$, give
\[
 H(z_\pm,z_\pm,L)=0 .
\]

For $c=0$ the third harmonics give $H(z_\pm,W_0,L)=0$. This comparison is valid on formal series by the Vandermonde determinant of the frequencies. In either case insert $L=P'n+Q'h$, since $P\perp a$. The two quadratics must have zero homogeneous resultant on a dense set of orthonormal pairs. At $n=(1,2,2)/3$, $h=(2,1,-2)/3$ the determinant of the four coefficient rows of the two quadratics multiplied by $P',Q'$ is, respectively, up to sign,
\[
 -2097152/129140163,\qquad -224/14348907,
\]
a contradiction.

Normalize $P_0=1$. Complete the first row algebraically to a reference frame and write $\theta$ for the remaining left spin. Only its infinitesimal generator is needed. With $p_a$ local angular coordinates, the actual commuting coordinate lifts have the form
\[
 X_i=\partial_{q_i}+\Omega_i\partial_\theta,\qquad
 Y_a=\partial_{p_a}+\eta_a\partial_\theta.
\]
The $\Omega_i$ are determined by $P\cdot r_{X_i}=0$. The normal equation gives the contraction of $\eta$ with $P_\angle$ in orthonormal components. To differentiate this contraction we use
\[
 X_i\eta_a=\partial_{p_a}\Omega_i+\eta_a\partial_\theta\Omega_i .
\]

This gives a second row $X_iP_\angle+(\partial_\theta\Omega_i)P_\angle$. These rows recover $\eta$ algebraically since otherwise the direction of $P_\angle$ is horizontally constant, just excluded. Consequently the Pfaff form annihilating all four lifts has algebraic coefficients, and its Frobenius identity holds in the field by density.
\end{proof}

\subsection{Coordinate lifts}
Write $R=i\zeta\partial_\zeta$ for spin, and $\mathcal X,\mathcal Y$
for the parallel angular lifts in the moving frame at fixed $b,c$
before imposing any tangency condition. Thus
\[
 [R,\mathcal X]=\mathcal Y,\qquad [R,\mathcal Y]=-\mathcal X,\qquad
 [\mathcal X,\mathcal Y]=K R .
\]
Use Puiseux series in $b$ with coefficients in a finite extension
of $\F(c)$ on a surface and of $\F(c,\zeta)$ in the dense case.
The horizontal and angular directions together are tangent to the
surface over the angular base or, in the dense case, to the integrable
Pfaffian equation. Whenever two fibre coordinates distinguish the two
horizontal directions, their lifts and those of two angular coordinate
derivatives commute. This follows by projecting the brackets, since
the distribution has no kernel over these four coordinates.

The projective horizontal quartic is recovered by \eqref{web}. The normal components of the angular variations are known by the surface equation or by Lemma~\ref{dense:bounds}. Two symmetric angular variations with the same normal components differ by a quartic whose insertions belong to the horizontal plane. Such a quartic is a multiple of $Q$. This follows from Lemma~\ref{lem:insert}. This recovers the angular motions up to adding a common scalar multiple of the two horizontal motions. Hence any normalization by a nonzero entry gives algebraic fields. The mixed brackets recover logarithmic derivatives of the horizontal scale by comparing the two independent horizontal coefficients. All such identities are first taken on the metric, where the scale exists. After eliminating its value they hold in the function field. The same applies to a change of angular gauge.

\subsection{Horizontal symmetry}
For an oriented orthonormal angular frame we use
$\nabla e_1=\Omega\otimes e_2$, $\nabla e_2=-\Omega\otimes e_1$.
Thus $U\theta=\Omega(U)$ includes the background connection, with
$\dd\Omega=-K\,\dd\mathrm{area}_h$ pulled back from the angular surface.
With $X=H_{e_1},Y=H_{e_2}$, put
\[
 C=(c,b,0,b+k/b),\qquad L=b^2-k,\qquad k_i=e_i k,\qquad
 \gamma=-k_1/L.
\]
The four entries of the covariant variation are
\[
 (\delta c-3b\delta\theta,\ \delta b+c\delta\theta,\
             L\delta\theta/b,\ L\delta b/b^2+\delta k/b).
\]
Hence
\[
 Xb=bY\theta,\quad L X\theta=b(Yb+cY\theta),\quad
 Yc=4bY\theta+cX\theta .
\]
We shall use the scale
\begin{equation}\label{eq:smallu}
 P=bYb\ne0,\qquad u=Y\theta/Yb=o(1/b).
\end{equation}
On a surface use $\Omega=\theta_b\dd b+\theta_c\dd c$ in the
horizontal directions. Since $\zeta$ is a unit, $b\theta_b=o(1)$
and $\theta_c=O(1)$. The three identities give
\[
 (1-b(4+c^2/L)\theta_c)Y\theta
      =(\theta_b+bc\theta_c/L)Yb .
\]
The pivot is a unit. Thus $Yb=0$ would annihilate all entries of
the $Y$ variation, and the estimate follows as well.

\subsection{The same scale for a dense frame}
Here the angle is an independent coordinate.
The pair $(Yb,Y\theta)$ cannot be zero, by the horizontal symmetry rows and rank. If \eqref{eq:smallu} fails, take $m=bY\theta$, $v=Yb/Y\theta=O(b)$, allowing $v=0$. Put $D=X/m$, $E=bY/m$, $e=(v+c)/L$ and $w'=b(4+ce)$. Then
\[
 \begin{array}{c|ccc}
 &b&\theta&c\\ \hline
 D&1&e& a+e s\\
 E&v&1& w'
 \end{array}
 \qquad
 \begin{gathered}
 D=T+eN,\qquad E=vT+N,\qquad s=w'-va ,\\
 T=\partial_b+a\partial_c,\qquad N=R+s\partial_c .
 \end{gathered}
\]
Here $1-ev$ is a unit. Change the angular gauge to $B\theta=0$ and put $Z=-Bb$. In this paragraph $A=V_1-\Lambda X,B=V_2-\Lambda Y$ use this gauge. The symmetry and alternating rows are
\[
 \begin{aligned}
 Ab&=b\gamma,& A\theta=\sigma&=-bZ/L,& Bc&=b\gamma-bcZ/L,\\
 Ac&=-(4+c^2/L)Z-\gamma(v-3b^2 e)+b(1+ce)k_2/L .
 \end{aligned}
\]
The last row follows by substituting in the four slots above. The resulting identity is polynomial in the velocities and the coefficient of $Ac$ is a unit after normalization.

We claim
\begin{equation}\label{eq:recip}
 b DZ=k+2Z+O(b)(1+O(Z)).
\end{equation}
Here and below the last notation means a sum of orders at least $1$ and $1+\operatorname{ord}_b Z$. Write $m_1=A\log m,m_2=B\log m$, $J=b(b+\sigma-Y\Lambda)$. Applying \eqref{h:eq:mix} in the new gauge, the $\theta,b$ components of $[E,B]$, $[D,B]$ and $[E,A]$ give
\[
 \begin{aligned}
 J&=-k-Z-bm_2+2b\sigma,& Bv&=b\gamma-\sigma v-EZ,\\
 (1-ev)m_2&=-DZ+eb\gamma-b+v\{Be+(b-\sigma)e\},\\
 m_1&=\gamma+E\sigma-Je,& Av&=(2\gamma-m_1)v+bE\gamma+Z-J .
 \end{aligned}
\]
Since $E$ preserves orders, $E\sigma,Av=O(b)+O(bZ)$ and $Be=O(1)+O(Z)$. Substitution proves \eqref{eq:recip}.

Suppose $a$ has a pole. Use $\epsilon=1/a$ and project onto $c,\theta$. The four lifts are
\[
 \partial_c+\epsilon\partial_b,\quad R+(v-w'\epsilon)\partial_b,\quad
 \mathcal X+g\partial_b,\quad \mathcal Y+n\partial_b,
\]
where
\[
 g=b\gamma-\sigma(v-w'\epsilon)-\epsilon Ac,\qquad
 n=-Z-\epsilon b(\gamma-cZ/L).
\]
The bracket of the second with the third is the fourth. Its $b$ entry gives
$n=O(b)+O(g)$, since $v-w'\epsilon=O(b)$. As $g=O(b)+o(1)Z$, we obtain $Z=O(b)$.
The first and fourth commute, hence $n_c=O(\epsilon)$ and $Z_c=O(\epsilon)$. Now $D=\partial_b+eR+((1-ev)a+ew')\partial_c$ gives $bDZ=O(b)$, contrary to \eqref{eq:recip}.

If $a$ is bounded, a pole of $Z$ would have order exponent $2$ in \eqref{eq:recip}, and so $Z$ is bounded with residue $-k/2$. Thus $EZ=o(1)$ and $Bv=o(1)$. Only $-Z\partial_b v$ can contribute to the residue of $Bv$, so $v=o(b)$. As $[T,N]=0$ we have $Ts=Na$. Taking residues gives
\[
 R a_0=4-c^2/k .
\]
This is impossible on a finite algebraic cover of the $\zeta$-line. The Euler derivative of a Puiseux series has zero constant coefficient at $\zeta=0$. This proves \eqref{eq:smallu}.

\section{Restriction to the polar divisor}\label{polarfield}
Put $W=bY/P$, $I=X/P$, $A=V_1-\Lambda X$, $B=V_2-\Lambda Y$,
with $\Lambda=V_2b/(Yb)$, and set $\sigma=A\theta$, $r=B\theta$.
From here on $r$ denotes an angular velocity.
Horizontal symmetry and angular symmetry give the first two and
last two rows, respectively, of
\[
\begin{array}{c|ccc}
 &b&\theta&c\\\hline
 W&1&u&w=b(4u+cd)\\
 I&u&d=(1+cu)/L&j\\
 A&b(\gamma+r)&\sigma=bcr/L&\pi\\
 B&0&r&b\{\gamma+(4+c^2/L)r\}.
\end{array}
\]
Here $d$ is a local scalar. In the alternating equation
$\omega(Q,T-\Lambda Q)=0$, the coefficient on $\pi$ after removal
of $P$ is $-uL/b^2$. Thus
\begin{equation}\label{eq:polaralt}
 u\pi=-(c^2+4L)r/L+\{(1-3b^2d)k_1+(u+cd)b k_2\}/L+brj .
\end{equation}
Put $P_1=A\log P,P_2=B\log P$. On radial invariants the mixed brackets are
\[
\begin{aligned}
 [W,A]&=uB+(P_1-\gamma-r)W+b(b+\sigma-Y\Lambda)I,\\
 [W,B]&=-uA+br I+(b+k/b-Y\Lambda+P_2)W,\\
 [I,A]&=dB+(c-X\Lambda+P_1)I+(1-\sigma/b)W,\\
 [I,B]&=-dA+(b+P_2)I-((X\Lambda+r)/b)W .
\end{aligned}
\]

For instance $[X,B]=-X\theta\, A+bX-(X\Lambda+r)Y$ and $[Y,B]=-Y\theta\,A+rX+(b+k/b-Y\Lambda)Y+H_\circ$.
Set
\[
 T=I-uW,\qquad \Delta=d-u^2 .
\]
If $\Delta=0$, $T$ spans the $c$ direction, by independence of
the horizontal fields. The bracket of the lift of $\partial_c$
with $W$ then gives $\partial_c u=0$, impossible in
$Lu^2=1+cu$. Hence $N=T/\Delta$ is defined in the field.
We have
\[
 Nb=0,\qquad N\theta=1,\qquad Nc=s,\qquad j=uw+\Delta s.
\]
Thus $N=R+s\partial_c$ in the dense case. On a surface it is
$s\partial_c$ on a graph with $s=1/\theta_c$.

\subsection{A formal leaf}
Suppose the lift of a parameter derivative $\partial_\tau$ at fixed values of the other coordinates has the form $\partial_\tau+fR$ with $\operatorname{ord}_\tau f>-1$. For lifts $\partial_i+g_i R$ of commuting reference coordinates (using a fixed reference angle), Frobenius gives
\[
 \partial_\tau g_i=\partial_i f+g_i Rf-f Rg_i .
\]
A pole of $g_i$ is impossible by orders. The residues of these lifts act on the coefficient field and commute. One may solve for the angle increment by integrating in $\tau$ starting with the identity on coefficients. Explicitly, in powers of $\tau^{1/e}$ the right side for the derivative in $\tau^{1/e}$ has nonnegative order. The recursion determines each new coefficient from earlier ones. The angular Taylor expansion uses $R$ on the algebraic coefficients. This conjugates the parameter lift to $\partial_\tau$ and makes the commuting reference lifts independent of $\tau$. Thus the first nonconstant degree of the angle is $1+\operatorname{ord}_\tau f$ if $f\ne0$.

\begin{lem}\label{surf:regular}
The fields $N,A,B$ preserve orders at $b=0$. The functions $s,u,j$
are bounded, $\Delta$ is a unit, and the spin parameter on a surface
has nonconstant residue over the $c$-line.
\end{lem}
\begin{proof}
Suppose first that $s$ has a pole. Project onto $b,c$. The two
angular velocities of these coordinate lifts are $u-w/s=o(1/b)$
and $1/s=o(1)$. In the dense case apply the formal-leaf rule with
$\tau=b$. The initial $c$ derivative is $\partial_c$, so the initial
angular lifts have coefficients independent of $c$ by commutation.
On a surface the graph is already given. In either description the
initial frame is constant in $c$ and the field of initial coefficients
can be taken algebraically closed over the constants for $\partial_c$.
On the graph write
\[
 \chi=\theta_c=1/s,\quad T=\ell\partial_c,\quad
 \ell=\Delta/\chi,\quad
 u=\frac{\theta_b+bc\theta_c/L}{1-b(4+c^2/L)\theta_c}.
\]
Put $\delta=\operatorname{ord}_b\chi>0$. Write $\alpha,\beta$ for the initial connection coefficients in directions $e_1,e_2$ and $X_*,Y_*$ for these initial axes. Let $U$ denote the size of $1,u$ together, so $O(U)$ means order at least $\min(0,\operatorname{ord}_b u)$. Then $u_c=O(\chi/b)$, $r=\beta+O(bU)$, $r_c,\gamma_c=O(\chi)$, and
\[
 \chi\pi=\sigma-\theta_{;e_1}|_{b,c}-\theta_b Ab
        =-\alpha+O(bU).
\]
These estimates follow from differentiating the two angle entries, using $Bc=O(b)$ and $\theta_b=O(U)$. In particular $B$ preserves orders.

In the mixed brackets we allow $\ell$ to have a pole. Subscripts $c$ denote partial derivatives. Applying $[T,B]$ to $c$, and $[W,B],[I,B],[W,A]$ to $b$, gives
\[
 \begin{aligned}
 P_2&=(Bc)_c-B\log\ell+\chi(\pi-wAb)-b+ubr=O(1),\\
 Y\Lambda&=b+k/b+P_2-bu\gamma,\qquad
 X\Lambda+r=b\{Bu-dAb+(b+P_2)u\}=O(bU),\\
 P_1&=2(\gamma+r)+bW(\gamma+r)-b(b+\sigma-Y\Lambda)u\\
    &=2(\gamma+r)+ku+O(bU).
 \end{aligned}
\]
For the first row, the coefficient on $W$ in $[T,B]$ in the basis $A,T,W$ is $\Delta Ab$. The $b$ entry of $[I,A]$ now reads
\[
 Au=-1+\sigma/b+u\{-\gamma-r+b(b+\sigma-Y\Lambda)u-c+X\Lambda\}
       +b\ell(\gamma+r)_c .
\]
If $u$ has a pole, multiply the alternating row for $u\pi$ by $\chi/u$. Since $j=\ell+uw$, it gives $\alpha=0$. Thus $\pi u_c=O(U)$ and $Au=O(U)$, whereas the last display gives $Au\sim-ku^2$. Hence $u$ is bounded, $\delta\ge1$, and
\begin{equation*}\tag{16.1a}\label{pol:Au}
 \begin{aligned}
 Au&=-1-cr/k-u(\gamma+2r+c+ku)+o(1),\\
 W\pi&=(-k+O(b))\ell+O\big(b(1+\lvert\pi\rvert)\big).
\end{aligned}
\end{equation*}
Here the last order is the smaller of the orders of $b$ and $b\pi$. The second row is $[W,A]c$, since $Aw=O(b)+O(b\pi)$. If $\alpha\ne0$ the derivative $W\pi$ has order $-\delta-1$, impossible. Thus $\alpha=0$, $X_*\beta=-K-\beta^2$ and $\beta\ne0$ by variable curvature.

If $\delta>1$, $u_0$ is independent of $c$, so $\Delta_0=-(1+cu_0)/k-u_0^2\ne0$. Write $\chi\sim\chi_\delta b^\delta$, $t=\delta-1$. Then \eqref{pol:Au} and the alternating row of \eqref{eq:polaralt} give
\[
 \pi\sim k\Delta_0 b^{-t}/(t\chi_\delta),\qquad
 u_0=t\beta/k,\qquad u_c\sim\delta\chi_\delta b^t .
\]
In the first row of \eqref{pol:Au} the left residue is
$X_*u_0+\delta k\Delta_0/t$. Using $X_*\log k=\gamma_0$ and $X_*\beta=-K-\beta^2$, subtraction of the right residue gives $-(Kt^2+k)/(kt)$, impossible as $K=1-k$ varies.

Finally let $\delta=1$. Now $\pi$ is bounded. The second row of \eqref{pol:Au} precludes $\Delta_0\ne0$ since $W\pi$ cannot have a simple pole. Thus
\[
 k u_0^2+cu_0+1=0,\quad \chi_1=\partial_c u_0,\quad
 u_0\pi_0=(c^2/k-4)\beta-\gamma_0 .
\]
For this last possibility the logarithmic equation comes from $[T,A]c$ and the $c$ derivative of $A\theta=\sigma$:
\[
 \begin{aligned}
 A\log\ell&=\pi_c-c+X\Lambda-P_1+ub(b+\sigma-Y\Lambda)
                      -\chi Bc-bw(\gamma+r)_c,\\
 A\log\chi&=\sigma_c/\chi-(r-\chi Bc)-\theta_b(Ab)_c/\chi-\pi_c .
 \end{aligned}
\]
Writing $\Delta\sim D b^\lambda$, addition gives
\[
 (X_*+\pi_0\partial_c)\log D+\lambda(\gamma_0+\beta)
       =-c-4\beta-2\gamma_0-2ku_0-\frac{\beta}{k\,\partial_c u_0}.
\]
There is a place with $u_0\sim-c/k$ at infinity, since $c=-ku_0-1/u_0$ and $u_0$ is nonconstant. At this place $\pi_0=O(c)$, so the left side is bounded by termwise differentiation in $1/c$. The right side is asymptotic to $c$. This rules out $\delta=1$.

We have proved that $s$ is bounded. On a surface this says exactly
that $\theta_c$ is a unit, so the residue of $\zeta$ varies.
From now on write $\chi=N\log P$. The horizontal bracket
$[X,Y]=-(X\theta)X-(Y\theta)Y$ gives
$[I,W]=(-bd+W\log P)I-(I\log P)W$. Hence
\[
 \begin{aligned}
 [W,N]&=-(Nu)N,& W\log(P\Delta)&=bd+Nu,\\
 Wu&=bdu+\Delta\chi,& W\log\Delta&=(c/L-2u)\chi+b(2d-4/L).
 \end{aligned}
\]
Indeed the first two follow by writing $I=uW+\Delta N$ and comparing the $b,\theta$ entries, and the last follows by differentiation. For $J=N\log(P\Delta)$ we get
\[
 WJ+(Nu)J=N(bd+Nu).
\]
At fixed $b$ the coefficient action of $N$ is $R+s\partial_c$
in the dense case and $s\partial_c$ on the graph. Since $s$ is
bounded and $Nb=0$, Lemma~\ref{lem:filtration} gives order
preservation. In particular $N\log\Delta$ is bounded for every
nonzero $\Delta$, regardless of its order.

By \eqref{eq:smallu}, $Nu$ and $N(bd+Nu)$ have order greater
than $-1$. On coefficients $W$ acts by $uR+w\partial_c$ in the
dense case and by $w\partial_c$ on the graph. These actions have
order greater than $-1$, whereas $Wb=1$. At a pole of $J$ of
order $p>0$ the term $WJ$ would have order $-p-1$, strictly
below the orders of the other terms. Hence $J$ and
$\chi=J-N\log\Delta$ are bounded. If $u$ had a pole of order
$0<p<1$, then $\Delta\sim-u^2$ and $Wu$ would have order
$-p-1<-2p$, impossible in $Wu=bdu+\Delta\chi$.
Thus $u$ is bounded. Now $W\log\Delta$ is bounded as well.
Writing $\Delta=b^\lambda d_0$ with $d_0$ a unit gives
$W\log\Delta=\lambda/b+o(b^{-1})$, since the constant term
of $d_0$ is annihilated by $\partial_b$ and the coefficient action is
bounded. Thus $\lambda=0$.

There are no fractional exponents in $s,u,J$. Indeed adjoin
$Ws=Nw-(Nu)s$ to the equations for $Wu,WJ$ and substitute
$\chi=J-N\log\Delta$. A first nonintegral degree would appear
one degree earlier on the derivative side. This uses
$N=R+s\partial_c$ on the independent coordinates, or $N=s\partial_c$
on the graph. In the graph case $W\theta=u$ now gives an ordinary
series for the increment of the angle.

In both cases $W-uN$ projects to $\partial_b$ at fixed spin,
with regular $c$ velocity $w-us$. In the graph case one may
invert the graph since $\theta_c$ is a unit. The angular coordinate
lifts at fixed $b,\theta$ have regular $c$ velocities, by commutation
with $W-uN$. Indeed a pole would be differentiated one degree
lower in $b$ on just one side of the commutation identity. The same
argument excludes fractional degrees. The angle entry of $[W,B]$
is
\[
 Wr=Bu-u\sigma+brd+bu^2\gamma .
\]
The right side is bounded up to a bounded multiple of $r$, since
$Bc=b\{\gamma+(4+c^2/L)r\}$. Thus $r$ is regular. Comparison of the
lift of $\mathcal X$ at fixed $b,\theta$ with $A$ gives regular
$\pi$ as well. In the table for $A,B$ the coefficient
velocities are now bounded and $Ab,Bb\in(b)$. The filtration
criterion applies to both fields. Also $j=uw+\Delta s$ is bounded.
All identities involving $W$ must be differentiated before
restriction, since $Wb=1$ prevents its action on the residue field.
\end{proof}

\subsection{The induced fields}\label{surf:commonspin}
The $b$ entries of $[W,B],[I,B],[W,A]$ and the angle entry of
$[I-uW,B]$ give
\[
\begin{aligned}
 Y\Lambda&=b+k/b+P_2-bu\gamma,&
 X\Lambda+r&=b\{Bu-dAb+(b+P_2)u\},\\
 P_1&=2(\gamma+r)+bW(\gamma+r)-b(b+\sigma-Y\Lambda)u,\\
 P_2&=Nr-B\log\Delta+\sigma-b+ubr-uAb .
\end{aligned}
\]
Thus $P_i$ are regular, $X\Lambda=-r+O(b)$,
$Y\Lambda=k/b+P_2+O(b)$. At zero, using also $[I,A]b$, we have
\[
 P_1=2\gamma+2r+ku,\qquad
 Au=-1-cr/k-u(\gamma+2r+c+ku).
\]
Let $M_b=PB\Lambda$ and $D_b=P A\Lambda/b$. The full angular
bracket is $[A,B]=-\sigma A-rB-D_b W+M_b I$. Its $b,\theta$
entries give regular $D_b,M_b$ with $D_b=u M_b$ at zero.
In the angle entry one subtracts $K$ from the bracket value for
the curvature of the connection. Applying this bracket to $\Lambda$
gives
\[
 A M_b-P_1 M_b-b(B D_b-P_2 D_b)
      =-b\sigma D_b-rM_b-bD_bY\Lambda+M_bX\Lambda .
\]
In particular $AM_b=2\gamma M_b$ at zero.
On the divisor write $G=A|_0$, keep $B,N$ for the restrictions,
and set
\[
 z=ku,\qquad h=k+cz+z^2=-k^2\Delta,\qquad M=M_b|_0/k^2.
\]
They are lifts of the parallel and spin directions with
\[
 Gc=\pi,\quad Bc=0,\quad Nc=s,\qquad
 G\theta=0,\quad B\theta=r,\quad N\theta=1 .
\]
More explicitly, in the dense case
$G=\mathcal X+\pi\partial_c$, $B=\mathcal Y+rR$, $N=R+s\partial_c$.
On a surface use the graph of $c$ over the spin parameter and
restrict these same formulas to it. We obtain
\begin{equation}\label{eq:spinmotion}
\begin{aligned}
 z\pi&=(c^2-4k)r-k_1,& Gz&=-h-(c+2z)r,& G\log h&=-c-2z-4r,\\
 Gr&=-K-r^2-hM,& GM&=0,& h&\ne0,\\
 N\pi&=Gs-rs,& \pi&=Bs+sNr,& B\pi&=hMs .
\end{aligned}
\end{equation}
The last line follows from
\[
 [N,G]=B-rN,\quad [N,B]=-G+(Nr)N,\quad [G,B]=-rB-hM N .
\]
Indeed the first two brackets lift the angular and spin brackets
at fixed $b$. The third is the angular bracket just computed.
The last line in \eqref{eq:spinmotion} follows by applying all
three to $c$.
With $l=k_1,m=k_2$ we claim
\begin{equation}\label{eq:spinmore}
\begin{aligned}
 (c^2-4k)Bz&=h\{(r+z)s-\pi\chi\}-(c+2z)m,\\
 B(r+z)&=h(NM-M\chi),\\
 G\chi&=N(r+z)+B\log h+r\chi .
\end{aligned}
\end{equation}
For the first row apply $W$ once to the alternating row for $uAc$. At zero use $Wu=\Delta\chi$, $Wr=Bu$, $W\pi=-k\Delta s$, $j=\Delta s$, $Wl=um$. For the second, apply $[W,B]$ and $[I,B]$ to $\Lambda$ before restriction, multiplying by $P$. The radial term in the former is $bH_\circ\Lambda=-b$. At zero the results are
\[
 \begin{aligned}
 W M_b-M_b W\log P&=m-kP_2,\\
 I M_b-M_b I\log P+Br&=-k(Bu+uP_2).
 \end{aligned}
\]
Subtract $u$ times the first row from the second. Finally the $N$ coefficient of $[I-uW,B]$ gives $P_2=Nr-B\log\Delta$. Thus $G\chi=NP_1-P_2+r\chi$, giving the last row since $P_1=2l/k+2r+z$.

On the divisor $s\ne0$. On a surface this was proved above.
In the dense case, if $s=0$ then $\pi=0$ and
$r=k_1/(c^2-4k)$. At $c=\infty$ the equation for $Gr$ gives
$hM\to-K$. Thus $G\log h=G\log(hM)$ is bounded, since
$G=\mathcal X$ preserves orders. This requires $z\sim-c/2$,
contrary to the equation for $Gz$. In the dense case $z$ cannot
vanish identically either. Otherwise $r=-k/c$ and
$k_1=-k(c^2-4k)/c$, contrary to independence of $c$ and spin.

\section{Contact at a finite frame}\label{surf:finite}
We test $c$ on the smooth complete models of the following finite
extensions. For a surface take a lift over $\F(c)$ as in
Section~\ref{surf:polar}. For a dense frame extend the constants
to the algebraic closure of $\F(\zeta)$, keeping their angular
and spin derivatives. In either case $c$ is transcendental over
the coefficient field. Set $t=1/c$ at any pole. The horizontal
lift of $\partial_t$ has angle velocity
\[
                           -\frac{1}{t^2s}.
\]
At a finite nonzero spin on a surface this has order greater than
$-1$, by logarithmic differentiation of the nonconstant spin
parameter. For a dense frame it has this order precisely when $ts$
has a pole. We treat these situations together.

On a surface take the graph of the lift. In the dense case use the
formal-leaf rule of Section~\ref{polarfield} with $\tau=t$ on the
divisor. The angular lifts fixing $t$ there are $G-(\pi/s)N$ and $B$.
First choose the horizontal coordinates $b,c$ at general $c$,
where $s|_0\ne0$. The coordinate lifts commute. After passing to
$t=1/c$, integrate the $t$ lift on $b=0$, then the regular $b$ lift
at fixed $t$. Commutation and uniqueness of the coefficient recursion
give the same $t$ equation on the resulting graph.

To specify the angular differentiation, transport the reference
derivatives on the initial field by this same parametrization, holding
$b,t$ fixed. In these coordinates they commute with the two coordinate
derivatives. The moving angular fields are linear combinations of the
reference derivatives and the coordinate fields, with the connection
term retained on the frame. Over a separable algebraic extension a
reference derivation $\delta$ is determined by
$\delta y=-(\delta P)(y)/P'(y)$ for the minimal polynomial $P$ of $y$.
In a Puiseux parameter it therefore acts on the coefficients and
annihilates $t^{1/e}$. This identifies the initial angular derivatives in
the two constructions.

\begin{lem}[Orders of contact]\label{surf:poles}
If $\operatorname{ord}_t(ts)<0$ then the first nonconstant term of
the angle has degree one or two in $t$.
\end{lem}
\begin{proof}

Write
\[
 \theta=\theta_*+A t^d+o(t^d),\quad d>0,\quad
 a=\theta_{;e_1}|_t,\quad r=\theta_{;e_2}|_t,\qquad
 \alpha=a(0),\quad \beta=r(0).
\]

Then
\[
 G=\delta_{e_1}|_t-\frac{a}{\theta_t}\partial_t,\quad
 z\,\frac{a}{\theta_t}=(1-4kt^2)r-k_1 t^2 .
\]

The first operator acts on scalars. Put $X=e_1(0),Y=e_2(0)$. The structure equations give
\[
 [X,Y]=-\alpha X-\beta Y,\qquad
 X\beta-Y\alpha=-K-\alpha^2-\beta^2 .
\]

The regular connection and frame coefficients at a finite nonzero frame give $a-\alpha,r-\beta=O(t^d)$ by the preceding filtration bound. Here $\alpha=0$ and $\beta=0$ designate identities in the generic angular coefficient field, so they may be differentiated in the reference directions.
Thus $\alpha,\beta$ cannot both vanish. If $\alpha=0$ then $a=O(t^d)$ so $G$ preserves order. The equation on $\log h$ forces $z\sim-1/(2t)$ and $h\sim-1/(4t^2)$, contradicting $Gz$. Therefore $\alpha\ne0$ and $GM=0$ makes $M$ a unit or zero.

For $\beta\ne0$ we have $z\sim dA\beta t^{d-1}/\alpha$. For $d<2$ we get $h\sim z/t$ and $G\log h$ has order $-d$, requiring $d=1,A=-\alpha,z_0=-\beta$. Since $Gr$ is bounded and $h$ has a pole, $M=0$. For $d>2$ we get $h-k\sim z/t$ and a double pole in $G\log h$ instead of a simple pole. For $d=2$ the same pole comparison gives $h_0\ne0$.

If $\beta=0$ then $r=O(t^d),z=O(t^{d-1+\min(d,2)})$. The equation for $G\log h$ requires $d\ge1$. For $d>1$ the constant terms of $Gz$ would give $0=-k$. At $d=1$ the simple pole of $G\log h$ requires $\operatorname{ord}h=\lambda>0,A=\lambda\alpha,z\sim-kt$. Hence $r\sim-kt/\lambda$, and $Gr$ gives $k/\lambda^2=-K$, impossible as $K$ varies.
\end{proof}

\subsection{A chart for interchanging the axes}
Write $B_*=b_*$ with $B_*^2=-k$. At a finite pole the second vanishing first-row entry can be labelled $l$ by a constant signed permutation. With $o$ the first entry the orthogonal columns are, in the basis $e_0,e_1,e_2$,
\[
\begin{gathered} O_0=(o,0,\tau),\quad O_1=(l,D/\tau,-ol/\tau),\quad O_2=(-D,l/\tau,oD/\tau),\\ D^2=1-o^2-l^2,\quad\tau^2=1-o^2.\end{gathered}
\]

Take the unit square roots. Direct substitution gives
\[
 b_{\rm root}=-Bo/\tau,\qquad t=\frac{l\tau D}{B(1-o^2-2l^2)} .
\]

Here $B=B_*$ and $b_{\rm root}$ is the earlier cubic entry. Thus $t_o=0$ at $o=0$ and $\theta_o=z/B$. Introduce $o=B r,l=B s$, reusing $r$ for a horizontal coordinate. Infinitesimal left rotation by $\xi$ gives
\[
 \delta o=\tau\xi_1,\qquad\delta l=(-ol\,\xi_1-D\xi_2)/\tau,\qquad
 \delta\theta=\xi_0-o\xi_2/\tau .
\]

The covector $\Omega-\theta_o\dd o-\theta_l\dd l$ therefore gives the left normal
\[
 P^L_0=1,\quad
 B P^L_1=-\tau\theta_r-krs\,\theta_s/\tau,\quad
 B P^L_2=(kr+D\theta_s)/\tau .
\]

Put $L=O^tP^L,n=(o,l,-D)$, and let $w_i$ be the component of $O_i$ on $-J\nabla k/k$. By Section~\ref{normal} the equation in this chart is
\[
 B P^L_1\,\theta_{;e_1}|_{o,l}+B P^L_2\,\theta_{;e_2}|_{o,l}
 =\mathcal H(U,V):=\tfrac12\big((\textstyle\sum U_i)(\textstyle\sum V_i)-2\sum U_iV_i\big),
\]
\[
 U_i=L_i n_j n_k,\qquad V_i=B L_i(n_jw_k+n_kw_j) \quad(i,j,k\text{ cyclic}).
\]

Let $\mathbb L$ be the extended initial coefficient field. At the origin
the Jacobian of $(b_{\rm root},t)$ with respect to $(o,l)$ is
$\operatorname{diag}(-B,1/B)$.
Consequently we may first substitute in the series in $b_{\rm root}$
at general $t$, expanding in $r$ over the field of Puiseux series in $s$. Indeed $b_{\rm root}$ is divisible by $r$, and $t/s$
is a unit with value one at the origin.

Write the angle increment as $\sum_{j\ge0}A_j(s)r^j$.
Suppose $A_0,A_1\in\mathbb L[[s]]$. At the origin $U=0$ for
all $L$, and the derivative of the normal equation, left side minus
right side, with respect to $\theta_r$ is $-\alpha\ne0$. Denote its
restriction to $r=0$ by $\mathcal P(s)$. In degree $j\ge1$ the only
term involving $A_{j+1}$ is
$(j+1)\mathcal P(s)A_{j+1}$. Indeed a derivative at fixed $o,l$
is the derivative at fixed $r,s$ plus
\[
 -(\delta\log B)(r\partial_r+s\partial_s),
\]
which preserves $r$-order. All other terms use $A_0,\ldots,A_j$
and their $s$ and reference derivatives. Since $\mathcal P(0)$ is
a unit, induction puts every $A_j$ in $\mathbb L[[s]]$.
At each step the same equation has a unique solution even over
the larger Puiseux coefficient field. The initial pair is read
from the chosen graph, with $\theta_o=z/B$ along $o=0$.
The simple and quadratic contact calculations below establish its
regularity in the original order of expansion. Hence the series
constructed by induction agrees with that graph coefficient by
coefficient in $r$.

Thus the angle increment belongs to
$\mathcal A=\mathbb L[[o,l]]$. By Lemma~\ref{lem:expansions}
the inclusions
\[
 \mathbb L((o))((l))\ \longleftarrow\
 \operatorname{Frac}(\mathcal A)\ \longrightarrow\ \mathbb L((l))((o))
\]
intertwine both coordinate derivatives and the reference derivatives
at fixed $o,l$. This holds on $\mathcal A$ coefficient by coefficient
and extends by the quotient rule. Thus the signed permutation
acts on a single fraction field. A denominator need only be
nonzero in this field, even if it vanishes at the origin.

The identities after permutation hold in the fraction field
of this ring. On a graph write $s=1/\theta_c$
and use the formula for $u$ in the proof of Lemma~\ref{surf:regular}.
Recover the angular velocities by
\[
 \begin{aligned}
 (1-b(4+c^2/L)\theta_c)r
   &=\theta_{;e_2}|_{b,c}+b\gamma\theta_c,\\
 \theta_c\pi&=\sigma-\theta_{;e_1}|_{b,c}-\theta_b Ab .
 \end{aligned}
\]
Then $\chi=(Wu-bdu)/\Delta$ and the two entries of $[A,B]$
recover $M_b,D_b$ with determinant $\pm\Delta$. All remaining
logarithmic scale derivatives in the mixed identities are given
in Section~\ref{surf:commonspin}. These formulas eliminate the
absolute scale. The identities before restriction hold in the
permuted frame as well, since they were obtained from tensor
identities for any signed labelling. Clear denominators in the
first expansion and use the two embeddings. In the second expansion
the pivots reduce to units as soon as the new angle varies with
the new $t$ and the new $h$ is nonzero.

\subsection{Two transport equations for either contact}
Return to $a,r$ for the angular rates at fixed $t=1/c$. Write $\mathcal X,\mathcal Y$ for the two angular directions at fixed $t$, so $a=\theta_{;e_1}|_t$, $r=\theta_{;e_2}|_t$. Put
\[
 U=a/\theta_t,\qquad S=r+z,\qquad C_*=S+a\chi .
\]
Then $G=\mathcal X-U\partial_t$, $B=\mathcal Y$, $N=\theta_t^{-1}\partial_t$, $s=-1/(t^2\theta_t)$, $\pi=-as$. In particular
\begin{equation}\label{eq:bothcontacts}
 \begin{aligned}
 U z&=(1-4kt^2)r-k_1t^2,&
 B\log U&=-hM/a,\\
 GS&=-1-S^2-S/t-hM,&
 a BS&=h(\mathcal X M-Ma\chi).
 \end{aligned}
\end{equation}
Use $B\pi=hMs$, add the rows for $r,z$, and note $GM=0$. The first and third equations of \eqref{eq:spinmore} give a conservation law,
\begin{equation}\label{eq:flux}
 \boxed{\quad
 C_*=-t\theta_t\{(1+2tz)B\log h-4t Bz\},\qquad
 \partial_t C_*=\mathcal X(\theta_t\chi)-\theta_t B\log h .\quad}
\end{equation}
Indeed $(c+2z)^2-4h=c^2-4k$ and $Bh=k_2+(c+2z)Bz$. For the derivative use $\partial_t a=r\theta_t+\mathcal X\theta_t$.

\subsection{Simple contact}
Here $M=0$, $U\to-1$ and $S\to0$. A first nonintegral degree $\delta>1$ of the angle would give first nonintegral terms of degree $\delta-1$ in $U$ and $S$, with nonzero coefficients since $r\to\beta\ne0$. In $GS+S/t=-1-S^2$ the multiplier of that coefficient of $S$ at degree $\delta-2$ would be $\delta\ne0$. Thus the angle is ordinary. The identity
$za=((1-4kt^2)r-k_1t^2)\theta_t$ and $a(0)=\alpha\ne0$
give an ordinary series for $z$, hence for $\theta_o$ as well.

Write $f=Xk,g=Yk,x=X\beta$. From the structure equations
\[
 r=\beta+(-Y\alpha+\alpha^2)t+\cdots
   =\beta+(k-1-\beta^2-x)t+\cdots.
\]

The constant and linear coefficients of $GS+S/t=-1-S^2$ give $S=-t/2-u_1t^2/6+O(t^3)$, where $u_1$ is the linear coefficient of $U$. Division of $(1-4kt^2)r-k_1t^2$ by $S-r$ gives
\[
 U=-1+u_1 t+u_2t^2+\cdots,\qquad
 u_1=\frac1{2\beta},\quad
 u_2=4k+\frac12+\frac f\beta+\frac{-3k+3x+2}{6\beta^2}.
\]

Since $BU=0$ differentiates at fixed $t$,
\[
 Y\beta=0,\quad Y u_2=-\alpha X u_1 .
\]

Using $Yx=\alpha x$ gives
\[
 \boxed{Y\beta=0,\qquad Y f=\left(-4\beta+\frac1{2\beta}\right)g.}
\]

In the two-axis chart $\theta(0,l)=\theta_*-\alpha l/B+O(l^2)$ and $\theta_o(0,0)=-\beta/B$. Apply the regularity argument and interchange the columns by $(O_1,-O_0,O_2)$. Then $o'=l,l'=-o$ and $\theta'=\theta-\pi/2+\arctan(-ol/D)$. On $o'=0$ the new linear coefficient is $\beta/B$ in $l'$, with $X'=-Y,Y'=X,\alpha'=-\beta,\beta'=\alpha$. Thus $z'_0=-\alpha$, the new $h$ has a pole and the required pivots are nonzero. The same argument gives
\[
 X\alpha=0,\qquad X g=-\left(-4\alpha+\frac1{2\alpha}\right) f.
\]

Put $y=Y\alpha$. Since $X\alpha=Y\beta=0$,
\[
 k=1+x-y+\alpha^2+\beta^2,\quad Yx=\alpha x,\quad X y=-\beta y .
\]

Thus $f=Xx+\beta y+2\beta x,g=\alpha x-Yy+2\alpha y$. Commuting once gives
\[
 Y f=2\alpha f-\beta g,\qquad X g=\alpha f-2\beta g .
\]

Combining,
\[
 2\alpha f=(-3+1/(2\beta^2))\beta g,\qquad
 2\beta g=(-3+1/(2\alpha^2))\alpha f .
\]

Since $\dd k\ne0$ both $\alpha f,\beta g$ are nonzero and
\[
 4=(-3+1/(2\beta^2))(-3+1/(2\alpha^2)).
\]

Applying $X,Y$ gives $x=y=0$ and constant $k$, impossible.

\section{Quadratic contact and the upper degree bound}\label{upperdegree}
Only quadratic contact remains at a finite nonzero frame. The conservation law gives both required horizontal comparisons from two terms of the expansion along one axis.

Write $\theta=\theta_*+A t^2+o(t^2)$, $z=t Z$, $Z_0=2A\beta/\alpha$, $h_0=k+Z_0\ne0$. In the polar equations denote the two angular rates by $a_*,r_*$ and put $a=\alpha/k,b=\beta/k,v=-Z_0/k$. In particular $v(1-v)\ne0$. Set
\[
 P=\frac{(1-4kt^2)r_*-k_1 t^2}{Z},\qquad h=k+Z+t^2 Z^2,\qquad
 P_0=-b/v .
\]

Then
\[
 G=\delta_{e_1}|_t-(P/t)\partial_t,\qquad
 P\theta_t=t a_*,\qquad
 P h_t=h+t\,\delta_{e_1}|_t h+(4tr_*+2t^2 Z)h .
\]

The pivot $1+2t^2Z$ for solving for $Z$ from $h$ is a unit,
and $P_0\ne0$. A first fractional term in $\theta,h$ would contribute one degree earlier on the derivative side. Thus the series are ordinary, including $Z,P$ and the derivative $\theta_o=z/B$ at $o=0$. The two-axis regularity argument now applies.

\subsection{The first two coefficients}
Keep $v=-Z_0/k$ and set $w=1-v=h_0/k$. Both are nonzero. In the two-axis chart the quadratic part of the angle is
\[
 T_2=-\frac{k}{2\alpha\beta}
       \{v(\alpha s+\beta r)^2-\beta^2r^2\}.
\]
Indeed the pure $s$ term is $A s^2$ and the linear part of the normal equation is $\alpha\partial_r T_2-\beta\partial_s T_2=k\beta r$. Interchanging the columns as in simple contact gives $v'=1-v$, by reading the pure $r$ term. The transformed $Z_0',h_0'$ are again nonzero.

In \eqref{eq:bothcontacts}--\eqref{eq:flux} write $P=tU$, $r=r_*$, $a=a_*$. Then $\mathcal X=X+O(t^2)$, $B=Y+O(t^2)$ on coefficients. Let $M_0$ denote the constant term of $M$. From $GM=0$ we have $M=M_0+O(t^2)$. Reading the constant and linear terms of the regular equations gives
\[
 P_0=\beta/Z_0,\quad h_1=Z_1=h_0/P_0,\quad
 P_1/P_0=-h_0/\beta,\quad a=\alpha+O(t^2),\quad r=\beta+O(t^2).
\]
The same two coefficients of $B\log P=-hM/a$ are
\[
 Y\log P_0=-h_0M_0/\alpha,\qquad
 Y(h_0/\beta)=h_0 M_0/(\alpha P_0).
\]
Since $h_0/\beta=k/\beta+1/P_0$, we get $Y(\beta/k)=0$ and therefore $X(\alpha/k)=0$ on interchanging the axes.

Write $L=Y\log h_0$. Since $z=t Z$ and $\theta_t=ta/P$, equation \eqref{eq:flux} uses just the products
\[
 \begin{aligned}
 C_*&=-\frac{\alpha t^2}{P_0}
   \left\{L+t\left(Y(1/P_0)+\frac{h_0}{\beta}L\right)\right\}+O(t^4),\\
 \theta_t\chi&=t(C_*-S)/P=-t Z_0-t^2(Z_0+h_0)/P_0+O(t^3).
 \end{aligned}
\]
To these orders $\theta_t B\log h=-C_*/t+O(t^3)$. The coefficients of $t,t^2$ in the differential identity are
\begin{equation}\label{eq:fluxpair}
 P_0 X Z_0=\alpha L,\qquad
 P_0 X\big((Z_0+h_0)/P_0\big)=2\alpha\big\{Y(1/P_0)+(h_0/\beta)L\big\}.
\end{equation}

For the angular comparison put
\[
 \begin{gathered}
 D=\beta X,\quad T=\alpha Y,\qquad F=D\log k,\quad J=T\log k,\\
 s=D\log(\beta/k),\qquad t'=T\log(\alpha/k),\\
 U=D\log(w/(1-w)),\qquad V=T\log(w/(1-w)).
 \end{gathered}
\]
Here $U$ is reused for an angular derivative. Substitute $Z_0=-k(1-w)$ and $h_0=kw$ in \eqref{eq:fluxpair}. We have $D\log P_0=s+wU$, $T\log P_0=wV$ and $M_0=-V/k$. The two equations, after using the first in the second, are
\begin{equation}\label{pot:projections}
 \begin{aligned}
 R_0&=wU+(1-w)V-F+J=0,\\
 R_1&=3wU-(1+2w)F+2wJ-(2w-1)s=0 .
 \end{aligned}
\end{equation}
For example the two sides of the second equation of \eqref{eq:fluxpair}, multiplied by $\beta/k$, are
$(2w-1)(F-s)+(3-4w)wU$ and $2w\{J+2(1-w)V\}$.
Interchanging axes replaces $(w,D,T,F,J,U,V,s)$ by $(1-w,-T,-D,-J,-F,V,U,-t')$. Add the two equations $R_1=0$ and use $R_0=0$ to obtain $(2w-1)(s+t')=0$. If $w=1/2$ identically they give $F=J=0$, contrary to $\dd k\ne0$. Hence $t'=-s$.

\subsection{Compatibility on the angular surface}
Let $A=\alpha^2,B=\beta^2,j=A+B,C=j+1-k$. In the last equation of \eqref{eq:bothcontacts} the constant terms of $S,a\chi$ are $\beta,-\beta$. Thus
\[
 \alpha Y\beta=h_0(XM_0+\beta M_0).
\]
With $M_0=-V/k$ this equation and its mate on the other axis give
\[
 DV=(F-B)V-BJ/w,\qquad TU=(J+A)U-AF/(1-w).
\]
Subtract and use $[D,T]=-(A+J)D+(F-B)T$ on $\log(w/(1-w))$. We obtain
\begin{equation}\label{pot:rad}
 AFw=BJ(1-w),\qquad AF+BJ\ne0 .
\end{equation}
Indeed $AF+BJ=0$ would force $F=J=0$.

The curvature equation gives $E_0=J-F=C+2s$. We have
\[
\begin{array}{c|ccccc}
 &\log k&A&B&s\\ \hline
 D&F&2FA&2(F+s)B&(F-B)s\\
 T&J&2(J-s)A&2JB&(J+A)s
\end{array}
\]
where the last column follows by commuting on $\log(\alpha/k),\log(\beta/k)$ using $[D,T]=-(A+J)D+(F-B)T$. Thus
\[
 d E_0=(2j-k+2s)\,d\log k.
\]
Apply $\dd$ once more. Evaluation on $D,T$ gives $2s(AF+BJ)=0$ up to sign. Thus $s=0$ by \eqref{pot:rad}, and $j/k^2$ is constant. In particular $C=J-F\ne0$ in the field, since $k$ varies.

Set $S=T-D$, $z=F/C$, $P_0=jz+B$, $H_0=Az^2+B(z+1)^2$. By \eqref{pot:rad}, $P_0\ne0$ and $w=B(z+1)/P_0$. The bracket on $\log k$ gives
$SF=DC+AF+BJ$, so $Sz=P_0$. Also $SA=2CA,SB=2CB$. Hence
\[
 Sw=-AB/P_0,\qquad
 3Sw=-F-w C
\]
where the second equation is $R_0=R_1=0$ with $s=0$. Comparison gives $CH_0=3AB$. Since $P_0^2=jH_0-AB$, one logarithmic derivative now gives
\[
 0=S\log(CH_0/(AB))=(2j-k)+2C+2P_0^2/H_0-4C,
 \qquad 4j+5k-8=0 .
\]
This is impossible for variable $k$ with $j/k^2$ constant. Quadratic contact is excluded.

\subsection{The leading coefficient on the spin line}
\begin{proof}[Proof of Proposition~\ref{coreB}]
Take $r=r_{\rm mat}$, let $s=\deg_c\mathcal B\le m$ and put
$L_0(r)=[c^s]\mathcal B$. Recall that $m>0$ by
Proposition~\ref{surf:trace}. In the splitting field over $\F(r)$,
counting multiplicities,
\[
        \mathcal B(r,c)=L_0(r)\prod_{\alpha=1}^s(c-c_\alpha).
\]
There is no vertical component over $r_0\ne0,\infty$. Indeed the
factor $r-r_0$ would have positive Laurent width, and the lifting of
Section~\ref{surf:polar} would give a constant residue of the frame
parameter, contrary to Lemma~\ref{surf:regular}. For every nonconstant
root the corresponding factor has positive Laurent width as well.
The local analysis of Sections~\ref{surf:finite}--\ref{upperdegree}
therefore applies to it.

We have excluded poles of $c$ over $\F^\times$. At a zero or pole of
$r_{\rm mat}$ take $\xi=r_{\rm mat}$ or its reciprocal tending to zero.
Write $\rho$ temporarily for the angular velocity denoted by $r$ in
\eqref{eq:spinmotion}. On the graph over the spin parameter let
$H=B-\rho N$ be the second parallel derivative. The two frame
vectors are linear combinations of $\xi,\xi^{-1}$, and spin acts by
a nonzero constant times $\xi\partial_\xi$. Thus the parallel lifts
$G,H$ lower order by at most one, with
$\operatorname{ord}\xi=1$ on every cover. The Euler operator
$\xi\partial_\xi$ acts on $\xi^{j/e}$ by the scalar $j/e$. If $c$ has a pole, $Nc$ has
the same order and $\rho=-Hc/Nc$ is $O(1/\xi)$. The equation for
$G\log h$ gives $c+2z=O(1/\xi)$. If the pole order exceeded one,
then $z\sim-c/2$, $h\sim-z^2$ and the right side of
$Gz=-h-(c+2z)\rho$ would have strictly larger pole order than the
left side.
This proves \eqref{pole:twoends} for every root, including the
constant ones. With orders normalized on the spin line, each root
is integral at finite nonzero $r$ and has order at least $-1$ at
both ends. A zero of $L_0$ at a
finite nonzero parameter would force every coefficient to vanish
there, giving a vertical factor. At the marked value $c_*$ the two
extreme powers of $r$ in $\mathcal B(r,c_*)$ are $-m,5m$ by
Lemma~\ref{surf:transfer}. Hence
\[
  \operatorname{ord}_0(1/L_0)\ge m-s,\qquad
  \operatorname{ord}_\infty(1/L_0)\ge5m-s>0 .
\]
We have found a nonzero regular function on the projective line
which vanishes at infinity. This is impossible.
\end{proof}

\section{The pole of the cubic in a varying frame}\label{infspin}
It remains to exclude a pole on the curve over the general spin.
We resume the notation $X=\mathcal X$, $Y=\mathcal Y$ on the
coefficient field. Put $x=1/c$. Sections~\ref{surf:finite} and
\ref{upperdegree} give $s=O(c)$, since either order of finite
contact leads to a contradiction.
\begin{lem}\label{lem:infrate}
At this place $s$ has exactly a simple pole in $x$. For some positive rational $\delta$,
\[
 xz\longrightarrow-1,\qquad xr\longrightarrow\rho=\frac{1}{2+\delta},
 \qquad \operatorname{ord}_x(x^2h)=\delta .
\]
\end{lem}
\begin{proof}

Use degree for negative order in $x$, with degree $-\infty$ for zero. Since $N$ preserves orders, $\pi=Bs+sNr$ gives
$\deg\pi\le1+\max(0,\deg r)$. If $\deg r<1$, then $G\log h=o(c)$ gives $z\sim-c/2$, impossible in $Gz$ as above. Put $a=\deg r\ge1$, $d'=\deg z$. The equation for $z\pi$ gives $d'\ge1$ and $\deg\pi=2+a-d'$. The equation for $G\log h$ gives $d'\le a$, with $d'=a$ if $d'>1$.

If $a=d'>1$, then $Gz$ has degree at most $a+1$, so $z\sim-2r$ and $\pi\sim-c^2/2$. Now $Gr$ gives $M\to-1/4$. As $GM=0$, we have $M=-1/4$ identically. Indeed on a nonzero term of nonzero degree, $\pi\partial_c$ gives strictly higher degree than $X$. Put $S=z+2r$. Then
\[
 GS=-\tfrac12(S^2+cS+k+4K),\qquad
 Gz=-k-(S+c/2)z-cS/2 .
\]
The first identity rules out $\deg S>1$, and comparison at degree two rules out $S\sim A c$ with $A\ne0$. Thus $S=o(c)$ and the second identity requires $a=1$.

If $a>1=d'$, the terms of degree $a+1$ in $Gz$ force $z\sim-c$ and $\pi\sim-cr$. Then $G\log h$ requires $\deg h=4$, impossible. It remains that $a=d'=1$. Write $q_0=\lim xz$, $v_0=\lim xr$. The degree-two terms in $Gz$ give $(1+q_0)(q_0+2v_0)=0$. Also $\pi\sim(v_0/q_0)c^2$ requires $s\sim P_* c$ with $P_*\ne0$. If $q_0=-2v_0$, then $N\pi=Gs-rs$ gives $-P_*=(-1/2-v_0)P_*$, so $q_0=-1$ in either case. Consequently $\delta=\operatorname{ord}_x(x^2 h)>0$. The leading terms in $G\log h$ give $(\delta+2)v_0=1$.
\end{proof}

\subsection{Geodesic time on the polar divisor}\label{twoscalar}
Along the angular geodesic through the place of
Lemma~\ref{lem:infrate}, the Jacobi equation determines the two
transverse derivatives in a common frame.

Put $a=\delta>0$, $L=a+2$, $\rho=1/L$, and write
\[
 p=xs,\qquad v=xr,\qquad t=x^2\pi,\qquad P=[p]_0\ne0 .
\]
Here $s=Nc$ and brackets mean residue. The leading values of $v,t$
are $\rho,-\rho$. The identity $\pi=Bs+sNr$ gives
$xBp=t-p(Nv+vp)$. Hence
\begin{equation}\label{jp:rotation}
 RP=-1-P^2,\qquad T=Y-PX,\qquad [R,T]=-PT .
\end{equation}
The letters $X,Y,R$ on the right denote the two parallel derivatives
and rotation on the initial frame field, including its algebraic
extensions. Write $l=Xk$, $m=Yk$ there. Thus $Rl=m$, $Rm=-l$ and
$l^2+m^2\ne0$.

Use the time $\tau$ of $G=X-t\partial_x$, starting at $x=0$.
On initial coefficients the change of variables is the formal
geodesic flow $\exp(\tau X)$. The scalar equation $x'=-t$ has
$x=\rho\tau+o(\tau)$ and determines each succeeding coefficient by
integration, since the leading coefficient is a nonzero constant.
Indeed a difference at order $b>1$ can affect a positive power $x^j$
only from order $b-1+j$ onwards. This gives an invertible substitution
of Puiseux fields. A prime now means $\partial_\tau$. In particular
$M'=0$. Denote the transported value of $k$ by $k(\tau)$.

Let $C_0,S_0$ solve $f''+(1-k(\tau))f=0$ with initial data $(1,0)$
and $(0,1)$. Set $A=T+P\partial_\tau$. At zero the lifts $N,Y^*=B-rN$
have initial values $R,A$. Indeed $Nx=-px$ and $Y^*x=vp$, and
$\partial_\tau$ already moves the frame by $X$. The brackets
$[G,N]=-Y^*$ and $[G,Y^*]=K N$ therefore give
\[
 N=C_0 R-S_0 A,\qquad
 Y^*=-C_0'R+S_0'A .
\]
These identities follow coefficient by coefficient, since $G$ is now
$\partial_\tau$. Define
\[
 \lambda=\frac{S_0'-rS_0}{rC_0-C_0'},\qquad J_0=S_0+\lambda C_0 .
\]
The Wronskian and $r'=-K-r^2-hM$ yield
\begin{equation}\label{jp:char}
 J_0=(rC_0-C_0')^{-1}\sim\tau,\qquad
 \lambda'=M h J_0^2,\qquad J_0 B=R+\lambda A,\qquad
 \boxed{\,Rc+\lambda Ac=0\,}.
\end{equation}
In particular $Nc=-J_0 Ac$. All initial derivatives in these formulas
hold $\tau$ fixed. The last equation expresses that $c$ is constant
along $B$.

\subsection{The three scalar equations}
Write
\[
 C=\tau c,\quad Z=\tau z,\quad V=\tau r,\quad H=\tau^2 h,\quad
 w=\lambda/\tau,\quad I=J_0/\tau,\quad b=\tau^2 k(\tau),\quad
 \dot f=\tau\partial_\tau f .
\]
Then $(C,Z,V)\to(L,-L,1)$ and $H\sim E\tau^a$, $E\ne0$. The radial
system from \eqref{eq:spinmotion} and \eqref{jp:char} is
\begin{equation}\label{jp:rad}
\begin{aligned}
 Z^2+CZ+b&=H,& Z(\dot C-C)&=(C^2-4b)V-\dot b+2b,\\
 \dot H&=(2-C-2Z-4V)H,&
 \dot V&=V-V^2-\tau^2+b-MH,\\
 \dot w&=-w+MH I^2,& I&=S_0/\tau+w C_0 .
\end{aligned}
\end{equation}
For a rescaled quantity $D=\tau^j f$ use the operators
\[
 A_j D=\tau TD+P(\dot D-jD),\quad
 \mathcal R_jD=RD+w A_j D,\qquad
 \mathcal N_jD=C_0 RD-(S_0/\tau)A_jD .
\]
They give $\tau^{j+1}I Bf=\mathcal R_jD$ and
$\tau^j N f=\mathcal N_j D$. Set $D_0=\dot C-C$,
$U_H=(\mathcal R_2H)/H$. Then
\begin{equation}\label{jp:chi}
 \chi=-I(V+Z)\frac{A_1 C}{D_0}
       +\frac{4\mathcal R_1 Z-(C+2Z)U_H}{I D_0}.
\end{equation}
Indeed $Bh=m(\tau)+(c+2z)Bz$ since $Bc=0$.
Replace $m(\tau)$ in the first row of \eqref{eq:spinmore} using this
identity and $(c+2z)^2=c^2-4k+4h$.
Thus the three remaining equations are
\begin{equation}\label{jp:three}
\begin{aligned}
 \mathcal E&=\mathcal R_1 C=0,\\
 \mathcal F&=HI(\mathcal N_0 M-M\chi)-\mathcal R_1(V+Z)=0,\\
 \mathcal G&=\dot\chi-V\chi-\mathcal N_1(V+Z)-U_H/I=0 .
\end{aligned}
\end{equation}
In particular the divisions in \eqref{jp:chi} use units, after
factoring $\tau^a$ out of $H$ in the logarithmic derivative.

\subsection{A first integral and all ramification orders}
Expand first in two formal variables $u=\tau^a$ and $\tau$.
Write $F_{ij}$ for the coefficient of $u^i\tau^j$ in any entry $F$.
The radial equations determine these coefficients uniquely. At positive
weight $b_*=ia+j$, set $H_{0j}=0$ and $H_{10}=E$.
The equation for $\dot H$ is homogeneous in $H$, so $u\mid H$.
This excludes the putative resonance $i=0,j=a$ even when $a$ is
integral. For $i\ge1$ and $(i,j)\ne(1,0)$ the divisor for $H_{ij}$ is
$(i-1)a+j>0$. Next compute
$V_{ij},w_{ij}$ with divisor $b_*+1$. The first two equations of
\eqref{jp:rad} then have pivots $L,b_*L$ after addition or subtraction.
There is no explicit term of degree one in $\tau$ in these radial data.
Upon setting $u=\tau^a$ we recover the given Puiseux series by the
same recursion in order of increasing weight. Coefficients with
the same weight are added before comparison.

Set
\[
 \gamma=\rho(1-\rho),\qquad J=M+\gamma,\qquad A_*=EJ .
\]
At $j=0$ one sets $b,\tau^2$ equal to zero in \eqref{jp:rad}, and
$C_0=S_0/\tau=1$. On writing
$q=z/c$, $W=r/z$, $u_0=1/c$, the unscaled equations at this order give
\[
 u_0'=-W,\quad q(M-W-W^2)=-J,\quad W'=c(W^2+W+\gamma).
\]
Indeed $c'=Wc^2$, $q'=-c(q+1)q(1+2W)$,
$W'=-c(q+1)(M-W-W^2)$, so the middle expression is constant
and its initial value follows from $q\to-1$, $W\to-\rho$.
It follows that $(u_0u_0')'=u_0'-\gamma$, whence
\begin{equation}\label{jp:flat}
 W=-1+\gamma C,\qquad \dot C=C(1+CW),\qquad
 JCW\,w=-M(1+CW).
\end{equation}
For the last identity, $w=1/V-1$, $V=qCW$ and the first integral give
\[
 JCWw=J/q-JCW=-M+W(1+W)-JCW=-M(1+CW),
\]
since $1+W=\gamma C$. This derivation also holds at $J=0$.
The recursion in \eqref{jp:rad} gives $C_{10}=LA_*/(a(a+1))$.
Thus $C$ in this layer is a series in $A_*u$ alone. In particular
\begin{equation}\label{jp:initial}
 \mathcal E_{10}=\frac{L}{a(a+1)}(R A_*-aEMP),\quad
 \mathcal F_{10}=(a+1)\mathcal E_{10},\quad
 \mathcal G_{10}=\frac{a-4}{L}\mathcal E_{10}.
\end{equation}

Suppose $R A_*=aEMP$. Then $J\ne0$, since otherwise $A_*=0$
and $M=-\gamma\ne0$, whereas $aEP\ne0$.
All three rows in \eqref{jp:three} vanish throughout this layer.
For the first, use $RC=\dot C\,(R A_*)/(aA_*)$ and \eqref{jp:flat}.
For the other two use rotation at fixed $c$, denoted by $R_c$.
In the present layer $B=r R_c$, $N=R_c-(P/r)\partial_\tau$, and
\[
 R_cW=-\frac{MP(W^2+W+\gamma)}{WJ},\qquad
 \chi=-\Big(1+\frac1W\Big)P-\frac{R_cq}{1+q}
      =\frac{MP+RM+P(1+W)^2}{M-W-W^2}.
\]
With $\partial=(W^2+W+\gamma)\partial_W$ the remaining identities are
\[
\begin{aligned}
 RM-M\chi&=\frac{W}{q+1}\{(1+W)R_c q+q R_c W\},\\
 \partial\chi-Wq\chi
 &=R_c((1+W)q)
 -\frac{P}{Wq}\{\partial((1+W)q)+W(1+W)q\}
 +\frac{W(1+2q)}{1+q}R_cq .
\end{aligned}
\]
Both follow by substituting $q=-J/(M-W-W^2)$.

\subsection{Terms of orders two and three}

Put $D=K+k/L^2$, with $k,K$ evaluated at the initial point.
In particular $D\ne0$ since $k$ varies. In the table
$\mathcal E_{12}$ uses $RA_*=aEMP$, and $\mathcal G_{03}$ uses $RE=0$.
\begin{equation}\label{jp:table}
\begin{aligned}
 \mathcal E_{21}&=\frac{LEM\,T A_*}{a(a+1)^2},&
 \mathcal F_{11}&=-E\,TM,\\
 \mathcal G_{11}&=-\frac{LE\,TM+2(a+1)J\,TE}{a},&
 \mathcal G_{02}&=-D\,RE/E,\\
 \mathcal E_{12}&=\frac{D(EMP L^2-RE)}{2L(a+3)},&
 \mathcal E_{03}&=-\frac{(a-2)(a+6)m}{12L},\\
 \mathcal F_{03}&=-\frac{(a+1)(a+6)m}{12L},&
 \mathcal E_{02}&=\mathcal F_{02}=0,\\
 12L^2\mathcal G_{03}
 &=(6a^3+37a^2+46a+60)m\phantom{.}\\
 &\qquad -6a(a+1)(a+5)Pl .
\end{aligned}
\end{equation}
To compute the coefficients, expand
$b=k\tau^2+l\tau^3+\cdots$, $C_0=1-K\tau^2/2+l\tau^3/6+\cdots$,
$S_0/\tau=1-K\tau^2/6+l\tau^3/12+\cdots$. In degree zero in $u$,
\[
 V_{02}=-K/3,\quad V_{03}=l/4,\quad
 C_{02}=LK/6+3k/(2L),\quad C_{03}=-(a-2)(a+6)l/(12L).
\]
At degree one in $u$ use $V_{10}=-w_{10}=-EM/(a+1)$.
For example, $H_{1j}/E=(-C_{0j}-2Z_{0j}-4V_{0j})/j$ for $j=2,3$.
These are the only extra $H$ coefficients needed in $U_H$ at $i=0$.
For $\mathcal E_{12}$ put
\[
\begin{gathered}
 (a+3)w_{12}=M(H_{12}-KE/3),\quad
 (a+3)V_{12}=-2V_{02}V_{10}-MH_{12},\\
 L(a+2) C_{12}=
 [Z(\dot C-C)-(C^2-4b)V-Z^2-CZ+H]_{12}\big|_{C_{12}=Z_{12}=0}.
\end{gathered}
\]
Then $\mathcal E_{12}=RC_{12}+P(C_{02}w_{10}-Lw_{12})$.
The terms of explicit degree one come only from $\tau T$.
Thus $\mathcal E_{01}=\mathcal E_{11}=\mathcal F_{01}=\mathcal G_{01}=0$.
In particular $\mathcal E_{21}=w_{10}TC_{10}$.
Equations \eqref{jp:chi}--\eqref{jp:three} give the remaining entries
by multiplication of series with unit denominators.
For any of the three residuals $\mathcal H$ the equation at weight
$\nu$ is
\[
 \sum_{0\le i\le\nu/a,\ \nu-ia\in\mathbb Z_{\ge0}}
       \mathcal H_{i,\nu-ia}=0 .
\]
The sum is finite. In particular the pairs at weight three are
$(0,3),(1,0)$ for $a=3$ and $(0,3),(1,1)$ for $a=2$.
For $a=1$ one must add the four entries with $i+j=3$.
The pure $u$ term in the latter case vanishes once the weight-one
equation has been imposed.

If $a>3$ the term $\mathcal E_{03}$ already gives a contradiction.
If $a=3$, $\mathcal G_{02}=0$ gives $RE=0$. In weight three take
$\mathcal G-(a-4)\mathcal E/L$ to cancel \eqref{jp:initial}.
The result is $16Pl=19m$, impossible by \eqref{jp:rotation}
since $R(m/l)=-1-(m/l)^2$ and $m/l$ varies.

For $0<a<3$ the coefficient at weight $a$ gives $RA_*=aEMP$.
All terms with $j=0$ now vanish. If $a<1$ compare weight $a+1$
in the last two rows of \eqref{jp:three}. This gives $TM=TE=0$
as $J\ne0$. Every term with $j=1$ now vanishes since the coefficients
of the layer $j=0$ depend only on $M,E$ and numerical constants
in the radial system. The weight two term of $\mathcal G$ and the
weight $2+a$ term of $\mathcal E$ give $RE=0$ and $M=0$.
Then $\lambda=0$ and $RC=0$. Up to weight three, the only initial
coefficient of the radial system with nonzero rotation derivative
is $l$ in $b$, and $\mathcal E_{03}$ is nonzero. This also covers
coincidence of weight three with $ia+2$.
For $1<a<3$ with $a\ne2$, only $\mathcal E_{03}$ contributes
at weight three and it is nonzero. At $a=2$ the pair $(1,1)$
must also be included. We have reduced all orders to $1$ and $2$.

\subsection{Two rotation identities}\label{stationlast}
For $a=2$ the equations give
\[
 RE=0,\qquad RM=2PM,\qquad TM=-m/(2E),\qquad
 (16M+3)TE=15m-7Pl.
\]
Indeed use $\mathcal G_{02}$ and then add the $(0,3),(1,1)$ entries
of the last two rows. Put $g=TE$. Apply $R$ to the two transverse
equations. By \eqref{jp:rotation},
\[
 4EM\,TP=l+Pm,\qquad 4PMg=Pm-l .
\]
Thus $3g=11m+(4/P-7P)l$. Applying $R+P$ yields
$(1+P^2)(l+Pm)=0$. In either case $l+Pm=0$, since $P^2=-1$
would give $TP=0$. Hence $M\ne0$ by the equation for $TM$, and
$TP=0$. Substitution gives $14M(1+P^2)=3$. Applying $T$ now gives
$14(1+P^2)TM=0$, contradicting $TM\ne0$.

For $a=1$ put $U=-RE/E$, $J=M+2/9$, $D_*=9K+k$.
Use weights one and two of \eqref{jp:three} and then weight three
of $\mathcal E$ alone. We obtain
\begin{equation}\label{jp:last}
 RM=PM+JU,\quad TM=0,\quad TE=\frac{D_*U}{36J},\qquad
 2PEM+EJU=-\frac{28m}{3D_*}.
\end{equation}
Indeed the last comparison is the sum
$\mathcal E_{03}+\mathcal E_{12}+\mathcal E_{21}$.
Here $M\ne0$, since otherwise $U=0$ by the first row and $m=0$.

We first show $TP=0$. Otherwise $R(TP)=-3P\,TP$.
The nonconstant algebraic function $P$ on the complete spin curve
has a pole. This pole lies over a finite nonzero spin parameter since
the Euler derivative $R$ preserves orders at the two ends. Write
$y=1/P$ there, so $Ry=1+y^2$. Thus $TP$ has order $-3$ in $y$.
The field $yT=yY-X$ acts with bounded coefficients on the initial
angular field, and $(yT)y=-y^3TP$ is a unit. It lowers every nonzero order
by one. This follows by differentiating Puiseux coefficients at fixed
$y$ over the algebraically closed angular field. As $TM=TJ=0$,
both $M,J$ are units. Moreover $yRM$ has zero residue, so
$[yU]=-[M/J]$. It follows that the order of $E$ in $y$ is
$[M/J]\notin\{0,1\}$. But $yTE$ is a unit by \eqref{jp:last},
forcing order one. This proves the assertion also if $U=0$.

Now $TU=0$ by differentiating $RM$. Rotation of $TE$ gives
$RU=-2PU/(9J)$. Write $x_1=EM$, $y_1=EJ$ and $c_*=-28/(3D_*)$.
Then $Ry_1=P x_1$, $Rx_1=P x_1+(y_1-x_1)U$. The last equation
of \eqref{jp:last} and its first rotation are
\[
 2P x_1+y_1U=c_*m,\qquad -2x_1+P y_1U=-c_*l .
\]
Consequently $2(1+P^2)x_1=c_*(l+Pm)$.
The factor $1+P^2$ cannot vanish, since $l^2+m^2\ne0$.
Rotating once more gives $Rx_1=P x_1$, hence $U=0$.
We get $m=Pl$ and $2x_1=c_*l$. Therefore
$Tk=Tx_1=Tl=Tm=0$. Since $T=Y-PX$ and $m=Pl$, the Hessian of $k$
annihilates the line perpendicular to its gradient. By symmetry
its image is contained in the gradient line. The rotation argument
in Appendix~\ref{app:rotation} gives a contradiction.

This proves \eqref{pole:twoends} on the smooth complete curve over
the algebraic closure of the initial spin field. The right hand
side is zero. But $c$ is transcendental over this field and so
cannot be regular everywhere. This proves Proposition~\ref{coreC}.

\paperpart{pt:six}{Conormal geometry and the complete curve}{Conormal geometry}
\section{The common conormal and the free normal plane}\label{twofree}
For $d=3$ and $t_O=2$ or $1$, the conormal equation describes
the variation of the horizontal frame surface with the angular point.
When $t_O=2$ we approach the radial normal along a general line and
compute a residue along a characteristic. When $t_O=1$ the derivative
of the normal relation along the characteristic determines the
angular motion modulo the horizontal quartic.

\subsection{The conormal equation}

In this section $p$ is the right normal and $P=Op$. Use the orthonormal angular fields $X,Y$ of Section~\ref{normal}, their dual forms $\theta^1,\theta^2$, and the connection form $\omega$ with values $s_*,t_*$ on $X,Y$. Write $n,u,v$ for the rows of $O$. The map from two angular and two transverse horizontal coordinates
to the angular point and $O$ is an immersion by \eqref{web}.
Indeed radial translation does not change $O$. We can use a
transversal since the radial direction lies in the kernel. These
are statements about the differential over the field of Taylor
series, also when the frame is complex. The conormal line has form
\[
 \Theta=p\cdot r+\zeta_1\theta^1+\zeta_2\theta^2,\qquad
 r=(O^{-1}\dd O)_{\rm axis}.
\]
In particular $\zeta_i$ is minus the pairing of $P$ with the corresponding angular motion in left axes. The equation of Section~\ref{normal} is
\begin{equation}\label{exactham}
 \mathscr H=P_1\zeta_1+P_2\zeta_2+d_*H(n,v,p)
               -P_0(P_1s_*+P_2t_*)=0 .
\end{equation}
The conormal bundle is Lagrangian, since it has dimension five and the tautological form $\Theta$ vanishes on it. Define $X_{\mathscr H}$ by $\iota_{X_{\mathscr H}}\dd\Theta=-\dd\mathscr H$. As $\mathscr H$ vanishes on the bundle, $X_{\mathscr H}$ is tangent to it. For a formal immersion write the lifted immersion as $\iota$. The
preceding linear algebra gives $X_{\mathscr H}\circ\iota=\dd\iota(D)$
for a field $D$ on the source. Differentiating this equation transports
variations, or one may exponentiate both derivations with an independent
formal time. Thus the assertion holds before every algebraic
specialization used below.

\subsection{The finite data at a radial normal}\label{eqpole}
Suppose $t_O=2$. In an oriented orthonormal frame let $\eta$ be the
covariant angular momentum, obtained by subtracting $P_0\omega$
from the angular part of $\Theta$. Write $g=\dd\log|\beta|$ and
$N,U,V$ for the initial rows. Under a rotation by $\varphi$ the
right form paired with $p$ acquires $-P_0\dd\varphi$, and $\omega$
acquires $\dd\varphi$. Thus \eqref{exactham} becomes
\begin{equation}\label{rayrow}
 (U\cdot p)\eta_1+(V\cdot p)\eta_2+
 H(N,g_2U-g_1V,p)=0 .
\end{equation}

\begin{lem}\label{raylemma}
On the complete model of a general line
$p=N+\tau(U+\varrho V)$, after a finite extension, we can specialize
at $\tau=0$ retaining the general frame and slope. In some oriented
chart $\epsilon\eta=(1,h)$ with $h$ bounded and
$\operatorname{ord}_\tau\epsilon\ge1$.
\end{lem}
\begin{proof}
The two coordinates of $p$ on $N\cdot p=1$ are independent over
$\F(O)$. Complete $\tau,\varrho$ to a transcendence basis of the
field of all the finite data used below, then take the algebraic closure
of the field of coefficients including all basis elements except
$\tau$. On the resulting finite cover every point over zero retains
$\F(O)(\varrho)$. At $W=g_2U-g_1V$,
\[
 H(N,W,N)=(N_0N_1N_2)^2\sum_i W_i/N_i\ne0
\]
since the projection of $(1/N_i)_i$ on $N^\perp$ is generically
nonzero and the spin is free. Now \eqref{rayrow} gives the assertion
by taking a component of least order.
Indeed $U\cdot p=\tau$, $V\cdot p=\tau\varrho$, and the last
summand of \eqref{rayrow} is a unit. This gives the lower bound
on $\operatorname{ord}_\tau\epsilon$. Equality will follow from
alignment in Section~\ref{sec:finite-term}.
\end{proof}

\section{The direction at a radial normal}\label{wedge}
We determine the first two terms of the angular momentum.
All differentiations precede specialization. Use coordinates
$\chi^0=\epsilon\chi$ in a normal angular frame, keeping the
scale constant during differentiation. Let $\zeta$ be coordinate
momentum in $\chi$, so $\zeta=\epsilon\eta$ at the center. With
moving rows $n,u,v$, set $E=\zeta_1u+\zeta_2v$ and
$W=g_2u-g_1v$. Then
\begin{equation}\label{ham}
 \mathfrak F=E\cdot p+\epsilon H(n,W,p)+O(\epsilon^2)=0 .
\end{equation}

\subsection{A two-form on horizontal planes}
Scale the original $D_i,a_i$ by division by $\sigma$ so $p_i=1/(a_i n_jn_k)$. Differentiating $m_i$ in \eqref{web} gives $D_i m_i=-m_jm_k$ before scaling. Consequently
\[
 r(D_i)=\mathbf e_k/p_k-\mathbf e_j/p_j,\qquad D_i\log\sigma=D_i\log p_i-p_i/(p_jp_k).
\]

Multiply the original $g_i,l_i$ by $\epsilon b(\chi)$ and denote the results by $\widehat g_i,l_i$. In the orthonormal frame the corresponding angular field
has components $n_i(u_i,v_i)$ by the definition of the normalized
axes. In the normal coordinates these acquire corrections of
order two. In the next display $E$ uses the scaled covariant
momentum and $g$ is evaluated at the moving angular point.
These expressions can thus also be used at order two.
\[
 \begin{gathered}
 l_i=\epsilon n_i(g_1u_i+g_2v_i),\quad y_i=p_i n_j n_k \widehat g_i,\quad
 z_m=n_m E_m+\sum_i p_i B^0_{mi},\\
 B^0_{ii}=n_j n_k(q_i l_j+(1/2-q_j)l_i),\qquad
 B^0_{ki}=n_j n_k(1/2-q_j) l_k,\\
 B^0_{ji}=-n_j n_k(1/2-q_k)l_j .
 \end{gathered}
\]
Row $m$ indexes the angular derivative and column $i$ the right axis. The corresponding component of the scaled lift is $B^0_{mi}$ plus $0,-n_j n_k \widehat g_i,n_j n_k \widehat g_i$ respectively for $m=i,k,j$. For this axis $\gamma$ in row $m$, substitute it in
\[
 \left(\frac{n_j\gamma_k-n_k\gamma_j}{n_i}-l_m/2\right)\xi_i
       +\frac{n_i\gamma_k}{n_j}\xi_j-\frac{n_i\gamma_j}{n_k}\xi_k .
\]
This is the scaled $\Pi_{mi}$ from Section~\ref{angtable}, by
$\sum q_i=1$, $\sum l_i=\sum \xi_i=0$. The connection of the
angular frame is accounted for in the covariant momentum. Pairing with the conormal gives $y_k-y_j=-z_i$. Write $U_i$ for the correction $U_i^{\rm corr}$ in Section~\ref{zero} evaluated with the new $l,a$. From the diagonal derivative of $\widehat g_i$ we get
\[
 D_i y_i-y_iD_i\log\sigma=
  -\frac{n_i p_k-p_i n_k}{n_k p_j p_k}\,z_k-\epsilon b_0 q_i+q_i p_i n_jn_k U_i .
\]

Indeed $q_i(a_i-a_k)a_j/a_i=(n_i p_k-p_i n_k)/(n_k p_jp_k)$. Eliminate $y_2$ using $y_0-y_2=-z_1$ and $y_1-y_2=z_0$. With $\vartheta_i=p_i r_i$, the form vanishing on the two horizontal vectors is
\begin{equation}\label{twol}
 \begin{aligned}
 \mathcal L={}&(\dd z_1-z_1\dd p_0/p_0)\wedge\vartheta_0
 -(\dd z_0-z_0\dd p_1/p_1)\wedge\vartheta_1+C\vartheta_0\wedge\vartheta_1 ,\\
 C={}&\frac{z_1p_0^2-z_0p_1^2-\sum_{\rm cyc}p_i(n_i p_k-p_i n_k)z_k/n_k}{p_0p_1p_2}
             -\epsilon b_0+\sum q_i p_i n_jn_k U_i .
 \end{aligned}
\end{equation}
Here $\vartheta_0(D_1)=1,\vartheta_1(D_0)=-1$. The $\dd z_i$ are full differentials. The fixed-$\zeta$ variation of $n_i E_i$ cancels in the alternating expression since $D_0(n_1 E_1)=D_1(n_0 E_0)$.

\subsection{Transport of a plane}
We use the characteristic of the exact $\mathfrak F$. The symplectic
form on variations $(A,B,r,q,\delta\zeta)$ with
$(A,B)=\delta\chi$, $q=\delta p$ is
\[
 \omega=\delta\zeta_1\wedge A+\delta\zeta_2\wedge B+
               \sum_i q_i\wedge r_i-\sum_{\rm cyc}p_i r_j\wedge r_k .
\]

Use $\Theta=\dd\mathfrak F=0$ on variations and divide out the characteristic and radial vectors. These span the symplectic orthogonal of
$\ker\Theta\cap\ker\dd\mathfrak F$ since the Hamiltonian is
homogeneous of degree two. At the initial radial limit, the radial
and characteristic directions have independent $\delta\zeta_1$
and $U$-axis components. The quotient is six-dimensional. The image of the tangent space is a Lagrangian three-plane with Pl\"ucker vector $w_*$ annihilated by the six rows $\omega\wedge e^j$. Transport the plane by the characteristic. Since $\dd\chi_1\wedge\dd\chi_2\wedge\mathcal L$ annihilates the lifted image, all Taylor rows of
\[
       R=\left(\prod p_i\right)\,
       (\dd\chi_1\wedge \dd\chi_2\wedge\mathcal L)(X_{\mathfrak F},\cdot,\cdot,\cdot)
\]
annihilate $w_*$. Changing representatives by a characteristic vector gives zero by alternation. Radial changes cancel in $\dd z_i-z_i\dd p_j/p_j$.
Take Fermi coordinates with metric
$\dd s_0^2+B_{\rm met}^2\dd t_0^2$, $B_{\rm met}=1$,
$\partial_{s_0}B_{\rm met}=0$ at $s_0=0$. For $\chi=(s,t_*)$
the entire calculation needs only terms modulo $\epsilon^3$.
With $P'=Op$, $b_0^2=\beta(0)$, $M=\nablah g$ at the center, put
\[
 G=g+\epsilon M\chi,\qquad
 Z=\zeta_2+\epsilon^2 K(s^2\zeta_2/2+sP'_0),\qquad
 \mathfrak F=\zeta_1P'_1+ZP'_2+\epsilon H(n,G_2u-G_1v,p).
\]
Indeed $\partial_{s_0}^2 B_{\rm met}=-K B_{\rm met}$.
In \eqref{twol} take $E=\zeta_1u+Zv$,
$l_i=\epsilon n_i(G_1u_i+G_2v_i)$ and use
$-\epsilon b_0(1+\epsilon g\cdot\chi/2)$ for the scalar term.
Differentials modulo $\dd\chi$ suffice.

At the center write
\[
 p=N+\pi U+yV,\qquad \zeta=(1,h),\qquad
 \pi+hy+\epsilon H(N,g_2 U-g_1 V,p)=0 .
\]
Solve for $\pi$ recursively, with $y$ independent of $\epsilon$. The pivot at $\epsilon=0$ is one. Both $\epsilon$ and $y$ will have positive order on the chosen line. Their relative orders will be determined below.

The exact initial variations with coordinates $(A,B_*,L_*,Q,T,d)$ are
\[
\begin{aligned}
 \delta\chi&=(A-h B_*,B_*),\quad\delta\zeta=(0,d),\\
 r_{\rm var}&=-(A+y L_*)N+L_* V,\\
 q&=Q N+(T+y Q+\pi A)V+q_U U ,
\end{aligned}
\]
where $q_U$ is solved from $\dd\mathfrak F=0$. The two-form is exactly $d\wedge B_*-Q\wedge A+T\wedge L_*$. This fixes the symplectic kernel throughout.

Write $[R]_{<j}$ for the first $j$ Taylor coefficients in time and
$\partial$ for time differentiation. Use the rows on the twenty minors
\begin{equation}\label{eq:circtest}
 \mathsf B(\epsilon,h,y)=
 \begin{pmatrix}
  (\omega\wedge e^j)_{1\le j\le6}\\
  [R]_{<5}\\
  [\mathscr P R/\epsilon]_{<10}
 \end{pmatrix},\qquad
 \mathscr P=\partial\prod_{j=1}^2
    (\partial^2+j^2(1+h^2)).
\end{equation}
In the last block the coefficient of $\epsilon^{-1}$ vanishes on
the kernel of the first six rows by Lemma~\ref{lem:free-limit} below.
Its omission therefore changes the rows only modulo those six rows.
The entries follow from the characteristic equations and their
linearization in the six initial directions
\[
 \dot\chi=\mathfrak F_\zeta,\quad r(X_{\mathfrak F})=\mathfrak F_p,\quad
 \dot p=p\times\mathfrak F_p-\sum_{w=n,u,v}\mathfrak F_w\times w,
 \quad \dot\zeta=-\mathfrak F_\chi,\quad
 \dot w=w\times r(X_{\mathfrak F}) .
\]
In each column the initial value of $q_U$ is obtained by setting
it to zero first, then dividing the negative Hamiltonian
differential by $\mathfrak F_p\cdot U$, a unit.

Put $\Pi=p_0p_1p_2$. In \eqref{twol} replace each paired differential
$(\dd z_i-z_i\dd p_j/p_j)\wedge\vartheta_j$ by
$(p_j\dd z_i-z_i\dd p_j)\wedge r_j$. Each $z_k$ contains $n_k$.
For the remaining correction the substitution $a_i=1/(p_i n_jn_k)$
gives
\[
\begin{aligned}
 q_i p_i n_jn_k U_i={}&l_i q_iq_k+
  2l_j q_k n_i p_i n_j/p_j\\
 &+(l_i+l_j)(q_i-3q_j)n_i p_i n_k/p_k .
\end{aligned}
\]
Thus $\Pi\mathcal L$ is polynomial. The order-five operator in
\eqref{eq:circtest} will be used through its action on harmonics.

\begin{lem}\label{lem:free-limit}
Division in \eqref{eq:circtest} is regular on the fixed symplectic
kernel. The limiting matrix $B(h)=\mathsf B(0,h,0)$ depends only
on $N,U,V,g$ and $h$. For the limiting direction $h$ of
Lemma~\ref{raylemma}, its kernel contains a nonzero decomposable
three-vector.
\end{lem}
\begin{proof}
We measure trigonometric degree by the largest absolute frequency. First suppose $1+h^2\ne0$. Rotate and rescale the zeroth order motion so that $\zeta=(1,0)$ initially. One may choose the representatives of variations with $\delta\zeta$ perpendicular to $\zeta$ by adding the radial direction. In this paragraph write $s$ for unit angular time.

At $\epsilon=0,\zeta=(1,0)$ write the initial rows as $N,U,V$. The solution is
\[
 n=N\cos s+V\sin s,\quad v=V\cos s-N\sin s,\quad u=U,\quad
 p=aN+bV
\]
with time $s$. Fix the radial freedom by $\delta\zeta=(0,d)$. The variations are
\[
 r=R_*+dn,\quad q=\text{constant},\quad A=-p\cdot r,\quad
 B=B_*+n\cdot(q+R_*\times p),
\]
\[
 R_*=\ell N+tV+kU,\qquad q=r_*N+s_*V+(b\ell-at)U .
\]
Indeed $\dot r=dv$ and $\dot B=v\cdot(q+R_*\times p)$. Use $k=1$ for the characteristic column and $(\ell,t,r_*,s_*,B_*,d)$ for the others. Then $\omega=d\wedge B_*+r_*\wedge\ell+s_*\wedge t$ as a form on columns.

\paragraph{The cubic harmonic.}
At scale zero the four-form $\Omega=(\prod p_i)\dd\chi_1\wedge\dd\chi_2\wedge\mathcal L$ has trigonometric degree at most three under this pullback. Indeed $\delta E=U\times R_*$ is constant, and the harmonics in $r,A$ are all proportional to $d$. Thus a cubic term must use $d$ as well as the first harmonic of $B$.

To compute the cubic term, take $n=N+iV$, $v=-in$ for one of the two frequencies, suppress a common scalar and retain terms linear in $d$ in
\[
 r=R_*+dn,\quad q=\delta p,\quad A=-p\cdot r,\quad B=n\cdot(q+r\times p).
\]
Work modulo $A,B$, so $p\cdot r=0$ and $\delta(n\cdot p)=0$.
Since $n\times p=i(n\cdot p)U$, we can multiply $z_i=n_i U_i$ by
$i(n\cdot p)$ and use $Z_i=n_i(n_jp_k-n_kp_j)$.
Differentiating gives $\delta n=n\times r$,
$\delta E=U\times R_*$, and $\delta(p\cdot E)=0$.
Use $C^\#$ for $C\prod p_i$ in \eqref{twol} with these $Z_i$ at order zero.

The part of the rescaled $\mathcal L$ containing $q$ is
$n_0n_1p_2\sum q_i\wedge r_i$. For the other terms substitute
$r_2=-(p_0r_0+p_1r_1)/p_2$ and write $\dot Z=\dd_n Z(n\times r)$.
The resulting coefficient is
\[
 p_0\partial_{r_1}\dot Z_1+p_1\partial_{r_0}\dot Z_0
       -C^\#/p_2-n_0n_1(p\cdot p)=p_0p_1(n\cdot n)=0 .
\]
Thus modulo $A,B$ the two-form is $n_0n_1p_2$ times the symplectic sum
$\sum q_i\wedge r_i-\sum p_i r_j\wedge r_k$.
After wedging with $A,B$ we can add $d\wedge B$ to this sum.
It then agrees with the part of $\omega$ independent of $d$.
Taking the term linear in $d$ therefore gives a multiple of $\omega\wedge d$
after contraction with the characteristic. The symplectic rows annihilate this term.
The other frequency uses $-i$ in place of $i$. This proves that
$\mathscr P$ annihilates the scale-zero rows.
The contribution of $b_0$ alone in the next coefficient has degree
at most two. In the four factors $A,B,r_0,r_1$ every nonconstant
term except the one in $B$ contains the same differential $d$.
The null directions follow by polynomial identity in $h$.
Dividing the plane vector by a minor of least order preserves the
equations for decomposability, proving the assertion.
\end{proof}

\subsection{A periodic row and two aligned planes}\label{oneframe}
Call a direction \emph{aligned} if one component of $U+hV$ vanishes.
At a proposed alignment we construct three kernel vectors for
arbitrary trial momenta. We use these vectors to determine the
limiting direction and its first transverse correction.

Restrict the last fifteen rows of \eqref{eq:circtest} to the
fourteen-dimensional space of primitive three-vectors, the kernel of
the initial six symplectic rows. Keep the notation $\mathsf B,B(h)$ for
the restricted maps. Write $\mathcal R$ for the polynomial row $R$ in
\eqref{eq:circtest} and $A_*,\delta$ for the first and last
coordinates of the initial data, formerly $A,d$. We use $(f,g)$ for the components
of $\dd\log|\beta|$ in the current angular frame.

\paragraph{Removing the first perturbation.}
For $\varpi^2=\zeta_1^2+\zeta_2^2\ne0$ take $U=E/\varpi$,
$v=n\times U$, and refer $f,g$ to this frame. Put
\[
 D_p(n)=\tfrac12\Big(\sum_{\cyc} p_i n_jn_k\Big)^2
              -\sum_{\cyc}p_i^2 n_j^2n_k^2,\qquad
 T(n)=\partial_U D_p(n).
\]
Thus $H(n,W,p)=\tfrac12\partial_W D_p(n)$.
With $T(x,y,z)$ the symmetric polarization, set
\[
 \mathcal G=-\frac{fD_p(n)+g\{T(n,n,v)+2T(v)/3\}}{2\varpi}.
\]
For $\mathfrak F_0=p\cdot E$ we have
$X_{\mathfrak F_0}\mathcal G=H(n,gU-fv,p)$, by $n'=\varpi v$,
$v'=-\varpi n$. In particular the derivatives of the last two
terms inside braces cancel in $T(n,v,v)$. Freeze the angular
coefficients at the center. The time-$\epsilon$ map of
$X_{\mathcal G}$ pulls $\mathfrak F$ back to $\mathfrak F_0+O(\epsilon^2)$ and
preserves $\Theta$ by homogeneity of degree one.
The change in the free initial data contributes only modes through
two by Lemma~\ref{lem:free-limit}, since $\zeta$ is unchanged and
that lemma holds for every nearby transverse momentum.

In unit angular time the free orbit is $n=N\cos s+V\sin s$,
$v=V\cos s-N\sin s$, $V=N\times U$. On the primitive space the
pulled-back first coefficient has frequencies at most seven.
Thus in the limiting test the ten high rows can be replaced by
the five pairs of frequencies three through seven. Appendix~\ref{app:ranktests}
derives the degree bound and the coefficient rule.
For the direction argument we shall specialize to the cyclic frame
\begin{equation}\label{eq:oneframe}
 N=(1,1,1)/\sqrt3,\quad U_0=(2,-1,-1)/\sqrt6,\quad
 V_0=(0,1,-1)/\sqrt2 .
\end{equation}
There $x=\prod U_i/\prod N_i$ and $y_c=\prod V_i/\prod N_i$
are $\cos(3\psi)/\sqrt2$ and $\sin(3\psi)/\sqrt2$ for
$U=U_0\cos\psi+V_0\sin\psi$. In particular $x=0$ is alignment.

\paragraph{Coordinates at an alignment.}
We may place the vanishing component first. In fact $\sum z_i=0$
by the displayed coefficients of $B^0$ and $\sum\vartheta_i=0$
modulo angular differentials. Cycling the pair $(0,1)$ in
\eqref{twol} changes $\mathcal L$ by
\[
 z_1\big\{\sum_i\dd p_i\wedge r_i-
             (p\cdot p)\vartheta_0\wedge\vartheta_1/\Pi\big\}
 =z_1\,\dd\Theta\quad\bmod\dd\chi ,
\]
which contributes zero on primitive columns after wedging.
A general aligned direction is nonisotropic. Rotate and rescale so
its angular coordinates are $(1,0)$. With bars for initial angles write
\[
\begin{gathered}
 D=\cos\theta,\quad L=\sin\theta,\quad B=\cos\phi,\quad C=\sin\phi,\\
 U=(0,B,C),\quad R=(0,-C,B),\quad p=d\mathbf e_0+cU+aR,\\
 n=D\mathbf e_0+LR,\qquad V=-L\mathbf e_0+DR.
\end{gathered}
\]
Use the unscaled angular momenta $z,e$, the spin $\sigma$ of this
frame, its connection $\tau$ and the parallel derivatives $\partial_i$
of Section~\ref{sec:residue}. We use the local Hamiltonian
equations \eqref{eq:charcircle}, obtained by contraction with
$\dd\Theta$ before passing to a general circle. In this paragraph
write $J_\sigma$ for the spin derivative, $Y=-Ld+Da$ and
$H=H(n,gU-fV,p)$. Put
\[
 u=B^2C^2,\quad v=BC(B^2-C^2)/2,\quad
 A=L^2(Duf+vg),\qquad F=LA,\qquad I=Le-dF .
\]
A prime on a scalar function of the angles denotes $\partial_\theta$.
The constant and linear coefficients in $c$ are
\[
 H_0=d^2F-adF',\qquad H_1=d(DA_\phi+J_\sigma A)+aD^2Lg/2 .
\]
At $\varpi=1,c=0$ the primitive has $\mathcal G_a=-dF$.
For the $f$ term use $D_p(n)|_{c=0}=-d^2uL^4/2+2aduDL^3$.
For the $g$ term integrate $H_{0a}$, using oddness under a half-turn.
Thus undoing the change of coordinates on trial ratios $h=O(\epsilon)$,
$y=O(\epsilon)$ gives $-\bar L h+\epsilon\bar D\bar F+O(\epsilon^2)$ for
the zeroth component of the unit direction. For the trial calculation put
$\alpha=\bar D\bar A$. Section~\ref{sec:finite-term} derives the
expansion \eqref{eq:alpha} for the branch from \eqref{eq:shift}.

\paragraph{The two-column identity.}
Let $ijk$ denote the exterior product of the initial columns in the
order $(A_*,B_*,L_*,Q,T,\delta)$ of Section~\ref{wedge}. Define
\[
\begin{gathered}
 r_*=\bar D/\bar L,\qquad P=245,\quad J(r)=124+r\,125-r^{-1}234-235,
 \qquad J=J(r_*),\\
 J'=125+r_*^{-2}234,\quad
 W=r_*(125+145-256)+r_*^{-1}234-246+345 .
\end{gathered}
\]
Write $\mathsf B(\epsilon,h,\epsilon\mu)=B_0+hD_1+\epsilon D_2+O((h,\epsilon)^2)$
with $\mu$ fixed, and $\rho=\mu-\bar L^{-1}\partial_\phi\alpha$.
We claim that $P,J,W$ are independent kernel vectors for $B_0$ and
\begin{equation}\label{eq:shift}
 (D_2+\alpha D_1)[P\ J]=(B_0J')(\alpha\quad\rho).
\end{equation}

\begin{proof}[Proof of the claim]
Use trial values $h=\epsilon\alpha$, $y=\epsilon\mu$, so $I=O(\epsilon)$
initially. The moving inverse momentum $\delta_z=1/z$ equals
$\epsilon+O(\epsilon^2)$ even on the first variations considered below.
Here $\epsilon$ is frozen. With $X=\delta_z X_{\mathscr H}$ we have
\[
 c=\epsilon adL A'+O(\epsilon^2),\qquad XI=\epsilon ad\,\Psi+O(\epsilon^2)
\]
for $\Psi$ independent of $a,d$. Indeed $H_{0a}=-dF'$ cancels
the constant term of $XI$ for every bounded $e$. This propagates
$I=O(\epsilon)$ on values and on variations with $\dd I=O(\epsilon)$
initially. Use $e=dA$ in the next terms, so
$c_1=-dAY-H_0=adL A'$. By \eqref{eq:charcircle} the first coefficient
of $XI$ is
\[
 -c_1 H_{1a}+DdA H_1-L\partial_2 H_0-\mathcal D_0(dF)
\]
where $\mathcal D_0$ means $e=dA,c=0$. It is homogeneous quadratic
in $a,d$ and affine in $a$. At $a=0$ the two angular derivatives
cancel, the coefficients of $\partial_\phi,J_\sigma$ are
$-d(LA+DA'),-dA'$, and what remains divided by $d^2$ is
\[
 A'\{-L(DA_\phi+J_\sigma A)+DF_\phi+J_\sigma F\}=0 .
\]
This proves the asserted linear dependence on $a$.

\paragraph{The horizontal form.}
In this calculation take $x=a/d$, $t=c/d$, $Q_0=D+Lx$,
$m=Bt-Cx$ and $Z_i=z_i/d$. Let $\Lambda$ be the differential
of the angle of the fixed-frame scaled momentum. By the normal
coordinates, $\dot\zeta=O(\epsilon^2)$ and the fixed-frame connection
has order two on scaled displacements. The relative angle is
$\arctan(e/z)=\epsilon dA+O(\epsilon^2)$, whence
$\tau=\Lambda-\epsilon\,\dd(dA)+O(\epsilon^2)$.
These estimates hold on the specified variations by the initial
condition $\zeta_1=1$ and $X\delta_z=O(\delta_z^3)$.
Reduce modulo angular position forms, after taking all differentials.
The contact equation gives
\[
 \dd\phi=t\,\dd\theta+Q_0\tau,\qquad
 r_0=-t\,\dd\theta-Lx\tau,\qquad r_1=B\,\dd\theta-CL\tau .
\]
With $\mathcal C=C_{\rm hor}\Pi/d^3$ for the coefficient
$C_{\rm hor}$ called $C$ in \eqref{twol}, that equation becomes
\[
 \mathcal L/d^2=\dd Z_1\wedge r_0-
 (m\,\dd Z_0-Z_0\,\dd m)\wedge r_1+
 L\mathcal C\,\dd\theta\wedge\tau .
\]
Direct substitution in the horizontal lift gives
\[
\begin{aligned}
 Z_1&=-BCL/d+O(\epsilon),&\mathcal C&=-BCDx/d+O(\epsilon),\\
 Z_0&=\epsilon(xG_0+tG_1-DI/d),&G_0&=-2vD^2L^4g,\\
 &&G_1&=D^2L^2g\{(2-4u)L^2-1\}/2.
\end{aligned}
\]
In fact $n_0(E)_0=-\epsilon DL e$ in the covariant frame and
$\sum_i p_i B^0_{0i}=\epsilon(dDF+aG_0+cG_1)$.
At order zero the two $\dd\theta\wedge\Lambda$ terms cancel.
Modulo $\Lambda$ one has $\dd\phi=O(\epsilon)$,
$r_0=\epsilon x F\,\dd d+O(\epsilon^2)$ and
$Z_0/m=-\epsilon G_0/C+O(\epsilon^2)$. The middle term therefore vanishes
through order one and the other two terms cancel at this order.
Direct substitution in the two-form, without division by any
angular projection minor, gives
\[
 \mathcal L/d^2=
 \{-BCL^2x\,\dd d/d^2+O(\epsilon)\}\wedge\Lambda+O(\epsilon^2).
\]

\paragraph{Two planes with the same first correction direction.}
In the original column basis take
\[
\begin{aligned}
 P_\epsilon&=2\wedge(4+\epsilon\alpha\,1)\wedge
                        (5+\epsilon\alpha r_*^{-2}\,3),\\
 J_\epsilon&=J(r_*-\epsilon\rho),\qquad
 J(r)=(1+r^{-1}\,3)\wedge2\wedge(4+r\,5).
\end{aligned}
\]
These are Lagrangian and their first changes are $-\alpha J'$ and
$-\rho J'$. Initially $\delta\theta=0$, $\delta\phi=L_*/\bar L$,
$\delta\sigma=-A_*+(r_*-y)L_*$ and
$\delta d=\bar D Q-\bar L T+O(\epsilon)$. Both planes have $\Lambda=0$ initially
and $\dd I=O(\epsilon)$. Indeed the latter condition is
$\delta\sigma=-\epsilon\delta(dA)+O(\epsilon^2)$. On the last two columns of $P_\epsilon$ the leading changes
of $d$ are $\bar D,-\bar L$. On the first column of $J_\epsilon$ the leading
change of $\phi$ is $1/\bar D$ and
$\delta\sigma=\epsilon(\rho-\mu)/r_*+O(\epsilon^2)$.

On $P_\epsilon$ extended by the clock the angular two-form vanishes
at order zero. The horizontal estimate gives $\mathcal R(P_\epsilon)=O(\epsilon^3)$.
For $J_\epsilon$ the angular projection has rank two. On its horizontal
kernel use $\theta,x$ as coordinates at order zero. Then
$\dd d=O(\epsilon)$, $r_0=O(\epsilon^2)$ and $\tau(\partial_x)=O(\epsilon^2)$.
The first and last terms of $\mathcal L/d^2$ again cancel through order
two, since their only contributions are opposite multiples of
$BCDLx\,\dd\theta\wedge\tau/d$. In the middle term use
$\dd\phi(\partial_x)=O(\epsilon^2)$ and
$t/x=\epsilon d L A'+O(\epsilon^2)$.
Thus only the $I$ term in $m^2\dd(Z_0/m)$ contributes on
$\partial_x$ through order two. With $I=\epsilon I_1+O(\epsilon^2)$,
\[
 [\epsilon^2](\mathcal L/d^2)=
 \frac{BCD}{d}(x\partial_x I_1-I_1)\,\dd\theta\wedge\dd x .
\]
At fixed $\theta$ the integral in $I_1$ is linear in $a=d\,x$
since $a,d$ and all angular data are fixed to leading order.
Hence $x\partial_x-1$ annihilates this entire integral.

Only the initial term remains. Its value is $\mu\bar L\bar F$.
Its variations on the third and second columns of $J_\epsilon$
are $(\partial_\phi\alpha)\bar F$ and $-\bar D\overline{\partial_2F}$
respectively, since the third column changes $d$ initially by
$-\epsilon\partial_\phi\alpha+O(\epsilon^2)$ and has zero spin.
At scale zero $\chi_2=\chi_{2,i}+q-q_i$ for $q=Dd+La$.
Thus the horizontal $\partial_x$ pulls back to $\bar D\bar L$ times
the third column minus $\bar D(L-\bar L)$ times the second.
The displacement of the initial angular point is scaled by $\epsilon$
and does not affect the leading integrand. Hence
\[
 x\partial_x I_1-I_1=
 -\bar L(\mu-\bar L\partial_\phi\alpha)\bar F+
     \bar L\bar D(L-\bar L)\overline{\partial_2F}.
\]
Evaluating the two angular differentials and
$\dd\theta\wedge\dd x$ gives the multiplier $\Pi\bar D^2/(\bar D\bar L)$
with $\Pi=-BC\bar D\bar L^2$. Consequently
\[
 \mathcal R(J_\epsilon)=\epsilon^2u D\bar D\bar L^2
 \{(\mu-\bar L\partial_\phi\alpha)\bar F
       -\bar D(L-\bar L)\overline{\partial_2F}\}+O(\epsilon^3).
\]
The clocks agree at leading order, so
$D=\cos(\bar\theta+s)$, $L=\sin(\bar\theta+s)$ here.
Only $D,DL$ occur. They are annihilated by $\mathscr P$ at $h=0$, and
$1+h^2=1+O(\epsilon^2)$ in the trial. Hence both tests in
\eqref{eq:circtest} are zero modulo $\epsilon^2$ on the two
corrected planes. Taking the first two coefficients proves
$B_0[P\ J]=0$ and \eqref{eq:shift}.

\paragraph{The null line of a hyperplane.}
In the initial quotient take the hyperplane $\ker\dd(\epsilon I)$.
At scale zero its defining covector is $\bar L(\Lambda-\dd\sigma)$.
In the free coordinates of Lemma~\ref{lem:free-limit}, denoted now by
$(\ell,t,R,S,b,\delta)$, a basis is
\[
 \mathsf A=\bar L R+\bar D S,\quad
 \mathsf D=\bar D R-\bar L S,\quad
 \mathsf\Phi=-\bar D\ell+\bar L t,\quad \mathsf T=b,\quad \mathsf H=\delta .
\]
Up to sign the only nonzero pairings are
$\omega(\mathsf\Phi,\mathsf D)=1$ and $\omega(\mathsf T,\mathsf H)=-1$.
Lift $\mathsf A$ to the null line of the restricted form.
Its $\Lambda$ is $O(\epsilon^2)$, since the coefficient of $\dd(\epsilon I)$
on the second initial column is $O(\epsilon^2)$ and $\delta$ is conjugate
to that column. Lift $\mathsf\Phi,\mathsf D,\mathsf T$ in the hyperplane
with $\Lambda=0$, and $\mathsf H$ with $\Lambda=1$.
These lifts are regular by the ranks at scale zero.
The horizontal estimate gives $\mathcal R=O(\epsilon^2)$ on the lift of
$\mathsf A\mathsf\Phi\mathsf D$. On the lift of $\mathsf A\mathsf T\mathsf H$
the differential of $d$ has order at least one on the extended plane,
and the angular two-form wedged with $\Lambda$ also has order at least
one, since the leading longitudinal form there is $-q\Lambda$.
Thus the same estimate holds for this product. Adjust the relative
coefficient by $1+O(\epsilon)$ to make their sum primitive, using the two
opposite pairings and the common null line. Its limit is
\[
 \mathsf A\wedge(\mathsf\Phi\wedge\mathsf D+\mathsf T\wedge\mathsf H)
     =\bar L(W+J).
\]
Taking the constant term in \eqref{eq:circtest} proves the assertion
for $W$. The entries $245,124,145$ give independence.
\end{proof}

\subsection{The limiting direction}
\begin{lem}\label{module}
The limiting direction is aligned.
\end{lem}
\begin{proof}
Suppose a nonaligned direction were possible for a general frame.
We use the following features of \eqref{eq:oneframe}, proved in
Appendices~\ref{sec:cyclic}--\ref{sec:nullaxis}.
A constant rotation allows a general gradient direction as in
\eqref{eq:gradparam}. For $xfg\ne0$, a half-turn and
decomposability reduce the test to two arrays with three columns
and one with five. They have no common projective solution of the
required type. The two gradient directions are excluded separately.
At an alignment the rank is eleven and the direction derivative
into the cokernel is injective on the span of the decomposable kernel
vectors. At each null direction the limiting rows admit one
Lagrangian plane. Its infinitesimal motions project to a ruling of
the quadric of normals. The real tilt \eqref{eq:tilt} is transverse
to both rulings and the linearization in plane, direction and tilt
is injective in a projective chart.

Specialize the frame to \eqref{eq:oneframe} along a curve with that
tilt. Act on the rows by $(1+K)(1-K)^{-1}$, with $K$ skew and its
linear coefficient half the prescribed infinitesimal rotation.
Choose three independent quadratic coefficients. The resulting frame
is generic, as one sees by solving for these coefficients at a generic
parameter $\lambda_0$. Extend the $\lambda_0$-adic valuation to the
field of the putative solution as in Lemma~\ref{raylemma}, after
completing $\lambda_0$ to a transcendence basis. Equivalently one
can dominate the valuation ring by a valuation ring of the larger
field \cite[Tag~\stag{00IA}]{Stacks}. The restriction is unchanged
since the inverse of each excluded nonzero element belongs to the
original maximal ideal. Divide the direction and plane separately
by coordinates of least value. At infinity use the oriented change
$(U,V)\mapsto(V,-U)$. The non-null, nonaligned residues have just
been excluded.

For a null residue subtract the limiting plane and direction in a
projective chart. Among all displacements including $\lambda_0$,
divide by one of least value, then reduce. The higher terms vanish
and the resulting nonzero tangent vector contradicts
\eqref{eq:nullrank}. This argument permits ramified branches.

At an aligned residue let $h_0$ be the exact moving alignment.
The rank there is eleven over both fields by the three kernel
vectors and a unit minor at the specialization. Apply
Lemma~\ref{lem:kernel-specialization} with difference $h-h_0\ne0$.
It puts the direction derivative on the reduced vector in the
image of the limiting matrix. On the kernel $cP+dJ+eW$ the
Pl\"ucker relation with indices $(12,2345)$ gives $-e^2=0$.
The span of $P,J$ consists of decomposable vectors since their
planes contain $2$ and $4+r_*5$. The derivative is injective modulo
the image on this span, a contradiction.
\end{proof}

\subsection{The finite term}\label{sec:finite-term}
The angular momentum is algebraic over $\F(O,p)$ on the chosen
affine chart. Otherwise the one free ratio $h$ in \eqref{rayrow}
could itself serve as a transcendence basis element with independent
residue in Lemma~\ref{raylemma}, contrary to Lemma~\ref{module}.

Permute to $E_0=0$ and rotate as above, fixing this choice during
differentiation. Then $h=o(1)$ and $y/\pi$ is a nonconstant
fractional linear function of the general slope. Hence $\pi$ has
order one, and
\[
 \pi(1+hy/\pi)=-\epsilon H(N,gU-fV,p)
\]
gives the same order for $\epsilon$ by \eqref{rayrow}. Thus
$y=\epsilon\mu$ with $\mu$ bounded.
At the general aligned frame the rank of $B_0$ is eleven, and
$D_1$ on the span of $P,J$ is injective into the cokernel by
Appendix~\ref{app:alignedrank}. In particular \eqref{eq:shift} has
rank one generically, since $J'$ is outside the kernel by the
$145,124,125$ coordinates and $\alpha$ is generically nonzero.
The limiting vector lies in the span of $P,J$ by the same
Pl\"ucker relation. Project the equation of the plane to the
cokernel. If $h$ has smaller order than $\epsilon$, division by $h$
contradicts the injectivity. Otherwise divide by $\epsilon$ and use
\eqref{eq:shift}. This gives
\begin{equation}\label{eq:alpha}
 h=\epsilon\alpha+o(\epsilon),\qquad
 \alpha=\bar D^2\bar L^2 B^2C^2 f+
             \tfrac12\bar D\bar L^2 BC(B^2-C^2)g .
\end{equation}

\section{A residue on the rotation circle}\label{sec:residue}
We follow a single momentum around the characteristic circle.
The obstruction will be the residue of an exact differential on
a finite cover of this circle.

\subsection{The characteristic in a moving frame}
Keep the aligned axis as the first right coordinate. Introduce
$(D,L)=(\cos\theta,\sin\theta)$, $(B,C)=(\cos\phi,\sin\phi)$.
Use an angular orthonormal pair in which the rows are
\[
 n=D e_0+L R,\qquad U=(0,B,C),\qquad
 V=-L e_0+D R,\qquad R=(0,-C,B).
\]
Let $\sigma$ rotate this pair relative to a fixed angular frame.
Write $\omega^1,\omega^2$ for its coframe and $\tau$ for its
connection form. Thus
$\dd\omega^1=\tau\wedge\omega^2$,
$\dd\omega^2=-\tau\wedge\omega^1$,
$\dd\tau=-K\omega^1\wedge\omega^2$.
Write $\partial_i$ for the parallel angular lifts at fixed
$\theta,\phi$ and $J$ for rotation in $\sigma$. Put
\[
 \begin{gathered}
 p=d e_0+c U+a R,\quad q=Dd+La,\quad y=-Ld+Da,\quad
 F=\log|\beta|,\; f=\partial_1 F,\; g=\partial_2 F,\\
 h=H(n,gU-fV,p),\;
 \Theta=c\,\dd\theta-d\,\dd\phi+q\tau+z\omega^1+e\omega^2,\quad
 \mathscr H=zc+ey+h .
 \end{gathered}
\]
Indeed the right axes for $\theta,\phi,\sigma$ are $U,-e_0,n$,
respectively. The momenta $(z,e)$ are now unscaled. We keep their
common homogeneity with $p$.

Use $\epsilon=1/z$, $E=Le$. By $\mathscr H=0$,
$c=-\epsilon(ey+h)$ with $e=E/L$. For functions of
$\theta,\phi,d,a$ and the angular frame define
\[
\begin{aligned}
 {\cal D}={}&h_c\partial_\theta-
 (h_d-Dh_a/L-e/L)\partial_\phi+
 (De+h_a)J/L+h_\phi\partial_d\\
 &-(ec+Jh+yh_c+Dh_\phi)\partial_a/L+
 c\partial_1+y\partial_2 .
\end{aligned}
\]
Contraction with $\dd\Theta$ gives for $X=\epsilon X_{\mathscr H}$
\begin{equation}\label{eq:charcircle}
 X=\partial_\theta+\epsilon{\cal D}\ \ \text{on these functions},
 \quad X\epsilon=O(\epsilon^3),\quad
 XE=-h_a+\epsilon\{Deh_c+L(Kqc-\partial_2 h)\}
\end{equation}
when $E$ is bounded. For example
$Xq=y-\epsilon(ec+Jh)$ and
$Xz=\epsilon\{e(De+h_a)/L-Kqy-\partial_1 h\}$.
Derivatives of $h$ hold its other arguments fixed.

Put $u=B^2C^2$, $v=BC(B^2-C^2)/2$. The coefficient at order zero is
\begin{equation}\label{eq:ecircle}
 E_0=d L^3(Du f+v g),\qquad \partial_\theta E_0=-h_a|_{c=0}.
\end{equation}
To pass from the line of Lemma~\ref{raylemma} to the generic
point of the circle, observe that initially $p\to n$, so $d\to D$ and
$a\to L$, up to any common nonzero scaling. Equation
\eqref{eq:alpha} gives precisely \eqref{eq:ecircle} there.
Apply the formal flow of $X$ for an independent time $s$ to the
initial data. Its coefficients in the displayed variables are
regular along $\epsilon=0$ at $L\ne0$. The equations are identities
on the Zariski closure of the conormal, because the characteristic
is tangent to the actual lift. Thus every differentiated relation,
and hence the relation evaluated on the formal flow, still holds.
The constant terms of $d,a$ are fixed and $\theta$ is replaced by
$\theta+s$. For initial angle $\theta_0$ and free scale
$\lambda\ne0$ the map on residues is
\[
 (\lambda,\theta_0,s)\longmapsto
 (\lambda\cos\theta_0,\lambda\sin\theta_0,\theta_0+s).
\]
Its Jacobian is $\lambda$ in the invariant angular differential.
Thus the map is dominant, so the circle coordinate remains
generic even after fixing $d,a$. The remaining frame variables
are free. At order zero the last equation in \eqref{eq:charcircle}
integrates to \eqref{eq:ecircle}. Also $\epsilon$ retains order one.
Thus the residues in the variables other than $\epsilon$ are
independent, and the field over these variables and $\epsilon$ is
algebraic by the algebraicity of the angular momentum.
Here independence in an angle refers to its circle. We can use
Puiseux expansions in $\epsilon$ at fixed values of the other variables.

\subsection{The coefficient of order two}
Let $h_j=\partial_c^j h|_{c=0}$ for $0\le j\le2$, using
$\partial_i h$ with an explicit partial sign for angular derivatives.
The three entries are
\[
\begin{aligned}
 h_0&=-a\partial_\theta E_0+d E_0,\qquad
 h_2=DL(2D^2-1)f,\\
 h_1&=dL^2\{(4D^2-1)v f+D(1/2-3u)g\}+D^2La g/2 .
\end{aligned}
\]
For $Y$ in place of $E$, evaluate the following expression with
$e=Y/L$, before substituting $c$,
\[
 {\cal A}(Y,c)=(ey+h)\partial_a h_1+
 Deh_c+L(Kqc-\partial_2h)-{\cal D}Y .
\]
Since $\partial_a h_2=0$, \eqref{eq:charcircle} gives, through order two,
\[
 \partial_\theta(E-E_0)=\epsilon {\cal A}(E,c)+o(\epsilon^2).
\]
Indeed $X\epsilon=O(\epsilon^3)$, so differentiating a positive
Puiseux power of $\epsilon$ in this term gives order above two.
Write $M_{ij}=(\nablah\dd F)_{ij}$.
Each coefficient of positive order below one is constant in
$\theta$. The coefficient of order one is $P+A$, where $A$ is
also constant in $\theta$. To obtain $P$ integrate the following
polynomial in $D$ with zero integration constant and $L^2=1-D^2$,
\[
\begin{aligned}
 P_D=-{\cal A}(E_0,0)/L
 =adL^2\big[&\tfrac u2\{(7L^4-10L^2+4)fg+(6L^2-4)M_{12}\}\\
            &+2vD(D^2g^2-M_{22})\big].
\end{aligned}
\]

Use $[\,\cdot\,]$ for the constant Laurent coefficient in
$D+iL$. This coefficient of $\partial_\theta$ of an algebraic
function is zero whenever the derivative is Laurent polynomial.
Indeed, set $\xi=D+iL$. At any place $P$ of the finite cover
above $\xi=0$, of ramification index $e_P$, a Laurent polynomial
$G$ satisfies
\[
 \operatorname{Res}_P\!\left(G(\xi)\frac{\dd\xi}{i\xi}\right)
       =\frac{e_P}{i}[\xi^0]G.
\]
For $n\ne0$, $\xi^n\dd\xi/\xi=\dd(\xi^n/n)$ is exact, while
$\dd\xi/\xi$ has residue $e_P$. Since $\dd\theta=\dd\xi/(i\xi)$,
an exact differential contributes zero to the test. For instance the quadratic
terms from orders $j,1-j$ with $0<j<1$ are multiples of
$L^{-2},DL^{-2}$, with primitives $-D/L,-1/L$, respectively,
after multiplication by $\dd\theta$.

Let $\mathcal T$ be the derivative in $Y$ of $\mathcal A(Y,0)$ at $E_0$,
and $c_1=-yE_0/L-h_0$. Then
\begin{equation}\label{eq:rtest}
 \big[{\cal T}P+c_1\partial_c{\cal A}(E_0,0)\big]=0 .
\end{equation}
To eliminate the integration constant $A$, write
\[
 {\cal T}=\frac{Dh_1+y\partial_a h_1}{L}
 -\frac{(\partial_\phi+D J)E_0}{L^2}-{\cal D}\big|_{E_0,0}.
\]
After $D^2=1-L^2$ the multiplication coefficient and the coefficients
of $\partial_\phi,J,\partial_d,\partial_a,\partial_2$ have no
denominators and all have zero constant term. Thus $[{\cal T}A]=0$.
For example, the multiplication coefficient reduces to
\[
 -4DL^3dfv-DL^2ag+Dag+4L^3dgu-\tfrac12 Ldg.
\]
Each term is odd in $D$ or in $L$. In general the constant
coefficient of $D^{2i}L^{2j}$ is
$(2i)!(2j)!/(4^{i+j}i!j!(i+j)!)$, by expansion in $D+iL$.
For \eqref{eq:rtest} use $Jf=g,Jg=-f$,
$JM_{12}=M_{22}-M_{11}$, $JM_{22}=-2M_{12}$ and
$\partial_\phi u=4v,\partial_\phi v=(1-8u)/2$. To retain both
variations in the linearization, take the coefficient of $z$ in
$\mathcal A(E_0+zP,zc_1)$ with $z$ constant under differentiation.
Reduce $D^2=1-L^2$, discard terms odd in $D$ or $L$, and replace
$L^{2j}$ by $4^{-j}\binom{2j}j$. Before reducing $v^2$, the result is
\[
\begin{aligned}
 -\frac{a^2d}{512}\big\{&
 96u(\partial_2 M_{12}+Kf)
 +\big(400(u^2+v^2)-68u\big)gM_{12}\\
 &+\big(160(u^2+v^2)+56u\big)fM_{22}
 +\big(196(u^2+v^2)-113u\big)fg^2\big\}.
\end{aligned}
\]
Using $u^2+v^2=u/4$ and dividing by $u a^2d/16$ gives
\[
\begin{array}{c|rrrrr|c}
 &\partial_2 M_{12}&fg^2&K f&f M_{22}&gM_{12}&
 \text{remaining terms}\\\hline
 \text{constant term}&-3&2&-3&-3&-1&0 .
\end{array}
\]
The divisor used in the division is nonzero at the generic point.

\subsection{The curvature obstruction}
\begin{proof}[Proof of Proposition~\ref{coreD}]
If the pencil $1/\Psi_i$ has a pole on the general line of
Lemma~\ref{raylemma}, \eqref{pole:cremona} puts it over $\tau=0$.
At every such place the preceding calculation gives
\[
        3\partial_2 M_{12}=2fg^2-3K f-3fM_{22}-gM_{12}.
\]
This is an identity in the angular frame. Put
$A=M_{11},B=M_{12},C=M_{22}$, let $U$ denote the right side
divided by three, and $V$ its image under
$(f,g,A,C)\mapsto(g,f,C,A)$ with $B$ fixed. By rotation and the
curvature commutator,
\[
\begin{array}{c|ccc}
 &A&B&C\\\hline
 \partial_1&-JV+2U-K f&V&U-K f\\
 \partial_2&V-Kg&U&JU+2V-Kg .
\end{array}
\]
For example the first entry in the second row follows by applying
$[\partial_1,\partial_2]=KJ$ to $f$. Apply that same bracket to
$B$, using $\partial_i K=(K-1)\partial_i F$. In the gradient frame
$g=0$ the table gives
\[
 0=\partial_1 U-\partial_2 V-K(C-A)
       =\tfrac13(2K+3)f^2 .
\]
Since $f\ne0$ in this frame, $K$ would be constant, contrary to
$\dd K\ne0$. Hence the pencil
has no pole. With $z_j=(U_j+\varrho V_j)/N_j$ in the initial notation,
its value on the line is $(1+\tau z_i)/\{\tau(z_j-z_k)\}$.
It is nonconstant since the slope is general, contradicting
\eqref{pole:ideal}.
\end{proof}

\section{Recovering the angular motion from a single relation}\label{recoverconormal}

Let $d=3$ and $t_O=1$. The Zariski closure of $(O,[p])$ over $\F$ is an irreducible hypersurface $\mathcal S$ in $\mathrm{SO}_3\times\mathbf P^2$.

For Proposition~\ref{coreE} we first determine $T$ modulo $Q$.
Sections~\ref{bounded}--\ref{endslope} then establish the algebraicity
of the normalized first horizontal derivatives. We study the coordinate
divisors on the resulting complete curve in Sections~\ref{vpoles}--\ref{finish}.

\begin{prop}[Recovery from the conormal]\label{recoverprop}
On this hypersurface the class of $T$ modulo $Q$ is rational over $\F(O,[p])$, where $p_i=1/m_i$. The same holds for $W$.
\end{prop}

\subsection{Two equations on the conormal}

Return to the unscaled conormal and the angular frame of \eqref{exactham}. The same characteristic now differentiates the equation defining the hypersurface of frames and normals.
Let $f(O,p)=0$ be a local reduced equation for $\mathcal S$, homogeneous in $p$, with angular coefficients. We work at the generic point and use the coefficient derivations on
$\F$.

By Section~\ref{twofree} the Hamiltonian field is tangent to the conormal bundle. In particular
\begin{equation}\label{transportf}
                         X_{\mathscr H} f=0.
\end{equation}
This row is affine linear in $\zeta$ by the canonical equations, since $f$ does not involve $\zeta$ and the Hamiltonian is affine linear in the angular momenta. Both rows hold on the actual lift. The characteristic differentiates a relation on the Taylor lift
by the chain rule. On algebraic coefficients this agrees with the
field derivation by separability. Whenever a coefficient or a residual independent of $\zeta$ vanishes there, it vanishes on $\mathcal S$ over the coefficient field. The first row has a nonzero momentum coefficient since $P_\angle=0$ would imply $p\parallel n$ and all $a_i$ equal. We will prove that the two rows determine $\zeta$.

\subsection{The normal cannot satisfy a relation of its own}\label{ponly}
We first exclude a hypersurface given by $f(p)=0$ alone, still allowing angular coefficients. This also disposes of $p\cdot p=0$. The frame is then free over the projective normal by dimension. Write
\[
 D_p(x)=\tfrac12\left(\sum_{\rm cyc}p_i x_j x_k\right)^2
                  -\sum_{\rm cyc}p_i^2 x_j^2 x_k^2,\qquad
 H(n,v,p)=\tfrac12\partial_v D_p(n).
\]
Here $\partial_v$ denotes the derivative of a polynomial in its argument. Set $w=f_p\ne0$ so $w\cdot p=0$. For a polynomial depending on vectors in right coordinates let $\delta_w$ differentiate all these vectors by $x\mapsto x\times w$, with $w$ held fixed.

In the convention $\iota_{X_{\mathscr H}}\dd\Theta=-\dd\mathscr H$, the equation for $\dot p\cdot w$ is $-\delta_w\mathscr H$. Indeed a variation with $r=w$ changes the frame rows by $x\times w$, and the Maurer term contributes $(p\times\mathscr H_p)\cdot w$. The terms involving $P$ alone are invariant under simultaneous rotation. Thus \eqref{transportf} reads
\[
 \tfrac{d_*}{2}\partial_v(\delta_w D)_p(n)
           =(Xf)_{\rm coeff}\,u\cdot p+(Yf)_{\rm coeff}\,v\cdot p .
\]
The notation $(\delta_w D)_p(x)$ means the simultaneous variation in $p,x$ followed by evaluation at the indicated argument. The derivative on the left includes the variation of the polynomial argument in $\delta_w D$. Adding the identities before and after the frame change $(n,u,v)\mapsto(-n,-u,v)$ eliminates the second coefficient. As $u=v\times n$, the tangential gradient of $(\delta_w D)_p$ on the unit sphere is a constant multiple of $n\times p$. The dual one-form of this rotation has exterior derivative on the sphere equal, up to sign, to $2(n\cdot p)$ times the area form. Exactness forces the multiple to vanish. These are polynomial identities on the complex sphere, including when $p$ is null.

By homogeneity $(\delta_w D)_p$ is a constant times $(x\cdot x)^2$. Its values at the three coordinate vectors are zero. At $x=e_i+h$ the quadratic term of $D_p$ is
\[
                   -\tfrac12(p_j h_k-p_k h_j)^2 .
\]
Consequently the linear term of its simultaneous rotation is
$-(p_j h_k-p_k h_j)(p_j w_j+p_k w_k)$.
It vanishes only if $p_iw_i=0$ for each $i$. All $p_i$ are nonzero, contradicting $w\ne0$.

\subsection{A circle in each normal plane}
Normalize $p\cdot p=1$. We have $P_0\ne0$ and $P_1^2+P_2^2\ne0$ generically. Indeed the weight coordinates are independent by Section~\ref{coord}, and $P_\angle/(bP_0)$ is real by the argument of Section~\ref{dens}. Vanishing of both angular components would make all $a_i$ equal. Put
\[
 P=(z,y\cos\phi,y\sin\phi),\qquad y^2+z^2=1,\quad
 t=u\cos\phi+v\sin\phi,\quad l=-u\sin\phi+v\cos\phi .
\]
Only circle coordinates and their infinitesimal derivatives are used. We have
\[
       p=zn+yt,\qquad m=yn-zt,\qquad l=m\times p,
       \qquad n=zp+ym,\quad t=yp-zm .
\]
Thus local coordinates are an orthonormal pair $(p,m)$, the angle $\phi$ and the point $(z,y)$ on the circle. These changes are finite and locally invertible on our chart. Write $\rho=l\cdot\dd m$. Direct differentiation gives
\begin{equation}\label{contactsplit}
 p\cdot r=\rho+z\,\dd\phi .
\end{equation}
For example the contribution of changing $\phi$ alone is a left rotation about the first axis. With $\phi$ fixed, $\dd m=m\times r$ up to a multiple of $p$, which gives the other term. On the three-dimensional space of pairs, $\rho$ has Reeb field
\[
        Rp=0,\qquad Rm=l,\qquad Rl=-m .
\]
Indeed $\rho(R)=1$, $\iota_R\dd\rho=0$, and $\dd\rho$ restricted to $\ker\rho$ is nondegenerate, as follows from $\dd\rho=\sum_i\dd l_i\wedge\dd m_i$ in the orthonormal frame.

Rotate the angular coframe to $\tau=\cos\phi\,\theta^1+\sin\phi\,\theta^2$ and $\nu=-\sin\phi\,\theta^1+\cos\phi\,\theta^2$. On the shell \eqref{exactham} the tautological form in this scale is
\[
 \alpha=\rho+z\dd\phi-G\tau+\lambda\nu,\qquad
 G=d_*H(n,v,p)/y-z\omega(\tau^\sharp).
\]
The free momentum $\lambda$ here is the component of $\zeta$ along $\nu$. Take the projected characteristic $D$ with $\tau(D)=1$, $\nu(D)=0$, possible since the angular velocity before rescaling is $y\tau^\sharp$. Then $\alpha(D)=0$ and $\iota_D\dd\alpha$ is a multiple of $\alpha$ on this shell. The multiple accounts for the radial normalization. For the component $B$ of $D$ on the pair space this gives
\begin{align}
 D\phi&=G_z,\qquad \rho(B)=G-zG_z,\label{circleflow}\\
 \dd\rho(B,W)&=-WG\quad (W\in\ker\rho),\qquad
 Dz=-\lambda-G_\phi+z\,RG .\nonumber
\end{align}
Here $G_z$ is taken along $y^2+z^2=1$. Test successively against $\partial_z$, use $\alpha(D)=0$, and test against $W,R,\partial_\phi$. The last two tests give the multiple $RG$ and the displayed equation for $Dz$, including the term $G_\phi$ from $-\dd G\wedge\tau$ and using $\partial_\phi\tau=\nu$, $\partial_\phi\nu=-\tau$.

\subsection{The two endpoint tests}
Fix one irreducible component of the finite coordinate cover
dominating the given hypersurface. Suppose the two linear equations
fail to determine the momentum. By \eqref{circleflow}, $\partial_z f$ vanishes on the hypersurface. Indeed projecting the Hamiltonian field, normalizing $p$ and dividing by $y$ only multiply the tangency test by a unit on $f=0$. Hence the circle coordinate is free over the other variables and a reduced local equation can be taken in $(p,m,\phi)$ alone. Indeed, over the field generated by the other coordinates
the tangent derivation fixes the coefficients and sends $z$ to
one. An algebraic minimal equation for $z$ would contradict
separability. The remaining coordinates therefore have
transcendence degree three. The generic fibre is dense in the
integral circle, and $Df=0$, now independent of $\lambda$, is
an identity in its function field. Both endpoints below refer
to this same component.

At $z=\epsilon=\pm1$, $y=0$, set
\[
 b_1=\partial_m D_p(p),\quad b_2=\partial_l D_p(p),\qquad
 h_\epsilon=-b_1\sin\phi+\epsilon b_2\cos\phi .
\]
Since $v=t\sin\phi+l\cos\phi$, the endpoint value of $2H$ is $h_\epsilon$. Multiplying $Df$ by $y^3$ and taking the value at the endpoint gives
\begin{equation}\label{endpointrow}
             h_\epsilon(\partial_\phi-\epsilon R)f=0 .
\end{equation}
Indeed $y^3G_z$ has limit $\epsilon d_* h_\epsilon/2$, whereas $G$ and the component of $B$ in $\ker\rho$ have at most simple poles. Derivatives of angular coefficients in $Df$ are bounded. We compare the two Laurent expansions of the same rational function of the circle parameter.

Neither endpoint factor can vanish identically. First, $b_1=b_2=0$ imposes $p_0^2=p_1^2=p_2^2$, since the $i$th component of the argument gradient at $p$ is $2(\prod p_j)^2/p_i$. This has codimension two in the pair and angle space. Both $h_+,h_-$ cannot vanish together either. Away from the preceding locus that would fix one of $\sin\phi,\cos\phi$ to zero and impose an independent condition on the pair. Finally if just $h_\epsilon$ vanishes, \eqref{endpointrow} at the other end makes $\partial_\phi+\epsilon R$ tangent to its zero locus. But
\[
   (\partial_\phi+\epsilon R)h_\epsilon
                   =-2(b_1\cos\phi+\epsilon b_2\sin\phi).
\]
Together with $h_\epsilon=0$ this forces both $b_i=0$, again impossible.

Thus $R$ and $\partial_\phi$ are both tangent. They are independent and fix $p$. If $p$ had two independent coordinates on the three-dimensional reduced hypersurface, its generic fibre would have dimension only one, contradicting these two derivations in characteristic zero. Hence $[p]$ satisfies a relation by itself, excluded in Section~\ref{ponly}. This proves independence of the two rows.

\begin{proof}[Completion of Proposition~\ref{recoverprop}]
Return to the original homogeneous coordinates and fix one nonzero $p_i$ to one. The two linear rows now recover $\zeta$ by a nonzero minor over $\F(O,[p])$. For each angular direction the normal component of the frame motion is therefore prescribed. The derivative of $C=b\sum A_i^3/n_i$ includes the known derivative of $b$ and the angular connection. Two choices of the motion differ by a horizontal motion, so the differences of the two insertions of $T$ lie in the span of $Q_1,Q_2$. By Lemma~\ref{lem:insert} their symmetric quartic difference is a multiple of $Q$. The actual motion gives consistency. Solving these linear equations with one nonzero component of $Q$ as pivot recovers a representative over the same field. Finally $W=T+Z_C$.
\end{proof}

\section{The complete curve and the mixed equations}\label{bounded}
Let $\K=\overline{\F(O)}$ and $\mathcal L_0=\K([a])$.
Since $t_O=1$, the extension $\mathcal L_0/\K$ has transcendence
degree one. On its smooth projective model~\cite[Theorem~53.2.6, Tag~\stag{0BY1}]{Stacks}
we represent $[a_0:a_1:a_2]$ locally by dividing by a coordinate
of least order. Any two such triples differ by a common unit.

\subsection{The field and its derivations}
The normalized first horizontal derivatives, obtained by dividing $D_i a_j$ by the square of a common nonzero scale, need not yet be in this function field. An algebraic change of scale does not change their algebraicity. For any nonconstant ratio coordinate $t$, the field $\mathcal L_0$ is finite over $\K(t)$. The derivatives on this field are determined once their values on the frame and on $t$ are given, even if the derivatives take values in a larger field.

By Proposition~\ref{recoverprop}, $g\bmod a$ is defined over $\mathcal L_0$. Once a representative $g-\lambda a$ is chosen, the frame derivatives of $U_i=V_i-\lambda D_i$ are known. All the following identities are first taken before specialization. In particular $H_\circ\lambda=-1$ is retained when any radial terms occur. The sums of the three fields of either type vanish. Angular parameters in the coefficient field are differentiated
throughout. The normalizations below can be imposed algebraically.
Before taking a quotient, multiply every horizontal field, $Q$ and
its scale by a new transcendental constant and divide $\lambda$
by that constant. The horizontal fields divided by the scale and
the corrected angular fields are unchanged. The new scale is free
over the field of normalized invariants. Even after adjoining the
scale, $\lambda$ is transcendental over this field, since $H_\circ$
annihilates the field and takes $\lambda$ to $-1$. Thus after differentiation
we may set the scale to $1$ and $\lambda$ to zero in the resulting
identities.

\subsection{Normalization by a coordinate difference}\label{zero}
The three coordinate lines form a triangle. Away from its vertices we shall rule out every intersection. At a vertex with $a_i$ a unit the target is $a_k-a_j=O(a_j^2)$ in this trivialization, with $a_k=O(a_j)$. This is the exact order needed to make $a_i(a_k-a_j)/(a_j a_k)$ regular.

First choose a pair with $a_0/a_1$ nonconstant. At a coordinate zero we relabel so that $a_0$ vanishes and $a_1$ is a unit.
Let $\mathcal L=\log|\beta|$, $\varrho=K/\beta$, $\ell_i^*=V_i\mathcal L$ and $L_i=\ell_i^*(q_j-q_k)$ in cyclic order. Put $F=\sum L_i$ locally, $A_\Delta=a_1-a_0$, $\lambda=(g_1-g_0+L_2)/A_\Delta$. Write
\[
 y_i=a_i/A_\Delta,\quad (y_0,y_1,y_2)=(t,1+t,t+r),\qquad
 X_i=D_i/A_\Delta,\quad U_i=V_i-\lambda D_i .
\]

The alternating row $\sum_{\rm cyc}\{g_i(a_j-a_k)+a_i L_i\}=0$ gives
\[
 G_i=g_i-\lambda a_i,\qquad (G_0,G_1,G_2)=(M,M-L_2,M+L_1+tF).
\]

The chart permits $a_1=a_2$ at the chosen place. With $x=q_0$, $y=q_1$, $c=1-x-y$, $l=\ell_0^*$, $m=\ell_1^*$, one has $F=(3y-1)l+(1-3x)m$. In particular $F\ne0$ at a general frame, since varying the rotation varies $(l,m)$ and $\dd k\ne0$. At an intersection with $a_0=0$, the coordinate $t$ is a nonzero element of positive order. Expand in rational powers of $t$. A bar on a derivation denotes its projection on the coefficients at fixed $t$. The remaining term is the derivation of $t$ times $\partial_t$. This rule holds first on rational functions, then on algebraic functions by separability. We use $o(1)$ for strictly positive order and $O(1)$ for nonnegative order.

In the basis $\xi_0,\xi_1$ put $e_0=(1,0)$, $e_1=(0,1)$, $e_2=(-1,-1)$ for the three coordinate columns. Let $\mathsf b_{ij}=q_i\delta_{ij}-q_iq_j$ and $C_{ij}=(\delta_{ij}-q_j)e_i-q_i e_j$. These are $\beta h(\xi_i,\xi_j)$ and the coordinates of $C_{\xi_i}\xi_j$. For the entries of $\beta Q,\beta T$ use the three $jjkk$ rows and the two $i012$ rows in Section~\ref{axesec}. Equivalently for each index list $I$ take the coefficient list of $\prod_{j\in I}(e_{j0}+z e_{j1})$ in increasing powers of $z$. The five indicated lists give an invertible matrix on the five components. Use the horizontal and angular table of Section~\ref{angtable} in normalized variables. For a scaled quartic $P$ define the fixed-entry derivative on slots $I$ by
\[
\begin{gathered} {\cal N}_i^D P(I)=D_i^{\,0}(P(I))-\sum_{\nu}P(I[\nu\leftarrow \Gamma_{i,I_\nu}]),\\ {\cal N}_i^V P(I)=V_i^{\,0}(P(I))-\ell_i^* P(I)                  -\sum_{\nu}P(I[\nu\leftarrow \Pi_{i,I_\nu}]).\end{gathered}
\]
The superscript zero holds $a,g$ fixed, differentiates the weights by the table, and uses
$D_i\ell_j^*=\dd\mathcal L(\Gamma_{ij})$,
$V_i\ell_j^*=(\nabla^2\mathcal L)_{ij}+\dd\mathcal L(\Pi_{ij})$.
For $i\ne j$ let $k$ be the remaining index. The mixed identities
\[
 \begin{aligned}
 (\vv_{\xi_m}Q)_{iabc}
   &=(\hh_{D_i}T)_{mabc}-Q(C_{\xi_m}\xi_i,\xi_a,\xi_b,\xi_c),\\
 (\vv_{\xi_i}T)_{jabc}-(\vv_{\xi_j}T)_{iabc}
   &=-\sum_{\text{three slots}} C(R^h(\xi_i,\xi_j)\xi_a,\xi_b,\xi_c)
 \end{aligned}
\]
give the following entries. In these formulas evaluate at $A_\Delta=1,\lambda=0$ after the indicated differentiations, so $a=y_\bullet,g=G_\bullet$. The rescaling and subtraction of the horizontal contribution retain the derivatives of both $\lambda$ and the scale. With $P=\beta Q$, $N=\beta T$,
\[
 B_{ij}=\frac{({\cal N}_i^V P-{\cal N}_i^D N)(i,i,k,k)+P(C_{ii},e_i,e_k,e_k)}{q_iq_k},
 \qquad B_{jj}=-\sum_{i\ne j}B_{ij}.
\]
Thus $B_{ij}=(V_i a_j-D_i g_j)/A_\Delta$. The horizontal diagonals $H_i,H_i^g$ are the following two right sides evaluated with $l_i=\ell_i^*$ and the same substitutions. Here the last line defines the scalar correction denoted by $U_i^{\rm corr}$.
\[
 \begin{aligned}
 D_i a_i &=q_i\{a_i(a_j+a_k)-a_j a_k\},\\
 D_i g_i &=q_i\{a_k g_i+(a_i-a_k)g_j-a_i+U_i^{\rm corr}\},\\
 U_i^{\rm corr}&=l_i(a_i q_k+a_k q_i-3a_k q_j)
      +l_j(2a_jq_k+a_k q_i-3a_k q_j).
 \end{aligned}
\]

For the second horizontal diagonal use $\beta W_{jjkk}=-q_jq_k(g_i-1)$ and $\beta W_{ijkk}=q_0q_1q_2 l_k$ for distinct indices. In the curl equation compare the $D_i$ derivative of the first entry with the $D_j$ derivative of the second. Write $t_i=g_i-1$ and $R_*=q_0q_1q_2$. With the moving slots subtracted as in $\mathcal N^D$, the first side is
\[
 -q_jq_k D_i t_i+2R_*(q_j a_k l_k+q_k a_j l_j).
\]
On the other side differentiate $R_* l_k$ using
$D_j l_k=-a_i(q_j l_k+q_k l_j)$, subtract the four slot contributions with $\Gamma_{ji},\Gamma_{jj},\Gamma_{jk},\Gamma_{jk}$ and put $l_k=-l_i-l_j$. The result is
\[
 -R_*\{a_k t_i+(a_i-a_k)t_j+U_i^{\rm corr}\}
       +2R_*(q_j a_k l_k+q_k a_j l_j).
\]
Equating the two expressions gives the stated correction and the term $-a_i$.

The angular diagonal $K_i$ is obtained by the second mixed identity. More explicitly with $I=(j,k,k)$ use
\[
 q_jq_k K_i=({\cal N}_i^V N)(j,I)-({\cal N}_j^V N)(i,I)
 +\varrho\sum_{\nu\in I}
 \big\{\mathsf b_{j\nu}(\beta C)(e_i,I\setminus\nu)-
       \mathsf b_{i\nu}(\beta C)(e_j,I\setminus\nu)\big\},
\]
where the sum runs over the three slot positions with multiplicity.

Now set
\[
 j_i=X_i\log A_\Delta,\quad \delta_i=D_i\lambda,\quad
 \sigma_i=B_{i1}-B_{i0}-\bar X_iL_2 .
\]

The diagonal equations and the mixed table give
\begin{equation}\label{eq:calcS1}
\begin{aligned}
 X_i y_i&=H_i-y_i j_i,& X_iG_i&=H^g_i-y_i\delta_i,\\
 U_i a_j/A_\Delta&=X_iG_j+\delta_i y_j+B_{ij},&
 U_i\log A_\Delta&=\delta_i+\sigma_i,\\
 U_it&=X_i M+B_{i0}-t\sigma_i,\\
 U_ir&=\bar X_i(L_1+tF)+F X_it+B_{i2}-B_{i0}-r\sigma_i .
 \end{aligned}
\end{equation}

The bracket on a radial invariant $p=t,r$ is
\begin{equation}\label{eq:calcS2}
[X_i,U_0]p=\sum_j\{\Gamma_{i0}^j U_jp+(C_{i0}^j-\Pi_{0i}^j)X_jp\}
             -\delta_i X_0p+(\delta_0+\sigma_0)X_i p .
\end{equation}

The term $\lambda\Gamma_{0i}$ in $\Pi_{0i}$ cancels the contribution of $V_j=U_j+\lambda D_j$. The same bracket holds for any radial invariant, including the logarithmic derivatives computed by applying the bracket to $A_\Delta$ and dividing by $A_\Delta$. We also use
\[
 U_iG_i+y_i\gamma_i=K_i,\qquad
 \gamma_i=A_\Delta U_i\lambda,\qquad
 X_1j_0=X_0j_1 .
\]
The first identity follows by expanding $g_i=G_i+\lambda a_i$ at $\lambda=0$. The last follows from $[D_0,D_1]=0$. Each of $j,\delta,\gamma$ has zero sum. Write
\begin{equation}
 \begin{gathered}
 p_i=X_it,\qquad v_i=U_it,\qquad
 C_i^*=\bar X_i L_1+t\bar X_i F+B_{i2}-B_{i0}-r\sigma_i ,\\
 v_i=M'p_i+b_i,\qquad r'v_i=Fp_i+c_i^*,\\
 b_i=\bar X_i M+B_{i0}-t\sigma_i,\qquad c_i^*=C_i^*-\bar U_i r .
 \end{gathered}                                                    \label{eq:two-speeds}
\end{equation}
Here $p_i$ denotes a velocity, locally unrelated to the conormal, and a prime denotes $\partial_t$ at fixed coefficients. These identities are just the chain rule in the last two equations of \eqref{eq:calcS1}. The quantities $B_{ij},\sigma_i,C_i^*$ are independent of $M$. The projections $\bar X_i$ preserve orders and the coefficients of $\bar U_i$ are at most linear in $M$. These statements follow by inserting the two triples in the preceding table.
In particular $C_i^*$ is the polynomial obtained by applying the
projected field to $L_1,F$ separately. Under a change of parameter
it is this polynomial that is pulled back. The chain rule for $tF$
contributes $F X_i t$ separately in \eqref{eq:two-speeds}.

\subsection{Transcendence of a first derivative}\label{freeline}
We call the normalized first horizontal jet algebraic over $\mathcal L_0$
if each entry is algebraic over that field, and transcendental otherwise. We study the
latter case using \eqref{eq:calcS1}--\eqref{eq:two-speeds}.

\begin{lem}[A transcendental first derivative]\label{lem:curve-pencil}
If the first jet is transcendental, the projective image of the ratio curve is a line. It meets an open edge of the coordinate triangle. Label that edge by $a_0=0$. Then $r$ and $M$ are affine functions of $t$ with coefficients in $\K$, and $r'M'=F\ne0$.
\end{lem}
\begin{proof}
Initially choose any two indices for which $t$ is nonconstant. All quantities $r,M$ are algebraic over $\K(t)$ by Proposition~\ref{recoverprop}. The $p_i=X_it$ determine the first jet, since $X_iy_i=\bar X_iy_i+y_i'p_i$ and the diagonals determine $j_i$. So some $p_i$ is transcendental. Eliminate $v_i$ in the last two speed equations. We get $r'M'=F$, and consequently $G_i'=M'y_i'$ for all $i$. Subtract $M'$ times the first diagonal from the second. It follows that
\[
                  \delta_i=M'j_i+d_i,\qquad d_i\in\overline{\K(t)} .
\]
Commuting $D_0,D_1$ on $\log A_\Delta$ and $\lambda$ before
specializing the scale and gauge gives $X_0j_1=X_1j_0$ and
$X_0\delta_1=X_1\delta_0$. Substitution cancels the derivatives
of the $j_i$ and gives
\[
 M''(p_0j_1-p_1j_0)=
   (\bar X_1M')j_0-(\bar X_0M')j_1+X_1d_0-X_0d_1 .
\]
The right side is affine in the $p_i$ over $\overline{\K(t)}$,
since $X_i d_j=\bar X_i d_j+p_i d_j'$ and the first diagonals
are affine. This is the extra constraint on $r'M'=F$.

Suppose $r''\ne0$. The sum of the three $j_i$ vanishes. With $a_*=(1+r')/(t+r)$ it gives
\[
 p_0=\alpha+\sigma p_1,\qquad
 \sigma=-\frac{1/(1+t)-a_*}{1/t-a_*},\qquad
 \alpha\in\overline{\K(t)} .
\]
The numerator and denominator in $\sigma$ are nonzero, since a zero would make $(t+r)/(1+t)$ or $(t+r)/t$ constant. Hence $p_1$ is transcendental. The coefficient of $p_1^2$ in $p_0j_1-p_1j_0$ is $\sigma/(t(1+t))$. Transcendence forces $M''=0$. But $F$ depends only on the
frame, so $0=F'=r''M'+r'M''$ contradicts $r''\ne0$ and $M'\ne0$. We have proved $r''=0$, so $r,M$ are affine by separability in characteristic zero.

The triple is $[t:1+t:t+r]$ and traces a line. It is contained in no coordinate line, since all three entries are generically nonzero. A line through two vertices would be a coordinate line, so there is an intersection with an open edge. After relabeling there, $t$ is again nonconstant, $r$ is affine and $r'M'=F$ by the velocity argument.
\end{proof}

Use $\Gamma$ for the smooth complete model of the ratio field when the first jet is transcendental. Otherwise take the model after adjoining the first jet, a finite extension. We rule out an open edge on either model. This will exclude the transcendental case before we study vertices.

\section{A zero away from the vertices}\label{edge}
Resume all the conventions of Section~\ref{zero}. Suppose $a_0=0$ at a place of $\Gamma$ with $a_1 a_2\ne0$ in a unit trivialization. Thus $r$ is a unit. All orders in this section refer to $t$, which may have arbitrary positive multiplicity.

\subsection{A transcendental velocity at an edge}
Suppose first that the jet is transcendental. By Lemma~\ref{lem:curve-pencil} the edge is at $t=0$ on a line and $\nu=r'$, $d=M'$ belong to $\K$ with $\nu d=F$. Write $s=p_1$. Use the expression for $p_0$ in that proof, valid at the edge since $t+r$ is a unit. The denominator in $\sigma$ has a simple pole and the numerator is bounded, possibly zero. Thus $s$ is transcendental, $p_0=\alpha+O(t)s$ and $\alpha=-xr+O(t)$, where the latter equality follows by summing the three $j_i$. We may work over $\K(s)$ with $s$ fixed while taking $t$ coefficients. All $p_i,j_i$ are bounded, the latter by the two unit diagonals and the zero sum. The speed equations and the two other pairs of diagonals now give bounded $v_i,\delta_i,\gamma_i$. In particular
\[
 v_0=H_0^g+B_{00}-t(\delta_0+\sigma_0)=O(t).
\]
Thus $U_0$ induces a derivation $\mathcal U$ on the \emph{coefficient field} $\K$, with $\mathcal UM=K_0$ at $t=0$. We treat the dependence on $s$ separately.

For a transcendental jet we use just one differentiated row on the edge, namely the equation for $S=X_0r/(xr)$ in \eqref{eq:calcS4}. We compute the terms involving derivatives of $s$ before taking residues. Put $Z_0=U_0-dX_0$. Its action on the ratio field is independent of $s$, since $Z_0t=b_0$. Moreover
\[
 Z_0s=X_1 b_0-[X_1,Z_0]t=O(1)
\]
by \eqref{eq:calcS2}, $[X_1,X_0]=j_0 X_1-j_1 X_0$, and boundedness of $X_1d$. In the identity for $[X_0,U_0]r$, the terms from differentiating $s$ on the left are precisely
\[
       (F X_0s-\nu U_0s)\,\partial_s p_0
                   =-\nu (Z_0s)\,\partial_s p_0=O(t).
\]
Indeed $X_0r=\bar X_0r+\nu p_0$ and $U_0r=F p_0+C_0^*$. We may therefore compute this residue by holding $s$ fixed. It gives the same equation for $S$, which belongs to $\K$ since $p_0|_0=-xr$. All undifferentiated edge rows are valid as identities in $s$. In particular $u=s/(xr)$ is free there. The equation for $\mathcal Uu$ and the scale bracket will only be used when the jet is algebraic.

\subsection{An algebraic velocity at an edge}
For the next three paragraphs suppose the first jet is algebraic. Here the orders can be fractional and all the velocities are in the function field of $\Gamma$.

\paragraph{Two weighted sums.}
Put $w_i=y_jy_k$ for a cyclic triple. The products $w_i y_i$ are equal, so summation with these weights removes the logarithmic derivatives of the scale and the angular derivatives of the translation at once. Choose $\mathfrak n$ with $\operatorname{ord}_t\mathfrak n=\min(0,\operatorname{ord}_t M)$. In \eqref{eq:two-speeds} the entries $b_i,c_i^*$ are $O(\mathfrak n)$. The angular diagonals $K_i$ are $O(\mathfrak n^2)$. The horizontal and angular diagonals give
\begin{align*}
 w\cdot p+w_2r'p_2&=\Phi:=w\cdot H-w_2\bar X_2 r,\\
 M'w\cdot v+w_2Fv_2&=O(\mathfrak n^2).
\end{align*}
Here $H=(H_0,H_1,H_2)$ and $\Phi$ is a unit with residue $-xr^2$. In the second equation all derivatives of $G_i$ with $t$ held fixed are $O(\mathfrak n^2)$. Substituting the two speed equations yields
\[
 (M')^2\Phi+M'w\cdot b+
 w_2\{M'r'b_2-M'c_2^*+F b_2\}=O(\mathfrak n^2).
\]
Indeed $M'r'p_2=Fp_2+c_2^*-r'b_2$. Since $w_2=t(1+t)$ and $tr'=o(1)$, the first term would dominate if $M'$ had lower order than $\mathfrak n$. A pole of $M$ would lower its order by one on differentiation. Consequently $M,M'=O(1)$.

\paragraph{Bounded speeds.}
Suppose $p_1$ has a pole. Then $j_1=(H_1-p_1)/(1+t)$ has a pole of the same order. We have $p_0=H_0-tj_0$. In $X_1j_0=X_0j_1$, if $j_0$ also had a pole, $p_1j_0'$ would dominate $\bar X_1j_0,\bar X_0j_1$ and $(H_0-tj_0)j_1'$. Hence $j_0$ is bounded and $p_0$ is a unit. Now
\[
 X_0p_1-X_1p_0=j_1p_0-j_0p_1
\]
is impossible, since $p_0p_1'$ dominates and $tp_0'=o(1)$. Thus $p_1$ is bounded. Use $p_2=-p_0-p_1$ in the first weighted sum. The coefficient of $p_0$ is a unit, since $w_0$ is a unit and $w_2r'=o(1)$. All $p_i$ are bounded, with $p_0|_{t=0}=-xr$.

The equations for $v_i$ give bounded $v_i$, and those for $X_iG_i,U_iG_i$ give bounded $\delta_i,\gamma_i$ using two units and the zero sums. In particular
\[
 v_0=H_0^g+B_{00}-t(\delta_0+\sigma_0)=O(t)
\]
since the polynomial $H_0^g+B_{00}$ vanishes at $t=0$. Thus $U_0$ preserves orders. Write $\mathcal U$ for its induced derivation. In the residue field $\mathcal U M=K_0$.

\paragraph{Passing to the residue field.}
If $r'$ is bounded, all $j_i$ are bounded by the two unit diagonals and the zero sum. Otherwise \eqref{eq:two-speeds} gives $v_i=o(1)$. Using \eqref{eq:calcS2} with angular index 1 gives $[X_0,U_1]t=O(1)$, as the bracket contains no $j_i$. Thus $p_0v_1'-v_1p_0'=O(1)$. The derivative of $v_1/p_0$ is bounded and its constant term before differentiation is zero, so $v_1=O(t)$. If $p_2$ is a unit then $j_2$ has a pole by its diagonal. Since $j_1$ is bounded, $j_0$ has a pole also. The identity $X_1j_0=X_0j_1$ forces $p_1=o(1)$ by comparing orders with $-1$. It follows that in the case of a pole of $r'$,
\begin{equation}\label{eq:edgeram}
 u:=\left.\frac{p_1}{xr}\right|_{t=0}\in\{0,1\},\qquad
 U_0,\ U_1\ \text{both preserve orders}.
\end{equation}
In particular $v_i r'$ has zero residue. The equations for $\mathcal U\log r$ and $U_1r$ in \eqref{eq:calcS4} below apply directly from the last line of \eqref{eq:calcS1}, with $U_1r=\bar U_1r$ in the residue. These two equations suffice when $r'$ has a pole.

\subsection{Common edge identities}
We now include both types of jet and suppose $r'$ is bounded. On the ratio field the following fields can be restricted even with fractional powers. In the algebraic case they also restrict on the finite cover. In the transcendental case the restricted values on the ratio field may depend on $s$, and the only differentiated row we use is the equation for $S$ in \eqref{eq:calcS4}.
\[
 X_1-(p_1/p_0)X_0,\qquad U_1-(v_1/p_0)X_0,\qquad U_0 .
\]
The first two annihilate $t$ identically and the third maps $t$ into $(t)$. Here $p_0$ is a unit with residue $-xr$.
The bounded coefficient projections and Lemma~\ref{lem:filtration}
justify restriction in the algebraic case. With $s$ free this
calculation on the ratio field takes values in the larger
coefficient field carrying $s$. For any bounded series $f$, $tf'=o(1)$. In particular the terms containing $tj_i'$ or $t\delta_i'$ have zero residue when one differentiates the diagonal equations. We differentiate the equations before restricting them to the edge. In the residue field set
\[
 w=X_1t,\quad \mu=U_1t,\quad R=X_0 r,\quad u=w/(xr),\quad S=R/(xr).
\]

Using the diagonal equations and zero sums yields
\begin{equation}\label{eq:calcS3}
\begin{aligned}
 (X_0t,X_1t,X_2t)&=(-xr,w,xr-w),& (U_0t,U_1t,U_2t)&=(0,\mu,-\mu),\\
 X_1r&=xr-w-R-r(j_0+H_1-w)-H_2,\\
 \delta_1&=H^g_1-\mu+B_{10}+\bar X_1L_2,\\
 r\delta_2&=H^g_2+H^g_0+\mu-B_{10}-\bar X_2L_1-F(xr-w).
 \end{aligned}
\end{equation}

When the first jet is algebraic, for $\mathcal U w$ use $X_1U_0t-[X_1,U_0]t$, first writing $U_0t=H_0^g+B_{00}-t(\delta_0+\sigma_0)$. For $\mathcal U R$ use $X_0 U_0r-[X_0,U_0]r$ after writing $X_0t=H_0-tj_0$. After differentiation, set $t=0$. The terms involving derivatives of $j_0,\delta_0$ vanish. Collect the coefficients of $l,m,M$ and divide by the indicated factors. The resulting system is
\begin{equation}\label{eq:calcS4}
\begin{aligned}
 \mathcal U\log r&=l(-12xy+3x+2y-1)+4mx(3x-2)=:\mathcal R,\\
 U_1r&=G+Fxru,\quad
 G/r=-1+3ly(2x+y-1)+m(-6x^2-3xy+6x+2y-1),\\
 \mathcal U u&=2\mu(1+(1-r)u/r)+2xF u(u-1),\\
 \mathcal U S&=g^\flat S+j^\flat.                                  \end{aligned}
\end{equation}

Here the scalar $G$ is distinct from the entries $G_i$, and
\[
 \begin{aligned}
 g^\flat={}&-M-l(4y-1)(2x+y-1)+2mx(4x+2y-3),\\
 j^\flat={}&3l(4rxy-12ry^2+6ry+16xy-4x+12y^2-15y+3)\\
            &-3m(4rx^2-12rxy-3rx+3ry+16x^2+12xy-18x-3y+3).
 \end{aligned}
\]

For example the linear coefficient in the last equation is $\partial_R(\mathcal U R)-\mathcal U\log(xr)$ and the constant term is $\mathcal U R|_{R=0}/(xr)$. The variables $j_0,w,\mu$ cancel from both. We also obtain
\[
 B_{10}=-2rxy(l+m),\qquad H_0^g=B_{10}+2x(1-x-y)m .
\]

Apply the two tangent fields $X_1+uX_0$ and $U_1+\mu X_0/(xr)$ to $M,r$, respectively. Use $X_1 M=\mu-B_{10}$ and $X_0 M=H_0^g$ in the first calculation. This gives
\begin{equation}\label{eq:calcS5}
\begin{aligned}
 \mu&=\bar X_1 M+B_{10}+u(\bar X_0 M-H_0^g),\\
 0&=(\mu/r)(S-I)+xFu+G/r-\bar U_1\log r,\qquad I=\bar X_0\log r/x .    \end{aligned}
\end{equation}

In particular $X_0r=\bar X_0r-xr\,r_t$, so $r_t=I-S$. The factor multiplying $S-I$ is $\mu/r$.

\subsection{The scale before taking either limit}
Use $a=\mu/r$, $C_1=G/r$ and write $g=g^\flat,\ j=j^\flat$. Put
\[
  \mathcal K=X_1+uX_0,\quad \mathcal V=U_1+(a/x)X_0,\quad
  J_\Delta=\mathcal K\log A_\Delta,\qquad P_i=U_i\log A_\Delta .
\]
In this subsection assume the first jet is algebraic. The notation for the tangent fields means the restrictions just constructed. By \eqref{eq:calcS3} the horizontal derivatives $j_i=X_i\log A_\Delta$ satisfy
\[
 \begin{aligned}
 j_1&=r(y-xu),\\
 j_0&=x(1-u)(1-S)-j_1-c-\mathcal K\log r,\qquad
 J_\Delta=j_1+u j_0 .
 \end{aligned}
\]
The two angular derivatives $P_i=\delta_i+\sigma_i$ are
\[
 \begin{aligned}
 P_0={}&(x-1)M+x+(r-1)a\\
   &{}+l(-3uxy+ux+7xy-2x-y)+m(3ux^2-ux-8x^2-xy+5x),\\
 P_1={}&yM+y-ra+l(-4xy-2y^2+2y)+m(4x^2+xy-4x-y^2).
 \end{aligned}
\]
The decisive equation comes from applying the tangent bracket $[\mathcal K,\mathcal U]$ to the logarithm of the scale. It reads
\begin{equation}\label{eq:scale-early}
 \mathcal K P_0-\mathcal U J_\Delta
   =g_0 P_0+g_1(P_1+a j_0/x)+e J_\Delta ,
\end{equation}
where
\[
 \begin{aligned}
 g_0&=-ry+u(ry+c-x),&g_1&=-x\{r+(1-r)u\},\\
 e&=P_0-x-\Pi_{01}^1-u\Pi_{00}^1 .
 \end{aligned}
\]
Indeed \eqref{eq:calcS2} gives the coefficients of $U_0,U_1,X_1$ in the bracket. Differentiation of the multiplier $u$ affects only $X_0$. Its coefficient is determined by tangency, since $X_0t=-xr$ is a unit. The radial term annihilates $A_\Delta$. This proves \eqref{eq:scale-early} before either valuation on the residue field.

Two cancellations will be useful,
\begin{equation}\label{eq:two-cancels}
 \begin{aligned}
 \mathcal K x-g_0x-g_1(y+u-1)&=x\{u^2-r(1-u)^2\},\\
 \mathcal U\log x+g+e&=(r-1)a-(2u-1)xF .
 \end{aligned}
\end{equation}
For the first use $\mathcal Kx=2x\{-ry+u(ry+c)\}$. For the second insert the axis table, in particular
\[
 \begin{aligned}
 \Pi_{01}^1&=-xG_2+x(c-y)m-2y(1-y)l,\\
 \Pi_{02}^1&= xG_1+x(y-c)(l+m)+2c(1-c)l,\qquad
 \Pi_{00}^1=-\Pi_{01}^1-\Pi_{02}^1.
 \end{aligned}
\]

\section{Parity on the frame conic}\label{cone}
The following two expansions concern valuations on the field of the divisor $t=0$. For this computation introduce
\[
 n^2=x,\qquad o^2=1-x,\qquad Y=y/o^2=(1+z)/2,\qquad b^2=B=(1-z^2)/4 .
\]

Choose an orthonormal angular frame $(E,F_\perp)$ with
\[
 \sqrt\beta\,\xi_0=noE,\qquad \sqrt\beta\,\xi_1=-YnoE+boF_\perp,\qquad
 \xi_2=-\xi_0-\xi_1.
\]

The rotation parameter of the frame, $z$ and $n$ are algebraically independent over $\F$ since the formula recovers $O$ up to finitely many choices and $d=3$. Let $\mathbb E$ be the algebraic closure after adjoining the rotation to $\F$, $\mathbb B=\overline{\mathbb E(z)}$. All entries on the divisor used in the expansions are algebraic over $\mathbb B(n,o)$, $n^2+o^2=1$. For a transcendental jet, compare coefficients in the free variable $u$ or set $u=0$ before expanding. We only use the algebraic entries $M,r,S$ and the coefficients of the affine equations in this case.

In this section $L,T$ denote the components of $\dd\mathcal L/\sqrt\beta$ and $A,H,J$ those of $\nabla^2\mathcal L/\beta$ in this orthonormal frame. Thus $l=noL$, $m=-YnoL+boT$. Let $\partial E=F_\perp$, $\partial F_\perp=-E$ define rotation differentiation. Generically $T\ne0$ and
\[
             \tau=L/T,\qquad \partial\tau=1+\tau^2\ne0,
\]
since the original real gradient is nonzero. Put
\[
 \begin{aligned}
 f_0&=L(Bn^3+(1/2-3B)n)-zbTn^2,&
 \gamma&=b\{znL+(1-3n^2)bT\},\\
 d_*&=-z(1+n^2)L+4n^3 bT,&
 C_0&=B(J-A)-H b z n,\\
 D_0&=-10n B L-5n^2T b z,&
 U_*&=B(A-L^2+T^2)-zb nLT,\\
 V_*&=B(5L^2B+L^2+5LTzb n-5T^2B).
 \end{aligned}
\]

The mixed table and $\mathcal UM=K_0$ give
\begin{equation}\label{eq:calcS6}
\begin{aligned}
 \mathcal U n&=n o^2(M+o f_0),\\ \mathcal U o&=-n^2 o(M+o f_0),\\
 \mathcal U z&=2no B d_*,\\ \mathcal U b&=-no zb d_*/2,\\
 \mathcal U|_{\mathbb E}&=no(\nabla^{\rm par}_{E/\sqrt\beta}+\gamma\partial),\\
 \mathcal U M&=n^2(M^2-\varrho+o^2 C_0+o^4 U_*+o^6 V_*-5L^2B^2 o^8)
             +o^3 M(D_0+6L B n o^2).                                  \end{aligned}
\end{equation}

Here $\nabla^{\rm par}$ moves the angular point with parallel frame. The rotation coefficient is obtained by taking the $F_\perp$ component of $\nabla_{\mathcal U}\xi_0$ and dividing by $no/\sqrt\beta$. The Hessian term uses
$\nabla^2\mathcal L(\xi_1,\xi_2)=o^2(Bn^2 A+znbH-b^2J)$.

\subsection{The place near the first end}
Take a common Puiseux embedding at $o=0,\ n=1$. A subscript \(*\) denotes a constant term of a bounded quantity. Put
\[
                    Z=4B\partial_z-b\partial .
\]
Equation \eqref{eq:calcS6} gives
\[
 \mathcal U\log o=-n^2(M+of_0),\qquad
 \mathcal U M=n^2\{M^2-\varrho+O(o^2)\}+O(o^3)M .
\]
The action of $\mathcal U$ on the coefficient field is $O(o)$. If $M$ has a pole, comparison in $\mathcal U\log M$ shows that its order is one. If it is bounded, $M_*=s$ satisfies $s^2=\varrho\ne0$. In both cases $(\mathcal U\log o)/M$ tends to $-1$. Since $\mathcal U\log r=\mathcal R=O(o)$, $r$ is a unit.

The following two columns record the limiting action on $\log o$ and on the coefficient field, respectively.
\[
 \begin{array}{c|cc}
     &\log o&\mathbb B\\\hline
 \bar X_0&-1+(1-r_*)Y&(1-r_*)Z\\
 \bar X_1&r_*Y&r_*Z\\
 M^{-1}\mathcal U&-1&0\\
 M^{-1}\bar U_1&Y&Z .
 \end{array}
\]
They follow from the frame table by using $D\log o=-Dx/(2o^2)$, $Dz=2(Dy+yDx/o^2)/o^2$ and rotation component $(b/n)(\nabla_D\xi_0)^1$ in the $\xi_0,\xi_1$ basis. The angular point velocities vanish at the endpoint.

\subsection{The bounded case}
Suppose $M_*=s$. Comparing the coefficient of $o$ gives
\[
 M=s-c_0 L o+O(o^2),\qquad c_0=\frac{\varrho-1}{6\varrho}.
\]
Indeed $\mathcal U\varrho=-(\varrho-1)l$, so the coefficient $M_1$ satisfies $-(\varrho-1)L/(2s)-sM_1=2sM_1$. No positive fractional power can occur first, since its multipliers would be $-\nu s$ and $2s$.

In this calculation write $R_*=Z\log r_*$. If $r'$ has a pole at the original edge, \eqref{eq:edgeram} and the two surviving rows of \eqref{eq:calcS4} give $sR_*=-1$ at once. This is impossible. At $z=1$ the residue of $Z\log r_*$ is $-2\operatorname{ord}_{z-1}r_*$, a rational number, since $b\partial$ contributes zero there. But $s^2=\varrho$ varies with the angle.

Now suppose $r'$ is bounded. Since $g_*=-s$ and $j=O(o)$, the linear equation for $S$ excludes a pole and gives $S_*=0$. The projection table and \eqref{eq:calcS5} give
\[
 \begin{aligned}
 I_*&=(1-r_*)R_*,& xF&=o f_1+O(o^3),\qquad f_1=zL-2bT\ne0,\\
 ra&=O(o)+u\,o\big(B_1+o(1)\big),&
 B_1&=c_0\{(1-Y+r_*Y)L+(1-r_*)bT\}.
 \end{aligned}
\]
Here $o(1)$ denotes a term of positive order. If the jet is transcendental, set $u=0$ in the two affine identities of \eqref{eq:calcS5}. Here $\mu=O(o)$, giving $sR_*=-1$ as before. For an algebraic jet and bounded $u$ the second row of \eqref{eq:calcS5} again gives $sR_*=-1$.

Let $u$ have pole order $\nu>0$. Then $\mathcal U\log u$ tends to $\nu s$. Its equation in \eqref{eq:calcS4} gives $\nu\ge1$. If $\nu>1$, divide that logarithmic equation by $2ou$ and the last equation of \eqref{eq:calcS5} by $ou$. Taking leading coefficients gives
\[
 D_1+f_1=0,\qquad -R_*D_1+f_1=0,\qquad D_1=(1-r_*)B_1/r_* .
\]
It follows that $R_*=-1$. Differentiate $(1-r_*)B_1+r_* f_1=0$ by $Z$, using $Zr_*=-r_*$, $Zb=-zb$, $ZL=-bT$, $ZT=bL$. The equation and its derivative are linear in $L,T$ with determinant $br_*^2(1+2c_0)\ne0$, a contradiction.

If $\nu=1$, set $D_2=[(1-r)a]_*$ and $T_2=[xFu]_*$. The constant terms give
\[
 D_2+T_2=s/2,\qquad -R_*D_2+T_2-1-sR_*=0.
\]
In particular $(1-r_*)(1+R_*)\ne0$. Indeed $r_*=1$ implies $R_*=D_2=0$, forcing $s=2$, and $R_*=-1$ forces $s=2/3$. The horizontal scale equations now give
\[
 j_0\sim-(1-r_*)(1+R_*)u,\qquad J_\Delta\sim u j_0 .
\]
Both $P_i$ are bounded, $\mathcal K P_0=O(u)$ and $\mathcal U\log J_\Delta\to2s$. By \eqref{eq:two-cancels} we have $e_*=s-D_2-2T_2$. Dividing \eqref{eq:scale-early} by $J_\Delta$ and taking the residue gives
\[
                   -2s=-D_2+e_*=s-2D_2-2T_2=0.
\]
This excludes every bounded value of $M$.

\subsection{The even part of the scale equation}
Suppose $M$ has a simple pole. Put $\epsilon=1/M$, $\Pi=oM$, $D_e=\epsilon\mathcal U$. By \eqref{eq:calcS6},
\[
 D_e\log\Pi=O(o^2),\qquad D_e\log o=-1+O(o^2).
\]
With $\Pi$ treated as an independent unit, the coefficients are even in $o$, and the action on $\mathbb B$ is even of order at least two. A first exponent $\nu>0$ outside $2\mathbb Z$ in $\Pi$ would have multiplier $-\nu$ on the left and zero on the right. Hence $\Pi$ is even. The same argument in $D_e\log r=\epsilon\mathcal R$ gives even $r$. Thus $M$ is odd. The frame table shows that $\bar X_i$ preserve parity and $\mathcal U,\bar U_1$ reverse it. Indeed on the coordinates $\log o,z$ and rotation the horizontal coefficients are even, while every angular coefficient is odd, including the angular point velocity.

If $r'$ had a pole at the original edge, $u=0$ or $1$ by \eqref{eq:edgeram}. The equation $\bar U_1\log r=C_1+xFu$ is impossible since its left side is odd and the even part of its right side is $-1$. Thus we may use the full scale equation.

If the jet is transcendental, compare the coefficients of $u$ in \eqref{eq:calcS5}. We obtain
\[
 r'(\bar X_0M-H_0^g)=xr F .
\]
Both $\bar X_0M-H_0^g$ and $xrF$ are odd and nonzero. Thus $r'$ is even. Now set $u=0$. The first equation gives odd $\mu=\bar X_1 M+B_{10}$. In the second equation $S-I=-r'$ is even, while $G/r$ has even part $-1$ and $\bar U_1\log r$ is odd. This excludes a transcendental first jet.

Henceforth the jet is algebraic. Set $\chi=[\epsilon\bar U_1\log M]_*$. By the projection table and \eqref{eq:calcS5}, $\epsilon ra$ is affine in $u$ with bounded even coefficients. Its limiting affine polynomial is
\[
                  r_*\chi+\{1+(1-r_*)\chi\}u .
\]
Indeed $\bar X_0-D_e-(1-r_*)\epsilon\bar U_1$ and $\bar X_1-r_*\epsilon\bar U_1$ have zero limiting action also on $\log M$. Therefore the equation for $D_eu$ has limiting polynomial
\[
 2\big(r_*\chi+(1+(1-r_*)\chi)u\big)\big(1+(1-r_*)u/r_*\big).
\]
Its two homogeneous linear factors have determinant $\pm1$. The zeros on the projective line are simple, with linearizations $2,-2$. At a pole of $u$ use the coordinate $1/u$. In either chart the residue is a zero, and the first positive exponent outside $2\mathbb Z$ would require $-\nu=\pm2$. This proves that $u$ is even and $a$ odd.

The linear equation $D_e S=\epsilon g S+\epsilon j$ has even coefficients with constant terms $-1,0$, respectively. It excludes a pole. A first positive exponent outside $2\mathbb Z$ must be one, and every exponent thereafter lies in the even or the odd class. The even part of the last equation of \eqref{eq:calcS5} is $aS_{\rm odd}-1=0$. The odd part of the linear equation is homogeneous. Hence
\begin{equation}\label{eq:log-a}
             a\ne0,\qquad S_{\rm odd}=1/a,\qquad \mathcal U\log a=-g.
\end{equation}
Set $H=xu(1-u)$. The scale equations yield
\[
  (J_\Delta)_{\rm odd}=-H/a,\quad
  (P_0)_{\rm even}=x,\quad
  (P_1+a j_0/x)_{\rm even}=y+u-1.
\]
The coefficient $e$ is odd, while $g_0,g_1$ are even. Taking the even part of \eqref{eq:scale-early}, multiplying by $a$, and using \eqref{eq:two-cancels} gives
\[
 \begin{aligned}
 0&=a\{\mathcal Kx-g_0x-g_1(y+u-1)\}+\mathcal U H+(g+e)H\\
  &=ax\{u^2-r(1-u)^2\}+x(1-2u)\mathcal Uu\\
  &\hspace{14mm}+xu(1-u)\{(r-1)a-(2u-1)xF\}\\
  &=-\tfrac{x}{2}(2u-1)\mathcal Uu .
 \end{aligned}
\]
The last equality uses \eqref{eq:calcS4}. If $2u=1$ its derivative also vanishes. Thus
\begin{equation}\label{eq:u-fixed}
                            \boxed{\mathcal U u=0.}
\end{equation}
A Puiseux expansion is an embedding of fields. Equations \eqref{eq:log-a} and \eqref{eq:u-fixed} hold in the residue field of the original edge and can be used at another place without carrying the parity assumption with them. More precisely, we transport
$\mathcal U\log a=-g$ and $\mathcal Uu=0$. The description of
$S_{\rm odd}$ belongs to the expansion at $o=0$.

\section{A regular function at the missing axis}\label{endslope}
\begin{prop}[No intersection with an open edge]\label{simple}
On $\Gamma$ no point has exactly one zero coordinate in the projective
triple $[a_0:a_1:a_2]$.
\end{prop}
\begin{proof}
Continue under the assumption of Section~\ref{edge}. By
\eqref{eq:calcS4}, \eqref{eq:log-a} and \eqref{eq:u-fixed},
\[
 G^\circ=r+(1-r)u,\qquad aG^\circ=xFu(1-u),
 \qquad u(1-u)G^\circ\ne0 .
\]
Indeed $u=0$ or $1$ would force $a=0$. Taking the logarithmic
derivative, the fraction $v=(1-u)r/G^\circ$ satisfies
\begin{equation}\label{eq:slope}
 v=\frac{\mathcal U\log(xF)+g}{\mathcal R},\qquad
 \mathcal U v=\mathcal R v(1-v).
\end{equation}

We now use the other projection of the same frame. Keep $x$ free and
take $b=0$, $z=-1$ in Section~\ref{cone}, so that the first angular
column $\xi_1$ disappears. Set
\[
 D=\mathcal U/l,\qquad W=(1-x)M/l,\qquad
 A_* = A/L^2,\qquad C_*=\varrho/L^2.
\]
Here $l=noL$. The derivation $D$ is tangent to $b=0$ by
\eqref{eq:calcS6}. First treat $W$ as a polynomial variable.
At $b=0$ we have $m=y=0$, $F=-l$,
$\mathcal R/l=3x-1$ and $g/l=2x-1-W/(1-x)$.
Equations \eqref{eq:calcS6} and \eqref{eq:slope} give
\begin{equation}\label{edge:split}
\begin{aligned}
 Dx&=x(1-x+2W), & DW&=-W^2-A_*W-C_*,\\
 v&=\frac{(2-4x)W+(1-x)A_*}{(1-x)(3x-1)},&
 Dv&=(3x-1)v(1-v).
\end{aligned}
\end{equation}
For example $D\log L=A_*-1/2$ and $D$ on the angular coefficient
field $\mathbb E$ is parallel differentiation along
$E/(\sqrt\beta L)$, independent of $x$.

Substitute the expression for $v$ into its differential equation
and multiply the left side minus the right side by
$(x-1)(3x-1)^2$. The resulting polynomial $P(x,W)$ satisfies
\[
\begin{array}{ll}
 [W^2]P=2(6x^2-3x+1),&
 [x^3]P=-6(A_*+4W),\\
 \deg_x P\le3,&
 P(1/3,W)=4(A_*+W)(3W+1)/9 .
\end{array}
\]
These four entries follow by the quotient rule. The substitution
before taking $b=0$ likewise has degree at most two in $W$ and
regular coefficients there. Indeed $D$ on frame coefficients is
affine in $W$, $DW$ is quadratic, and $\mathcal R$ is a unit.
The leading coefficient at the general $x$ is nonzero. Thus $W$
has no pole over $b=0$, and \eqref{edge:split} holds in the residue
field.

On the smooth complete curve over $\mathbb E$ defined by the finite
extension in $x,W$, a pole over $x=0$ is excluded by $[W^2]P$.
At a finite $x_0\ne0$ a pole would give
$D(x-x_0)\sim2x_0 W$, so $DW$ would have strictly larger pole order
than $W^2$, by Puiseux differentiation. At infinity the only
possible pole given by $P$ is $W\sim2x$. Then $DW\sim6x^2$ by
the first equation, whereas the second gives $-4x^2$.

It follows from \eqref{pole:ideal} that $W$ is constant in $x$.
The coefficient of $x^3$ in $P$ now gives $A_*=-4W$.
Substitution in $P(1/3,W)=0$ gives $W=0$ or $-1/3$.
Thus $DW=0$ and $C_*=3W^2$. This is impossible,
since $\varrho\ne0$ and $L^2$ varies under rotation of the frame.
\end{proof}

\begin{prop}[Algebraicity of the first horizontal derivatives]\label{prop:curve-first-jet}
If $d=3$ and $t_O=1$, all normalized first horizontal derivatives are algebraic over $\K([a])$.
\end{prop}
\begin{proof}
A transcendental first derivative would give a line meeting an open
edge by Lemma~\ref{lem:curve-pencil}, contrary to Proposition~\ref{simple}.
\end{proof}

\subsection{The field at the vertices}
We may now work on the smooth complete curve $\Gamma$ of the finite extension $\mathcal L$ of $\K([a])$ obtained by adjoining all normalized first horizontal derivatives. Implicit differentiation determines the actions of $D_i/A$ on the field once their values on $O,t$ are given. The three diagonal equations determine $(D_i/A)\log A$ by writing $a_i=A y_i$. Repeated use of
\[
 A^{-j-1} D_i P=(D_i/A)(P/A^j)+j(P/A^j)(D_i/A)\log A
\]
gives the higher normalized horizontal jets in $\mathcal L$. Conversely the generating first jet is recovered from $O,Q/A,HQ/A^2$.

Proposition~\ref{recoverprop} gives $W\bmod Q$ over $\F(O,[p])\subset\mathcal L$. Equivalently $g\bmod a$ belongs to this field. In any such representative $g-\lambda a$, the values of $V_i-\lambda D_i$ on $O$ are determined by the moving axes. Horizontal angular-entry diagonals give $D_i\lambda$, and $V_m a_i-D_m g_i$ gives the derivatives of ratios. The angular diagonals then determine $A(V_i-\lambda D_i)\lambda$. These operations are over the field, before taking values at places. See the component formulas in Section~\ref{zero}.

By the normalization above we can calculate on
$\mathcal L(A,\lambda)$ before setting $\lambda=0$. At a place take a Laurent parameter over $\K$, or rational powers of a specified nonconstant function. Differentiation of coefficients holding the parameter fixed preserves the valuation filtration when the base projections are bounded. The full derivative adds the parameter velocity times the parameter derivative. A formal angular displacement $\Delta p$ of positive order acts on coefficients by $\sum_I(\Delta p)^I\partial_p^I/I!$. This is multiplicative by Leibniz' rule and finite in every fixed order.

\section{The angular representative at a vertex}\label{vpoles}
\begin{lem}\label{lem:curve-bounded}
At a vertex take $a_1$ a unit and $a_2=O(a_0)$. If $a_2-a_0$ has order less than twice the order of $a_0$, the class of $g$ modulo $a$ admits a bounded representative.
\end{lem}
\begin{proof}
We use one parameter for all orders of contact. The two weighted sums give transport along one direction in the frame. The angular bracket supplies a third equation. Its derivative in that same direction will distinguish a genuine pole from a solution of the two sums alone.

\paragraph{Frame and parameter.}
In the notation of Section~\ref{zero}, $r=O(t)$ and $t^2=o(r)$. Suppose that $M$ has a pole. Use the following coordinates on the generic frame:
\[
 a=n_0,\quad n=n_1,\quad z=n_2,\quad x=a^2,\quad y=n^2,\quad
 N=1-y,\quad p=x/N,\quad q=az/N .
\]
Write $a=\sqrt N\sin\theta$, $z=\sqrt N\cos\theta$. For a unit vector $F$ of azimuth $\phi$ in the angular plane and its quarter turn $J_2 F$, the angular columns of the frame are
\[
 A_0=-n\sin\theta F-\cos\theta J_2 F,\quad A_1=\sqrt N F,\quad
 A_2=-n\cos\theta F+\sin\theta J_2 F .
\]
These are circle derivations, for instance $\partial_\theta s=\mathrm i s$ on $s=\exp(\mathrm i\theta)$. We write $F_{\rm alt}$ for the alternating scalar in Section~\ref{zero}. Set
\[
 A=az\partial_\theta,\quad D=nN\partial_n,\quad
 P_0=q(\partial_\theta+n\partial_\phi)-pD,\quad P_1=D,\quad P_2=-P_0-D.
\]
Use $r$ as parameter and put
\[
 w=t/r,\quad e=1-r,\quad h=1+t,\quad
 \epsilon=(M-x\ell_1^*)^{-1},\quad \tau=\operatorname{ord}_r\epsilon,\quad
 T=r\partial_r,\quad j=T\log\epsilon .
\]
Here $\tau>0$ and $j=\tau+o(1)$. Put $U_i=\epsilon(V_i-\lambda D_i)$ for this proof. A bar holds $r$ fixed. By~\eqref{web} and Section~\ref{angtable},
\[
 \bar X_0=eA+(t+r)P_0,\qquad \bar X_1/t=D+(A-P_0)/w,\qquad
 \bar U_i=P_i+\epsilon Q_i
\]
with $Q_i$ bounded on coefficients. All orders in the proof are Puiseux orders. A star denotes the value at $r=0$ whenever defined.

\paragraph{Three equations.}
Put $G_i=\epsilon^{-1}+b_i'$, $E_i=y_i\epsilon^2\gamma_i$ and
\[
 e_i=B_{i0}-t\sigma_i,\quad e'_i=e_i+X_i(x\ell_1^*),\qquad
 I_i=H_i^g-Mq_i y_i+e_i-X_i(G_i-M).
\]
We use the velocities $d_0=X_0\log r$, $d_1=X_1\log r/t$, $U_i\log r=\epsilon c_i$. The last two rows of~\eqref{eq:calcS1} give
\begin{equation}\label{v:vel}
 X_i\log\epsilon=-U_i t+\epsilon e_i',\qquad
 r c_i=C_i^*+F_{\rm alt}X_i t .
\end{equation}
The entries of Section~\ref{zero} give $e'_i,C_i^*=O(t)$ and $C_1^*=O(r+t^2)$. Indeed $e_i$ at the vertex is $(-2xz^2\ell_1^*,0,2xz^2\ell_1^*)_i$, cancelled by the shift. The middle $C_1^*$ has no pure linear $t$ term. Eliminating $c_i$ gives
\[
 (j+\epsilon F_{\rm alt}(Tt)^2/r)X_i\log r
 =-\bar X_i\log\epsilon-\bar U_i t+\epsilon e'_i
 -\epsilon (Tt)(C_i^*+F_{\rm alt}\bar X_i t)/r .
\]
The coefficient on the left is a unit. Hence $d_0,d_1,c_1=O(1)$, $c_0=O(w)$, and $X_i t=O(t)$.

Write $\rho=((t+r)/t)_*$. The leading horizontal equation is
\[
 A\rho=(\rho-1)(x\rho-z^2).
\]
Indeed multiply $\sum X_i\log y_i=\sum H_i/y_i$ by $t(t+r)$ and divide by $t^2$. The left side has initial value $-A\rho$, since $T((t+r)/t)=o(1)$ and $X_1$ has order at least that of $t$. Thus $\rho\ne0$ and $t+r\asymp t$. Now $I_i/y_i=O(1)$, since in the two small entries $H_i^g-Mq_i y_i+e_i-\bar X_i(G_i-M)$ vanishes at the vertex.

The other diagonals and the angular bracket give
\begin{align}
 \sum_i U_i t/y_i&=1+\epsilon(x\ell_1^*+\textstyle\sum_i I_i/y_i),&
 \sum_i E_i/y_i&=0,\label{v:sums}\\
 E_i&=\epsilon^2 K_i+U_i\log\epsilon-\epsilon U_i b_i',&
 \epsilon^2 K_i&=q_i+O(\epsilon),\nonumber\\
 \frac{E_1}{h}d_0-E_0d_1
 &=\epsilon\{U_0c_1-U_1c_0-\epsilon(\Pi_{01}-\Pi_{10})\cdot c\}.\label{v:bracket}
\end{align}
Here one sums using $\sum\delta_i=\sum\gamma_i=0$ and uses Appendix~\ref{app:diagonal}. For~\eqref{v:bracket} evaluate the bracket of $V_0-\lambda D_0,V_1-\lambda D_1$ on $\log r$ before scaling. The derivatives of $\lambda$ give the left side after multiplication by $\epsilon^2$. The antisymmetric connection row is bounded.

\paragraph{Transport of the bracket.}
Use logarithms only through derivatives and positive-order series coefficients. Define
\[
 \begin{gathered}
 L=\log w,\qquad J=\log\frac{\epsilon}{nr^\tau},\qquad
 \omega=\frac1{ew},\quad \Lambda=h\omega,\quad m=\frac te,\quad
 H=(1+w)\Lambda,\\
 \mathcal D=D-\Lambda P_0,\quad
 u=P_0L,\quad v=P_0J,\quad d=aznL_\phi,\quad f=aznJ_\phi .
 \end{gathered}
\]
All these derivatives are bounded even if $w$ has a pole. Modulo $O(\epsilon)$, the two sums are
\begin{equation}\label{v:two}
             \mathcal D L=-H,\qquad \mathcal D J=(t+r)/e .
\end{equation}
Indeed the first sum uses $U_0\log t/w-(e/h)U_1\log t$, and the second uses $E_0/w-(e/h)E_1+\sum E_i$. Here
\[
 E_i=\delta_{i1}+P_iJ+j\epsilon c_i+O(\epsilon),\qquad \sum E_i=1+O(\epsilon).
\]
The possible large $c_0$ is divided by $w$ in each sum.

Define the residual and two coefficients by
\[
 \begin{gathered}
 B=H-\omega u,\qquad Y=Bv+mu,\qquad \mathcal R=f-Y,\\
 \sigma=1-3y-\Lambda(1-3x),\qquad \Delta=-y-\Lambda(1-x)+\omega u .
 \end{gathered}
\]
The reason for this choice is that modulo $O(\epsilon)$,
\begin{equation}\label{v:R}
 j\{(1+DJ)d_0/h-vd_1\}=\mathcal R,\qquad
 \mathcal D\mathcal R=(\sigma-B)\mathcal R+3\Delta Y .
\end{equation}
For the first identity insert the velocities from~\eqref{v:vel},
\[
 jd_0=-tu-eAJ-(t+r)(v-x),\qquad
 jd_1=-DL-N-DJ-(AJ-v+x)/w .
\]
The omitted $U_0t$ correction is $O(\epsilon tw)=O(\epsilon)$ since $tw=t^2/r=o(1)$. Use $AJ=Nv+xDJ-f$ and~\eqref{v:two}. For the second identity use $[D,P_0]=azn\partial_\phi$. Still modulo $O(\epsilon)$,
\begin{align*}
 \mathcal D u&=d+(\omega-m)u-\omega u^2,&
 \mathcal D v&=f+mu-\omega uv,\\
 \mathcal D d&=(\sigma+\omega-m-\omega u)d,&
 \mathcal D f&=\sigma f+(m-\omega v)d .
\end{align*}
In $\mathcal D(f-Bv-mu)$ the terms containing $d$ cancel, using $\mathcal D\omega=H\omega$ and $\mathcal Dm=-Hm$ to this precision. This proves~\eqref{v:R}. All differentiations here hold $r$ fixed, so these errors keep their orders.

\paragraph{Equal leading terms.}
Suppose $\rho=1$. Put $\nu=\operatorname{ord}_r t\in(1/2,1)$ and $\eta=\tau+\nu-1$. Now $1/w=o(1)$. Equation~\eqref{v:two} gives
\[
 [r^\nu]t=\sqrt N\,L_0/n,\qquad [r^\tau]\epsilon=nJ_0,
 \qquad DL_0=DJ_0=0,\qquad (jd_1)_*=y.
\]
The notation $[r^s]$ denotes extraction of a coefficient. Write $\mathcal G=(c_0/w)_*$. If $\mathbb C_0$ is the subfield of $D$ constants in the algebraic coefficient field, then
\[
                  \mathcal G=-1+\sqrt N\,G_1,\qquad G_1\in\mathbb C_0(n).
\]
In fact $C_0^*/t$ has constant term $-1$ apart from terms linear in the angular gradient with coefficients polynomial in the $q_i$. Each $\ell_i^*$ is $\sqrt N$ times an element of $\mathbb C_0(n)$ by the frame columns. The additional term $F_{\rm alt}X_0\log t$ has the same parity since $(X_0\log t)_*=A\log L_0-\nu A\log J_0/\tau$.

Keeping the large entry in~\eqref{v:bracket} gives
\begin{equation}\label{v:large}
 \mathcal R=\tau\epsilon w\{(1+y-D)\mathcal G+o(1)\}.
\end{equation}
Indeed $E_0-v=j\epsilon c_0+O(\epsilon)$, $(U_1 c_0/w)_*=(D-1)\mathcal G$, while $U_0c_1=O(1+\epsilon w)$. Thus even when $\eta\le0$ all omitted terms are $o(\epsilon w)$.

Since $\Delta_*=-y$ and $B_*=1$,~\eqref{v:R} gives $Y,f=O(r^\eta)$ and then the equation for $\mathcal D f$ gives $md=O(r^\eta)$, since $(m-\omega v)d=(Hmd-\omega dY)/B$ and $H_*=1$. Write $R_0,f_0,b_0$ for the coefficients at order $\eta$ of $\mathcal R,f,md$. As $\eta<\tau$, the preceding identities yield
\[
        DR_0=-3yf_0,\qquad Df_0=(1-3y)f_0+b_0,\qquad Db_0=-3yb_0.
\]
Solving from the right, $b_0=cN^{3/2}$, $f_0=c'nN-cN^{3/2}$, whence
\[
             R_0\in\mathbb C_0+\mathbb C_0 n^3+\mathbb C_0 N^{3/2}.
\]
But the $\sqrt N$ component in~\eqref{v:large} is $-\tau L_0J_0(1+y)\sqrt N$. This cannot be a constant multiple of $N^{3/2}$, since $n$ is transcendental over $\mathbb C_0$ and $1-n^2$ has a simple zero in $\mathbb C_0(n)$. This excludes equal leading terms.

\paragraph{Distinct leading terms.}
Now $w,w+1$ are units. Put $w=-p+qg/n$ and write $\ell=(g_*)_n$. The leading equations are
\begin{equation}\label{v:ric}
 \begin{gathered}
 (g_*)_\theta=0,\qquad \mathcal B g_*=\frac nN(1+g_*^2),\qquad
 \mathcal B J_*=0,\qquad (J_*)_\theta=\ell D J_*,\\
 \mathcal B=\frac{\partial_\theta+n\partial_\phi}{N}-g_*\partial_n .
 \end{gathered}
\end{equation}
Indeed the first is the horizontal equation for $\rho$. Then $P_0-w_*D=az\mathcal B$, and~\eqref{v:two} gives the next two. In particular the corrected equation for $g_* /(nN)=f_{\rm old}$ is
$\mathcal B f_{\rm old}+(1-2N)f_{\rm old}^2-N^{-2}=0$.
Using $Dw_*=az(\ell-g_*/n)$, we have
\[
 B_*=-D\log w_*,\quad \Delta_*=az\ell/w_*,\quad
 \mathcal R_*=az(\ell D J_*-(J_*)_\theta)=0,
 \qquad \tau(d_{0*}-w_*d_{1*})=az\ell .
\]
Here $\mathcal R=O(\epsilon)$ by~\eqref{v:bracket}--\eqref{v:R}.

We need the first explicit $\epsilon$ terms. In the following table only the part independent of the angular data is displayed:
\[
 \begin{array}{c|ccc}
 &0&1&2\\ \hline
 (c_i)_*&-w_*&-1&1+w_*\\
 (e_i'/r)_*&w_*&-w_*&0\\
 (I_i/y_i)_*&1-x&-y&-z^2 .
 \end{array}
\]
For example at zero angular gradient $B_{ij}=(2q_i-1)y_j$ for $i\ne j$ and $B_{ii}=2q_i y_i$. The rows follow by subtraction in Section~\ref{zero}. All other explicit first corrections, including $Q_i$, the linear coefficient in $\epsilon^2K_i$ and $P_i b_i'$, are linear in an angular insertion. This follows from Section~\ref{angtable}: use the moving angular basis $F,J_2F$, in which the frame coefficients are independent of $\phi$. The connection and the derivatives of angular parameters enter evaluated on $\xi_i$. Hessian and curvature terms in $K_i$ have degree zero in $M$.

In both arguments below a projection will remove those linear terms. We record the surviving correction once. Neither sum in~\eqref{v:two} has one, since $c_0/w_*-c_1$ and the sum of the last row vanish. The same holds for the velocities in~\eqref{v:R} since $e'_0=O(r)$ and $e'_1/t-c_1$ has zero constant part. In~\eqref{v:bracket} the entries $E_1/h,E_0$ acquire $-\tau\epsilon,-w_*\tau\epsilon$ and the right side gives $\epsilon Dw_*$. Hence, with $\epsilon_\tau=[r^\tau]\epsilon$, the explicit contribution to $[r^\tau]\mathcal R$ is
\begin{equation}\label{v:forced}
         \tau\epsilon_\tau\{Dw_*+az\ell\}
          =\tau\epsilon_\tau az(2\ell-g_*/n).
\end{equation}

\paragraph{The equator.}
At a place of the coefficient field over $n=0$, keeping both circles generic, equation~\eqref{v:ric} reads
\[
 Ng_*(g_*)_n=n((g_*)_\phi-1-g_*^2).
\]
A pole is impossible by orders. A positive order must be one with coefficient $\iota$, $\iota^2=-1$. Subtracting the exact solution $\iota n$ rules out a next term of order $s>1$, since its coefficient on the left is multiplied by $\iota(s+1)$ and that on the right is zero. Thus either $g_*$ is a unit there or $g_*=\iota n$.

First take the unit case. The regular equation for $g_*$ determines its series from its value at zero, with only even powers. Indeed $\partial_n$ lowers the first undetermined positive exponent by one, while $\partial_\phi$ preserves the filtration. The same applies to $H_0=\epsilon_\tau/n$, since~\eqref{v:ric} gives
\[
 N(g_*-n\ell)(H_0)_n=n(H_0)_\phi .
\]
It first forces $H_0$ to have order zero. Its initial value is independent of $\theta$ by the last differential equation in~\eqref{v:ric}, hence so is the whole series.

Use the reflection $(n,\theta,\phi)\mapsto(-n,-\theta,\phi)$. It fixes the derivations $A,D,P_i$ and reverses all $\xi_i=n_i A_i/\sqrt\beta$. Lift the reflection of the $\theta$ circle to the algebraic coefficient field at $n=0$, fixing the algebraic closure of the field of $\phi$ and the angular parameters. Use $\sqrt N$ with initial value one and extend $n\mapsto-n$ compatibly to fractional powers. Fix the powers of $r$. Each algebraic coefficient has finite orbit, since the square fixes the base field.

All coefficients of $g,\epsilon/(nr^\tau)$ below order $\tau$ are fixed. Indeed the equations with the explicit $\epsilon$ corrections omitted are invariant. At the first possible difference of positive order $\mu<\tau$, let $G,Z$ be the differences in $g,J$. The horizontal sum gives $G_\theta=0$. To see the absence of a parameter term, its left side is
\[
 \frac{X_0 w}{w(1+w)}-\frac{t d_1}{h}
              +\frac{(r-1)X_1 w}{h(1+w)}.
\]
Here $Tw$ and $d_0$ both have zero initial value, and~\eqref{v:vel} determines the velocities by a unit pivot. The leading equation is $Aw=(z^2-x)w-x$. Linearizing the first transport equation now gives
\[
           Ng_* G_n=nG_\phi-(2ng_*+N\ell)G .
\]
Every solution is regular and even by the same comparison at zero, so $G$ is fixed. A fixed difference must vanish by the finite orbit property in characteristic zero. With $G=0$, the second transport equation and $\mathcal R=O(\epsilon)$ give $\mathcal B Z=0$, $Z_\theta=\ell DZ$. As for $H_0$, this makes $Z$ regular, even and independent of $\theta$, so $Z=0$.

At order $\tau$ take half the difference with the reflected equations. Since $\epsilon_\tau=nH_0$ changes sign, the linear angular corrections cancel: each changes sign as a coefficient or a derivation by the frame table. The horizontal equation still gives $G_\theta=0$, the two sums still give $G=0$ and $\mathcal B Z=0$, and~\eqref{v:forced} gives
\[
                 Z_\theta-\ell DZ=\tau nH_0(g_*/n-2\ell).
\]
The equation $\mathcal B Z=0$ excludes a pole at $n=0$. At zero the last display makes the $\theta$ derivative of an algebraic function a nonzero constant in $\theta$. This is impossible since $\mathrm i s\partial_s$ has zero constant coefficient on every Puiseux series at $s=0$.

\paragraph{The two isotropic values.}
If $g_*=\iota n$, then $Dw_*=0$, $B_*=0$, $\Delta_*=\iota az/w_*\ne0$. Thus~\eqref{v:R} gives $Y,f=O(\epsilon)$, in particular $\epsilon_\tau$ is independent of $\phi$. At order $\tau$ take constant terms at $\exp(\mathrm i\phi)=0$ in a common Puiseux field. This operation kills $\partial_\phi$ and commutes with $\partial_\theta,\partial_n$. Each linear angular correction has only the first azimuth harmonics, since $w_*,\epsilon_\tau$ are independent of $\phi$ and each angular insertion contains one factor of $F$ or $J_2F$. Thus the two transport equations have zero mean error at this order. Their differentiated errors also have zero mean. All multipliers in their use in~\eqref{v:R} have $\phi$-independent initial values.

Write $\overline R$ for the constant term of $[r^\tau]\mathcal R$. Since $f=aznJ_\phi$, the corresponding term in $Y$ is $-\overline R$. As $\mathcal R,Y=O(\epsilon)$,~\eqref{v:R} and~\eqref{v:forced} now give
\[
 \mathcal D_*\overline R=(\sigma_*-3\Delta_*)\overline R,\qquad
 \overline R=\tau\iota az\,\epsilon_\tau\ne0 .
\]
Yet $\mathcal D_*J_*=0$ and $\mathcal D\log(azn)=\sigma$, so the second expression has logarithmic derivative $\sigma_*$. This is the required contradiction in both cases. Hence $M$ is bounded and the indicated representative exists.
\end{proof}

\section{The three roots at a vertex}\label{amp}
In two of the vertex cases a horizontal logarithmic derivative has a pole. We will use it to restrict the equations to the residue field and then let the three roots coalesce. All letters in the root frame are local.

\subsection{Exact and residual equations}
Choose a nonisotropic simple root and use its unit covector as first direction of an orthonormal frame $e_1,e_2$. Set
\[
 C=b(a,1,0,1+r),\quad r=k/b^2,\quad e=1-r,\quad z=et-a,\quad g_*=1-tz .
\]

Then $be(a^2+4e)\ne0$ by simplicity and $k\ne0$. Write $X=H_{e_1}$, $Y=H_{e_2}$, $\lambda=W_{1222}/Q_{1222}$, $F_i=V_{e_i}-\lambda H_{e_i}$. The chart requires $Q_{1222}\ne0$ in the field. The rotation rates $\langle\nabla e_1,e_2\rangle$ for $X,Y,F_1,F_2,H_\circ$ are $tp,p,bs,0,0$. This follows by differentiating $C_{122}=0$, with $p=Q_{1222}/(be)$, $t=Q_{1122}/Q_{1222}$. Use
\[
 \begin{gathered}
 D=Y/p,\qquad \mathcal X=X/p,\qquad U=F_1/b,\quad V=F_2/b,\\
 J_*=Dp/p,\quad \varkappa=1/b^2 .
 \end{gathered}
\]
\[
 l=\dd k(e_1)/b^3,\quad m=\dd k(e_2)/b^3,\quad
 (d,f,h)=(k_{;11},k_{;12},k_{;22})/b^4 .
\]
\[
 u=-l/e,\quad f_0=((z-3t)l+(1+at)m)/e,\quad
 H=X\lambda/b=et(1+s)+\alpha .
\]
\[
 S=Y\lambda/b-1-s,\quad T=pF_2\lambda/b^2,\quad N=pF_1\lambda/b^2 .
\]

We write $x=\alpha$ below. Since $r$ fixes $b$ up to sign, and $l/m$ fixes the frame up to finitely many choices for nonisotropic gradient, $r,a,l/m$ are independent at the generic frame. In particular $G=(2+r)l-am\ne0$.

The bracket table at $S=T=0$ is
\[
 \begin{aligned}
 [Y,X]&=tpX+pY,\\
 [Y,F_1]&=pF_2,\qquad
 [Y,F_2]=-pF_1+\{b(1+r)-Y\lambda\}Y+H_\circ,\\
 [X,F_1]&=tpF_2+(ba-X\lambda)X+b(1-s)Y+H_\circ,\\
 [X,F_2]&=-tpF_1+bX-(X\lambda)Y,\\
 [F_1,F_2]&=-bs F_1-(F_1\lambda)Y,\qquad
 [H_\circ,F_j]=0 .
 \end{aligned}
\]

Away from that locus the right side of $[Y,F_1]$ has the additional term $-bSX$, and $[F_1,F_2]$ the term $(F_2\lambda)X$. Keep $Y\lambda=b(1+s+S)$ in $[Y,F_2]$. These follow by differentiating the coefficients of $V-\lambda H$ in \eqref{h:eq:mix}. The horizontal symmetry and the rotation and $b$ components of $[Y,X]$ give
\[
 \begin{gathered}
 \mathcal X b=b,\quad D b=zb,\quad
 \mathcal X r=-2r,\quad D r=-2rz,\quad D a=4+a(t-z),\\
 Q/(bp)=(\mathcal X a+a-3t,\ 1+at,\ et,\ e,\ ez).
 \end{gathered}
\]
\[
 \begin{aligned}
 \mathcal Xp/p&=tJ_*+Dt-1-t^2,\\
 [D,\mathcal X]&=(t-J_*)(\mathcal X-tD)+(Dt)D,\\
 \mathcal X z&=(J_*-t)g_*-zDt .
 \end{aligned}
\]

The two equations for $\dd_\Sigma k$ give entries $1112,2222$ of $W-\lambda Q$ and the alternating equation determines entry $1111$, giving
\[
 \begin{aligned}
 W&=\lambda Q+(1+s)Z+b^2\Pi,\\
 Z/b^2&=(a^2+1-4r,\ a,\ e,\ 0,\ e^2),\qquad
 \Pi=(f_0,u,0,0,m).
 \end{aligned}
\]

Set $\eta=\mathcal Xs-g_*(1+s)$, $j=Ds$ and $u_1=\mathcal Xu+2u=-(tm-l)/e+2rl/e^2$. With final slots $111,122,222$, the horizontal curl is obtained by adding the column $-S(Q_{1111},Q_{1122},Q_{1222})^t/(bp)$ to the left side of
\[
 \begin{pmatrix}
  1+at & a& -(a^2+1-4r)\\
  e&0&-e\\
  ez&e^2&0
 \end{pmatrix}
 \begin{pmatrix}\alpha\\\eta\\j\end{pmatrix}
 =
 -\begin{pmatrix}
  u_1+tf_0-D f_0-2zf_0+4u\\
  -tm-2u\\-tl
 \end{pmatrix}.
\]

In particular the last two rows control $\mathcal Xs,H$ from $Ds,S$ at bounded $t$. The angular cubic derivative $(sZ+b^2\Pi)_i$ gives
\[
\begin{array}{c|cc}
 &U&V\\ \hline
 b &ub&esb\\
 r &(1+r)l/e&m-2res\\
 a &s(a^2+4e)+f_0-au &u+ars\\
 l &d+sm-3lu & f-3esl\\
 m &f-sl-3mu& h-3esm
\end{array}
\]

Using the brackets on the rotation angle, with curvature term $-K/b^2=r-\varkappa$ in the angular rotation equation, and on $b$, gives
\[
 \begin{aligned}
 R_U=U\log p&=zs+Ds+tS,\quad R_V=V\log p=2s-r+S,\\
 Ut&=2s-1+\mathcal Xs-(a-H)t-tR_U,\quad Vt=H-t(e+s+S),\\
 Vs&=rs^2+N-tT+\varkappa-r,\quad
 Us=(-su-Nz+T+Vu-sUe)/e,\\
 [D,U]&=V+R_U D-zU-S\mathcal X,\qquad [D,V]=-U+sD-zV,\\
 [U,V]&=-rsU-ND-uV+T\mathcal X.
 \end{aligned}
\]

The bracket identities displayed here act on radial invariants. In the last angular equation the term $-tT$ in $Vs$ comes from the rotation of $X$.

The horizontal action on the gradient is $Dl=m-3zl$, $Dm=-l-3zm$.
In particular, whenever $S,T$ and $S Q_{1111}/(bp)$ have zero residue and $D,U,V$ preserve orders, the last two curl rows on bounded entries give, with $x=\alpha$,
\[
 \eta=tl/e^2-zx/e,\qquad j=x-tm/e+2l/e^2,\qquad \mathcal Xs=g_*(1+s)+\eta .
\]
Here $\mathcal Xs$ denotes the residue of the indicated derivative. The derivation $\mathcal X$ itself need not preserve orders.

\subsection{A common obstruction for the root equations}\label{rootslope}
\begin{lem}\label{lem:root-obs}
Work in an algebraic extension of the generic frame field. The residual root equations above with $S=T=0$ and with the $S Q_{1111}/(bp)$ term zero in the first curl row are incompatible with
\[
                   VN=\{e+2(1+r)s\}N .
\]
\end{lem}
\begin{proof}
We use a place where the two roots of a quadratic factor approach the distinguished root. Adjoin $q$ with $q^2=e$ and set
\[
  a=q y,\quad \tau=qt,\quad \sigma=q^3s/l,\quad
  \chi=q^4 x/l,\quad \nu=q^6N/l^2,\quad
  Z=\tau-y,\quad Y=y^2+4 .
\]
Thus $z=qZ$. Expand at $q=0$ keeping $y$ and the rotation free. This is possible since $a,r$ and the rotation are independent over the angular field. Here $b^2=k/(1-q^2)$ is a unit and $l$ is a unit at a general rotation. All variables may have fractional orders. Set
\[
       \widehat D=qD,\qquad \widehat V=q^3 V/l,\qquad
       \widehat U=q^4 U/l .
\]
This calculation takes place in the field obtained after
restriction at the vertex. The new valuation measures order
in $q$ on this field. The two needed columns of the frame table are
\[
 \begin{array}{c|cc}
   &\log q&y\\\hline
 \widehat D&rZ&Y\\
 \widehat V&r\sigma-qm/(2l)&-1+qym/(2l).
 \end{array}
\]
On the angular point and rotation these two fields have bounded coefficients tending to zero. In particular $\widehat V$ has bounded coefficient projection at fixed $q$, regardless of the size of $\sigma$.

First $\sigma$ is bounded. Indeed, with $L_V=\widehat V\log l=q^3 f/l^2-3q^2\sigma$ and $Q_V=\widehat V\log q$, one has
\[
 \begin{aligned}
 \widehat V\sigma&=r\sigma^2+\nu+q^6(\varkappa-r)/l^2+(3Q_V-L_V)\sigma,\\
 \widehat V\nu&=\{q^3 e/l+2(1+r)\sigma+6Q_V-2L_V\}\nu .
 \end{aligned}
\]
If $\sigma$ has pole order $p>0$, the first equation gives $\nu\sim-(p+4)\sigma^2$. In the second equation the leading terms, divided by
$\sigma\nu$, give $-2p=10$. Thus $\sigma$ is bounded. The first
equation now bounds $\nu$, since $\widehat V\log q$ is bounded.

For $\tau$ the two equations for $Vt,Ds$ give the exact identities
\[
 \widehat V\tau=\chi-\frac{qm}{2l}\tau,\qquad
 \widehat D\sigma=\chi+2-\frac{qm}{l}\tau+
                         \left(3Z-\frac{qm}{l}\right)\sigma .
\]
The first curl row, multiplied by $q^4/l$, has the form
\[
 (3+O(q))\widehat D\tau+rY\chi+
          8+10y\tau-12\tau^2+\sum_{j=0}^2 O(q)\tau^j=0 .
\]
To compute the orders for possibly unbounded $\tau$, use
\[
  q^3 f_0/l=-3\tau+q^2Z+q(1+y\tau)m/l,\quad
  q^4 j/l=\chi+2-qm\tau/l,\quad
  q^5\eta/l=\tau-Z\chi .
\]
In $q^4 Df_0/l$ differentiate the first expression by $\widehat D$ and add $(\widehat D\log l-3rZ)$ times that expression, with $\widehat D\log l=qm/l-3q^2 Z$. These substitutions give the displayed row, the coefficient of $\widehat D\tau$ being $3-q^2-qym/l$. If $\tau$ has pole order $p>0$, then $\chi=O(\tau)$ by $\widehat V\tau$ and $\widehat D\tau\sim-p\tau^2$. The row would require $-3p=12$. This proves boundedness of all four normalized scalars.

Now $\widehat D\log q$ and $\widehat V\log q$ are bounded.
The table for $Ur$ gives $\widehat U\log q\to-1$ and the
formula for $Ua$ gives $\widehat U y\to y-3\tau$. Its rotation
coefficient $q\sigma$ tends to zero. The hypotheses of
Lemma~\ref{lem:filtration} therefore hold for all three fields.
On the residue field the three derivations act as $Y\partial_y,-\partial_y,(y-3\tau)\partial_y$, respectively. From $Ut$ one obtains $\widehat U\tau\to-2\tau-Z\chi$ by $q^5\eta/l=\tau-Z\chi$ and $q^4j/l=\chi+2+O(q)$. Denote residues by the same letters, and let prime denote $\partial_y$. Since $\chi=-\tau'$, the two equations for $\tau$ become
\[
       (2\tau-y)\tau'=\tau,\qquad Y\tau'+4+5y\tau-6\tau^2=0 .
\]
Eliminating $\tau'$ gives $(y-3\tau)(\tau^2-y\tau-1)=0$. The first factor contradicts the first equation. Thus
\[
 y=\tau-\tau^{-1},\quad \tau'=\frac{\tau^2}{1+\tau^2},\quad Z=1/\tau .
\]
The remaining three rows read
\[
 \tau(1+\tau^2)\frac{\dd\sigma}{\dd\tau}
       =3\sigma+\tau(2-\tau'),\qquad
 \nu=-\sigma'-4\sigma^2,\qquad \nu'=-10\sigma\nu .
\]
The residue field is algebraic over the field generated by $\tau$ over the angular and rotation parameters. The relation $y=\tau-\tau^{-1}$ makes $\tau$ nonconstant.
At any place above $\tau=0$, normalize order by
$\operatorname{ord}\tau=1$. The first equation forces $\sigma\sim-\tau$. Indeed a lower exponent would have to equal three. Hence $\nu\sim-3\tau^2$. The two sides of the last equation have leading terms $-6\tau^3$ and $-30\tau^3$, a contradiction.
\end{proof}

\section{Two vanishing entries at a vertex}\label{vertex}

\begin{lem}[Contact at a vertex]\label{lem:curve-contact}
Suppose $a_i$ is a unit at a vertex of $\Gamma$ and write $y=a_j/a_i$, $v=a_k/a_i$ for the two vanishing coordinates. Then $y$ and $v$ have the same order and $v-y=O(y^2)$.
\end{lem}

\noindent\emph{Proof of Lemma~\ref{lem:curve-contact}.}
Order $y,v$ so that $v=O(y)$. In this section we prove $v-y=o(y)$, which gives equal orders and equal leading coefficients. Section~\ref{equal} strengthens this to second-order divisibility.

Write $a_m^{\rm ax}$ for the three entries to distinguish them from the unit-frame scalar $a$. We first exclude
\[
 (a_i^{\rm ax},a_j^{\rm ax},a_k^{\rm ax})=A_0(1,y,v),\qquad
 v=O(y),\qquad v-y\asymp y.
\]

Put $\rho=\operatorname{ord}_y v\ge1$ and
\[
 E_m=D_m/A_0,\qquad h_m=E_m\log A_0,\qquad b_m=E_m\log y.
\]

The frame projection of $E_i$ is $O(y)$, the others are bounded. The diagonal equations and closedness give
\[
 h_i=q_i(y+v-yv),\quad h_j=q_j(1+v-v/y)-b_j,\quad
 h_k=q_k(1+y-y/v)-E_k\log v,\quad E_i h_j=E_j h_i .
\]

For the last identity one uses the flat horizontal derivatives of a scalar and the symmetry of the horizontal derivatives of the axes with distinct indices.
The valuation is taken over the general frame. If $b_j$ is bounded
there are two possibilities. Either $\rho>1$ and $v/y$ has zero
residue, or $\rho=1$ and $v/y$ has residue different from both
zero and one. A pole of $b_j$ will be treated independently of
$\rho$. In passing between the two frames we use the following
consequence of Lemma~\ref{lem:filtration}. If $D$ has bounded coefficient part at fixed $y$, write
\[
 D=D|_y+(D\log y)y\partial_y .
\]
For $z=y^c z_*$ with $c\ne0$ and $z_*$ a unit, one has
$D\log z=(c+o(1))D\log y+O(1)$. Thus boundedness of $D\log z$
is equivalent to preservation of orders by $D$. The coefficient
derivations extend over the algebraic coefficient field by
separability.

Relabel $i=1,j=0,k=2$, take the $i$ axis along $e_2$ and use Section~\ref{amp}. If $\xi_1=\gamma e_2,\xi_0=\alpha e_1+\nu e_2$, direct insertion gives
\[
\fitmath{\nu/\gamma=-q_0/(1-q_1),\quad
 \beta\gamma^4 Q_{2222}=-q_1(q_0a_2^{\rm ax}+q_2a_0^{\rm ax}),\quad
 \beta\alpha\gamma^3 Q_{1222}=\frac{q_0q_1q_2}{1-q_1}(a_2^{\rm ax}-a_0^{\rm ax}).}
\]

Together with $Q_{2222}=eQ_{1122}-aQ_{1222}$ this makes $t$ an invertible affine change over the frame of $a_0^{\rm ax}/(a_2^{\rm ax}-a_0^{\rm ax})$. Put $A=Xa,P=p/A,Z=X/A,B=Y/A$. The residue of $Q/A_0$ has only slot $1111$ nonzero, so $A/A_0$ is a unit, $P\asymp y$ and $t$ is bounded. The representative in the root gauge is bounded. Indeed from a bounded representative solve the $1111,1122$ entries for the relative translation times $A$ and for $s$ using the quartic expansion in Section~\ref{amp}. The first column is $Q/A$, the second $Z_{\rm quartic}/b^2$ with $1122$ entry $e$. This gives an invertible residue matrix. In particular $U,V$ have bounded frame projection.

\subsection{Order preservation in the two root frames}
If $b_j$ has a pole, then $h_j\sim-b_j$. In $E_i h_j=E_j h_i$ the fixed-$y$ part of the left side and the entire right side are $O(y b_j)$. As $y\partial_y h_j$ has the same order as $b_j$, we get $b_i=O(y)$. Thus $D=Y/p$ preserves orders, including bounded $J_*=D\log p$, since $p/A_0$ has order one and $h_i=O(y)$. Here $Z$ is a unit multiple of $E_j$ plus a bounded multiple of $E_i$. In particular $Z\log y$ has a pole. The horizontal identity
\[
              Zz=P\{(J_*-t)(1-tz)-zDt\}
\]
bounds $Zt$ by $Za=1$, $Zr=-2rP$ and $z=et-a$. Also $Bt$ is bounded.

If $b_j$ is bounded, then $h_i,h_j$ are bounded and
$h_k=-h_i-h_j$. Since $E_k\log v=(\rho+o(1))b_k+O(1)$, the
diagonal for $h_k$ gives
\[
 (\rho+o(1))b_k=-q_k y/v+O(1),\qquad b_i=-b_j-b_k .
\]
For $\rho=1$ both $b_k$ and $b_i$ are bounded. In this case $Z,B$ preserve orders. For $\rho>1$ one has $b_k\sim-q_k y/(\rho v)$ and $b_i\sim q_k y/(\rho v)$. In this last case adapt the root frame to the $j$ axis. Then $p/A_0$ is a unit, $D$ preserves orders and $\mathcal X\log y$ has a pole of order $\rho-1$. Both $t$ and $\mathcal Xa$ are bounded by the components of $Q/(bp)$.

We examine the action of $U,V$ in both frames. Write $t_\Delta,r_\Delta,\lambda_\Delta$ for the variables $t,r,\lambda$ of Section~\ref{zero}, and $X_m^\Delta=D_m/A_\Delta$. Evaluating $W_{1222}/Q_{1222}$ in the two frames gives
\[
 A_\Delta(\lambda-\lambda_\Delta)
   =F\, t_\Delta/r_\Delta\quad (i\text{ axis}),\qquad
 A_\Delta(\lambda-\lambda_\Delta)
   =F(1+t_\Delta)/(r_\Delta-1)\quad (j\text{ axis}).
\]
For instance, for the $i$ axis take the ratio of the entries $0111+q_0(1111)/(1-q_1)$ of the two quartics in axis coordinates. Both shifts are bounded after scaling. The terms $C_m^*$ of \eqref{eq:two-speeds} are $O(y)$ by substitution of $t_\Delta=r_\Delta=0$. For the $i$ axis,
\[
 (V_m-\lambda D_m)\log r_\Delta
      =F X_m^\Delta(t_\Delta/r_\Delta)+C_m^*/r_\Delta .
\]
The ratio is affine in the root parameter $t$ over the frame. The bounded derivatives $Zt,Bt$ and the bounded frame projections show that the right side is bounded. For the $j$ axis put $c_\Delta=t_\Delta+r_\Delta\asymp v$. Then
\[
 (V_m-\lambda D_m)r_\Delta=
       F\frac{c_\Delta X_m^\Delta t_\Delta-(1+t_\Delta)X_m^\Delta c_\Delta}
                    {r_\Delta-1}+C_m^* .
\]
Here $t_\Delta\asymp y$ and $c_\Delta\asymp v$.
The fixed-$y$ derivatives preserve order, and the Euler multipliers
are $O(y/v)$. Hence $X_m^\Delta t_\Delta=O(y^2/v)$ and
$X_m^\Delta c_\Delta=O(y)$. Multiplication by $c_\Delta$ in the
first term gives $O(y^2)$. The right side is $O(y)$. In both frames $r_\Delta\asymp y$, so the angular fields preserve orders.

\subsection{A logarithmic derivative detects both singular cases}
Suppose either $b_j$ has a pole or $b_j$ is bounded and $\rho>1$. In the respective root frames $D,U,V$ preserve orders, $s,t$ are bounded, and $L=\mathcal X\log y$ has a pole. Moreover
\[
                          \mathcal Xa=o(L).
\]
Indeed in the first case $\mathcal Xa=1/P$ and $L=(Z\log y)/P$, and in the second $\mathcal Xa$ is bounded. Apply the brackets $[D,U]$ and $[U,V]$ of Section~\ref{amp} to $\log y$. All derivatives by these three fields of bounded functions remain bounded. Using $R_U=zs+Ds+tS$ gives
\[
  SL=O(1)+O(S),\qquad TL=O(1)+O(N).
\]
Dividing by $L$ absorbs the term $O(S/L)$, so $S=O(1/L)$.
Since $N=Vs-rs^2+tT-\varkappa+r=O(1)+O(T)$, the second estimate
similarly gives $T=O(1/L)$ and $N=O(1)$. The $Vt,Ut$ equations now bound $H,\mathcal Xs$. In particular $S Q_{1111}/(bp)=S(\mathcal Xa+a-3t)=o(1)$. Hence the three curl equations restrict to the residue field without correction. Finally, the bracket $[F_1,F_2]$ on $\lambda$ gives
\[
 UT+(2u-R_U)T-VN-(2es-R_V)N=-(1+2s+S)N+TH.
\]
Here $T=O(1/L)$ has strictly positive order, and $U$
preserves the maximal ideal of the valuation ring. Hence $UT$
has zero residue. We get $VN=(e+2(1+r)s)N$ there. This contradicts Lemma~\ref{lem:root-obs} and excludes both alternatives.

\subsection{Equal orders with distinct leading coefficients}
It remains here to treat $\rho=1$ with $b_j$ bounded. Use the original $i$ axis, $f_a=Da=4+a(t-z)$, and $Za=1,Ba=P f_a$. The three brackets $[Y,X],[X,F_1],[Y,F_1]$ on $a$ give
\[
 \begin{aligned}
 B\log A&=Z(P f_a)+P f_a Z\log A+P(t+P f_a),\\
 U\log A&=Z(Ua)+P Ua-Pt Va-(a-H)-(1-s)P f_a,\\
 S&=U(P f_a)+P f_a U\log A+P Va-B(Ua)-Pz Ua.
 \end{aligned}
\]

All terms in the second row other than $H$ are bounded, since $U,V$
preserve orders and $Z$ does also in this case. Hence
$U\log A=H+O(1)$ and the third row gives $S=O(1)+O(P)H$.
Substituting $H=Vt+t(e+s+S)$ gives a unit pivot $1+O(P)$.
Thus $S,H,U\log A$ and $R_V$ are bounded. Now $P$ has order
one, so $U\log P$ is bounded by order preservation. It follows that
\[
 R_U=U\log A+U\log P=O(1),\qquad
 Ds=R_U-zs-tS=O(1).
\]
The $Ut$ equation gives bounded $\mathcal Xs$, hence $Zs=O(P)$.
The rotation bracket gives
\[
 Z\log A+Z\log P=t(B\log A+B\log P)+Bt-P(1+t^2)
\]

Together with the first row the pivot is $1-tP f_a$, a unit. Hence $Z\log A$ is bounded and $B\log A=O(P)$. On the frame residue $Z$ varies only $a$, whereas $B$ is zero. Thus the residue of $s$ is independent of $a$, $B(Ua)=o(1)$, and $S=o(1)$. More explicitly, $[U,V]a$ and $Vs$ take the form
\[
 T/P-f_aN=[U,V]a+rs\,Ua+u\,Va,\qquad
 N-tT=Vs-rs^2-\varkappa+r .
\]
Both right sides are bounded and $1-Ptf_a$ is a unit. Thus
$N=O(1)$ and $T=O(P)$.

In the residue field we have
\[
 Vs=rs^2+N+\varkappa-r,\qquad
 Us=\frac{5\delta l s-\delta f+lm}{\delta^3}+\frac{Nz}{\delta},\quad
 \delta=r-1.
\]

Here $f=k_{;12}/b^4$. On functions independent of $a$ the angular actions use only $b,s$, angle and angular parameters. Thus $N,Nz$ are both independent of $a$.

\paragraph{One place for both angular equations.}
Keep the rotation free and take a place above $\delta=r-1=0$.
Write
\[
 L=k_1/k^{3/2},\quad M=k_2/k^{3/2},\quad
 F=k_{;12}/k^2,\quad G=k_{;22}/k^2,\quad A=k_{;11}/k^2.
\]
Choose the square root so $l=Lr^{3/2},m=Mr^{3/2}$.
Put $W=\delta s$, $n=\delta^2 N$, $c=\varkappa-r$. The bracket on
$\lambda$ gives $VN=\{e+2(1+r)s\}N$ as above. Thus
\begin{equation}\label{eq:verticalplace}
\begin{aligned}
 V\delta&=m+2rW,& \delta U\delta&=-(1+r)l,\\
 \delta VW&=mW+3rW^2+n+\delta^2 c,\\
 \delta Vn&=\{2m+(2+6r)W-\delta^2\}n,\\
 \delta^2 UW&=(4-r)l W+lm-\delta f+nz .
\end{aligned}
\end{equation}
For instance $u=l/\delta$ and $e=-\delta$ give
\[
 Vu=\frac{f+3Wl}{\delta}-\frac{l(m+2rW)}{\delta^2},\qquad
 \delta^2UW=\delta^2s\,U\delta+\delta^3 Us .
\]
Inserting these in the equation for $Us$ gives the last row.
For the preceding row use
$\delta Vn=(2V\delta+\delta e+2(1+r)W)n$.
Work in the subfield independent of $a$ after the first
restriction. At fixed $\delta$ the coefficient action of $V$ is
bounded already. Its base velocity is $1/b$ in the second
parallel direction, its rotation velocity is zero and $b$ is a
unit. The quantity $W$ enters its parameter velocity
$V\delta=m+2rW$. At a pole of order $p>0$ in $W$, the leading
term of $\delta VW$ is $-2pW^2$. This gives
$n\sim-(2p+3)W^2$ and then $-4p=8$ from $\delta Vn$.
A pole of $n$ alone is impossible by the $W$ equation.
Now $\delta U$ has bounded coefficient action as well, since its
rotation velocity is $W$. Both $\delta V$ and $\delta^2 U$ have
bounded logarithmic speed and positive-order coefficient action.
They therefore annihilate residues of bounded series in this
subfield. With subscript zero
denoting residue, \eqref{eq:verticalplace} yields
\[
 n_0=-W_0(M+3W_0),\qquad (2M+8W_0)n_0=0,\qquad
 [nz]_0=-L(3W_0+M).
\]
The last equality concerns the product, whose boundedness follows
from the last row, even when $z$ is unbounded.

Suppose $n\ne0$, so $z$ too is independent of $a$. The useful
direction is $X=\delta U-zV$. Before restriction the two mixed
brackets on $\log b$ give
\[
 \begin{aligned}
 Uz&=-es-zDs-sz^2-m/e+2lz/e^2+S(1-tz),\\
 Vz&=u+rsz+eDs .
 \end{aligned}
\]
Eliminate $Ds$ and restrict to get
\[
 \delta Xz=\{\delta^2-(1+2\delta)z^2\}W+\delta m+lz .
\]
The residue $W_0$ cannot vanish. Otherwise $n_0=0$ and $nz\to-LM$,
so $z$ has a pole of order $p>0$. Dividing the last equation by
$z^2$ would give $pM=0$, since $X\delta=-(1+r)l-z(m+2rW)$.
If $W_0=-M/3$, then $V\delta$ has residue $M/3$. The logarithmic
equation for $n$ gives $(M/3)\operatorname{ord}_\delta n=-2M/3$,
contrary to boundedness. Hence $n_0\ne0$, and the three residue equations give
\[
 W_0=-M/4,\qquad n_0=M^2/16,\qquad z_0=-4L/M .
\]
Both $W-W_0$ and $n-n_0$ are $O(\delta)$. For a first correction
of degree $0<p<1$, the two $V$ equations have coefficient matrix
\[
  \begin{pmatrix} (p+1)M/2&-1\\-M^2/2&pM/2\end{pmatrix},
  \qquad \det=M^2(p-1)(p+2)/4 .
\]
The last equation of \eqref{eq:verticalplace} gives
$z-z_0=O(\delta)$ as well.

The product $Wz$ now removes the remaining unknown $n$. Write
$T_*=(Wz-l)/\delta$. The constant terms of $Wz-l$ and
$X\delta=-(1+r)l-z(m+2rW)$ vanish. Hence $T_*$ is bounded,
$X\delta=O(\delta)$, and $X$ preserves orders. We obtain
\[
 \begin{aligned}
 XW&=-(4l+3rT_*)W-mT_*-f-z\delta c,\\
 XT_*&=W^2-z^2c-d-5Wz T_*-(4-2r)T_*^2 ,
 \end{aligned}
\]
where $d=k_{;11}/b^4$. To see the cancellation, form
$\delta XW=\delta^2UW-z\delta VW$ in \eqref{eq:verticalplace}.
The terms $nz$ cancel and $l=Wz-\delta T_*$. For the second row use
\[
 \delta XT_*=zXW+WXz-Xl-T_*X\delta,\qquad
 Xl=\delta d+Wm-3l^2-zf-3Wzl.
\]
Substitution of $\delta Xz$ cancels the constant terms and leaves
$\delta$ times the second right side.
On angular coefficients and rotation the induced field is
$X_0=-(M/4)J+(4L/M)\nabla_2/\sqrt k$ with $J$ the rotation
derivative. The first row, applied to $W_0$, gives
\[
 (T_*)_0=-7L/4-4F/M+4LG/M^2 .
\]
The second row is therefore an identity in the rotation alone
over the angular field. Evaluate it at $L=0$, where $M\ne0$.
Since $JL=M$, $JM=-L$ and $JF=G-A$, it gives
\[
 -A+7M^2/16=-A+M^2/16-32F^2/M^2 .
\]
This would give $256F^2+3M^4=0$. This evaluation was made after eliminating
the unknown coefficients, so only the frame identity is specialized.
In the real frame with $k_1=0$, the entries $F$ and $M^4$ are
real with $M^4=k_2^4/k^6>0$. The displayed sum cannot vanish,
even if the chosen square root of $k$ is nonreal.

Consequently $n=0$ identically. The product equation gives
$W_0=-M/3$ since $L\ne0$ at a general rotation. In the $VW$ row
a first correction of degree $0<p<1$ would give $pM/3=-M$.
Write $W=-M/3+\delta x+o(\delta)$ and use
\[
 \begin{gathered}
 (l,m)=(1+3\delta/2)(L,M)+O(\delta^2),\\
 [VM]_0=G-3M^2/2,\qquad [\delta UM]_0=-W_0L,\qquad
 [\delta U\delta]_0=-2L .
 \end{gathered}
\]
The identity for $\delta UM$ uses $JM=-L$ and the rotation velocity
$\delta s=W$. Taking the coefficients of $\delta$ in the two
residuals of \eqref{eq:verticalplace} gives
\[
\begin{aligned}
 [\delta^1](\delta VW-mW-3rW^2-\delta^2 c)
       &=(2M^2+4Mx-G)/3=0,\\
 [\delta^1](\delta^2UW-(4-r)lW-lm+\delta f)
       &=-(35LM+90Lx-18F)/18=0 .
\end{aligned}
\]

Elimination gives $20LM^2-45LG+36MF=0$. At rotations with $k_2=0$ and $k_1=0$ the transverse and mixed Hessian entries in the gradient frame vanish respectively. Inserting the remaining longitudinal entry in the same rotation identity yields
\[
                    \nabla^2 k=\frac{20}{9k}dk\otimes dk .
\]

This is impossible by the rotation argument in
Appendix~\ref{app:rotation}.

\section{Second-order divisibility at a vertex}\label{equal}
We have reduced the vertex analysis to $v-y=o(y)$. We prove
\[
                     v-y=O(y^2).
\]

The root quotient used in Section~\ref{vertex} now has a small denominator. Use the same $i$ axis with rotation angle $\theta$ and instead put
\[
  \begin{gathered}A=Xa,\quad q=X\theta,\quad p=Y\theta,\\
  \eta=q/A,\quad w=p/q,\quad Z=X/A,\quad B=Y/A,\quad E=X/q,\quad D=Y/q .\end{gathered}
\]

Thus $Q_{1122}=beq,Q_{1222}=bep$, and the two independent combinations of small entries give $\eta\asymp y$, $w\asymp(v-y)/y$. If $v-y$ vanishes identically there is nothing further to prove.
Otherwise $v-y=o(y)$ gives $\operatorname{ord}_\eta w>0$.
Failure of second-order divisibility is precisely
$w\asymp\eta^\chi$ with $0<\chi<1$. Assume this and expand
in $\eta$. In this section $\chi$ is the contact exponent,
and $\varkappa=1/b^2$ retains its meaning from Section~\ref{amp}.
In particular $\eta=o(w)$ and $v-y$ has order $1+\chi<2$ in
$y$, precisely the hypothesis of Lemma~\ref{lem:curve-bounded}.

\subsection{A bounded choice of translation}
Put $F_i=V_{e_i}-\lambda H_{e_i}$, $U=F_1/b,V=F_2/b$ and choose $\lambda$ so that $Ua=0$. Since $A=Xa$ and $A/A_0$ is a unit, Lemma~\ref{lem:curve-bounded} gives bounded projections on frame and angular variables. Set $s=U\theta,c=V\theta,H=X\lambda/b,S=Y\lambda/b-1-s$. In Section~\ref{amp} replace the old $t,s$ by $1/w,s-c/w$ and add $cX/p,cY/p$ to the two normalized angular derivatives. Solving $Ua=0$ gives
\[
\begin{aligned}
 f&=Da=ar+(4+a^2)w,\quad z=D\log b=e-aw,\quad E\log b=w,\\
 C_0&=((2+r)l-am)/e,\qquad g=Va=u+ars+(4+a^2)c,\\
 U\log b&=u+c,\qquad V\log b=e s-ac,\\
 c&=\eta\frac{C_0-w\{s(a^2+4e)+(-al+m)/e-au\}}{1-\eta(a^2+4e)}.
\end{aligned}
\]

Here $u=-l/e,e=1-r$. The bracket $[Y,X]=qX+pY$ on rotation and on $b$ gives
\[
 \begin{aligned}
 B\log q-wZ\log q-Zw&=\eta(1+w^2),\\
 w B\log q+B w-z Z\log q-Zz&=\eta w(1+z).
 \end{aligned}
\]

If $b_j$ has a pole, the proof of $b_i=O(y)$ in Section~\ref{vertex} still applies. Thus $B\log q,B\log w=O(\eta)$. With $Zz=2r\eta w-w-aZw$ the system for $Z\log q,Zw$ has matrix
$\left(\begin{smallmatrix}-w&-1\\-z&a\end{smallmatrix}\right)$
of determinant $-aw-z=-e$. The right sides are $O(\eta)$ and $O(w)$,
respectively, so $Zw=O(w)$. But $Z\log y$ has a pole and $y\partial_y\log w\to\chi$. This contradiction gives order preservation for $Z,B$ and bounded $Z\log A,B\log A$. The same equations give $B\log q,Z\log q=O(w)$. Applying the bracket to $a$ gives
\[
 B\log A=\eta\{Z f+f Z\log q+1+w\eta f\},\qquad
 Z f=r+O(w).
\]

The constant $r$ comes from $Za=1$. Denote residues by square brackets. We obtain
\[
 \begin{gathered}B\log A=\eta(1+r+O(w)),\quad R=B\log\eta=O(w),\\
 [R/w]=[Z\log w]=:\gamma,\quad h=[Z\log\eta]=-[Z\log A].\end{gathered}
\]

On the frame variables the residue of $Z$ is $\partial_a$ and $B$ acts by $O(\eta)$.

In the difference chart of Section~\ref{zero}, $t_\Delta\asymp\eta,r_\Delta\asymp\eta w$. For $U_m^\Delta=V_m-\lambda_\Delta D_m$, \eqref{eq:two-speeds} reads
\[
 U_m^\Delta r_\Delta=F X_m^\Delta t_\Delta+C_m^* .
\]
Substituting $r_\Delta=0$ into the table gives $C_m^*=O(t_\Delta)$ there, with
\[
 C_1^*\big|_{r_\Delta=0}
  =t_\Delta^2\big\{(7q_1-9q_1^2)\ell_0^*
                +(9q_0q_1-2q_0-2q_1+1)\ell_1^*\big\}.
\]
Thus $C_m^*=O(\eta)$, $C_1^*=O(\eta^2)+O(r_\Delta)$.
The field $X_1^\Delta$ is a unit multiple of $B$, so its action
on $\log t_\Delta$ is $O(w)$. Consequently the two terms in
the numerator of $U_1^\Delta\log r_\Delta$ are $O(\eta w)$,
since $\eta^2=o(\eta w)$. Division by $r_\Delta$ gives $O(1)$
in this row and $O(1/w)$ in the other two. Changing gauge adds bounded multiples of $Z,B$. The second frame direction corresponds to axis 1, and $\eta\partial_\eta\log r_\Delta\to1+\chi$. Hence
\[
                    U\log\eta=O(1/w),\qquad V\log\eta=O(1).
\]

In particular $wU$ acting on any bounded function has zero residue.

Indeed, in a Puiseux expansion at fixed $\eta$ the coefficient part of $U$ is bounded on the frame and angular coordinates. Multiplication by $w$ gives this part positive order. The other part is $(wU\log\eta)\eta\partial_\eta$, with bounded multiplier. The Euler operator annihilates the constant term and preserves the maximal ideal. Thus $[wUf]=0$ for every bounded $f$, while the
logarithmic velocity $[wU\log\eta]$ may be nonzero.

\subsection{The two mixed projections}
Let $\omega$ denote the frame rotation form. Use
\[
 [H_{e_i},F_j]=\omega(H_{e_i})F_{Je_j}
     -\omega(F_j)H_{Je_i}+H_{C_{e_j}e_i}
     -(H_{e_i}\lambda)H_{e_j}+\delta_{ij}H_\circ
\]

Applying the four brackets to $a$ and to rotation gives the first and last four rows, respectively, of the system
\[
 \begin{aligned}
 U\log A&=H-a-\eta g-(1-s)\eta f,\\
 V\log A&=Zg+\eta w g-1+(c+H)\eta f,\\
 S&=\eta\{Uf+fU\log q+w g\},\\
 Dg+zg-Vf-fV\log q&=c/\eta+(r-s-S)f,\\
 U\log q&=Es+ws-c-a+H-(1-s)w,\\
 V\log q&=Ec+wc+s-1+(c+H)w,\\
 U w+w U\log q&=D s+zs-wc+S,\\
 V w+w V\log q&=D c+zc+ws-c-(r-s-S)w .
 \end{aligned}
\]

Subtract the equation for $U\log A$ from that for $U\log q$.
The terms in $H$ cancel, and
\[
 \eta^{-1}Zs=U\log\eta-ws+c+(1-s)w-\eta g-(1-s)\eta f .
\]
Thus $Zs=O(\eta/w)=o(1)$, the residue $s_0=[s]$ is independent
of $a$, and $[Zg]=rs_0$. Write $c=\eta(C_0+O(w))$.
Since $Z$ preserves orders and $B$ on coefficients is $O(\eta)$,
\[
 Ec=C_0 Z\log\eta+ZC_0+O(w),\qquad
 Dc=C_0 B\log\eta+O(w).
\]
Here $[ZC_0]=-m/e$. Subtraction of the two $V$ logarithmic equations
gives
\[
 (w-\eta f)H=V\log\eta-Ec-wc-s-cw+Zg+\eta w g+c\eta f .
\]
The right side is bounded and $w-\eta f\sim w$, so $wH$ is bounded.
The third row, with $U\log q=O(1/w)$, gives $S=O(\eta/w)$. Put
\[
 A_*=[wU\log\eta],\quad H_*=[wH],\quad v_*=[V\log\eta],\quad d_*=[Ds].
\]

Writing $w=\eta^\chi w_*$ with $w_*$ a unit gives
$Uw=\chi wU\log\eta+wU\log w_*\to\chi A_*$.
The seventh row now bounds $Ds$ and
$[wU\log q]=A_*+H_*$. Dropping the residue subscript on $s$ we have
\[
 \begin{aligned}
 v_*&=C_0h-m/e+es+H_*,\\
 d_*&=(1+\chi)A_*+H_*-es,\\
 (1+\chi)A_*&=C_0 h-e-2m/e .
 \end{aligned}
\]

For the last equality use $[Da]=ar$, $[Dr]=-2re$,
$[Dl]=-3el$ and $[Vr]=m-2res$. The limits of $Dg,Vf,V\log q$
in the fourth equation are
\[
 (-3e-2r)u+ar^2s-2ares+ar d_*,
 \qquad r(u+ars)+a(m-2res),\qquad v_*+rs-1 ,
\]
respectively. Substituting the first two residue equations
reduces the fourth row to
\[
 ar\big((1+\chi)A_*-C_0h+e+2m/e\big)=0 .
\]
The factor $ar$ is nonzero at the generic frame.

Set $N_i=qF_i\lambda/b^2$. The angular bracket is
\[
 [U,V]=-(rs+ac)U-(u+2c)V+N_2 E-N_1 D .
\]

Applying the bracket to $a$ gives
$N_2=\eta\{Ug+(u+2c)g+fN_1\}$. Applying it to $\log b$ and
substituting for $N_2$ gives
\[
\begin{aligned}
 (z-\eta fw)N_1={}&-(rs+ac)(u+c)-(u+2c)(es-ac)\\
 &+\eta w\{Ug+(u+2c)g\}-U(es-ac)+V(u+c).
\end{aligned}
\]
The pivot has residue $e\ne0$. After multiplication by $w$ the
right side has zero residue, because $V$ preserves orders and
the image of each bounded argument under $wU$ has zero residue. Thus
$N_1=o(1/w)$ and $N_2=o(\eta/w)$. In the rotation equation
$N_2E\theta-N_1D\theta=N_2-wN_1=o(1)$ and $Uc=O(\eta/w)$.
Including the curvature term $-K/b^2$ gives at the residue
\[
 V s=rs^2+K/b^2,\qquad bV=\nabla_2+b^2 e s\,\partial_b
\]
where $\varkappa-r=(1-k)/b^2=K/b^2$. The second identity
acts on functions independent of $a$, and $\nabla_2$ holds the frame parallel and $b$ fixed. An identically zero $s$ would force $K=0$.

\subsection{Two horizontal commutations}
On radial invariants the brackets are
\[
 \begin{aligned}
 [Z,U]&=\eta V-\eta w U+(a-H+U\log A)Z+(1-s)B,\\
 [Z,V]&=-\eta U-\eta w V+(1+V\log A)Z-(c+H)B,\\
 [B,U]&=\eta w V-\eta z U-S Z+(U\log A) B .
 \end{aligned}
\]

In the first row $a-H+U\log A=O(\eta)$. Apply that row to $\log\eta,\log A$ and multiply by $w$, then use the second on $\log\eta$. For a bounded $u_*$,
$[wUu_*]=0$ and $[Zu_*]=\partial_a[u_*]$. In the first
bracket the product rule gives
\[
 w[Z,U]\log\eta
 =Z(wU\log\eta)-(Z\log w)(wU\log\eta)-wU(Z\log\eta).
\]
The final term has zero residue since $Z\log\eta$ is bounded.
The middle term contributes $-\gamma A_*$. Similarly
$[wU\log A]=H_*$ by the first mixed row. In particular
\[
 [wZ(U\log\eta)]=\partial_a A_*-\gamma A_*,\qquad
 [(c+H)B\log\eta]=H_*\gamma .
\]
The three resulting equalities are
\[
 \partial_a A_*=\gamma A_*,\qquad
 \partial_a H_*=\gamma H_*,\qquad
 \partial_a v_*-Vh=rs h-H_*\gamma .
\]

Here $Va=u+ars$. Put $R=B\log\eta=O(w)$. Suppose $R\ne0$ and $\rho=\operatorname{ord}_\eta R<1$.
Then $\rho\ge\chi>0$. On bounded series in $\eta$ we have
\[
 B=R\,\eta\partial_\eta+O(\eta),\qquad
 wU=(A_*+o(1))\,\eta\partial_\eta+o(1)
\]
where the remainders differentiate coefficients only. Thus $B$ of
a bounded series is $o(R)$, while $B\log w=\chi R+o(R)$ and
$wUR=(\rho A_*+o(1))R$. To compare the two sides of the last
bracket, use for $d=A,\eta$
\[
 w[B,U]\log d=B(wU\log d)-(B\log w)(wU\log d)-wU(B\log d).
\]
The first term is $o(R)$. The contribution of the last term is
$O(\eta)$ for $d=A$ and $-\rho A_*R+o(R)$ for $d=\eta$.
On the right side of the bracket the first three terms after
multiplication by $w$ are $O(\eta)$ or smaller since $S=O(\eta/w)$.
The fourth is $(H_*+o(1))B\log d$. Dividing by $R$ gives
\[
        -\chi H_*=0,\qquad -(\chi+\rho) A_*=H_* .
\]
Hence $A_*=H_*=0$. In the complementary case $R=O(\eta)$,
including $R=0$, we have $\gamma=[R/w]=0$.
Thus in both cases $\gamma A_*=\gamma H_*=0$ and the first
two commutations give $\partial_a A_*=\partial_a H_*=0$.
Using $[Zs]=0$ in the mixed projections and then the third
commutation gives
\[
 \partial_a(C_0h)=\partial_a v_*=0,\qquad Vh=-rs h .
\]

\subsection{A single test at infinity}
On residues independent of $a$ we have
\[
 V=b^{-1}\nabla_2+s e b\partial_b,\qquad Vs=rs^2+K/b^2.
\]
In particular $s$ cannot have a pole at $b=\infty$. For $s\sim C b^p$, $p>0$, the term $p C^2 b^{2p}$ on the left would be alone.

Suppose first $h\ne0$. Put $a_c=(2+r)l/m$ and $J_0=C_0h$.
At a general rotation $m\ne0$, and $\partial_a J_0=0$ gives
\[
 \frac1h=\frac{m}{eJ_0}(a_c-a),\qquad V(1/h)=rs/h .
\]
The coefficient $m/(eJ_0)$ is independent of $a$, as is its
$V$ derivative. Thus the differentiated identity for $1/h$
is polynomial in $a$. At $a=a_c$ the term from differentiating
the coefficient vanishes. Since the slope is nonzero, we get
$Va_c=u+a_c rs$. With $F=k_{;12}/b^4,G=k_{;22}/b^4$ we have
\[
 \frac{m}{l}Va_c=m-2res+(2+r)(F/l-G/m),\qquad
 \frac{m}{l}(u+a_c rs)=-m/e+(2+r)rs .
\]
Subtracting gives
\[
 r(4-r)s=m+m/e+(2+r)(F/l-G/m).
\]

Multiplying by $b$ and taking the limit gives $k_{;12}k_2-k_{;22}k_1=0$ at every rotation. Thus $\nabla_{e_2}\operatorname{grad}k$ is parallel to
$\operatorname{grad}k$ for every $e_2$. Two independent
directions suffice for the contradiction of
Appendix~\ref{app:rotation}.

If $h=0$, set $E_0=e+2m/e$. Then $A_*=-E_0/(1+\chi)\ne0$, so $R=O(\eta)$ and $D$ preserves orders. Its residue on quantities independent of $a$ is $eb\partial_b$. We now have $Dc=O(\eta)$, so dividing the last rotation equation for $Vw$ by $w$ and using the mixed projections gives
\[
 L=[V\log w]=s+e+m/e-H_*,\qquad Ds+L=rs-m/e .
\]

Apply $[U,V]$ to $\log\eta$ and multiply by $w$. In the expression
\[
 wU(V\log\eta)-V(wU\log\eta)+(V\log w)(wU\log\eta)
\]
the first term has zero residue, so the left residue is
$-VA_*+LA_*$. On the right, $wN_1D\log\eta=o(1)$ since $D$
preserves orders, and $wN_2E\log\eta=o(1)$ since
$E\log\eta=O(1/\eta)$. The remaining residue is $-rsA_*$.
Substituting $A_*=-E_0/(1+\chi)$ gives
\[
 L=V\log E_0-r s,\quad Ds=2rs-m/e-V\log E_0.
\]

Since $E_0=e+O(b^{-3})$ and $De=2re$, we get
\[
 Ds=(2r-D\log E_0)s-m/e-b^{-1}\nabla_2\log E_0=O(b^{-3}).
\]
On functions independent of $a$, $D=eb\partial_b$ in the residue
field. At infinity $e=1+O(b^{-2})$, so a first nonconstant term
$C b^{-p}$ with $0<p<3$ would contribute $-p C b^{-p}$ to $Ds$.
Thus $s=J+O(b^{-3})$ with $J$ independent of $b$. In the rotation
equation this gives
\[
 b^{-1}\nabla_2 J+O(b^{-3})
   =b^{-2}(kJ^2+K)+O(b^{-5}).
\]
Consequently $\nabla_2J=0$ and $J^2=-K/k$. Differentiating the
second identity gives $k_2/k^2=0$, impossible at a generic rotation.
This excludes $0<\chi<1$. Hence $w=O(\eta)$ and
$v-y=O(y^2)$, completing the proof of
Lemma~\ref{lem:curve-contact}.\qed

\section{The contradiction on the complete curve}\label{finish}
\begin{proof}[Proof of Proposition~\ref{coreE}]
Suppose $d=3$ and $t_O=1$. Proposition~\ref{recoverprop} recovers the angular class. Proposition~\ref{prop:curve-first-jet} supplies the finite extension defining the smooth complete curve $\Gamma$ of Section~\ref{bounded}. On the open set where all three coordinates are nonzero consider the nonconstant map
\[
           [H_0:H_1:H_2]=[1/a_0:1/a_1:1/a_2].
\]
It extends to $\Gamma$ by removing the common order at each place. Proposition~\ref{simple} excludes a coordinate zero away from the vertices. At a vertex with $a_i$ a unit, Sections~\ref{vertex} and~\ref{equal} give
$a_k/a_j\to1$ and $a_k-a_j=O(a_j^2)$. Hence each $\Psi_i=(H_j-H_k)/H_i$ in~\eqref{pole:cremona} is regular there and at the other vertices. By completeness all three functions are constant.

Thus the image is contained in each of the lines
$H_j-H_k=\Psi_i H_i$. Since it is nonconstant the lines must coincide. But they contain, respectively, the three noncollinear points
\[
                         [0:1:1],\qquad [1:0:1],\qquad [1:1:0].
\]
This is impossible.
\end{proof}

\paperpart{pt:constant}{Constant angular curvature and spectral parameters}{Constant angular curvature}
Return to the smooth product \eqref{h:eq:product} and fix a nonempty
connected component of $\rankset$ over a coordinate box in $\OO$.
By Proposition~\ref{coreA}, its Gaussian curvature $\kappa$ is constant.
The local reductions below apply in every nonempty open subset of a
regular frame chart.

\section{The regular set in dimension three}\label{const:split}
Write $k=1-\kappa$ and $\beta=-k$. A frame patch is regular if the
roots of $P$ are simple and nonisotropic. For $\kappa=1$ this means
that both diagonal coefficients of the cubic are nonzero. For
$\kappa\ne1$ the algebra then splits by Lemma~\ref{lem:axes}.

\begin{lem}\label{const:exist}
The component contains a regular frame patch.
\end{lem}
\begin{proof}
Otherwise $P$ has a multiple root throughout. Indeed a simple-root
open set contains a nonisotropic one by the first paragraph in the
proof of Lemma~\ref{regularlemma}. Work where $C\ne0$, possible
by injectivity of the contraction map. On the double-root locus the calculation of that
lemma gives
\[
 C=(a,b,0,2b),\; b^2=1-\kappa,\quad
 Q_{1112}=aw\ne0,\quad Q_{1122}=Q_{1222}=Q_{2222}=0,\quad u=w_2=0 .
\]
A triple root on an open set would give $a=0$ and contradict
the same symmetry calculation. Choose the signs locally with $a>0$.
Symmetry of $T$, the mixed bracket $[X,V]=-wU+bX$ and the angular
curvature on the frame give, respectively,
\[
             Va=at,\qquad Vw=(t-b)w,\qquad Vt=t^2+\kappa .
\]
The $V$ curves on a fixed indicatrix are geodesics. Along any one
of them $(1/a)''=-\kappa/a$ and $(\log|w/a|)'=-b$. At a finite
endpoint $a$ is bounded by compactness and bounded away from zero
by the linear equation. Thus $aw$ stays away from zero. In the
limiting orthonormal frame the displayed entries give rank two
for the actual quartic. The endpoint belongs to the same component
by connectedness of the extended segment. Its root is exactly double,
so the geodesic continues with the same equations.

If $b=0$ the function $1/a$ is a nowhere zero solution of
$f''=-f$ on the real line. If $b\ne0$, direct the geodesic so that
$b>0$. Its position vector $y$ in the original tangent space satisfies
\[
        y''+2b y'+y=0
\]
by \eqref{h:eq:affine}, since $C_VV=2bV$. Both characteristic roots
have negative real part. Hence $y$ tends to zero, contradicting
$F(y)=1$.
\end{proof}

\section{The unit-curvature obstruction}\label{unitcase}
For the higher-dimensional continuation arguments see
\cite[Section~6]{LMZ} and \cite[Section~8]{LLFinite}.
On an angular surface we can work locally. The two commuting
axes give a Killing field, and the resulting equations along
orthogonal geodesics are incompatible.

\begin{prop}[Exclusion of unit curvature]\label{pr:unit}
No connected component of $\rankset$ has $\kappa=1$.
\end{prop}
\begin{proof}
All frames in this section are real. The Gauss identity gives commuting symmetric multiplication operators at each point. Simplicity of the roots keeps both diagonal entries nonzero. Use a moving diagonalizing frame and write
\[
 C=(1/a,0,0,1/b),\qquad \xi_1=a e_1,\quad \xi_2=b e_2,\quad
 D=H_{\xi_1},\quad E=H_{\xi_2},\quad L=D+E .
\]

Here $a,b$ are signed reciprocals, local to this proof. If $D\theta=w$ is its rotation rate, horizontal symmetry gives, in the unit frame,
\[
 \begin{gathered}
 E\theta=-w,\quad Ea=-bw,\quad Db=-aw,\qquad
 (Q_{1112},Q_{1122},Q_{1222})=
       \left(\frac{w}{a^2},-\frac{w}{ab},\frac{w}{b^2}\right).
 \end{gathered}
\]

Since $\HH_D\xi_2=\HH_E\xi_1=-w(b e_1+a e_2)$ we have $[D,E]=0$, hence $Lw=0$. Put
\[
 p=L\log|a|,\qquad q_*=L\log|b|.
\]

If $w=0$ on an open set, the diagonal frame there depends only on
the angular point. Write $t_1,t_2$ for its angular rotation rates.
The symmetry of $T$ gives $t_2/a+t_1/b=0$. The horizontal
differential of $(1/a,1/b)$ has rank two, forcing $t_1=t_2=0$,
although $\kappa=1$. Thus we may take $w\ne0$.
Now $P(e_1)=0$ and $R_Q(e_1)=w/b^2\ne0$, so the three rows of
Section~\ref{binary:quartics} are independent. Also $Q$ and the
diagonal quartic $Z$ are independent.

Since $\dd_\Sigma k=0$, $W=\lambda Q+\mu Z$ with $Z=(a^{-2},0,0,0,b^{-2})$. Put $f=D\lambda$, $g=E\lambda$. Compare the $1122$ component differentiated along $H_{e_1}$ with the $1112$ component differentiated along $H_{e_2}$. This gives
\[
 -fw=(g-\mu)w,\qquad \mu=f+g,\qquad H_\circ\lambda=-1.
\]

Write $(D_1,D_2)=(D,E)$, $(a_1,a_2)=(a,b)$ and $(p_1,p_2)=(p,q_*)$. Set
\[
 Y_i=V_{\xi_i}-\lambda D_i,\qquad U=Y_1\lambda,\qquad V=Y_2\lambda .
\]

The identity $\nabla_{Y_i}C=(\mu-1)Z_{\xi_i}$ implies that the unit axes are parallel along $Y_i$ and $Y_i\log|a_j|=(1-\mu)\delta_{ij}$. Thus $[H_\circ,Y_i]=0$. Extending $Y_X=V_X-\lambda H_X$ linearly, we get the scalar brackets
\begin{equation}\label{eq:calc16-1}
\begin{aligned}
 [D_i,Y_j]&=Y_{\hh_{D_i}\xi_j}+\mu\delta_{ij}D_i
                  -(D_i\lambda)D_j+\delta_{ij}a_i^2 H_\circ,\\
 [L,Y_i]&=p_iY_i+a_i^2 H_\circ,\qquad [Y_1,Y_2]=V D-U E .
 \end{aligned}
\end{equation}

The last bracket on vectors includes curvature. Parallelism along both $Y_i$ and $R^h(\xi_1,\xi_2)e_1=-ab e_2$ give
\[
 (U+V)w=ab .
\]

The mixed bracket on the frame gives $Y_1 w=-gw$, $Y_2 w=-fw$. Applying the second bracket to $w$ then gives $Lg=pg$, $Lf=q_* f$. The last bracket on the two logarithms gives
\[
 Y_2\mu=p V+b^2,\qquad Y_1\mu=q_* U+a^2.
\]

For instance $Y_2\mu=V D\log|a|-U E\log|a|=pV+(U+V)bw/a$. The second bracket on $\lambda$ gives $LU=(p+q_*)U$, $LV=(p+q_*)V$, since $H_\circ\lambda=-1$ cancels the squares.

We may restrict to $p\ne q_*$. If $p=q_*$ throughout an open
set, then $L\mu=p\mu$ and $L\log|a/b|=0$. Applying $[L,Y_1]$
to $\log|a/b|$ gives $-L\mu=p(1-\mu)$, hence $p=q_*=0$.
As $L\theta=0$, this would put $\xi_1+\xi_2$ in the insertion
kernel of $Q$.

Introduce
\[
 u=U/(ab),\qquad v=V/(ab),\qquad n_1=g/a,\qquad n_2=f/b.
\]

The five quantities $w,u,v,n_1,n_2$ are annihilated by $L,H_\circ$ and $u+v=1/w$. On this algebra of invariants $E=-D$ and the operators $D,A_1=Y_1/a,A_2=Y_2/b$ preserve the algebra with
\begin{equation}\label{eq:calc16-2}
[A_1,A_2]=D/w,\qquad [D,A_1]=n_1D+wA_2,\qquad
 [D,A_2]=n_2D-wA_1 .
\end{equation}

We have $\mu=a n_1+b n_2$. The last bracket of \eqref{eq:calc16-1} on $\lambda$ becomes
\begin{equation}\label{eq:calc17-1}
0=v-u+a\{A_1v+(2u-v)n_1\}
          +b\{-A_2u+(u-2v)n_2\} .
\end{equation}

The three coefficients are $L$-invariant. If $u=v$, then $u=v=1/(2w)$ and $A_i u=u n_i$. Substitution yields $a n_1=b n_2$. Differentiating along $L$ forces $n_1=n_2=0$ since $p\ne q_*$. Thus $\mu=0$, $V=ab/(2w)$ and $p=-2bw/a$ by $Y_2\mu=0$.
In particular $Y_2 p=p\ne0$, whereas $[L,Y_2]\log|a|=-Y_2p=0$.

\paragraph{An affine line.}
Divide \eqref{eq:calc17-1} by $u-v$ to define $t,z$ by the two resulting coefficients. Thus
\begin{equation}\label{eq:calc17-2}
t a+z b=1,\qquad Lt=Lz=H_\circ t=H_\circ z=0 .
\end{equation}

If $aA+bB=0$ with $LA=LB=0$, one more derivative along $L$ shows $A=B=0$ by $ab(p-q_*)\ne0$. Write $T=(t,z)$, $N=(n_1,n_2)$, $M=N-T=(m,n)$. Taking $Y_i$ derivatives in \eqref{eq:calc17-2} and comparing coefficients gives
\[
 A_i T=T_i M .
\]

For $X=Dt-wz$, $Y=Dz+wt$, the $D,E$ derivatives are
\begin{equation}\label{eq:calc17-3}
t La=-aX-bY,\qquad z Lb=aX+bY .
\end{equation}

If $t=0$ persists this gives $X=Y=0$, although $X=-wz\ne0$. Likewise for $z$. Restrict to $tz\ne0$.

Define
\[
 \alpha=X/t,\qquad \delta=Y/z,\qquad H=\delta-\alpha,\qquad
 h_*=(aX+bY)/(tz).
\]

Then $La=-zh_*$ and $Lb=th_*$. Hence $h_*\ne0$ and $Lh_*=Hh_*$. Apply $[D,L]$ to $b$, $[E,L]$ to $a$, and $[L,Y_1],[L,Y_2]$ to $b,a$ respectively. The result is
\[
 D\log|h_*|=-\alpha,\quad E\log|h_*|=\delta,\quad
 Y_i\log|h_*|=-a_i M_i.
\]

For example $D(th_*)=L(-aw)=zh_*w$. The brackets $[D,L]$ and $[L,Y_i]$ on $\log|h_*|$ now give $DH=Y_iH=0$, so $H$ is constant.

The two expressions $h_*=(\alpha+Hzb)/(tz)=(\delta-Hta)/(tz)$ give
\[
 D\alpha=\delta(\alpha+wz/t)-\alpha w t/z,\qquad
 A_1\alpha=\alpha t n/z,\qquad A_2\delta=\delta z m/t.
\]

Thus $x=\alpha/z$, $y=\delta/t$ satisfy
\[
 Dx=wy,\quad Dy=-wx,\qquad A_1 x=A_2 y=0 .
\]

In particular $xe_1+ye_2$ is horizontally constant. Differentiating $H=ty-zx$ by $A_1,A_2$ gives
\[
 A_1 y=-A_2 x=n x-m y=:\varkappa .
\]

\paragraph{The orthogonal geodesics.}
The vector $P=xe_1+ye_2$ is independent of the base point, and
$h_*=ax+by\ne0$. Regard $T,M,N$ also as vectors with the indicated
components. The preceding equations say
\[
 \nablah_X P=\varkappa JX,\qquad
 \langle T,JP\rangle=-H,\qquad \langle M,JP\rangle=\varkappa .
\]
In particular $P$ is a nonvanishing Killing field on the angular
patch. The unit curvature equation gives $\grad\varkappa=JP$, so
$p_0=|P|$ satisfies $p_0^2+\varkappa^2=c^2$ for a constant $c>0$.
The orthogonal curves are geodesics after reparametrization.

Use local coordinates $l,r$ with
$\partial_l=P,\ \partial_r=JP$, which commute. Choose the origin
of $r$ so that
\[
 \varkappa=c\tanh(cr),\qquad p_0=c/\cosh(cr).
\]
Let $\gamma$ be the angle of $e_1$ relative to $E=P/p_0$.
The quantities invariant under $L,H_\circ$ are locally functions of
$l,r,\gamma$. Indeed these three functions are independent since
$D\gamma=w\ne0$, and $L,H_\circ$ span their common kernel.
On this space $D/w=\partial_\gamma$, and $A_i$ are the parallel
frame lifts of $e_i$ since the axes are parallel along $Y_i$.
For angular vectors let $\nabla^\circ$ use these lifts. The equations
for $T$ and $w$ are
\[
 \nabla^\circ_X T=\langle X,T\rangle M,\quad
 X^\circ\log|U_0|=\langle X,N\rangle,\quad
 \partial_\gamma T=U_0tzP,\qquad U_0=1/w .
\]
Here the last derivative is in fixed angular slots. The lifts of
$P,JP$ are $\partial_l-\varkappa\partial_\gamma,\partial_r$
because $\nablah_P E=\varkappa JE$ and $\nablah_{JP}E=0$.

Write $T=(\xi E-HJE)/p_0$. Integration along $JP$ gives
\[
 U_0=p_0^{-1}e^{-Hr}U(l,\gamma),\qquad
 \langle P,N\rangle=A+\varkappa B,\quad
 A=\partial_l\log|U|,\quad B=-\partial_\gamma\log|U| .
\]
In particular $A_\gamma+B_l=0$. The two components needed from the
equations for $T$ are
\begin{align}
 \xi_r&=(H-\varkappa)\xi-H(A+\varkappa B),\label{kill:lin}\\
 \xi_\gamma&=U_0(\xi\cos\gamma-H\sin\gamma)
                 (-\xi\sin\gamma-H\cos\gamma).\label{kill:rot}
\end{align}
If $H=0$, then $\xi=p_0 f(l,\gamma)$ by \eqref{kill:lin}. The
$E$ component in direction $P$ gives
\[
 f_l-\varkappa f_\gamma=f(A+\varkappa B)-p_0 f^2 .
\]
The functions $1,\varkappa,p_0$ are linearly independent, forcing
$f=0$ and contradicting $ta+zb=1$.

Let $H\ne0$. For each $l,\gamma$ the linear equation
\eqref{kill:lin} continues $\xi$ real analytically in $r$ to the
whole line. Its $\gamma$ derivative has the same property, so
\eqref{kill:rot} holds on $\R$ by the identity theorem. The continuation is that
of the scalar solution and its parameter derivative. Consider any end with
$|U_0|\to\infty$ and put $a=\lim\varkappa=\pm c$. The integrating
factor $U_0$ in \eqref{kill:lin} gives
\[
 \xi\longrightarrow \xi_a=\frac{H(A+aB)}{H-a}.
\]
The same limit rule holds after $\gamma$ differentiation, since
the coefficients of the homogeneous equation depend only on $r$.
Thus \eqref{kill:rot} forces $\xi_a$ to equal $H\tan\gamma$ or
$-H\cot\gamma$ locally at a general angle.

If $|H|<c$ both ends apply. Then $A$ and $B$ are independent of
$l$, and $A$ is a linear combination of these two trigonometric
functions with coefficients summing to one. It cannot be constant,
contrary to $A_\gamma+B_l=0$. If $|H|\ge c$, use the end opposite
in sign to $H$. Both roots in \eqref{kill:rot} are simple there,
so $U_0(\xi-\xi_a)$ is bounded. But
\[
 \partial_r\{U_0(\xi-\xi_a)\}
       =-(\xi_a+HB)(\varkappa-a)U_0 .
\]
The last two factors have fixed sign near the end and their product
has magnitude comparable to $\exp((|H|-c)|r|)$. Hence
$\xi_a+HB=0$, giving $A=\xi_a$, again impossible by
$A_\gamma+B_l=0$. This proves the proposition.
\end{proof}

\section{Differentiation on the edges of a triangle}\label{h:sec:frameeq}
We recall the two families of edge coefficients and their
differential equations from \cite[Lemma~13.1]{LMZ}. We give
the calculation for three labels to fix the normalization and
the signs of the mixed brackets.
We use the three axes of Lemma~\ref{lem:axes} on a regular frame patch
with $\kappa\ne1$.
In this section $\lambda=\kappa-1$. Write $I_i=a_i f_i$ for the
primitive idempotents with $\langle f_i,f_j\rangle=\delta_{ij}$,
$q_i=a_i^2$, $E_i$ for the angular projection of $f_i$,
$U_i=a_i E_i$, and $\mu_i(X)=h(U_i,X)/q_i$. In the notation of Section~\ref{axesec}, the idempotent $I_i$
was denoted by $E_i$, its angular projection $U_i$ by $\xi_i$,
and the character $\mu_i$ by $\theta_i$. The weights $q_i$ and
$\lambda q_i$ here correspond respectively to $\widehat q_i$
and $q_i$ there. Put
\[
 \begin{gathered}
 \alpha_{ij}=-Q(f_i,f_i,f_j,f_j),\qquad
 \beta_{ij}=-T(f_i,f_i,f_j,f_j),\\
 H_i=H_{E_i},\quad V_i=V_{E_i},\quad X_i=a_iH_i,\quad Y_i=a_iV_i .
 \end{gathered}
\]
For a derivative $\nabla=\Nh,\Nv$ take
$(D,p)=(Q,\alpha),(T,\beta)$ respectively, extending both tensors
by zero on the unit $e$. Differentiating $f_i*f_i=f_i/a_i$ gives
\[
    (\nabla_X\mu_i)(Y)=D(X,f_i,f_i,Y).
\]
In fact the product with $\nabla_X f_i$ vanishes by orthogonality.
Differentiating $f_i*f_j=0$ and pairing with a third axis shows
that entries with three labels vanish. Inserting the unit gives
$D_{iiij}=(a_j/a_i)p_{ij}$. Taking the component along $f_j$ in
the first identity gives the connection entries below.

To state identities for both types of derivative, let $(d_i,D_i,p)$ stand for either $(H_i,X_i,\alpha)$ or $(V_i,Y_i,\beta)$.

\begin{lemma}\label{h:lem:commuting}\label{h:lem:table}
For $i\ne j$ one has
\begin{align}
 D_iq_j&=-2q_iq_jp_{ij},\qquad [D_i,D_j]=0,\label{h:eq:commute}\\
 [X_i,Y_j]&=(\beta_{ij}-\lambda)(q_iX_j+q_jX_i)
         -\alpha_{ij}(q_jY_i+q_iY_j)-\lambda q_iq_j\ho .\label{h:eq:mix2}
\end{align}
The equations involving the radial horizontal label are
\begin{align}
 [\ho,X_i]&=0,\qquad [\ho,Y_i]=-X_i,\qquad \ho q_i=0,\label{h:eq:rad}\\
 \ho\alpha_{ij}&=0,\qquad \ho\beta_{ij}=-\alpha_{ij}.\label{h:eq:radab}
\end{align}
For three distinct labels $i,j,k$ and two symmetric arrays $p,s$ let
\[
 \mathcal Q_{ijk}(p,s)=(p_{ij}-p_{jk})s_{ik}+p_{jk}s_{ij}.
\]
The subscripts will be omitted in the next formula. Each entry equals the derivative of the indicated column by the operator in the first column.

For distinct $i,j,k$,
\begin{equation}\label{h:eq:four}
 \begin{array}{c|cc}
 &\alpha_{ij}&\beta_{ij}\\ \midrule
 X_k/q_k&\mathcal Q(\alpha,\alpha)&\mathcal Q(\alpha,\beta)-\lambda\alpha_{ij}\\
 Y_k/q_k&\mathcal Q(\beta,\alpha)+\lambda\alpha_{ij}&\mathcal Q(\beta,\beta)-\kappa\lambda
 \end{array}
\end{equation}
For every angular label $X$ and $i\ne j$,
\begin{equation}\label{h:eq:inc}
 H_X\beta_{ij}-V_X\alpha_{ij}
     =\alpha_{ij}(\mu_i+\mu_j)(X).
\end{equation}
\end{lemma}
\begin{proof}
Write $p=\alpha,\beta$ for the array belonging to the indicated
derivative. From the character equations,
\[
 \omega_{ij}(d_k)=\langle f_i,\nabla_{d_k} f_j\rangle
        =p_{ij}(a_i\delta_{jk}-a_j\delta_{ik}),\qquad
 d_k a_i=-a_i a_k p_{ik}\quad(k\ne i).
\]
Thus $\nabla_{d_k}E_i=-a_i p_{ik} E_k$ for $k\ne i$ and
$\nabla_{d_i}E_i=\sum_{j\ne i}a_jp_{ij}E_j$. Since
$C_{E_k}E_i=\delta_{ik} E_i/a_i-\lambda(a_i E_k+a_k E_i)$,
the brackets \eqref{h:eq:hh} and \eqref{h:eq:mix} give
\[
\begin{aligned}
 [d_k,d_i]&=p_{ik}(a_kd_i-a_i d_k)\quad(k\ne i),\\
 [H_k,V_i]&=a_k(\beta_{ik}-\lambda)H_i-a_i\alpha_{ik}V_k
                  -\lambda a_i H_k-\lambda a_i a_k\ho\quad(k\ne i),\\
 [H_i,V_i]&=(1-\lambda q_i)\ho+(a_i^{-1}-2\lambda a_i)H_i
               +\sum_{j\ne i}a_j(\alpha_{ij}V_j-\beta_{ij}H_j).
\end{aligned}
\]
Multiplying by the two scalar factors proves
\eqs{h:eq:commute}{h:eq:mix2}. The multiplication is parallel along
$\ho$, so its idempotents are parallel. Commuting $\ho$ with the
two derivatives of $C$ gives $\Nh_y Q=0,\Nh_y T=-Q$ by
\eqref{h:eq:hh} and \eqref{h:eq:mix0}, proving the radial equations.

Evaluate $(\dd\omega+\omega\wedge\omega)_{ij}$ on
$d_k,\widetilde d_i$ for distinct $i,j,k$, with arrays $p,s$.
The derivative terms and the matrix product together are
\[
       -a_j d_k s_{ij}+a_ja_kp_{jk}(s_{ij}-s_{ik}).
\]
For the product only the intermediate index $k$ occurs. By the
brackets above the term $-\omega_{ij}([d_k,\widetilde d_i])$,
divided by $a_j a_k$, is
\[
 \begin{array}{c|cc}
    &H_i&V_i\\\midrule
 H_k&\alpha_{ik}\alpha_{ij}&(\beta_{ik}-\lambda)\alpha_{ij}\\
 V_k&\alpha_{ik}\beta_{ij}+\lambda\alpha_{ij}&\beta_{ik}\beta_{ij}.
 \end{array}
\]
The curvature after the same division vanishes except on $V_k,V_i$,
where it is $\kappa\lambda$ since
$h(E_i,R_0(E_k,E_i)E_j)=\lambda a_j a_k$.
This proves the table. Interchanging $i,j$ in its upper right
entry gives
\begin{equation}\label{h:eq:col}
 (\alpha_{ij}-\alpha_{jk})(\beta_{ik}-\beta_{jk})
   =(\alpha_{ik}-\alpha_{jk})(\beta_{ij}-\beta_{jk}).
\end{equation}
The two mixed entries therefore differ by
$-2\lambda\alpha_{ij}$, giving \eqref{h:eq:inc} on $U_k$.
For $H_i,V_i$ the curvature and matrix product vanish, the two
derivatives of $a_j$ cancel, and the sum in $[H_i,V_i]$ pairs to
zero with $\omega_{ij}$. This gives
$H_i\beta_{ij}-V_i\alpha_{ij}=(a_i^{-1}-2\lambda a_i)\alpha_{ij}$.
It proves \eqref{h:eq:inc} on $U_i$ and likewise on $U_j$.
\end{proof}
The identity \eqref{h:eq:col} says that the three edge points
$P_{ij}=(\alpha_{ij},\beta_{ij})$ of each triangle are collinear.

\section{Three spectral parameters for \texorpdfstring{$\kappa\ne1$}{curvature different from one}}\label{neg}
The construction of projective parameters in
\cite[Section~14]{LMZ} uses a noncollinear triple of edges at
one vertex. A triangle has only two edges at a vertex. Once two labels are fixed,
only one remains, whereas the comparison in
\cite[Section~9]{LLFinite} uses two remaining labels. We use the collinearity
of the three edge points in \eqref{h:eq:col} and their mixed
derivatives to recover the parameters.

Put $\beta=\kappa-1\ne0$ and $L=1/\beta$. We retain the
unnormalized weights $q_i$ of Section~\ref{h:sec:frameeq} and
write $\xi_i=U_i$. Thus $q_i$ here is $\widehat q_i$ in
Section~\ref{axesec}. Put $D_i=H_{\xi_i}$, $V_i=V_{\xi_i}$
and $\alpha_{jk}=1/r_i$ for
distinct labels. In particular
\[
              \sum q_i=L,\qquad D_i q_j=-2q_iq_j/r_k.
\]
The $r_i$ are defined on a dense open set by \eqref{diag}.
If all three first coordinates of the edge points coincide on an
open set, the three normalized entries $a_i$ of \eqref{diag} have
a common nonzero value $a$. Summing that identity gives $a^2=0$.
By \eqref{h:eq:col} the line through the three edge points has
a unique slope $\sigma$ and intercept $\nu$ on a dense open set.
These functions are smooth and satisfy
\[
       \beta_{jk}=\sigma/r_i+\nu,\qquad
       \ho\sigma=-1,\quad \ho\nu=0 .
\]
Put
\[
 Y_i=V_i-\sigma D_i,\quad
 u=\nu-\beta,\quad \psi=\nu^2-\beta\kappa,\quad
 s_i=D_i u,\quad t_i=Y_i u-q_i\psi .
\]
Subtract $\sigma$ times the first column of
\eqref{h:eq:four} from the second, using the edge $jk$.
In the first row the result is $q_i u/r_i$ after restoring the
factor $q_i$. Taking $Y_i$ in the same subtraction gives
$q_i\psi$. Consequently
\begin{equation}\label{eq:calc22-1}
\begin{gathered}
 D_i\sigma=q_i u-r_i s_i,\qquad Y_i\sigma=-r_i t_i,\\
 \sum s_i=0,\quad \sum r_i s_i=Lu,\qquad
 \sum t_i=-L\psi,\quad\sum r_i t_i=0.
\end{gathered}
\end{equation}
The incidence identity \eqref{h:eq:inc} on the edge opposite $j$
now reads
\[
 D_i\sigma+r_j s_i+Y_i\log r_j=1-\delta_{ij}-2\beta q_i ,
\]
or
\begin{equation}\label{eq:calc22-2}
 Y_i r_j=-r_j\{q_i(u+2\beta)-1+\delta_{ij}+(r_j-r_i)s_i\}.
\end{equation}
Thus $r_i=r_j$ on an open set would give
$Y_i\log(r_i/r_j)=-1$ there. We can take the three $r_i$ pairwise
distinct. Also $u$ cannot vanish identically on an open set.
Indeed it would give $s_i=0$, $t_i=\beta q_i$ and
$\sum q_i r_i=0$. By \eqref{h:eq:commute},
$Y_i q_j=-2\nu q_i q_j$ for $j\ne i$. Thus
\eqref{eq:calc22-2} gives $Y_i\sum_j q_jr_j=q_i r_i\ne0$.

\subsection{The mixed derivatives}
Commuting the horizontal derivatives of $\sigma$ gives
\begin{equation}\label{con}
 D_i s_j=\mathcal A_{ij}s_i+\mathcal A_{ji}s_j,\qquad
 \mathcal A_{ij}=\frac{q_j+D_jr_i}{r_j-r_i}\qquad(i\ne j).
\end{equation}
Diagonal entries follow by summation. The brackets
\eqs{h:eq:commute}{h:eq:mix2} give, for distinct $i,j,k$,
\begin{equation}\label{eq:calc21-1}
\begin{aligned}
 [D_i,Y_j]&=-\frac{q_iY_j+q_jY_i}{r_k}
        +u q_j D_i+r_i s_i D_j-\beta q_i q_j H_\circ ,\\
 [Y_i,Y_j]&=(Y_j\sigma)D_i-(Y_i\sigma)D_j .
 \end{aligned}
\end{equation}

Apply the first bracket in \eqref{eq:calc21-1} to $u$ and $\sigma$. The two unknowns $D_i t_j,Y_j s_i$ enter with rows $(1,-1),(-r_j,r_i)$. Solving, and using the second bracket on $u,\sigma$ for the last row, gives
\begin{equation}\label{eq:calc22-3}
\begin{aligned}
 D_i t_j&=(\mathcal A_{ji}-q_i/r_k)t_j
        +r_i s_i\big(2s_j-1/(r_i-r_j)\big),\\
 Y_i s_j&=q_i(u+2\beta)s_j+q_i t_j/r_k+r_j s_i s_j+
                  \mathcal A_{ij}t_i+r_j s_j/(r_i-r_j),\\
 Y_i t_j&=2q_i\nu t_j+2r_i s_jt_i+r_j s_i t_j
             -(r_it_i-r_jt_j)/(r_i-r_j).
 \end{aligned}
\end{equation}

For diagonal terms differentiate the two sums in \eqref{eq:calc22-1} and $\sum s_i=0$.

If $t_j$ vanishes throughout an open set, any point at which another entry is nonzero has both other entries nonzero by $\sum r_it_i=0$. The last row of \eqref{eq:calc22-3} then says
\[
 0=r_i t_i\left(2s_j-\frac1{r_i-r_j}\right)\qquad(i\ne j).
\]
The two values for $2s_j$ disagree. Thus every $t_i$ vanishes and $(u+\beta)^2=\beta \kappa$. Constancy of $u$ forces $s_i=0$, hence $u=0$. This is impossible. We may shrink so that all $t_i$ and at least two $s_i$ are nonzero.

\subsection{Two entries in each column}
For distinct $i,j,k$ write $\Delta_{ij}=r_i-r_j$ and $d_{ij}=\Delta_{ij}t_j$.
We may restrict to $d_{ij}\ne d_{ik}$. Indeed if $E=d_{02}-d_{01}=0$
on an open set, then
\[
 Y_0E=-2r_0t_0(\Delta_{01}s_1-\Delta_{02}s_2).
\]
Thus $\Delta_{01}s_1=\Delta_{02}s_2\ne0$. Now $Y_1 E=-4s_1t_1\Delta_{01}^2\ne0$.
For the latter derivative eliminate $t_1$ by $\sum r_i t_i=0$ before applying
\eqref{eq:calc22-2}--\eqref{eq:calc22-3}, and impose $E=Y_0E=0$ afterwards.

Interpolate the two entries of column $i$ by
\[
 r_k \mathcal A_{ji}=J_i+G_i/\Delta_{ji},\qquad
 r_j \mathcal A_{ki}=J_i+G_i/\Delta_{ki}.
\]
Define
\[
 \begin{gathered}
 \rho=r_0r_1r_2,\qquad e_i'=\frac{\rho s_i}{r_i t_i},
 \quad B_i=J_i-s_i e_i',\qquad
 \Omega_{ij}=r_it_i s_j-r_jt_j s_i,\\
 W_i'=d_{ij}(G_k+e_j')+d_{ik}(G_j+e_k').
 \end{gathered}
\]
The next two commutators imply $e_0'=e_1'=e_2'$.
Let $U_{ijk}$ and $V_{ijk}$ be the residuals of the two brackets
\eqref{eq:calc21-1} on $t_k$ (left minus right), each multiplied by
$\Delta_{ik}\Delta_{jk}$. Their useful combinations are
\begin{align}
 U_{ijk}&=s_i(d_{ik}G_j-2d_{ij}G_k-d_{ij}e_j')
                 -(d_{ij}-d_{ik})J_i,\label{eq:column-u}\\
 U_{ijk}-\frac{s_i}{t_i}V_{ijk}
   &=-(d_{ij}-d_{ik})B_i+
     \frac{s_i t_k\Delta_{jk}}{t_i\Delta_{ij}}W_k'.\label{eq:column-v}
\end{align}
Adding \eqref{eq:column-u} to its version with $j,k$ interchanged gives
$s_i W_i'=0$. For each $i$ choose $k\ne i$ with $s_k\ne0$.
Equation~\eqref{eq:column-v} now gives $B_i=0$ identically.
With the same choice one more angular derivative gives, at $B_i=0$,
\[
 Y_j B_i=-\frac{\Omega_{ij}}{\Delta_{ij}t_i}(G_i+e_i')
          -\frac{r_j s_i}{\Delta_{ij}\Delta_{jk}t_i}W_k'.
\]

For the calculation, first apply \eqref{eq:calc21-1} without
eliminating derivatives of the interpolated entries. The two
expressions to be reduced are
\[
\begin{aligned}
 \frac{U_{ijk}}{\Delta_{ik}\Delta_{jk}}
  ={}&D_i(Y_jt_k)-Y_j(D_it_k)
      +(q_iY_jt_k+q_jY_it_k)/r_k\\
     &-u q_jD_it_k-r_i s_iD_jt_k,\\
 \frac{V_{ijk}}{\Delta_{ik}\Delta_{jk}}
  ={}&Y_i(Y_jt_k)-Y_j(Y_it_k)
       +r_jt_jD_it_k-r_it_iD_jt_k.
\end{aligned}
\]
Here $H_\circ t_k=0$ and the signs in the second bracket
use $Y_j\sigma=-r_jt_j$. Substitute
\eqref{con} and \eqref{eq:calc22-2}--\eqref{eq:calc22-3}.
The only differentiated entries of $\mathcal A$ are obtained for $l=k,j$ by
\[
 \Delta_{il}Y_j \mathcal A_{li}
   =Y_jq_i+D_i(Y_jr_l)-[D_i,Y_j]r_l-\mathcal A_{li}Y_j\Delta_{il}.
\]
Use the diagonal $Y_jr_j=-q_jr_j(u+2\beta)$ when $l=j$.
In the first residual replace $D_i r_l$ by
$\Delta_{il}\mathcal A_{li}-q_i$ for $l\ne i$.
After inserting the two interpolated entries per column, eliminate
$s_k=-s_i-s_j$ and $t_k=-(r_i t_i+r_j t_j)/r_k$.
The $q$ terms cancel. The coefficients of $(G_j,G_k,J_i)$ in
$U_{ijk}$ are $(s_id_{ik},-2s_i d_{ij},d_{ik}-d_{ij})$,
with remainder $-s_i d_{ij}e_j'$. In the difference
$U_{ijk}-(s_i/t_i)V_{ijk}$ collect the $G_i,G_j$ terms as
$d_{kj}G_i+d_{ki}G_j$ times the common factor in
\eqref{eq:column-v}. The remaining terms give the two $e'$ terms
of $W_k'$ and $-(d_{ij}-d_{ik})B_i$.

For the angular derivative use
\[
\begin{aligned}
 J_i&=(\Delta_{ji}r_k\mathcal A_{ji}
              -\Delta_{ki}r_j\mathcal A_{ki})/\Delta_{jk},\\
 Y_j e_i'&=\frac{r_jr_k}{t_i}Y_js_i+
 e_i'\left(\frac{Y_jr_j}{r_j}+\frac{Y_jr_k}{r_k}
                         -\frac{Y_jt_i}{t_i}\right).
\end{aligned}
\]
Differentiate $B_i=J_i-s_i e_i'$ with these formulas before
putting $J_i=s_i e_i'$. This avoids division by $s_i$.
The term containing a weight is $-2\nu q_j B_i$ and vanishes
under this substitution. The two remaining terms are the displayed
ones in $Y_jB_i$.

If the two zero-sum triples $(s_i)$ and $(r_i t_i)$ were independent,
every $\Omega_{ij}$ would be nonzero. Thus $G_i=-e_i'$ for all $i$.
For any $s_i\ne0$ the equation $W_i'=0$ would read
$(d_{ij}-d_{ik})(e_j'-e_k')=0$, a contradiction. Hence
\[
                    \boxed{\quad s_i=\eta r_i t_i,\qquad \eta\ne0.\quad}
\]
All $s_i$ are now nonzero, and $e_i'=\eta\rho$.
Equations $W_i'=0$ and \eqref{eq:column-u} give $G_i=-\eta\rho$
by addition and subtraction. This recovers the connection directly.

\subsection{Three normalized abscissas}
Put $z_i=r_i/(\eta\rho)$. The recovered connection and its first
moment are
\begin{equation}\label{eq:calc25-1}
 \mathcal A_{ij}=\eta r_i r_j\left(s_j+\frac1{r_j-r_i}\right),\qquad
 \sum_i q_i z_i=L\nu .
\end{equation}
Indeed put $P_i=(r_i-r_j)(r_i-r_k)$. Summing $D_jr_i$ over the three directions gives
\[
 q_i P_i=Lr_jr_k-\eta\rho
 \left(\sum_l r_l^2s_l-r_i Lu+r_j+r_k\right).
\]
Multiply by $r_i/P_i$ and sum, using
$\sum_i r_i^a/P_i=0,0,1$ for $a=0,1,2$ respectively.

For $j\ne i$, differentiate $\eta=s_j/(r_jt_j)$ using
\eqref{con} and \eqref{eq:calc22-2}--\eqref{eq:calc22-3}.
Substitution of \eqref{eq:calc25-1} gives
\begin{equation}\label{eq:calc25-2}
\begin{aligned}
 D_i\log\eta&=q_i(1/r_j+1/r_k)-\eta r_i(1+r_i s_i),\\
 Y_i\log\eta&=2\beta q_i-1+q_i z_i-r_i s_i .
\end{aligned}
\end{equation}
Define
\[
 m_i=-\sigma-\frac1{\eta r_i},\qquad R_i=z_i-\nu,\qquad
 A_{ij}=1/r_k,\qquad B_{ij}=\sigma/r_k+\nu\quad(i\ne j).
\]
Then
$Q_{iijj}=-q_iq_j A_{ij}$ and $T_{iijj}=-q_iq_j B_{ij}$
on the primitive idempotents. In particular
\begin{equation}\label{three:incidence}
 R_i-R_j=A_{ij}(m_i-m_j),\quad B_{ij}=-m_i A_{ij}-R_j,\quad
 \sum_i q_iR_i=0 .
\end{equation}
The $R_i$ and the $m_i$ are each pairwise distinct and compatible
with conjugation. This follows from the distinct $r_i$ and uniqueness
of the proportionality coefficient $\eta$.

For $i\ne j$, \eqref{eq:calc25-2} and the derivatives of $\sigma$
give
\[
 D_i m_j=q_i(z_i-u),\qquad
 Y_i m_j=q_i(z_i-u)/(\eta r_j).
\]
The diagonal entries follow by summation. Since $H_\circ C=H_\circ Q=0$,
$H_\circ W=-Q$ and $[H_\circ,Y_i]=0$, the quantities $u,r_i,\eta$
are radially constant. Recall that $Y_i=V_i-\sigma D_i$ here.
Returning to the angular derivative yields
\begin{equation}\label{three:normalized}
 \begin{aligned}
 D_i m_j&=q_i(R_i+\beta)-\delta_{ij},\qquad H_\circ m_j=1,\\
 V_i m_j&=-m_j\{q_i(R_i+\beta)-\delta_{ij}\}.
 \end{aligned}
\end{equation}

\paperpart{pt:spectrum}{Heights and spectral gaps on one indicatrix}{Heights and spectral gaps}
\section{The height equation}\label{spec:height}
The normalized equations obtained below can be compared with
\cite[Sections~15--16]{LMZ} and \cite[formulas (9.7)--(9.9)]{LLFinite}.
In the latter notation $\alpha_{ij},\beta_{ij}$ correspond to
$A_{ij},B_{ij}$ and the vector in the angular logarithmic
derivative is $\zeta=-Z$ in our conventions. We derive the
equations from the three-label calculation in Section~\ref{neg}.

Return to the notation of Section~\ref{h:sec:frameeq}, with
$\lambda=\kappa-1\ne0$, $I_i=a_i f_i$ and
$\langle e,e\rangle=1/\lambda$. Put
\[
 q_i=\langle I_i,I_i\rangle,\quad U_i=I_i-\lambda q_i e,\quad
 \mu_i(X)=h(U_i,X)/q_i,\quad X_i=H_{U_i},\quad Y_i=V_{U_i}.
\]
The characters $\mu_i$ are the $\theta_i$ of Section~\ref{axesec}.
Here $Y_i$ is the angular lift of $U_i$. Extend angular tensors by
zero on $e$.
We write $A_{ij}=-Q(f_i,f_i,f_j,f_j)$,
$B_{ij}=-T(f_i,f_i,f_j,f_j)$ and $P_{ij}=(A_{ij},B_{ij})$ for
$i\ne j$. These are the coefficients on each edge between two
primitive axes. The elementary character identities are
\begin{equation}\label{spec:characters}
\begin{gathered}
 \mu_i(U_j)=\delta_{ij}-\lambda q_j,\quad
 \mu_i(C_XY)=\mu_i(X)\mu_i(Y)-\lambda h(X,Y),\\
 \sum_iq_i\mu_i^2=h,\qquad \sum_iq_i\mu_i^3=C .
\end{gathered}
\end{equation}
The weights sum to $1/\lambda$, and $\sum q_i\mu_i=0$ is
the only relation up to scalars. These formulas follow by expanding
angular vectors in the idempotents. The signs of square roots of
$q_i$ will be immaterial.

Applying the character identity
$(\nabla_X\mu_i)(Y)=D(X,f_i,f_i,Y)$ of Section~\ref{h:sec:frameeq}
with $D=Q,T$ gives
\begin{equation}\label{spec:edges}
 \Nh\mu_i=-\sum_{j\ne i}q_j A_{ij}(\mu_i-\mu_j)^2,\qquad
 \Nv\mu_i=-\sum_{j\ne i}q_j B_{ij}(\mu_i-\mu_j)^2 .
\end{equation}
Indeed the values on the other primitive axes are the mixed entries
of the quartic, and the row sums on the $I_j$ vanish. The incidence formula \eqref{h:eq:inc} will be used with
$(\alpha_{ij},\beta_{ij})=(A_{ij},B_{ij})$.

\subsection{The common factor}
Put $\xi=z^\flat$. All local spectral data will be used with
their common scale. Write $\mathcal D=\nabla-\omega$ on quantities
of weight one, with $\omega$ a real one-form and $\nabla$ the
ordinary connection, including ordinary differentiation on scalars.
Thus replacing the data by $e^\varphi$ times the data replaces
$\omega$ by $\omega+\dd\varphi$. The equations are
\begin{equation}\label{spec:weighted}
\begin{aligned}
 \mathcal D_H b&=0,& \mathcal D_V b&=\xi,&
 \mathcal D_{\ho} b&=0,\\
 \mathcal D_H s_i&=\xi-b\mu_i,& \mathcal D_V s_i&=s_i\mu_i,&
 \mathcal D_{\ho}s_i&=b,\\
 s_i A_{ij}+b B_{ij}&=-\mu_j(z),&
 \mu_i(z)-\mu_j(z)&=A_{ij}(s_i-s_j) &&(i\ne j).
\end{aligned}
\end{equation}
The $H,V$ entries in the first two rows are one-forms on the
angular space. Take $b=1$, $s_i=m_i$,
$z=\sum_i R_i I_i$, $\omega(V_X)=-\xi(X)$ and $\omega$ zero
horizontally. These are precisely \eqref{three:incidence} and
\eqref{three:normalized}, since $\mu_i(z)=R_i$.
In particular the three values of $s_i$ are distinct.

\begin{prop}[Removal of the common factor]\label{spec:flat}
The form $\omega$ is closed. In a local scale in which it vanishes,
\begin{equation}\label{spec:system}
 \boxed{\begin{gathered}
 \Nh b=0,\quad \Nv_X z=-\kappa bX,\quad \ho s_i=b,\\
 V_X s_i=s_i\mu_i(X),\qquad H_X s_i=h(z,X)-b\mu_i(X),\\
 s_i A_{ij}+b B_{ij}=-\mu_j(z),\qquad
 A_{ij}(s_i-s_j)=(\mu_i-\mu_j)(z).
 \end{gathered}}
\end{equation}
In particular $z=\grad_h b$ is horizontally parallel.
\end{prop}
\begin{proof}
On a scalar of weight one the curvature of $\mathcal D$ is
$-\dd\omega$. Apply the mixed bracket \eqref{h:eq:mix} to $s_i$.
By $\mu_i(C_XY)=\mu_i(X)\mu_i(Y)-\lambda h(X,Y)$, we obtain
\begin{equation}\label{spec:common}
\begin{aligned}
 (\mathcal D_{V_Y}\xi)(X)+\kappa b h(X,Y)
   ={}& s_i\,\dd\omega(H_X,V_Y)\\
   &+\big(s_i\Nh\mu_i+b\Nv\mu_i-C_z+\xi\odot\mu_i\big)(X,Y).
\end{aligned}
\end{equation}
Here $\alpha\odot\delta=\alpha\otimes\delta+\delta\otimes\alpha$.
The second line vanishes since \eqref{spec:edges}
and \eqref{spec:weighted} give
\[
 s_i\Nh\mu_i+b\Nv\mu_i
    =\sum_j q_j\mu_j(z)(\mu_i-\mu_j)^2=C_z-\xi\odot\mu_i .
\]
Thus subtraction for two distinct $s_i$ gives
$\dd\omega(H_X,V_Y)=0$ and the asserted equation for
$\mathcal D_V\xi$. The radial mixed component vanishes by
\eqref{h:eq:mix0} on $s_i$, using radial parallelism of $\mu_i$.
Two horizontal derivatives commute on $b$ by \eqref{spec:weighted}
and horizontal flatness. Two angular derivatives on $s_i$ give zero
curvature since $\dd_\Sigma\mu_i=0$. At least one $s_i$ is
nonzero at each point, and $b=1$ in the initial scale. Hence
$\dd\omega=0$.

Choose a local primitive of $\omega$ and multiply the data by the
exponential of its negative. This gives \eqref{spec:system}.
Horizontal parallelism of $z$ follows by differentiating the
base-independent function $b$ on the common indicatrix.
\end{proof}

Along a unit-speed angular geodesic, $b''+\kappa b=0$.

\subsection{The first integral of the height equation}
Since $b$ is nowhere zero, put
$m_i=s_i/b,\ Z=z/b,\ R_i=\mu_i(Z),\ \xi_0=Z^\flat$. Then
\begin{align}
 &\sum_i q_iR_i=0,\quad R_i-R_j=A_{ij}(m_i-m_j),\quad
 B_{ij}=-m_iA_{ij}-R_j,\label{spec:normalized}\\
 &\dd_H m_i=\xi_0-\mu_i,\quad
 \dd_\Sigma m_i=-m_i(\xi_0-\mu_i),\quad
 \ho m_i=1 .\label{spec:derivatives}
\end{align}
Here $\dd_H$ takes angular labels. The first two equations for
the normalized field are immediate,
\begin{equation}\label{spec:ric}
        \Nh Z=0,\qquad \Nv_X Z=-\kappa X-\xi_0(X)Z,\qquad
        |Z|^2=-\kappa>0 .
\end{equation}
For the last assertion, $Z\ne0$ since the $R_i$ are distinct.
Let $W_i=Y_i+m_iX_i$ and keep $j\ne i$. By \eqref{spec:edges},
\[
 X_iR_j=q_i A_{ij}(R_j-R_i),\qquad
 W_iR_j=q_i(\lambda\kappa-R_j^2).
\]
Indeed $(W_i\mu_j)(Z)=-q_iR_j(R_j-R_i)$, with the derivative
taken on the covector. For the diagonal entry the corresponding
sum is $\sum_j q_j R_j(R_i-R_j)=-|Z|^2$. Thus
\begin{equation}\label{spec:defect}
 W_iR_i=q_i(\lambda\kappa-R_i^2)-(\kappa+|Z|^2).
\end{equation}
On the other hand $B_{ij}=-m_i A_{ij}-R_j$. Equation
\eqref{h:eq:inc} with $X=U_i$ gives
\[
 W_i A_{ij}=q_i(\lambda-R_j)A_{ij},\qquad
 W_i(m_i-m_j)=-q_i(R_i+\lambda)(m_i-m_j).
\]
The second formula follows directly from \eqref{spec:derivatives}.
Apply $W_i$ to $R_i=R_j+A_{ij}(m_i-m_j)$. This gives
$W_iR_i=q_i(\lambda\kappa-R_i^2)$, proving that the last
parenthesis in \eqref{spec:defect} vanishes.

Thus $|z|^2+\kappa b^2=0$. Locally a radial translation makes all
$s_i$ nonzero at once by $\ho s_i=b$. The choice of a constant
factor in the solution has no effect on the spectral ratios.

\section{A maximum principle for a finite spectrum}\label{spec:gaps}
We adapt the spectral continuation and maximum arguments of
\cite[Sections~18--19]{LMZ} and
\cite[Section~10, in particular Proposition~10.3]{LLFinite}.
Li and Liu use gaps between the moduli of representatives of
distinct factors and a phase term for a conjugate pair
\cite[formula (10.5)]{LLFinite}. We compare the three roots
directly, including pairs of equal modulus.

Write $\xi=Z^\flat$. On a fixed
indicatrix, at points where the $m_i$ are nonzero and distinct, put
\begin{equation}\label{spec:gap}
       \Phi=\prod_{i<j}\frac{|m_i-m_j|^2}{(|m_i|+|m_j|)^2}.
\end{equation}
For example, the triple $(1,-1,2)$ gives $\Phi=1/9$ despite
the tie in modulus. The function is independent of the numbering
and of any common nonzero scale. Thus $0<\Phi\le1$, and
\begin{equation}\label{spec:ratios}
           \dd_\Sigma\log(m_i/m_j)=\mu_i-\mu_j .
\end{equation}

\begin{lem}\label{spec:no-max}
The function $\Phi$ has no local maximum on this open set.
Its angular differential is bounded uniformly on the fixed
indicatrix wherever the formula applies.
\end{lem}
\begin{proof}
Conjugation permutes the three labels, so at least one label $p$
is real. By \eqref{spec:characters}, the two differences
$\mu_i-\mu_p$ for $i\ne p$ form a basis of the complexified
cotangent space. By \eqref{spec:ratios}, the two ratios $m_i/m_p$
are local coordinates if both are real. If they are conjugate,
the real and imaginary parts of one ratio are local coordinates,
since their differentials span the same complexified space.

Write $m_i=\exp(a_i+\sqrt{-1}\theta_i)$ locally. Each factor in
\eqref{spec:gap} equals
\[
  1-\frac{\cos^2((\theta_i-\theta_j)/2)}
          {\cosh^2((a_i-a_j)/2)} .
\]
Group conjugate labels together and let each real label form its
own group. Order the groups by nondecreasing $a_i$, breaking ties
arbitrarily. Increase the $a_i$ with strictly increasing speeds in
this order, equal within a group, keeping the arguments fixed.
After subtracting the speed of $p$ this is a variation of the
ratios, realized in these coordinates. Each factor is nondecreasing along this variation. A pair in different groups has strictly
increasing absolute log-modulus difference, even when it starts
at zero. Its factor therefore increases strictly unless their
quotient is negative real. Among three real numbers two
have the same sign, and a nonreal number and a real one cannot
lie on opposite rays. Hence the product increases. At equal
moduli the increase may be quadratic in time.

Both first derivatives of the last display in the relative
coordinates are bounded. For unit angular $X$, the numbers
$\mu_i(X)$ are eigenvalues of multiplication by $X$, which has
bounded coefficients in an auxiliary positive metric on the
compact indicatrix. In defining that multiplication outside the
patch keep $\lambda$ fixed, without requiring associativity.
Equation~\eqref{spec:ratios} now gives the claimed uniform bound.
\end{proof}

\section{Reconstruction and continuation of the spectrum}\label{spec:reconstruct}
For the recovery of spectral data at an endpoint compare
\cite[Lemmas~18.2--18.3]{LMZ} and \cite[Lemmas~10.1--10.2]{LLFinite}.
Here the directions of a single triangle suffice. We recover
the full insertion rank of the actual quartic at the endpoint
before invoking Proposition~\ref{coreA} there.

Let $\mathcal S$ be the open set in the chosen component of $\rankset$
where the augmented multiplication splits over $\C$. Our local
construction works on a dense open subset $\mathcal S_0$.
In dimension three, to see the density also near a split point
with isotropic directions, note that $C_{U_i}U_i=(1-2\lambda q_i)U_i$.
The three lines $J U_i$ are distinct roots of $P$ and the isotropic
condition has empty interior by the rank argument in
Lemma~\ref{regularlemma}. All subsequent restrictions removed closed
conditions with empty interior on the patch then under consideration.

\subsection{Recovery from a triangle}
Consider the points
\[
                      w_i=(m_i,R_i,-m_i R_i)
\]
on the affine quadric $z=-xy$. The direction of $w_i-w_j$ is
$[1:A_{ij}:B_{ij}]$ by \eqref{spec:normalized}. As long as the $m_i$
are distinct and the $R_i$ are not all equal, the points cannot
be collinear. Otherwise both $R_i$ and $m_i R_i$ are affine functions
of $m_i$, forcing $R_i$ to be constant by interpolation at three
distinct values.

For each $i$ choose $p,l$ such that $w_i,w_p,w_l$ form a triangle.
Take a coordinate functional $c$ nonzero on $P_{ip}-P_{il}$. Closing
the three sides gives
\[
 D_i^*=\frac{c(P_{pl}-P_{il})}{c(P_{ip}-P_{il})}
       =\frac{m_i-m_p}{m_l-m_p}.
\]
Differentiating the ratio with \eqref{spec:derivatives} gives
\begin{equation}\label{spec:recover}
 X_i D_i^*=\frac{-1}{m_l-m_p},\qquad
 Y_i D_i^*=\frac{m_i}{m_l-m_p},\qquad
 m_i=-\frac{Y_i D_i^*}{X_i D_i^*}.
\end{equation}
The formula on the left defining $D_i^*$ uses only the original
axes and quartics. Thus it can be differentiated on a neighborhood
in the total space. Once the $m_i$ are recovered, use
$R_j=-B_{ij}-m_i A_{ij}$. In particular all local choices agree.

Let $\mathcal S_1$ be the union of open subsets of $\mathcal S$ on
which the $m_i,R_i$ extend smoothly from $\mathcal S_0$, with
distinct $m_i$. We use local labels. Density makes the extensions
unique and preserves the differential identities by continuity.
A small radial translation makes all $m_i$ nonzero somewhere on
$\mathcal S_1$. Fix such a base point $x$ and a connected component
$U$ in its indicatrix of the open set defined by $\mathcal S_1$ and
$\prod m_i\ne0$.

\subsection{The spectral endomorphism}
The augmented pairing may be indefinite, so control of eigenvalues
alone does not bound the projections. Let $\Pi_i=L_{I_i}$ be the
spectral projections and $M=\sum m_i\Pi_i=L_{Me}$, with $L_a$
denoting multiplication by $a$. Extend $\Nv$ by keeping $e$ parallel.
Then
\begin{equation}\label{spec:endomorphism}
 \Nv_X M=M L_X-\xi(X)M-e\odot(M L_X Z)+(M Z)\odot X .
\end{equation}
Here $(a\odot b)v=\langle a,v\rangle b+\langle b,v\rangle a$.
Indeed the diagonal correction from the last two terms cancels,
leaving $V_X m_i=m_i(\mu_i(X)-\xi(X))$. The $(i,j)$ entry for
$i\ne j$ on the left is
\[
  (m_j-m_i)a_i a_j B_{ij}(\mu_j-\mu_i)(X).
\]
On the right the coefficient of $a_i a_j(\mu_j-\mu_i)(X)$ is
$m_iR_i-m_jR_j=(m_j-m_i)B_{ij}$.

\begin{lem}\label{spec:boundary}
If an angular curve of finite length in $U$ tends to $q$ with $\Phi$
bounded below by a positive number on its final segment, then
$q\in U$.
\end{lem}
\begin{proof}
Label the idempotents continuously along the parameter interval
of the curve $\gamma$. The character values $\mu_i(X)$ are
eigenvalues of $L_X$, hence bounded for unit $X$ by the norm of
multiplication in a fixed positive definite auxiliary metric.
Since $|Z|^2=-\kappa$, the forms $\dd_\Sigma\log m_i=\mu_i-\xi$
are bounded. Their integrals along a finite length arc converge.
Exponentiating along the interval gives finite nonzero limits
$m_i^*$, distinct by the lower bound on $\Phi$.

Use a parallel frame and a positive definite matrix norm in
\eqref{spec:endomorphism}. The coefficients involve only the
bounded multiplication, pairing, $e$ and $Z$. For arc length
$\ell(s,t)$ between parameters $s$ and $t$ one has
\[
 \|\dot M\|\le C|\dot\gamma|\|M\|,\qquad
 \|M(t)\|\le\|M(s)\|\exp\!\big(C\ell(s,t)\big).
\]
Gronwall's inequality gives the second bound, whence
$\|M(t)-M(s)\|\le C C_1\ell(s,t)$ with $C_1$ a uniform bound
on $\|M\|$. Thus the whole operator converges to a limit $M_*$.

\noindent\emph{The algebra at the endpoint.}
The roots $m_i^*$ of the limiting characteristic polynomial are
distinct. By continuity the algebra is associative and $M_*=L_{M_*e}$.
All multiplication operators commute with $M_*$ and are diagonal
in its eigenbasis. The faithful regular representation has dimension
three, so its image is the full diagonal algebra. The projectors
$\Pi_i=\prod_{j\ne i}(M-m_j\Id)/(m_i-m_j)$ converge by the gap
bound. The $I_i^*=\Pi_i^*e$ form an orthogonal basis with nonzero
weights by nondegeneracy. Thus $A_{ij},B_{ij}$ have limits, as do
$R_j=-B_{ij}-m_i A_{ij}$ and $Z$.

The $R_i$ cannot all agree since
$\sum q_i R_i=0$, $\sum q_i=1/\lambda$ and $|Z|^2=-\kappa>0$.
Join $i$ and $j$ when $A_{ij}\ne0$ at the limit.
By \eqref{spec:normalized}, vertices with different $R$ values
are adjacent, so the graph is connected. We have
\[
             Q=-\sum_{i<j}q_iq_j A_{ij}(\mu_i-\mu_j)^4 .
\]
The mixed entries and vanishing on $e$ prove the formula, which
passes to the limit. On the angular plane the character differences
$x=\mu_1-\mu_0$, $y=\mu_2-\mu_0$ are independent. Indeed a
vector annihilated by both has equal character values, and their
weighted sum vanishes on the angular plane. Since $\sum q_i\ne0$
the common value is zero, and the characters separate vectors.
The squares $x^2,y^2,(x-y)^2$ are independent by their mixed
and diagonal coefficients. For a vector $v$ in the kernel of
insertion in $Q$, insert $v$ twice. Independence forces
$q_iq_j A_{ij}(\mu_i(v)-\mu_j(v))^2=0$ for every pair.
Connectedness gives equality of all three character values,
hence $v=0$.

\noindent\emph{Continuation.}
Injectivity is open. A connected neighborhood of the endpoint in
$\rankset$ meets the final segment, so the extended arc lies in the same component of $\rankset$,
and the curvature is constant in a neighborhood of the endpoint.
Extend $M_*e$ locally as a smooth section of the augmented bundle.
Multiplication by this section has simple spectrum near the endpoint,
so its spectral projections applied to $e$ give smooth local
idempotents. The limiting triangle is noncollinear, and we can
choose $c$ in each $D_i^*$ with nonzero denominator there.
By \eqref{spec:recover}, $X_iD_i^*$ tends to $-1/(m_l^*-m_p^*)\ne0$.
The quotient $-Y_iD_i^*/X_iD_i^*$ therefore extends $m_i$ smoothly
from $\mathcal S_0$, with distinct nonzero values at $q$.
The denominators remain nonzero on a smaller neighborhood.
There the same formulas recover the $R_i$ smoothly, and density
of $\mathcal S_0$ gives agreement wherever the local labels overlap.
Hence $q\in\mathcal S_1$ and the extended arc gives $q\in U$.
\end{proof}

If $U\ne\Sigma$, join $p\in U$ to a nearest point of its complement
by a minimizing segment. Its interior lies in $U$. Along it $\Phi$
has a limit by Lemma~\ref{spec:no-max}, necessarily zero by
Lemma~\ref{spec:boundary}. Thus $\Phi(p)\le C\,d_h(p,\Sigma\setminus U)$,
so extension by zero is continuous. In either case compactness gives
a positive maximum in $U$, contrary to Lemma~\ref{spec:no-max}.

\section{Conclusion}\label{spec:finish}
\begin{proof}[Proof of Theorem~\ref{main}]
If $\OO\ne\varnothing$, Lemma~\ref{lem:rank} and
Proposition~\ref{pr:flat} give a nonempty component of $\rankset$
in a product neighborhood. Its angular curvature is constant by
Proposition~\ref{coreA}, and it contains a regular frame patch by
Lemma~\ref{const:exist}. Proposition~\ref{pr:unit} excludes
$\kappa=1$, and Section~\ref{spec:reconstruct} excludes $\kappa\ne1$.
Thus $D_y^3G=0$. Each slit tangent space is connected, so $D_y^2G$
is constant on it. Homogeneity of degree two now gives
$G(x,y)=\tfrac12 D_y^2G(x,y)[y,y]$, proving the Berwald condition.
\end{proof}

\paragraph{Use of generative AI.}
The authors used generative AI tools to explore proof strategies,
assist with symbolic calculations and revise the exposition.

\clearpage
\appendix
\renewcommand{\currentpart}{Algebraic appendices}
\fancypagestyle{algebra}{%
  \fancyhf{}
  \fancyhead[L]{\small\color{ink}\currentpart}
  \fancyhead[R]{\footnotesize Zhuoqi Li and Zheming Xu}
  \fancyfoot[C]{\thepage}\renewcommand{\headrulewidth}{.3pt}}
\pagestyle{algebra}
\phantomsection
\addcontentsline{toc}{part}{Appendices}
\section{Function fields and valuations}\label{app:places}
All fields have characteristic zero. For expansions at a place
of a one-variable function field we use the following form of
Newton--Puiseux \cite[Section~3.1]{Bartolome}. A finite extension
of $K((t))$ embeds over $K((t))$ into $K_0((t^{1/e}))$ for
some finite extension $K_0/K$ and some positive integer $e$.
To see the finiteness assertion, take a primitive element and
a Puiseux expansion over $\overline K$. Acting on its coefficients
by $\operatorname{Gal}(\overline K/K)$ produces only finitely
many series, since all satisfy the same polynomial. Choose a
finite set of coefficients distinguishing the original series
from every other series in this orbit. Every automorphism fixing
this set fixes the series. All coefficients therefore belong to
the finite extension generated by this set, since the characteristic
is zero. The same field and ramification index work for every
rational expression in the primitive element.

For a parameter $t$ of positive order we normalize
$v(t)=1$, even on a ramified cover. Thus $O(t^\alpha)$ means
$v\ge\alpha$, $o(t^\alpha)$ means $v>\alpha$, and $f\asymp g$
means that $f/g$ is a unit. We write $[f]$ for the residue of
an integral element and $[t^\alpha]f$ for a coefficient of its
chosen Puiseux expansion. The latter operation also applies to
elements with poles.
The frame specialization in Section~\ref{wedge} uses a curve
with independent coefficients. The subsequent tests in the residue
field can be kept separate or the valuation rings can be composed by
successive inverse images \cite[Tag~\stag{088Z}]{Stacks}.
Only the valuation ring is needed in
Lemma~\ref{lem:kernel-specialization}.

\begin{lem}[Preservation of the filtration]\label{lem:filtration}
Let $L=K_0((t^{1/e}))$ with valuation ring $\OO$ and maximal
ideal $\mathfrak m$. Suppose a continuous derivation $D$ of $L$
satisfies $D(K_0)\subseteq\OO$ and $Dt/t\in\OO$. Then
$v(Df)\ge v(f)$, with $v(0)=+\infty$. In particular $D$ preserves
$\OO$ and $\mathfrak m$ and induces a derivation on $\OO/\mathfrak m$.
If $D(K_0)\subseteq\mathfrak m$, this induced derivation is zero.
\end{lem}
\begin{proof}
For $f=\sum_{j\ge j_0}a_jt^{j/e}$ with $a_{j_0}\ne0$,
\[
 Df=\sum_{j\ge j_0}
       \left(Da_j+\frac je a_j\frac{Dt}{t}\right)t^{j/e}.
\]
Each parenthesis is integral. At order zero for integral $f$
only $Da_0$ can contribute. This proves all assertions.
\end{proof}

In applying the lemma we use coefficientwise differentiation at
fixed $t$ and the parameter term $(D\log t)t\partial_t$, where
$D\log t$ denotes $Dt/t$. The series formula defines a continuous
action whenever the coefficient orders are uniformly bounded below
and the logarithmic velocity has finite lower bound. It agrees on
algebraic elements with the unique extension forced by a minimal
polynomial $P$,
\[
       D\alpha=-\frac{(D_{\rm coeff}P)(\alpha)}{P'(\alpha)} .
\]
Here $D_{\rm coeff}$ differentiates the coefficients of $P$ over
its field of definition. When extending reference derivations to
an algebraic coefficient field at fixed $t$, the denominator is a
nonzero coefficient. For a moving parameter it may have positive
order. For example $u^2=t$ gives $\partial_tu=1/(2u)$.
Even $\partial_u$ preserves $K_0[[u]]$ but sends $u$ to $1$ and
hence does not descend to the residue field.

\begin{lem}[Two orders of expansion]\label{lem:expansions}
For $A=L_0[[o,l]]$ over a field $L_0$, the two natural maps into
$L_0((l))((o))$ and $L_0((o))((l))$ extend to embeddings of
$\operatorname{Frac}(A)$. Any polynomial relation over $L_0$
among a fixed tuple of fractions holds in one target if and only
if it holds in the other.
\end{lem}
\begin{proof}
Group terms by the exponent of $o$ or by the exponent of $l$.
A nonzero series retains a nonzero coefficient in either grouping.
Both maps therefore invert every nonzero denominator. In either
target the relation is equivalent to vanishing in the fraction field.
\end{proof}

For example, $1/(l-o)$ maps to $\sum_{n\ge0}o^nl^{-n-1}$ and
$-\sum_{n\ge0}l^no^{-n-1}$, respectively. These series represent
one fraction. To transport identities in Section~\ref{surf:finite}
we first identify that common source by uniqueness of the normal
recursion.

\begin{lem}[First-order specialization of a kernel]\label{lem:kernel-specialization}
Let $R$ be a valuation ring with maximal ideal $\mathfrak m$,
fraction field $K_0$ and residue field $k_0$. Let $B(T)$ be an
$m\times n$ matrix over $R[T]$. Suppose $h,h_0\in R$ satisfy
\[
 0\ne h-h_0\in\mathfrak m,\qquad
 \rank_{K_0}B(h_0)=\rank_{k_0}\overline{B(h_0)}=r .
\]
If $w\in R^n$, $\bar w\ne0$ and $B(h)w=0$, then
\[
 \overline{B(h_0)}\,\bar w=0,\qquad
 \overline{B'(h_0)}\,\bar w\in\im\overline{B(h_0)} .
\]
\end{lem}
\begin{proof}
A unit minor of size $r$ gives an identity block by invertible
row and column operations over $R$. The remaining block vanishes
by the rank over $K_0$. Hence the cokernel of $B(h_0)$ is free.
Let $\pi$ denote the quotient map and put $d=h-h_0$. Expansion
over $R$ gives, for an integral matrix $C$,
\[
    0=\pi B(h)w=d\,\pi B'(h_0)w+d^2\pi Cw .
\]
Cancel $d$ in the free module and reduce. The split block
description identifies the reduced quotient with the cokernel
over $k_0$. Direct reduction of the starting equation gives the
kernel condition.
\end{proof}

\noindent\textbf{Parameters used in the restrictions.}
Each row uses the local notation of the indicated section.
\par\smallskip
\begingroup
\small
\setlength{\tabcolsep}{4pt}\renewcommand{\arraystretch}{1.23}
\noindent\begin{tabularx}{\linewidth}{@{}ll>{\raggedright\arraybackslash}X@{}}
\toprule
Section & Parameter & Fields and order of operations\\
\midrule
\ref{polarfield} & $b$ &
Bound $s$ first, then use $N$ on coefficients. The bounds for
$A,B$ follow from the velocity table. Apply $W$ before reduction.\\
\ref{edge} & $t$ &
$X_1-(p_1/p_0)X_0$ and $U_1-(v_1/p_0)X_0$ annihilate $t$.
Use $U_0t=O(t)$ and treat the free velocity separately.\\
\ref{cone} & $o$ &
At a simple pole $D_e=\mathcal U/M$ has logarithmic velocity
$-1+O(o^2)$. Parity is local to this parameter.\\
\ref{vpoles} & $r$ &
Use $T=r\partial_r$ and $U_i=\epsilon(V_i-\lambda D_i)$. Keep the
parameter velocities. Apply the frame transport at fixed $r$.\\

\ref{amp} & $q^2=e$ &
Keep $y$ and rotation free. Bound $\sigma,\nu,\tau,\chi$
before reducing $qD,q^3V/l,q^4U/l$.\\
\ref{vertex} & $\delta=r-1$ &
On the $a$-independent field bound $W$ with $V$, then use
$\delta V,\delta^2 U$.\\
\ref{equal} & $\eta$ &
$Z,B,V$ preserve orders. The residue action of $wU$ is zero
even when $[wU\log\eta]\ne0$.\\
\bottomrule
\end{tabularx}
\endgroup

\clearpage
\renewcommand{\currentpart}{Algebraic calculations}
\section{Algebraic calculations}\label{app:calculations}

\subsection{Equal weights in the radial recursion}
Write $[3]$ for the coefficient of $\tau^3$ after setting $u=\tau^a$.
For a row $\mathcal H$ of \eqref{jp:three}, the contributing indices
are as follows. The last column uses the equations of lower weight.
\[
\begin{array}{c|l|l}
 a & ia+j=3 & \text{combination used}\\ \hline
 3 &(0,3),(1,0) & [3](\mathcal G+\mathcal E/5)\\
 2 &(0,3),(1,1) & [3]\mathcal F,\ [3]\mathcal G\\
 1 &(0,3),(1,2),(2,1),(3,0) & [3]\mathcal E,\quad\mathcal E_{30}=0
\end{array}
\]
For $a=3$, \eqref{jp:initial} cancels the $(1,0)$ term. With
$RE=0$ the remaining sum from \eqref{jp:table} is
$3(19m-16Pl)/25$. For $a=2$ the same table gives
\[
 [3]\mathcal F=-m/2-E\,TM,\qquad
 [3]\mathcal G=(29m-21Pl)/16-2E\,TM-3J\,TE.
\]
Setting these to zero and using $J=M+3/16$ gives the two transverse
equations of Section~\ref{stationlast}. For $a=1$ the pure layer
vanishes by \eqref{jp:initial} and the first integral. The lower
weights give $TM=0$ and $TA_*=J\,TE=D_*U/36$. Thus
\[
 \begin{aligned}
 [3]\mathcal E
 &=\mathcal E_{03}+\mathcal E_{12}+\mathcal E_{21}\\
 &=\frac{7m}{36}+\frac{D_*}{216}(9EMP+EU)
                    +\frac{D_*}{48}EMU\\
 &=\frac{7m}{36}+\frac{D_*}{48}(2EMP+EJU).
 \end{aligned}
\]
This is the last equation of \eqref{jp:last}.

\begingroup\linespread{1.03}\selectfont
\setlength{\abovedisplayskip}{8pt plus 2pt minus 3pt}
\setlength{\belowdisplayskip}{8pt plus 2pt minus 3pt}
\subsection{The periodic coefficient rule}\label{app:ranktests}
Subsections~B.2--B.6 give the calculations for Section~\ref{wedge}.
We use a separate basis for the null directions.
The columns are $(A_*,B_*,L_*,Q,T,\delta)$, where $A_*$ denotes
the initial coordinate formerly written $A$. Write $\mathcal R$ for $R$ in
\eqref{eq:circtest}, and $\nu=1+h^2$.

To first order, take $G=fu+gv$, $l_i=n_iG_i$ with the scale
taken out, and $q_i=n_i^2$. Write the correction in \eqref{twol} as

\begin{align*}
 b_i={}&p_i n_jn_k\{n_i l_j+(\tfrac12-q_j)G_i\}
       +p_j n_kn_i(\tfrac12-q_k)G_i
       +p_k n_i n_j(q_j-\tfrac12)G_i,\\
 B_{\rm corr}={}&\sum_{\cyc}
 \left\{l_i q_iq_k+2 l_j q_k n_i p_i n_j/p_j+
 (l_i+l_j)(q_i-3q_j)n_i p_i n_k/p_k\right\}.
\end{align*}
Write $\Pi=p_0p_1p_2$. The row from \eqref{twol}, with its covariant angular
components in $E$, is
\begin{equation}\label{eq:horizontal}
\begin{aligned}
 z_i&=n_i(E_i+\epsilon b_i),\\
 C^\#&=z_1p_0^2-z_0p_1^2
 -\sum_{\cyc}p_i(n_i p_k-p_i n_k)(E_k+\epsilon b_k)
 +\epsilon\Pi(B_{\rm corr}-b_{\rm ang}),\\
 \Pi\mathcal L&=\Pi\{(p_0\dd z_1-z_1\dd p_0)\wedge r_0
       -(p_1\dd z_0-z_0\dd p_1)\wedge r_1\}
           +C^\#p_0p_1\,r_0\wedge r_1 .
\end{aligned}
\end{equation}
Here $b_{\rm ang}$ denotes the initial scalar $b_0$.
For the normalized direction the columns and free motion are
those of Lemma~\ref{lem:free-limit} at $p=N$. In particular
$n=N\cos s+V\sin s$, $u=U$ and $v=V\cos s-N\sin s$.
\paragraph{Extracting the row.}
Let the six free coordinates be $(\ell,t,R,S,b,\delta)$ and prepend the
clock column $k$. Write $c_s=\cos s$, $s_s=\sin s$. The unperturbed
variations at the radial point are
\begin{equation}\label{eq:freevar}
\begin{aligned}
 R_*&=\ell N+tV+kU,\qquad r=R_*+\delta n,\qquad
 q=\delta p=RN+SV-tU,\\
 A&=\delta\chi_1=-\ell-\delta c_s,\qquad
 B_*^{\rm mov}=\delta\chi_2=b+R c_s+(S-k)s_s .
\end{aligned}
\end{equation}
At $s=0$ the change to the initial columns of Section~\ref{wedge} is
\[
 (A_*,B_*,L_*,Q,T,\delta)=(-\ell-\delta,b+R,t,R,S,\delta).
\]
Thus $\omega=R\wedge\ell+S\wedge t+\delta\wedge b$.

We compute the first variation as follows.
In the expression for $\mathcal G$ set $\varpi=1$ after using homogeneity. Form
\[
 \xi=\mathcal G_p,\quad m=p\times\xi-
 \sum_{w=n,U,v}\mathcal G_w\times w,\qquad
 \varphi=g\mathcal G_f-f\mathcal G_g+
              v\cdot\mathcal G_U-U\cdot\mathcal G_v .
\]
The first-order changes of $n,U,v$ are $w\times\xi$, that of $p$ is $m$,
and those of the two angular positions are $-\mathcal G,\varphi$.
Write $\Delta$ for the variation on the arguments of these formulas given by
\[
 \Delta w=w\times R_*,\qquad \Delta p=q,\qquad
 \Delta f=g\delta,\qquad \Delta g=-f\delta.
\]
In fact $\delta U=U\times r+v\delta=U\times R_*$, and the corresponding
identity holds for $v$. The first-order changes of \eqref{eq:freevar} are
\begin{equation}\label{eq:cnf}
 r^{(1)}=\Delta\xi+r\times\xi,\quad q^{(1)}=\Delta m,\quad
 A^{(1)}=-m\cdot r-p\cdot r^{(1)},\quad
 (B_*^{\rm mov})^{(1)}=\Delta\varphi-\mathcal G\delta .
\end{equation}
The last summand accounts for the change of the momentum basis.
These identities follow by differentiating the coordinate change,
using the contact equation for $A^{(1)}$. In \eqref{eq:horizontal}
one uses
\[
 z_i^{(0)}=n_iU_i,\quad
 z_i^{(1)}=(n\times\xi)_i U_i+n_i(U\times\xi)_i+n_i b_i,
 \qquad (\dd z_i)^{(j)}=\Delta z_i^{(j)}.
\]
Differentiate the factors $\Pi$ and $C^\#$ as well. This gives
$\mathcal R_0$ and the first-order row $\widetilde{\mathcal R}_1$ in periodic coordinates.
Both rows are evaluated along the free orbit.

\begin{lem}\label{lem:seven}
On primitive vectors $\widetilde{\mathcal R}_1$ has trigonometric degree at most
seven. The high rows in \eqref{eq:circtest} can be replaced by the cosine
and sine coefficients of frequencies three through seven.
\end{lem}
\begin{proof}
The changes generated by $\mathcal G$ raise the free degree bound of
three by at most four. Indeed $\xi,m,\varphi$ and their $\Delta$-variations
have degree at most four, and the possible degree-five part in
$r^{(1)}$ is proportional to $\delta$. In $A^{(1)}$ one may also use
$-\Delta\mathcal G-\varphi\delta$. In the direct correction $n_i b_i$
and $\Pi B_{\rm corr}$ the bound is six. Together with one harmonic
from $\delta\chi_2$ and one proportional to $\delta$, only degree eight
requires checking.

At either extreme frequency the leading $n$ is null and $v$ is a scalar
multiple of $n$. A variation of this common factor proportional to
$\delta$ cannot reach degree eight, since another $\delta$ is needed.
Suppress common factors, so the top $l_i$ is $n_i^2$.
Then the top correction to $z_i$ is
\[
 Z_i=m_i(m_jp_k-m_kp_j),\qquad m_i=n_i^3 .
\]
For this calculation only, $m_i$ denotes these cubes. Modulo the two
angular differentials we have $p\cdot r=0$. The part of the two-form
containing $q$ is $m_0m_1p_2\sum_i q_i\wedge r_i$, by direct cancellation.
Substitute $r_2=-(p_0r_0+p_1r_1)/p_2$, and put
$\dot Z_i=\dd_n Z_i(n\times r)$. With the degree-six contribution to
$C^\#$, including $\Pi B_{\rm corr}$, the remaining identity is
\begin{equation}\label{eq:eight}
\begin{aligned}
 &p_0\partial_{r_1}\dot Z_1+p_1\partial_{r_0}\dot Z_0
       -C^\#/p_2-m_0m_1(p\cdot p)\\
 &\hspace{12mm}=-\frac{n\cdot n}{p_2}
     \sum_{\cyc}p_i^2p_j n_i n_k(n_i^2-3n_j^2)=0 .
\end{aligned}
\end{equation}
This follows by collecting the coefficients of $p_i^2p_j$ after
multiplication by $p_2$. The corresponding formula with $m_i=n_i$ for
the cubic term has right side $p_0p_1(n\cdot n)$.

The top two-form is thus proportional to the rotational part of $\omega$.
After wedging with the angular differentials one may add
$\delta\wedge B_*^{\rm mov}$ to that part. Equivalently, retain the
extreme harmonic of $B_*^{\rm mov}$ and use $r=R_*+\delta n$.
The resulting two-form is $R\wedge\ell+S\wedge t$.
Taking the coefficient linear in $\delta$ after contraction with the
clock gives a multiple of $\omega\wedge\delta$, which vanishes.
This proves the bound. Finally $\mathscr P$ acts invertibly on the ten high
modes. Their first ten Taylor rows are an invertible Vandermonde system
on the distinct frequencies $\pm3,\ldots,\pm7$ multiplied by $i$.
\end{proof}

\paragraph{The half-turn.}
Let $X$ have basis $(\ell,t,R,S)$ and $Y$ have basis $(b,\delta)$.
Use juxtaposition for exterior products of the named basis vectors.
Shifting $s$ by $\pi$ and negating $b,\delta$ preserves the free row.
In the first-order row the part multiplying $f$ has the same parity,
and the part multiplying $g$ has the opposite parity. This follows
from $(n,v)\mapsto(-n,-v)$ in $\mathcal G$ and \eqref{eq:cnf}
and in $n_i b_i$. For example $T(n,n,v)$ changes sign, and $D_p(n)$
is fixed. The even and odd primitive spaces have dimensions four and ten.
Use coordinates $e=(e_0,e_1,e_2,e_3)$ in the even basis
\begin{equation}\label{eq:even}
 \ell tS-\ell b\delta,\quad -\ell tR-tb\delta,\quad
 \ell RS-Sb\delta,\quad tRS+Rb\delta ,
\end{equation}
and write the odd part as $Z(z)b+Z(w)\delta$ where
\begin{equation}\label{eq:odd}
 Z(z)=-z_0\ell t-z_1\ell S+z_2tR+z_3(tS-\ell R)+z_4 RS .
\end{equation}
Direct contraction with $\omega$ verifies this basis.

Set $\Pi_N=\prod N_i$, $x=\prod U_i/\Pi_N$, $y_c=\prod V_i/\Pi_N$.
In the following frequency calculations abbreviate $y_c$ to $y$.
This letter here is unrelated to the initial transverse momentum in
\eqref{ham}. For the free row, in the order $1,\cos 2s,\sin 2s$
on $e$ and $\cos s,\sin s$ on $(z,w)$, the two matrices are
$-\Pi_N^2 A/2$ and $-\Pi_N^2 B$, where
\begin{equation}\label{eq:low}
\begin{aligned}
 A&=\begin{pmatrix}
 3&-3y&3x&0\\-1&-y&x&0\\ y&-1&0&x
 \end{pmatrix},\\
 B(z,w)&=\binom{-y z_0+x z_1+y w_2+w_3+x w_4}
                  {-z_0-x z_3+w_1+y w_3}.
\end{aligned}
\end{equation}
One obtains these coefficients by inserting \eqref{eq:freevar} in
\eqref{eq:horizontal} at scale zero and replacing $c_s^2$ by $1-s_s^2$.
In particular the direction enters the low equations
through just two products of coordinates.

\paragraph{Chart change.}
Write $\gamma=1/\varpi$,
$\lambda=h/\varpi$, $\varpi^2=1+h^2$. For initial rows $N,U_0,V_0$ the normalized pair is
$\gamma U_0+\lambda V_0,-\lambda U_0+\gamma V_0$. Rotate positions
by the same matrix and multiply them by $\varpi$. Rotate momenta
and divide by $\varpi$. On the initial columns, subtract the radial
component $h\delta/\varpi^2$ and clock component $\lambda L_*$
in the new chart. The resulting free-column change $T_h$ is
\[
 \begin{aligned}
 \ell&=-A_*-\delta/\varpi^2,& t&=L_*/\varpi,&
 R&=Q-h\delta/\varpi^2,\\
 S&=\varpi T+hL_*/\varpi,&
 b&=-hA_*+\varpi^2 B_*-Q+h\delta/\varpi^2,&
 \delta_{\rm new}&=\delta/\varpi^2 .
 \end{aligned}
\]
The characteristic time changes to $\varpi s$ and the scale to
$\epsilon/\varpi$. In the row, the angular two-form gains
$\varpi^{-2}$, the horizontal form gains $\varpi$, and the clock
column gains $\varpi$. Thus the low rows are the time coefficients
of the normalized free row applied to $\bigwedge^3 T_h$. At degree $m\ge5$ in \eqref{eq:nullrows} below each frequency $j$ of the normalized
first-order row receives the multiplier
\[
 \frac{(-1)^{\lfloor m/2\rfloor}j^m\varpi^{m-1}}{m!}
           \left(1-\frac5{j^2}+\frac4{j^4}\right)
\]
on the cosine coefficient for $m$ even and the sine coefficient for
$m$ odd. This formula explains the use of the high frequencies alone.

\subsection{Ordinary directions at the cyclic frame}
\label{sec:cyclic}
Return to the primitive coordinates \eqref{eq:even}--\eqref{eq:odd}.
For a non-null direction in \eqref{eq:oneframe} put $U=U_0\cos\psi+V_0\sin\psi$ and
$V=N\times U$. By \eqref{eq:low} we may use
\begin{equation}\label{eq:xy}
 x=\cos(3\psi)/\sqrt2,\qquad y=\sin(3\psi)/\sqrt2,\qquad
 x^2+y^2=\tfrac12 .
\end{equation}
These are polynomial identities on the angle circle. The three
components of $U$ are nonzero exactly when $x\ne0$.
The cyclic permutation of right coordinates shifts $\psi$ by a third
of a turn. Its invariants in this calculation are therefore especially
short in $x,y$.

\begin{lem}\label{prop:ordinary}
If $xfg\ne0$ at \eqref{eq:oneframe}, there is no nonzero decomposable
primitive vector satisfying the limiting rows.
\end{lem}
\begin{proof}
We give the coefficient tests explicitly. Let $\mathcal R_{k}$ in this proof
mean the pair of coefficients of $\cos(ks),\sin(ks)$ in
$\widetilde{\mathcal R}_1$. The low equations are \eqref{eq:low}. Since
$x\ne0$, they imply
\[
 e=\lambda(0,x,y,1),\qquad B(z,w)=0.
\]
For this even part the seventh and sixth frequency pairs, multiplied
by $62208$ and divided respectively by $f,g$, are
\begin{equation}\label{eq:Q}
 \begin{gathered}
 Q w+\lambda(f/g)(0,0,-360x^2,144x^2y)^t,\\
 Q=\begin{pmatrix}
 19y&-121x&40x&32xy&26y\\
 34-16x^2&16xy&-16xy&161x&16x^2-43\\
 -38x&150y&-127y&80x^2-212&-27x\\
 26xy&54x^2-111&101-26x^2&-277y&-54xy
 \end{pmatrix}.
 \end{gathered}
\end{equation}
Both pairs of coefficients are independent of $z$. The last summand comes
from the even part. The normalization of
each frequency pair is common to its two rows.

\paragraph{Nonzero even part.}
For a Lagrangian plane the rank of its projection to $Y$ is either
one or two, since a three-plane in the symplectic four-space $X$ cannot
be isotropic. If the projection has rank one, the two-plane in $X$
is Lagrangian in $X$. Isotropy then allows the third vector to be
taken in $Y$, and the even part is zero. Hence when $\lambda\ne0$ the
projection has rank two. Its kernel in $X$ is the line
$(0,-x,1,-y)$ read off from the $b\delta$ coefficient of \eqref{eq:even}.
Both $Z(z),Z(w)$ contain this line. Wedging with its generator shows
that $z,w$ belong to the column space of
\[
 M=\begin{pmatrix}x^2&0\\xy&0\\0&-x\\-x&0\\1&y\end{pmatrix}.
\]
Thus \eqref{eq:Q} is the following matrix on the two coefficients of
$w$ and $\lambda f/g$, with $T=x^2$:
\[
 \begin{pmatrix}
 -2y(67T-13)&13-66T&0\\
 -32T^2-103T-43&y(32T-43)&0\\
 -4x(67T-65)&100xy&-360T\\
 16xy(5T+7)&16x(5T-8)&144Ty
 \end{pmatrix}.
\]
Its first three and last three rows have determinants
\[
 -1440x^4(4T-27)(136T-27),\qquad
 -576x^3(1344T^3-4908T^2+2453T-5805).
\]
They have no common zero for $x\ne0$. This contradicts $\lambda f/g\ne0$.

\paragraph{Zero even part.}
A rank-two projection would have nonzero $b\delta$ coefficient.
Hence $z=s_1 Z,\ w=s_2 Z$ for a single nonzero five-vector $Z$ with
\begin{equation}\label{eq:pf}
 \operatorname{Pf}(Z)=Z_3^2-Z_0Z_4-Z_1Z_2=0 .
\end{equation}
If $s_2=0$ the low rows give $z=(xj,yj,k,-j,m)$.
The third and fifth pairs, multiplied by $62208/f$ and $186624/f$,
respectively, act on $(j,k,m)$ by
\begin{equation}\label{eq:V}
 \begin{pmatrix}
 -2(472T+9)&18y&-38x\\
 -4y(160T+63)&-6(22T-21)&-28xy\\
 -6(152T+29)&174y&-90x\\
 12y(32T-5)&30(2T+1)&36xy
 \end{pmatrix}.
\end{equation}
The determinants on rows $123$ and $134$ are
$-13824x^3(412T-381)$ and $96768x^3(4T-27)$, again incompatible.

Finally let $s_2\ne0$. Put $q_j=(-1)^j\det Q_{\widehat{\jmath}}$
for $0\le j\le4$, with column $j$ deleted. If $\rank Q=4$ then $Z$
is proportional to $q$. The two necessary equations are
\[
 p(T)=\operatorname{Pf}(q)=0,\qquad
 r(T)=x^{-1}\det\!\big[B(q,0)\quad B(0,q)\big]=0 .
\]
They are still necessary if $\rank Q<4$, since then $q=0$.
Write $q=(x a,y b,y c,d,x e)$ with $a,b,c,d,e$ polynomials
of degree at most three in $T$. Indeed every cofactor has degree
at most eight in $x,y$, and its separate parities give the
displayed factors. When the fourth column is deleted the first
row has degree one, giving the sharper bound six for $d$ by parity.
The highest terms of the second and fourth rows of $Qq=0$ give
\[
 a_3-c_3+b_3-e_3=0,\qquad
 26(a_3-c_3)+54(b_3-e_3)=0 .
\]
Thus $a_3=c_3$ and $b_3=e_3$. In
\[
\begin{aligned}
 p&=d^2-Tae-(\tfrac12-T)bc,\\
 r&=(\tfrac12-T)(b-a)(b+d)+(a+d)\{(\tfrac12-T)c+d+Te\}
\end{aligned}
\]
the degree-seven coefficient of $p$ vanishes. Therefore the degree
bounds for $p,r$ are six and seven. It suffices to do the remaining
arithmetic modulo $19$, since all denominators are powers of two.
The five cofactors after the indicated factors have been removed
have the following coefficients, in descending powers of $T$:
\[
 \begin{array}{c|rrrr}
  &T^3&T^2&T&1\\\hline
  a&-3&-2&-7&4\\
  b&-4&-4&-6&2\\
  c&-3&9&1&9\\
  d&-1&-4&-5&2\\
  e&-4&9&3&-7
 \end{array}
\]
This gives
\begin{center}
\begin{tabular}{c@{\qquad}rrrrrrrr}
\toprule
&$T^7$&$T^6$&$T^5$&$T^4$&$T^3$&$T^2$&$T$&$1$\\
\midrule
$p$& &9&$-3$&1&$-5$&3&$-5$&$-5$\\
$r$&$-1$&$-9$&4&6&8&$-5$&$-9$&$-3$\\
\bottomrule
\end{tabular}
\end{center}
The degrees are preserved. A direct certificate for $up+vr=1$
modulo $19$ is
\[
 \begin{aligned}
 u&=9T^6+T^5-8T^4-8T^3+6T^2-T-7,\\
 v&=5T^5-6T^4+8T^3-6T^2-8T+5 .
 \end{aligned}
\]
The resultant is therefore nonzero in characteristic zero.
This finishes the ordinary directions.
\end{proof}

\paragraph{Fourier coefficients in \eqref{eq:Q} and \eqref{eq:V}.}
Use \eqref{eq:cnf} at \eqref{eq:oneframe}, take the exterior product on
the seven columns, and apply \eqref{eq:even} and \eqref{eq:odd}.
For a monomial $\cos^j s\sin^k s$ the coefficient at exponential
frequency $m$ is
\[
 2^{-j-k}i^{-k}
 \sum_{j+k-2a-2b=m}(-1)^b\binom ja\binom kb .
\]
First extract the two pairs in question in $s$, then use the same rule
in $\psi$. Only multiples of three occur for the latter angle. Replace
the cosine and sine of $3\psi$ by $\sqrt2 x,\sqrt2 y$ and reduce $y^2$.
This gives \eqref{eq:Q} and \eqref{eq:V}. The two gradient components
can be extracted separately at $(1,0)$ and $(0,1)$. The determinants
can be evaluated by fraction-free elimination \cite{Bareiss}.

\subsection{The gradient directions}
\label{sec:exceptional}
We can assume that the gradient in the initial frame has general
projective direction. Indeed, adjoin a transcendental $\beta_*$ and
use a constant rotation to put the gradient on the line
\begin{equation}\label{eq:gradparam}
 (1+\beta_*,i(\beta_*-1)).
\end{equation}
Both the original and the new squared lengths are nonzero. We may
take a common scalar factor out of the high rows since they are linear
in the gradient. The initial frame is still generic over this enlarged
field. We can therefore specialize the gradient separately in each
exceptional case, leaving its angular derivatives unrestricted.

\paragraph{Two linear systems.}
At the cyclic frame the direction parallel or perpendicular to a
general gradient is general on the direction circle. In the first case
$(f,g)$ is proportional to $(1,0)$, in the second to $(0,1)$.
In each case we can test nonexistence at
$x=1/\sqrt2$, $y=0$. Indeed a solution for the generic direction would
specialize to a projective solution there, by dividing the primitive
coordinates by one of least order. The displayed rows are regular
at this point.

Write $j=\sqrt2$. The even part is $\lambda(0,1/j,0,1)$.
In the parallel case the cosine of frequency six, scaled by $62208$,
is $-180\lambda$. In the perpendicular case the sine of frequency
three with the same multiplier is $-612j\lambda$. Hence $\lambda=0$.
By decomposability write $z=t w$ if $w\ne0$. On the column
$(w_0,w_1,w_2,jw_3,w_4)^t$ the two low equations followed by the
pairs of frequencies $(3,7)$ or $(4,6)$ are, up to row factors,
\begin{equation}\label{eq:gradarray}
\begin{aligned}
 D_\parallel&=\begin{pmatrix}
 0&t&0&1&1\\-2t&2&0&-t&0\\
 -548t&185&424&216t&-38t\\-64&528t&120t&115&630\\
 0&-121&40&0&0\\52&0&0&161&-70
 \end{pmatrix},\\[2pt]
 D_\perp&=\begin{pmatrix}
 0&t&0&1&1\\-2t&2&0&-t&0\\
 226&12t&104t&-338&251\\-266t&116&260&-t&18t\\
 -38&0&0&-172&-27\\0&-21&22&0&0
 \end{pmatrix}.
\end{aligned}
\end{equation}
Here the low equations are the two entries of $B$ in \eqref{eq:low}.
Starting with these and the high rows multiplied by $62208$, the
additional factors are $(j,2,j,2,j,2)$ and $(j,2,3/j,3/4,j,1/4)$.
Eliminate two variables in the last two rows. Equivalently, omitting
row four and then row three gives the following determinants:
\[
\begin{array}{c|rr}
 \parallel&160t(14585t^2-80531)&-80(87315t^2+11996)\\
 \perp&144(11171t^2-16852)&-24t(1485t^2+14738).
\end{array}
\]
Neither pair has a common root. For $w=0$, take the coefficients
of $t$ acting on the corresponding $z$ column. Their kernel is the
line $z=(1,0,0,-j,c)$ with $c=-490/19$ or $44/3$, respectively.
The Pfaffian is $2-c\ne0$.

\subsection{The three alignments}\label{app:alignedrank}
Choose the sign of the unit direction so $x=0$, $y=1/j$.
Then $f,g$ are both nonzero. We record the calculation of the kernel
and of its first derivative together. Use the primitive basis as
in \eqref{eq:low}. Augment the fifteen rows by the two columns
obtained by differentiating in $x$ on the vectors
\[
 z=(0,-y,-2y,1,0),\quad (0,0,0,0,1),\qquad w=e=0 .
\]
Call the two extra unknowns $p_*,q_*$. Here $x$ is a local parameter,
since $x_\psi=-3y$, $y_\psi=0$. The derivatives of $f,g$ do not
contribute, as the two vectors are annihilated separately by both gradient
parts. A change of column basis adds only elements of the image
to these two derivatives.

The even low rows give $e_0=e_1=0$. The seventh pair gives
$19 w_0+26w_4=34 w_0-43w_4=0$, so $w_0=w_4=0$.
The odd low rows then give
\[
 Z=z_0+p_*,\qquad w_1=Z-w_3/j,\qquad w_2=Z-jw_3 .
\]
The third pair and the sine of frequency five give
\[
 \begin{pmatrix}30&9&-38\\156&63&-14\\12&5&6\end{pmatrix}
 \begin{pmatrix}jz_1+z_3\\jz_2+2z_3\\q_*\end{pmatrix}=0.
\]
Its determinant is $2592$. Finally the fourth and sixth pairs give
\begin{equation}\label{eq:alignarray}
 \begin{pmatrix}
 264&-271/3&768&-320\\348&616/3&-1344&560\\
 204&23&-320&0\\-57&-10&-368&0
 \end{pmatrix}
 \begin{pmatrix}Y\\ Z\\w_3/j\\p_*\end{pmatrix}=0,\quad
 Y=(f/g)(e_2-e_3/j).
\end{equation}
The two sets of multipliers on the high rows after $62208$ are
$(1,1/j,1/j)/f$ and $(1/j,1,j,1)/g$.
Seven times the first row plus four times the second gives
$120Y+7Z=0$ after division by $27$. Twenty-three times the third
minus twenty times the fourth gives $8Y+Z=0$ after division by $729$.
All four unknowns vanish.

Thus the kernel has at most three dimensions. It has exactly three
by the three columns of Section~\ref{wedge}, with the two $z$ directions just
displayed and one even direction. Since $\bar D\bar L BC\ne0$ at the cyclic frame,
the construction applies there even if $H(N,gU-fV,N)$ vanishes. The two $z$ directions span a
projective line of decomposable vectors by \eqref{eq:pf}.
They account for the entire decomposable locus in the kernel.
Indeed on $cP+dJ+eW$ the Pl\"ucker relation indexed by $(12,2345)$
gives $-e^2=0$, so the displayed line is $\mathbb P(\Span\{P,J\})$.
The calculation $p_*=q_*=0$ proves that the derivative into the
cokernel is injective on their span. These ranks hold generically on
the aligned locus by the same nonzero minors.

\subsection{The null directions and the rulings of the normal quadric}
\label{sec:nullaxis}
At $h=i$ the cyclic frame admits one extra plane. We show that its
possible first-order motions project to one of the two lines on
$N^2=1$ through the cyclic normal. In particular the tilt
\begin{equation}\label{eq:tilt}
 \dot N=U_0,\qquad \dot U_0=-N,\qquad \dot V_0=0
\end{equation}
is transverse. We use the bilinear dot product throughout.

\paragraph{A regular primitive.}
Write $e=(u+iv)/\sqrt2$, $m=(u-iv)/\sqrt2$, $[a,b]=i\,a\times b$,
so $[n,e]=e$, $[e,m]=n$, $[m,n]=m$. Put
\[
 \rho=(1-ih)/\sqrt2,\qquad \eta=(1+ih)/(1-ih),\qquad
 E=e+\eta m,\quad t=-i\rho s,\quad \mu=-i\epsilon/\rho .
\]
Normalize the gradient to $m+\gamma e$ with
$\gamma=(f-ig)/(f+ig)$, absorbing the common factor in $\epsilon$.
The Hamiltonian divided by $\rho$ is
$\mathbf p\cdot E+\mu(D_m-\gamma D_e)/2+O(\mu^2)$, with
$D=D_{\mathbf p}(n)$ from Section~\ref{oneframe}. Subscripts are
constant-direction derivatives in $n$. The free field $X_0$ has
$n'=e-\eta m$, $e'=\eta n$, $m'=-n$, $\mathbf p'=0$.
For the ambient Laplacian $\Delta$ put
\[
 G=(1-\gamma\eta)(\eta D_{mmmm}-4D_{mm}-(\Delta D)_{mm})/72
                                      -\gamma D/2 .
\]
Then $X_0 G=(D_m-\gamma D_e)/2$. Indeed for any homogeneous quartic,
Euler's identity and $\Delta=\partial_n^2+2\partial_e\partial_m$ give
\[
 X_0D_{mm}=\tfrac12(\Delta D)_m-9D_m-\eta D_{mmm},\;
 X_0(\Delta D)_{mm}=-2(\Delta D)_m,\; X_0D_{mmmm}=-4D_{mmm}.
\]
As in Section~\ref{oneframe}, lift $G$ homogeneously as
$G(\zeta_m/\zeta_e)/\zeta_e$ and use its time-$\mu$ map.
It preserves the contact form and removes the first perturbation.
The change of free initial data is killed by the free annihilator
by Lemma~\ref{lem:free-limit}, also at $\eta=0$.

\paragraph{Evaluation on a plane.}
Use $\mathbf p=N$ and initial frame $(N,e_0,m_0)$. Prepend the
clock $k$ to $(\ell,x,U,V,b_\circ,d)$, with $U,V$ scalar coordinates.
For $\delta\zeta_e=0,\ \delta\zeta_m=d$ the free columns are
\[
\begin{aligned}
 \mathbf r&=\ell N+x m_0+kE+d\int_0^t m,\quad
 \mathbf q=U N+V e_0-(x+\eta V)m_0,\\
 \alpha&=-\mathbf p\cdot\mathbf r,\quad
 \beta=b_\circ+\int_0^t m\cdot(\mathbf q+[\mathbf r,\mathbf p]),\quad
 \Omega=d\wedge b_\circ+U\wedge\ell+V\wedge x .
\end{aligned}
\]
These follow from $\mathbf r'=dm$, $\delta(\mathbf p\cdot E)=0$
and the angular velocity $\mathbf p\cdot m$. In fact, with
$C_j=\sum_{r\ge0}(2\eta)^r t^{2r+j}/(2r+j)!$ and $v_0=e_0-\eta m_0$,
\[
 \int_0^t m=t m_0-C_2N-C_3v_0,\qquad
 \beta=b_\circ-C_2U+C_1(V-k)+d(2C_4-tC_3).
\]
Use
$\delta w=[w,\mathbf r]$ for $w=n,e,m$, $\delta\mathbf p=\mathbf q$,
$\delta\eta=d$. With dot gradients, put
$s_G=G_{\mathbf p}$, $v_G=[\mathbf p,s_G]-\sum_w[G_w,w]$,
$\phi=G_\eta$. The first changes, as in \eqref{eq:cnf}, are
\[
 \begin{aligned}
 w^{(1)}&=[w,s_G],\quad \mathbf p^{(1)}=v_G,\quad
 \mathbf r^{(1)}=\delta s_G+[\mathbf r,s_G],\quad
 \mathbf q^{(1)}=\delta v_G,\\
 \alpha^{(1)}&=-\delta G-\phi d,\qquad\beta^{(1)}=\delta\phi .
 \end{aligned}
\]
In \eqref{eq:horizontal} use $i\mathbf r,\rho E,i\rho\mu$ for the old
axis, direction and scale, omitting $b_{\rm ang}$ by
Lemma~\ref{lem:free-limit}. Write $L=27\Pi\mathcal L/\rho$ and
$R_0+\mu R_1=(\alpha\wedge\beta\wedge L)(k,\cdot)$ modulo $\mu^2$.
Indeed $\dd\chi_1\wedge\dd\chi_2=-i\alpha\wedge\beta/\rho^2$
and the clock changes by $-i\rho$. Put $F_j=[t^j]R_0$, $T_j=[t^j]R_1$.
Besides $F_0,\ldots,F_4$ use
\begin{equation}\label{eq:nullrows}
 H_j=T_j+\frac{5\sigma T_{j-2}}{j(j-1)}
       +\frac{4\sigma^2 T_{j-4}}{j(j-1)(j-2)(j-3)},\qquad 5\le j\le14 .
\end{equation}
Here $\sigma=-2\eta$ since $n''=2\eta n$. In the original time
the rule uses $\sigma=\nu$ and the original coefficients.

\paragraph{The special fiber.}
Use the dual Lagrangians
$\mathcal J=(x,\ell+4U,b_\circ)$, $\mathcal K=(V,(U-\ell)/5,d)$,
naming vectors by their columns. The factor four is forced by
$H_7(x,l\ell+uU,b_\circ)=2(4l-u)/27$. In the spin and radial
directions $\delta e_0=-l e_0$, $\delta\mathbf p=u\mathbf p$,
so $u=4l$ stabilizes $\mathbf p\otimes e_0^{\otimes4}$.
Use primitive coordinates $(\lambda,X,Y,D_*)$ given on the
graph $\mathcal J+\mathcal K X$ by $(1,X,X^\#,\det X)$, where
\[
 X=\begin{pmatrix}p&c&b\\c&q&a\\b&a&r\end{pmatrix},\quad
 Y=\begin{pmatrix}P&C&B\\C&Q&A\\B&A&R\end{pmatrix},\qquad
 X^\#=\lambda Y,\quad Y^\#=D_*X,\quad XY=\lambda D_* I .
\]
Here $\#$ is the adjugate. The equations hold also at $\lambda=0$
by homogeneity and density of graphs. At the cyclic null point
\[
 R_0=(B-R)/5+b+p+t(D_*/5-Q-a-c)
       -3t^2C/2-5t^3(b+r)/2+5t^4Q/4 .
\]
Thus $C=Q=0$, $b=-r$, $c=D_*/5-a$, $R=B+5(p-r)$.
Successively $H_{11}=-25r/72$, $H_9=-35a/108$,
$180H_8=10B+17P$ give $r=b=a=0$ and $10B=-17P$.
Now $PA=0$, $AB=D_*^2/5$, $-A^2=D_*p$ by the second adjugate
equation, so $D_*=A=c=0$. Then $H_7=-2q/27$ gives $q=0$.
Since $pP=0$, $PR=B^2$, $R=B+5p$, we get $B(P-B)=0$,
hence $P=B=0$. Finally $H_5=5p/36$ gives $p=R=0$.
Only $\lambda$ remains. Conversely on this plane $v_*$ one finds
$R_1=-t/3+\gamma t^2-5t^4/6$, so it passes every test.

\paragraph{Checking the scalar evaluations.}
For the individual summands use the following representative of $L$.
Set $\theta_i=\mathbf p_i\mathbf r_i$, $w=E+i\mu b$, $z_i=n_i w_i$,
$S=\sum_{\cyc}\mathbf p_i(n_i\mathbf p_k-\mathbf p_i n_k)w_k$,
where $b$ here is the vector in Appendix~\ref{app:ranktests}.
Take the cyclic average of
\[
 27i\Pi(\dd z_1\wedge\theta_0-\dd z_0\wedge\theta_1
            -z_1\dd\theta_0+z_0\dd\theta_1)
       +27(S-i\mu\Pi B_{\rm corr})\theta_0\wedge\theta_1 .
\]
Indeed $\dd\mathbf r_i=-i\mathbf r_j\wedge\mathbf r_k$ and
$\sum\theta_i=-\alpha$ cancel the two squares in \eqref{eq:horizontal}
modulo $\alpha$. Cycling preserves the row by Section~\ref{oneframe}.

At $\eta=0$ use $n=N+t e_0$, $m=m_0-tN-t^2e_0/2$. In the basis
$(N,e_0,m_0)$, componentwise multiplication times $\sqrt3$ has unit
$N$ and $e_0m_0=N$, $e_0^2=m_0$, $m_0^2=e_0$. Assign weights
$(1,0,-1,0,1,2,-2)$ to the columns starting with $k$.
Pulling back by $\diag(1,z,z^{-1})$ changes the two squares to
$\upsilon m_0,\upsilon^{-1}e_0$ with $\upsilon=z^3$. The cyclic shift acts diagonally by
$1,\omega,\omega^2$, where $e_0=(1,\omega,\omega^2)/\sqrt3$.
A cyclic sum of products of $a$ entries is $3^{1-a/2}$ times
the unit component of the product of the corresponding shifted vectors.
With hats denoting evaluation at $t=1$ in this product, a triple of
weight $w$ satisfies
\[
 z^w R_0(z)=\widehat R_0,\qquad
 z^w R_1(z)=z^2\widehat R_{1,m}+\gamma\widehat R_{1,e}.
\]
Indeed the free $n,e,m$ transform by the diagonal map with additional
factors $1,z^{-1},z$. The formula follows by substitution in $G$ and the columns above,
canceling the clock weight. For a triple of weight $w$ the two
terms can only contribute to orders $j$ with $j+w$ congruent to
$2,0$ modulo three, respectively. Thus, for example, on $r$ of weight $-3$ the
order eleven term is $[\upsilon^2]\widehat R_{1,m}$. In the three
terms $\alpha^{(1)}\beta L_0$, $\alpha\beta^{(1)}L_0$, $\alpha\beta L_1$
this gives $5/54+5/216-25/54=-25/72$. On $P$ of the same weight
the top coefficient vanishes and $[\upsilon]\widehat R_{1,m}$
is $-1/45+1/540+31/270=17/180$, as used for $H_8$.

\paragraph{The ruling.}
At $\lambda=1$, $X=0$ we have $\delta Y=\delta D_*=0$.
Vary the frame by $\delta N=\xi e_0+\psi m_0$,
$\delta e_0=-\psi N$, $\delta m_0=-\xi N$. At fixed $v_*$ we obtain
\[
 \delta R_0=3\psi-2\eta t,\qquad
 \delta R_1\equiv\psi t^5/4+(\xi/9-95\eta/108)t^6
                                      \pmod{\{\deg_t\le4\}} .
\]
To check this use $n=(1+\eta t^2)N+(t+\eta t^3/3)(e_0-\eta m_0)$,
$m=m_0-\int_0^t n$ to first order. With $W=k,Y_1=x,Z_1=\ell+4U$,
the column $b_\circ$ pairs only with $\beta$, so $R_0=-L_0(W,Y_1)$ and
\[
 R_1=(\alpha^{(1)}\wedge L_0)(W,Y_1,Z_1)-L_1(W,Y_1).
\]
Here $L_0(W,Z_1)=5t-4\eta+2\xi+5\eta t^3/3$ and
$L_0(Y_1,Z_1)=-7+20\psi t-7\eta t^2$. The projection in
\eqref{eq:nullrows} adds $5\eta/18$ to the change of $T_6$.

Allowing the plane to vary, $H_{11},F_3,H_9,H_7$ still give
$r=b=a=q=0$ to first order. Then $F_0,F_1$ give $p=-3\psi$,
$c=-2\eta$. Since the cofactor $R$ has zero differential, the
term $R/18$ in $H_5$ drops out. The next two equations are
\[
 0=\psi/4-5p/36=2\psi/3,\qquad
 0=\xi/9-65\eta/108+8c/27=\xi/9-43\eta/36 .
\]
The first residual equals $-\tfrac12\delta\sum_i E_i^4$ at $e_0$,
since $e_{0,i}^3=1/(3\sqrt3)$ and $\delta E=-\psi N+\eta m_0$.
Thus the projected tangent lies along $e_0$. Under \eqref{eq:tilt},
$\xi=\psi=\dot\lambda_0/\sqrt2$ and therefore
\begin{equation}\label{eq:nullrank}
 \delta(F_0,\ldots,F_4,H_5,\ldots,H_{14})=0
       \quad\Longrightarrow\quad
                \delta X=\dot h=\dot\lambda_0=0 .
\end{equation}
Conjugation interchanges the two rulings and replaces $\gamma$ by
its reciprocal. The tilt works at both null points.

\endgroup

\subsection{The constant term on the rotation circle}
In \eqref{eq:rtest}, take the columns in the order
$\partial_2 M_{12},fg^2,Kf,fM_{22},gM_{12}$. After using
$u^2+v^2=u/4$, the common factor $-ua^2d/512$ leaves the row
\[
       (96,\ 196/4-113,\ 96,\ 160/4+56,\ 400/4-68).
\]
Division of the original constant term by $ua^2d/16$ therefore
multiplies this row by $-1/32$, giving $(-3,2,-3,-3,-1)$.
Only the generic point is needed for this division.

\subsection{Diagonal coefficients on the ratio curve}\label{app:diagonal}
In Section~\ref{freeline} the first two diagonal equations give
$j_0=(H_0-p_0)/t$ and $j_1=(H_1-p_1)/(1+t)$. Hence
\[
 p_0j_1-p_1j_0=\frac{p_0 H_1}{1+t}-\frac{p_1 H_0}{t}
                      +\frac{p_0p_1}{t(1+t)} .
\]
The substitution $p_0=\alpha+\sigma p_1$ gives the nonzero
quadratic coefficient $\sigma/(t(1+t))$ in the nonlinear case.

For the angular diagonal in Section~\ref{vpoles} take $i,j,k$
distinct and keep degree two in $M$. In the moving slots of
Section~\ref{angtable}, $g_i=M+O(1)$ gives
\[
 V_iq_j=-2q_iq_jM+O(1),\qquad
 \Pi_{ij}=-M(q_j\xi_i+q_i\xi_j)+O(1).
\]
The raw entries of $N=\beta T$ satisfy $N_{jjkk}=-q_jq_kM+O(1)$
and $N_{ijkk}=O(1)$. In $\mathcal N_i^V N(j,j,k,k)$ the two
weight derivatives at fixed $g$ give $4q_iq_jq_kM^2$. The four
slot corrections each give $-q_iq_jq_kM^2$. In
$\mathcal N_j^V N(i,j,k,k)$ only replacement of the first slot
by the $\xi_j$ component contributes at degree two. Indeed
$\Pi_{jj}$ is proportional to $\xi_j$ to first order in $M$, and a slot list containing all three labels gives
an entry of order $O(1)$. The second row therefore contributes
$-q_iq_jq_kM^2$ before subtraction. Division by $q_jq_k$ gives
$\epsilon^2K_i=q_i+O(\epsilon)$ as used in the weighted sum.

\subsection{The rotation argument}\label{app:rotation}
Here $X,Y$ are the parallel lifts of Section~\ref{dens} on the
oriented frame, and $R$ is rotation. Write $p=(Xk,Yk)^{\mathsf t}$
and $H=(k_{;ij})$. In Section~\ref{equal} the identity
$k_{;12}k_2-k_{;22}k_1=0$ says that $H$ sends the second
direction into the gradient line. Two independent choices of that
direction give $\im H\subseteq\langle p\rangle$. The same inclusion
follows in Sections~\ref{infspin} and~\ref{vertex} from the vanishing
of the transverse and mixed entries. By symmetry $H=\lambda pp^{\mathsf t}$.
Since $p\cdot p\ne0$, take $\widehat p=p/\sqrt{p\cdot p}$ on a
finite extension. For $D=X,Y$,
\[
 D\widehat p=\frac{Dp}{\sqrt{p\cdot p}}-
             \frac{p(p\cdot Dp)}{(p\cdot p)^{3/2}}=0 .
\]
But rotation differentiates the components by \eqref{jp:rotation}
and the frame identities, so
\[
 0=[X,Y]\widehat p=KR\widehat p
       =K(\widehat p_2,-\widehat p_1)^{\mathsf t}.
\]
This contradicts $K\ne0$ at the generic point of the chosen patch.

\clearpage
\pagestyle{plain}
\phantomsection
\par\bigskip
\begingroup
\small\raggedright
\setlength{\parindent}{0pt}
\begin{minipage}{\linewidth}
\textsc{Zhuoqi Li}\\
Dongguan Middle School Songshan Lake School, Dongguan, Guangdong, China\\
\emph{E-mail address:} \href{mailto:lizhuoqi1997@icloud.com}{\texttt{lizhuoqi1997@icloud.com}}

\medskip
\textsc{Zheming Xu}\\
Department of Mathematics, Pohang University of Science and Technology,\\
Pohang 790-784, Republic of Korea\\
\emph{E-mail address:} \href{mailto:zhemingxu@postech.ac.kr}{\texttt{zhemingxu@postech.ac.kr}}
\end{minipage}\par
\endgroup
\end{document}